\documentclass[11pt, a4paper]{amsart}

\usepackage{amssymb}
\usepackage{amsmath}
\usepackage{hyperref}
\usepackage{fullpage}
\usepackage{etoolbox}
\usepackage{enumitem}
\usepackage[all]{xy}
\usepackage{xcolor}
\usepackage{tikz-cd}
\usepackage[normalem]{ulem}
\usepackage{mathtools}

\numberwithin{equation}{subsection}

\newtheorem{theorem}[equation]{Theorem}
\newtheorem{lemma}[equation]{Lemma}

\newtheorem{proposition}[equation]{Proposition}

\newtheorem{corollary}[equation]{Corollary}

\newtheorem*{introtheorem}{Main theorem}

\theoremstyle{definition}
\newtheorem{definition}[equation]{Definition}
\newtheorem{assumption}[equation]{Assumption}
\newtheorem{condition}[equation]{Condition}
\newtheorem{remark}[equation]{Remark}

\theoremstyle{remark}

\allowdisplaybreaks[1]

\newcommand{\Z}{\mathbb{Z}}
\newcommand{\Q}{\mathbb{Q}}
\newcommand{\R}{\mathbb{R}}

\newcommand{\cA}{\mathcal{A}}
\newcommand{\cB}{\mathcal{B}}

\newcommand{\cT}{\mathcal{T}}

\newcommand{\cO}{\mathcal{O}}
\newcommand{\cH}{\mathcal{H}}

\newcommand{\sG}{\mathsf{G}}

\newcommand{\sS}{\mathsf{S}}

\newcommand{\ra}{\rightarrow}
\newcommand{\ira}{\hookrightarrow}

\newcommand{\xra}{\xrightarrow}

\newcommand{\Lie}{\operatorname{Lie}}

\newcommand{\Ad}{\operatorname{Ad}}
\newcommand{\ad}{\operatorname{ad}}

\newcommand{\Spec}{\operatorname{Spec}}

\newcommand{\Rep}{\operatorname{Rep}}

\newcommand{\ind}{\mathrm{ind}}

\newcommand{\Tr}{\operatorname{Tr}}
\newcommand{\Gal}{\operatorname{Gal}}
\newcommand{\Id}{\operatorname{Id}}
\newcommand{\ff}{\mathfrak{f}}
\newcommand{\fg}{\mathfrak{g}}
\newcommand{\fh}{\mathfrak{h}}
\newcommand{\fp}{\mathfrak{p}}

\newcommand{\fw}{\mathfrak{w}}

\newcommand{\sfG}{\mathsf{G}}
\newcommand{\ol}{\overline}

\newcommand{\isoarrow}{\stackrel{\sim}{\longrightarrow}}

\newcommand{\DY}{\mathrm{DY}}

\newcommand{\Hom}{\operatorname{Hom}}

\newcommand{\supp}{\operatorname{supp}}

\newcommand{\Fr}{\mathrm{Fr}}

\DeclareMathOperator{\Mod}{Mod-}
\DeclareMathOperator{\res}{res}

\DeclareMathOperator{\End}{End}
\DeclareMathOperator{\Red}{Red}

\DeclareMathOperator{\HW}{HW}

\DeclareMathOperator{\der}{der}
\DeclareMathOperator{\cpt}{c}

\newcommand{\abs}[1]{\left\lvert#1\right\rvert}

\newcommand{\psimeq}{\overset{\oplus p}{\sim}}
\newcommand{\Pic}{\operatorname{Pic}}

\title{Reduction to depth zero and Gelfand--Graev representations}
\author{Kazuma Ohara}
\address[K. Ohara]{Universität Bonn\\
	Mathematisches Institut\\
	Endenicher Allee 60\\
	53115 Bonn\\
	Germany}
\email{kohara@math.uni-bonn.de}
\thanks{The first-named author was partially supported by the European Research Council (ERC) under the
European Union’s Horizon 2020 research and innovation programme (grant agreement n° 950326).}
\author{Cheng-Chiang Tsai}
\address[C.-C. Tsai]{Academia Sinica, Institute of Mathematics, 6F, Astronomy-Mathematics Building, No. 1, Sec. 4, Roosevelt Road, Taipei 106319, Taiwan\vskip.1cm
also at National Sun Yat-Sen University and National Taiwan University}
\email{chchtsai@as.edu.tw}
\thanks{The second-named author is supported by AS grant AS-IV-115-M07 and NSTC grants 115-2628-M-001-002 and 114-2115-M-001-009.}

\begin{document}
\begin{abstract}
Let $G$ be a quasi-split connected reductive group over
a non-archimedean local field $F$ of residue
characteristic $p$.
Assume that $G$ splits over a tamely ramified extension
of $F$, that $p\ne2$, and that $p$ does not divide the
order of the absolute Weyl group of $G$.
Let $R$ be an algebraically closed field of characteristic zero, $\overline{\mathbb Z}_\ell$, or $\overline{\mathbb F}_\ell$, where $\ell$ is banal for $G$ in the latter two cases.

Dat and Fintzen decompose the category of smooth
$R$-representations of $G(F)$ into direct factors
$\Rep_R^{\phi,I}(G(F))$, indexed by a wild inertia
parameter $\phi$ and a cohomological invariant $I$.
For each factor, they construct equivalences with
the category of depth-zero $R$-representations of
$G^0(F)$ for a twisted Levi subgroup $G^0$ of $G$.
In this paper, we prove that for each $\phi$ and Whittaker datum $(U, \psi)$ for $G$, there is a unique $I$ for which the associated
Gelfand--Graev representation $W_{\psi} = \operatorname{ind}_{U(F)}^{G(F)}(\psi)$ has a nonzero projection
to $\Rep_R^{\phi,I}(G(F))$.
We also prove that there is a Whittaker datum
$(U^0,\psi^0)$ for $G^0$ such that every equivalence of Dat and Fintzen for $\Rep_R^{\phi,I}(G(F))$ identifies the projection
of $W_\psi$ with the depth-zero summand of the
Gelfand--Graev representation $W_{\psi^0}$ associated with $(U^0, \psi^0)$.
The $G^0(F)$-conjugacy class of $(U^0,\psi^0)$ is
characterized by an explicit compatibility condition
in the dual Lie algebra of $G$.
As a corollary, these equivalences preserve generic
representations for the corresponding Whittaker data.
We establish this preservation of generic representations more generally over
any nonzero commutative
$\mathbb Z[\mu_{4p^\infty},1/\sqrt p]$-algebra.
\end{abstract}
\maketitle
\tableofcontents

\section*{Introduction}

In this paper, we prove that the reduction-to-depth-zero
equivalences of Dat and Fintzen preserve Gelfand--Graev
representations, and hence generic representations, under the assumptions specified below.

Let $F$ be a non-archimedean local field of residue
characteristic $p$, and let $G$ be a quasi-split connected
reductive group over $F$ that splits over a tamely ramified
extension.
We assume that $p\ne2$ and that $p$ does not divide the order
of the absolute Weyl group of $G$.
For simplicity, we first describe our results for complex
representations.

Dat and Fintzen \cite{2026arXiv260212333D} decompose the
category of smooth complex representations $\Rep(G(F))$ of $G(F)$ into direct
factors indexed by a wild inertia parameter $\phi$ and a $G(F)$-conjugacy class $I$ of $F$-rational embeddings of a torus $S_\phi$ into $G$:
\[
\Rep(G(F)) = \prod_{\phi, I} \Rep^{\phi, I}(G(F)).
\]
Here, $\phi$ records the restriction of an $L$-parameter
to wild inertia, and $I$ ranges over the rational classes
in a geometric conjugacy class $I_\phi$ determined by $\phi$.
For $\iota\in I$, put $G^0=Z_G(\iota(S_\phi))$.
By \cite[Theorem~3.4.11]{2026arXiv260212333D}, a
Heisenberg--Weil coefficient system $\mathcal W_\iota$
determines an equivalence
\[
 I_{\mathcal W_\iota}\colon
 \Rep^1(G^0(F))
 \isoarrow
 \Rep^{\phi,I}(G(F)),
\]
where $\Rep^1(G^0(F))$ is the subcategory of $\Rep(G^0(F))$ consisting of depth-zero representations. Thus, this equivalence reduces questions about each direct factor to questions about depth-zero representations of a twisted Levi subgroup.

This paper concerns the behavior of Gelfand--Graev
representations under the equivalence $I_{\mathcal W_\iota}$.
For a Whittaker datum $(U,\psi)$ for $G$, the corresponding Gelfand--Graev representation $W_{\psi}$ is defined as the compact induction $\ind_{U(F)}^{G(F)}(\psi)$.
An irreducible
smooth complex representation $\pi$ is called $\psi$-generic
if 
\[
 \Hom_{G(F)}(W_\psi,\pi)\ne0.
\]
Hence, the Gelfand--Graev representation encodes the genericity of irreducible smooth representations.
Generic representations play a central role in the normalization of
the local Langlands correspondence.
The local Langlands correspondence predicts a partition
of the irreducible smooth representations of $G(F)$
into finite sets called $L$-packets, indexed by $L$-parameters.
In the expected internal parametrization of tempered
$L$-packets, the generic representation for a fixed
Whittaker datum corresponds to the trivial enhancement (see \cite[Introduction]{Kal13}).
Moreover, the Gelfand--Graev representation has a corresponding role
in the recently developed categorical local Langlands correspondences.
The categorical local Langlands correspondence seeks to
extend the classical correspondence to an equivalence
of suitable derived categories.
In the formulation of Fargues and Scholze, the two sides
are categories of sheaves on the stack of $G$-bundles on
the Fargues--Fontaine curve and of coherent sheaves on
the stack of $L$-parameters.
The former provides a geometric setting for smooth
representations of $G(F)$.
The conjectured equivalence is normalized by requiring
that the structure sheaf of the stack of $L$-parameters correspond
to the Whittaker sheaf defined by $W_\psi$
\cite[\S~I.10]{FS26}.
In addition, for unramified groups with $\overline{\mathbb Q}_\ell$-coefficients, Zhu's tame categorical correspondence
sends the depth-zero Gelfand--Graev representation to
the structure sheaf of the stack of tame $L$-parameters
\cite[Theorem~1.6(4) and Lemma~4.133]{Zhu25}.
Therefore, establishing compatibility of the equivalence
$I_{\mathcal W_\iota}$ with Gelfand--Graev representations
is an essential step toward applying reduction to depth
zero to local Langlands correspondences.

\subsection*{Main results}

The following statement summarizes
Proposition~\ref{prop:unique-Whittaker-component},
Corollary~\ref{cor:nonzero-GG-comparison},
Proposition~\ref{prop:preservation-genericity}, and
Theorem~\ref{thm:preservation-banal} over $\mathbb C$.

Fix a wild inertia parameter $\phi$ in the Dat--Fintzen decomposition
and a Whittaker datum $(U,\psi)$ for $G$.
For each $G(F)$-conjugacy class $I\subseteq I_\phi$, we write $e_{\phi,I}$ for the central projection onto
$\Rep^{\phi,I}(G(F))$.
Dat and Fintzen predict that $(U,\psi)$ determines
a unique class $I$ for which $e_{\phi,I}(W_\psi)\ne0$,
and that the inverse image of this component under
$I_{\mathcal W_\iota}$ is the depth-zero summand
of a Gelfand--Graev representation
\cite[\S~4.3.1]{2026arXiv260212333D}.
Our results establish this expectation.

\begin{introtheorem}

There is a unique rational conjugacy class
$I\subseteq I_\phi$ such that
\[
 e_{\phi,I}(W_\psi)\ne0.
\]
For $\iota\in I$, the group $G^0=Z_G(\iota(S_\phi))$
is quasi-split, and there is a Whittaker datum
$(U^0,\psi^0)$ for $G^0$ such that, for every
Heisenberg--Weil coefficient system $\mathcal W_\iota$, we have
\[
 I_{\mathcal W_\iota}
 \bigl((W_{\psi^0})^{\le0}\bigr)
 \simeq e_{\phi,I}(W_\psi).
\]
Here $(W_{\psi^0})^{\le0}$ denotes the depth-zero summand
of $W_{\psi^0}$.
In particular, for every irreducible
$\pi^0\in\Rep^1(G^0(F))$, we have
\[
 I_{\mathcal W_\iota}(\pi^0)
 \text{ is }\psi\text{-generic}
 \quad\Longleftrightarrow\quad
 \pi^0\text{ is }\psi^0\text{-generic}.
\]
For $\iota' \in I_{\phi} \smallsetminus I$, the representation $I_{\mathcal W_{\iota'}}(\pi^0)$ is not $\psi$-generic for any irreducible representation $\pi^0\in\Rep^1(G_{\iota'}(F))$ where $G_{\iota'}:=Z_G(\iota'(S_\phi))$.
\end{introtheorem}

The datum $(U^0,\psi^0)$ is characterized up to
$G^0(F)$-conjugacy by the following condition in the
dual Lie algebra $\fg^*$ of $G$.
Choose a maximal torus in the Borel
subgroup with unipotent radical $U$, and let $\delta$
be half the sum of the corresponding positive
absolute coroots.
Using a fixed nontrivial additive character $\Psi$
of $F$, choose regular nilpotent elements $n^*$ and
$n^{0,*}$ representing $(U,\psi)$ and $(U^0,\psi^0)$,
respectively, with $n^*$ of $\delta$-weight $-1$.
Let $X^*$ be the semisimple functional obtained from
the realizing elements in the Dat--Fintzen construction,
so that $Z_G(X^*)=G^0$.
Then the compatibility condition is given by
\[
 \Ad^*(G(F))(X^*+n^{0,*})
 \cap
 \bigl(n^*+{}^\delta_{\ge0}\fg^*(F)\bigr)
 \ne\emptyset,
\]
where $\Ad^*$ denotes the coadjoint action and
${}^\delta_{\ge0}\fg^*$ is the sum of the nonnegative
$\delta$-weight spaces in $\fg^*$.

\subsection*{More general coefficient rings}

We also prove comparison results over more general
coefficient rings.
Let $R$ be a nonzero commutative
$\mathbb Z[\mu_{4p^\infty},1/\sqrt p]$-algebra,
and we consider the representations and coefficient
systems over $R$.
We impose a normalization condition on
Heisenberg--Weil coefficient systems
(Assumption~\ref{assumption:HW-initial-normalization})
and prove that, for every coefficient system
$\mathcal W_\iota$ satisfying this condition,
there is a positive integer $a$ such that
\begin{equation}\tag{$\dagger$}
\label{eq:intropinftyequiv}
 I_{\mathcal W_\iota}
 \bigl((W_{\psi^0})^{\le0}\bigr)^{\oplus p^a}
 \simeq e_{\phi,I}(W_\psi)^{\oplus p^a}.
\end{equation}
This comparison implies the preservation of generic
representations, which in fact holds without
Assumption~\ref{assumption:HW-initial-normalization}
(Proposition~\ref{prop:preservation-genericity}).

In the banal setting, we obtain the actual isomorphism as follows. 
Let $N_{G^0}$ be the product of all primes dividing the
pro-order of at least one compact open subgroup of
$G^0(F)$.
A prime $\ell$ is called banal for $G^0$ if
$\ell\nmid N_{G^0}$.
If $R$ is a $\overline{\mathbb Z}[1/N_{G^0}]$-algebra,
then we prove in Theorem~\ref{thm:preservation-banal} an
isomorphism
\[
 I_{\mathcal W_\iota}
 \bigl((W_{\psi^0})^{\le0}\bigr)
 \simeq e_{\phi,I}(W_\psi)
\]
under Assumption~\ref{assumption:HW-initial-normalization}.
This applies, for example, to algebraically closed
fields of characteristic zero or of characteristic
$\ell$ banal for $G^0$, and to
$\overline{\mathbb Z}_\ell$ for such a prime $\ell$.
Let us remark that Assumption~\ref{assumption:HW-initial-normalization} is automatic when
$\Pic(R)=0$, as is the case for these examples.

\subsection*{Reduction to depth zero via Hecke algebra isomorphisms}

Over $\mathbb C$, we also consider the equivalences
arising from the Hecke algebra isomorphisms of
\cite{AFMO24,AFMO24b}.
We formulate a compatibility condition for Hecke algebra isomorphisms determined by
the Whittaker datum and prove that any support-preserving
Hecke algebra isomorphism satisfying this condition
induces an equivalence that identifies the projections
of the Gelfand--Graev representations onto the
corresponding Bernstein blocks
(Theorem~\ref{thm:AFMO-preservation}).

\subsection*{Method of proof}

We briefly explain the proofs of the main results.
We adapt arguments of Yang \cite{MR4464221} to smooth
representations of $p$-adic groups and obtain a
description of the depth filtration on Gelfand--Graev
representations.
In particular, we describe $(W_{\psi^0})^{\le0}$ as the
compact induction of a character of an open
pro-$p$ subgroup of $G^0(F)$.
Combining this with a formula for $I_{\mathcal W_\iota}$ on compactly induced representations, we obtain a description of
$I_{\mathcal W_\iota}((W_{\psi^0})^{\le0})$ as a compact induction.

Using the Moy--Prasad filtrations of the twisted Levi
subgroups in the Dat--Fintzen construction, we define
a family $(K_t,\rho_t)$, indexed by $t>0$, where $K_t$
is an open pro-$p$ subgroup of $G(F)$ and $\rho_t$ is
a character of $K_t$.
We say that two smooth representations $\pi_1$ and
$\pi_2$ of $G(F)$ are $p^\infty$-equivalent
if $\pi_1^{\oplus p^a}\simeq\pi_2^{\oplus p^b}$ for
some nonnegative integers $a$ and $b$.
We use the preceding description of $I_{\mathcal W_\iota}((W_{\psi^0})^{\le0})$ and a comparison of Heisenberg representations to show that
$I_{\mathcal W_\iota}((W_{\psi^0})^{\le0})$ is
$p^\infty$-equivalent to $e_{\phi,I}\left(
   \ind_{K_\epsilon}^{G(F)}(\rho_\epsilon)
 \right)$
for sufficiently small $\epsilon>0$.
Using the depth filtration on $W_\psi$, we also show
that $e_{\phi,I}(W_\psi)$ is $p^\infty$-equivalent to $e_{\phi,I}\left(
   \ind_{K_{t_{\mathrm{end}}}}^{G(F)}
     (\rho_{t_{\mathrm{end}}})
 \right)$
for a suitable $t_{\mathrm{end}}>0$.
We further prove that the representations
$e_{\phi,I}(\ind_{K_t}^{G(F)}(\rho_t))$ are mutually
$p^\infty$-equivalent for $0<t\le t_{\mathrm{end}}$.
This follows by comparing the projections of the compact
inductions at $t$ and $t\pm\epsilon$ for each of
the finitely many parameters $t$ in this interval
at which $(K_t,\rho_t)$ changes and for a sufficiently small $\epsilon$.
Combining these comparisons, we prove
\eqref{eq:intropinftyequiv}.

To pass from $p^\infty$-equivalence to an isomorphism,
we work with Bernstein components on the depth-zero side.
The description of the endomorphism
rings of the projections of Gelfand--Graev representations in
\cite{MR1981032,DHKM24banal} reduces the problem to a
cancellation statement for finite projective modules over an invariant ring.
The obstruction is a $p$-primary torsion class in a
Picard group.
We prove that this obstruction vanishes for the relevant
invariant rings over $\overline{\mathbb Z}[1/N_{G^0}]$ under the assumption that $p$ does not divide the order of the absolute Weyl group of $G$.

\subsection*{Structure of the paper}

In Section~\ref{sec:depth-GG}, we describe the terms
of the depth filtration on Gelfand--Graev
representations as compact inductions.
In Section~\ref{sec:techinicallemma}, we recall
relevant results of Dat and Fintzen
\cite{2026arXiv260212333D} and record the technical
lemmas needed for the comparison, with some Lie algebra results proved in Appendix \ref{appendix:inductionforwhittakerquadruples}.
In Section~\ref{sec:Kos}, we prove
\eqref{eq:intropinftyequiv} and the preservation of
generic representations.
Combining this with the cancellation argument in Appendix~\ref{sec:cancellation}, we prove the preservation of the Gelfand--Graev representations over banal coefficient rings in Section~\ref{sec:main}.
In Section~\ref{sec:AFMOsection}, we prove the
preservation of the projections of the Gelfand--Graev representations under equivalences induced by compatible
Hecke algebra isomorphisms.

\subsection*{Acknowledgments}
The authors thank Sean Cotner, Jean-Fran{\c{c}}ois Dat, Stephen DeBacker, Arnaud Eteve, Jessica Fintzen, and Tasho Kaletha for
helpful discussions during the preparation of this paper.
The first-named author thanks OpenAI for providing free access to ChatGPT through the ChatGPT for Academic Researchers program. The second-named author thanks the University of Bonn for their hospitality during his visits, where part of the work was done.

\subsection*{AI disclaimer}

This project began in 2025 and was largely completed in August 2026. Up to that point, the authors had used AI only to obtain background information on commutative algebra from GPT-5.6 Sol (OpenAI) for Proposition~\ref{prop:class-group-invariants}. During the subsequent months, while finalizing the manuscript, the authors used GPT Astra (OpenAI) and Claude Fable (Anthropic) to assist with writing and proofreading, identifying typographical errors and potential mistakes, searching the literature, and suggesting simplifications of existing arguments, mainly those in Appendix~\ref{sec:cancellation} and some in \S\ref{subsec:Induction_of_Whittaker_quadruples}. AI contributed no new ideas beyond suggestions for simplifying arguments that the authors had already developed. The authors take full responsibility for the content of the paper.

\section{Notation and assumptions}

\subsection{General notation}

We fix a prime number $p$ and an algebraic closure $\overline{\mathbb Q}$ of $\mathbb Q$.
We denote by $\overline{\mathbb Z}$ the ring of algebraic integers in $\overline{\mathbb Q}$.
For each positive integer $n$, we write $\mu_{n} = \left\{
\zeta \in \overline{\mathbb Z} \mid \zeta^{n} = 1
\right\}$.
We also write $\mu_{p^\infty}=\bigcup_{m\ge0}\mu_{p^m}$ and $\mu_{4p^\infty}=\bigcup_{m\ge0}\mu_{4p^m}$.
For each prime $\ell\ne p$, fix an algebraic
closure $\overline{\mathbb Q}_\ell$ of $\mathbb Q_\ell$ and an
embedding $\overline{\mathbb Q}\hookrightarrow
\overline{\mathbb Q}_\ell$.
We write $\overline{\mathbb Z}_\ell$ for the integral closure
of $\mathbb Z_\ell$ in $\overline{\mathbb Q}_\ell$.
We denote by $\overline{\mathbb F}_\ell$ the residue field of $\overline{\mathbb Z}_\ell$.
Unless otherwise specified, all representations are smooth, and tensor products and Hom spaces of representations are
taken over the coefficient ring in use.

For a commutative ring $R$ and a locally profinite group $H$,
let $\Rep_R(H)$ denote the category of smooth
$R$-representations of $H$.
For a representation $(\rho, V_{\rho})$ of $H$, we will often identify $\rho$ with its representation space $V_{\rho}$ by abuse of notation.
For a subgroup $K$ of $H$ and $h \in H$, we denote $hKh^{-1}$ by $^hK$. If $\rho$ is a representation of $K$, we write $^h\!\rho$ for the representation $x\mapsto \rho(h^{-1}xh)$ of $^h\!K$.
For a smooth representation $(\rho, V_{\rho})$ of a closed subgroup $K$ of $H$, we define the compactly induced representation $\left(
\ind_{K}^{H}(\rho), \ind_{K}^{H}(V_{\rho})
\right)$ of $\rho$ as the right regular representation of $H$ on
\[
\ind_{K}^{H}(V_{\rho}) = \left\{
f \colon H \to V_{\rho} \ \middle|\
\begin{array}{l}
f \text{ is smooth and compactly supported modulo } K,\\
f(kh) = \rho(k)(f(h)) \quad (k \in K,\ h \in H)
\end{array}
\right\}.
\]
Here, a function $f \colon H \to V_{\rho}$ is called smooth if there exists a compact open subgroup $K_f$ of $H$ such that $f(hk) = f(h)$ for all $h \in H$ and $k \in K_f$.

For a closed subgroup $K\subseteq H$, a smooth character
$\theta:K\to R^\times$, and $(\pi,V)\in\Rep_R(H)$, put
\[
\begin{aligned}
 V^{(K,\theta)}
 &=\{v\in V \mid \pi(k)v=\theta(k)v\text{ for all }k\in K\},\\
 V_{(K,\theta)}
 &=V/\langle\pi(k)v-\theta(k)v \mid k\in K,\ v\in V\rangle_R,
\end{aligned}
\]
where $\langle\pi(k)v-\theta(k)v \mid k\in K,\ v\in V\rangle_R$ is the $R$-submodule generated
by the indicated elements.
We write $V^K=V^{(K,1)}$.

For any module $V$, we write $\Id_V$ for the identity map on $V$.

\subsection{Notation for $p$-adic groups}

Let $F$ be a non-archimedean local field of residue characteristic $p$.
We write $\cO_{F}$ for the ring of integers of $F$ and $\mathfrak{p}_{F}$ for the maximal ideal of $\cO_{F}$.
We write $\ff=\cO_F/\fp_F$ and fix an algebraic closure $\overline\ff$ of $\ff$.
Let $\operatorname{ord}:F^\times\to\mathbb Z$ be the normalized valuation extended to $F$ by $\operatorname{ord}(0)=\infty$.
On a finite extension $E/F$, we use the extension of $\operatorname{ord}$ to $E$ without
renormalizing it, and write $\cO_E$, $\fp_E$, and $\ff_E$ for its
ring of integers, maximal ideal, and residue field.
For a linear algebraic group $G$ over $F$ and an algebraic field extension $E$ of $F$, we write $G_{E}$ for the base change of $G$ to $E$.
We denote by $\Lie(G)$ the Lie algebra of $G$ and by $\Lie^{*}(G)$ the dual of $\Lie(G)$.
We also write $\Lie(G)=\mathfrak g$ and $\Lie^*(G)=\mathfrak g^*$,
and use $\langle Y^*,Z\rangle$ for the evaluation pairing for $Y^{*} \in \Lie^*(G)$ and $Z \in \Lie(G)$.
For $g \in G$, we denote by $\Ad(g)$ (resp.\ $\Ad^{*}(g)$) its adjoint action (resp.\ coadjoint action) on $\Lie(G)$ (resp.\ on $\Lie^{*}(G)$).
We also denote by $\ad^{*}$ the coadjoint action of $\Lie(G)$ on $\Lie^{*}(G)$.

We fix a smooth additive character
$\Psi:F\ra\mu_{p^\infty}\subseteq\mathbb Z[1/p,\mu_{p^\infty}]^\times$ that is trivial on
$\fp_F$ but non-trivial on $\cO_F$. We denote its scalar extension to a $\mathbb Z[1/p,\mu_{p^\infty}]$-algebra $R$ by the same
symbol.

Let $k \in \{F, \ff\}$.
Suppose that $G$ is a connected reductive group defined over $k$.
We write $G^{\der}$ for the derived subgroup of $G$.
For a closed subgroup $M$ of $G$, we denote by $N_{G}(M)$ (resp.\ $Z_{G}(M)$) the normalizer (resp.\ centralizer) of $M$ in $G$.

For a split torus $S$ over $k$, we denote by $X^{*}(S)$ and $X_{*}(S)$ the (algebraic) character group and cocharacter group of $S$, respectively.
Let $\langle \phantom{x},\phantom{x} \rangle$ denote the canonical pairing on $X^{*}(S) \times X_{*}(S)$.
For a maximal split torus $S$ of $G$, let $\Phi(G, S)$ denote the relative root system of $G$ with respect to $S$.
For $\alpha \in \Phi(G, S)$, let $U_{\alpha} \subset G$ denote the corresponding root subgroup.
We denote by $\mathfrak g_\alpha$ the $S$-weight space of weight
$\alpha$.
We write $W_G(S)=N_G(S)/Z_G(S)$ for the relative Weyl group.
We write $W_{\mathrm{abs}}(G)$ for the absolute Weyl group of $G$.
For a maximal torus $T$ of $G$, we also write $\Phi(G,T)$
for the absolute root system, and the corresponding root subgroups
are understood over a splitting field of $T$.
We use the same notation after extension of the ground field.

Suppose that $G$ is quasi-split and let $B$ be a Borel subgroup of $G$ defined over $k$ with unipotent radical $U$.
Let $S$ be a maximal split torus of $G$ contained in $B$.
We denote by $\Phi(G, S)^{+}_{B}$ and $\Delta(G, S)_{B}$ the set of positive roots and the set of simple roots of $\Phi(G, S)$ determined by $B$, respectively.
If the Borel subgroup $B$ is clear from the context, we omit the subscript $B$ and simply write $\Phi(G, S)^{+}$ and $\Delta(G, S)$ instead of $\Phi(G, S)^{+}_{B}$ and $\Delta(G, S)_{B}$.
We also write $\Phi(G, S)^{-} = - \Phi(G, S)^{+}$.
For a smooth character $\psi \colon U(k) \to \mu_{p^\infty}$, we say that $\psi$ is \emph{nondegenerate} if the restriction of $\psi$ to $U_{\alpha}(k)$ is non-trivial for every $\alpha \in \Delta(G, S)$ following \cite[1.2~Definition]{MR1981032}.
A \emph{Whittaker datum} for $G$ is a pair $(U, \psi)$, where $U$ is the unipotent radical of a Borel subgroup $B$ of $G$ defined over $k$, and $\psi$ is
a nondegenerate character of $U(k)$. 
We use the same notation $\psi$ for its scalar extension to a $\mathbb Z[1/p,\mu_{p^\infty}]$-algebra $R$.

Suppose that $G$ is defined over $F$.
We denote by $\cB(G,F)$ the enlarged Bruhat--Tits building
of $G$, and by $\cA(G,S,F)$ the apartment attached to a
maximal split torus $S$.
For $x\in\cB(G,F)$, let $[x]_G$ denote its image
in the reduced building of $G$.
For a subgroup $H\subseteq G(F)$, write $H_x$ and
$H_{[x]_G}$ for the stabilizers of $x$ and $[x]_{G}$, respectively.
We use analogous notation for buildings over finite extensions
of $F$.
Let $x\in\cB(G,F)$.
We denote by $G(F)_{x,0}$ the group of $\cO_{F}$-points of the connected parahoric group scheme of $G$ associated to the point $x$, and by $G(F)_{x,0+}$ the pro-$p$ radical of $G(F)_{x,0}$.
Let $\sfG_x^\circ$ be the connected reductive quotient of the special
fibre of this parahoric group scheme. Thus,
$\sfG_x^\circ(\ff)=G(F)_{x,0}/G(F)_{x,0+}$.
For $x\in\cB(G,F)$ and $r\ge0$, let $G(F)_{x,r}$
denote the Moy--Prasad filtration subgroup of depth $r$
\cite{MP94,MP96}.
For a maximal split torus $S$, a point
$x\in\cA(G,S,F)$, a root $\alpha\in\Phi(G,S)$,
and $r\in\mathbb R$, we denote by $U_\alpha(F)_{x,r}$ the corresponding root subgroup filtration.
We use analogous notation for Lie algebra lattices,
allowing arbitrary real depths.
A subscript $r+$ denotes the union over depths $s>r$.
For a torus, these filtrations are independent of $x$,
so we omit $x$ from the notation.
For the dual Lie algebra and $r\in\mathbb R$, we define
\[
\begin{aligned}
 \mathfrak g^*(F)_{x,r}
 &= \left\{Y^*\in\mathfrak g^*(F) \mid
      \langle Y^*,\mathfrak g(F)_{x,(-r)+}\rangle\subseteq\fp_F \right\},\\
 \mathfrak g^*(F)_{x,r+}
 &= \left\{Y^*\in\mathfrak g^*(F) \mid
      \langle Y^*,\mathfrak g(F)_{x,-r}\rangle\subseteq\fp_F \right\}.
\end{aligned}
\]
For $a\le b$, we write $G(F)_{x,a:b}=G(F)_{x,a}/G(F)_{x,b}$
whenever this is a group quotient, and use the same convention for
Lie algebra and dual Lie algebra lattices.
We use analogous filtration notation over finite extensions of $F$.
For a unipotent subgroup $U\subseteq G$ and $r\ge0$,
we also write $U(F)_{x,r}=U(F)\cap G(F)_{x,r}$.

\subsection{Notation for Whittaker data}\label{subsec:coefficients-and-points}
For a Whittaker datum $(U,\psi)$, write
$W_\psi=\ind_{U(F)}^{G(F)}(\psi)$ for the Gelfand--Graev
representation over the coefficient ring under consideration.

Suppose that $G$ is quasi-split and splits over a tamely ramified extension of $F$. Fix a Borel subgroup $B=TU$ and
a maximal split torus $S\subseteq T$, and let
$\overline B$ be the Borel subgroup opposite to $B$ with respect to $T$.
For a Whittaker datum $(U,\psi)$, we call an absolutely special
point $\fw\in\cA(G,S,F)$ (see \cite[Definition~7.11.1]{KalethaPrasad}) \emph{adapted to $(U,\psi)$} if
\[
 \psi\restriction_{U(F)_{\fw,0+}}=1
 \qquad
 \text{and}
 \qquad
 \psi\restriction_{U_\alpha(F)\cap G(F)_{\fw,0}}\ne1
 \quad(\alpha\in\Delta(G,S)).
\]
Such a point $\fw$ always exists. Indeed, choose the pinning corresponding to $\psi$ via $\Psi$ (see \cite[discussion following Definition 5.1]{DHKM24banal}), and let $\fw$ be the associated Chevalley valuation. Then $\fw$ is absolutely special \cite[Lemma G.2]{KalethaSupercuspidal}, and the adaptedness follows from the Bruhat–Tits parametrization of the root groups and the fact that $\Psi\circ\operatorname{Tr}_{E/F}$ has conductor $\fp_E$ for every finite tamely ramified extension $E/F$. Fix such a point $\fw$ and choose a rational cocharacter
$\delta\in X_*(S\cap G^{\der})\otimes_{\mathbb Z}\mathbb Q$
with $\langle\alpha,\delta\rangle=1$ for every
$\alpha\in\Delta(G,S)$, and put $\fw_t=\fw+t\delta$.
Then for every $t\ge0$, we have
\[
 \psi\restriction_{U(F)_{\fw_t,t+}}=1
 \qquad
 \text{and}
 \qquad
 \psi\restriction_{U_\alpha(F)\cap G(F)_{\fw_t,t}}\ne1
 \quad(\alpha\in\Delta(G,S)).
\]

For an algebraic representation $V$ of a split torus, we write ${}^\delta_sV$
for its $\delta$-weight-$s$ subspace, and use
${}^\delta_{\ge s}V$, ${}^\delta_{>s}V$, ${}^\delta_{\le s}V$, and
${}^\delta_{<s}V$ for the corresponding sums of weight spaces.
For rational $\delta$, choose $N\ge1$ such that $N\delta$ is an
integral cocharacter, and weight $s$ means weight $Ns$ for $N\delta$.
This convention is independent of $N$.
For Lie algebra lattices, we put
\[
 {}^\delta_s\mathfrak g(F)_{x,r}
 =
 \bigl({}^\delta_s\mathfrak g(F)\bigr)
 \cap\mathfrak g(F)_{x,r},
\]
and use the induced notation on lattice quotients.
We use analogous notation for sums of weight spaces
and for the dual Lie algebra.
We write ${}^\delta_{>0}G$ and ${}^\delta_{<0}G$ for the unipotent
subgroups associated with the positive and negative weights of
$\delta$, respectively.

We will use the following tameness assumptions.
\begin{assumption}\label{hyp:P}
The group $G$ splits over a tamely ramified extension of $F$, $p\ne2$, and
$p\nmid |W_{\mathrm{abs}}(G)|$.
\end{assumption}

\section{Depth filtration on the Gelfand--Graev representation}\label{sec:depth-GG}

In this section, we describe the depth filtration on the
Gelfand--Graev representation $W_{\psi} = \ind_{U(F)}^{G(F)}(\psi)$
by establishing an analogue of
\cite[Section~6]{MR4464221} for representations of $p$-adic groups.

\subsection{The set-up}\label{subsec:depth-GG-setup}

Throughout this section, let $R$ be a nonzero commutative algebra over $\mathbb{Z}[\mu_{p^{\infty}}, \frac{1}{p}]$.
Let $G$ be a quasi-split connected reductive group over $F$
that splits over a tamely ramified extension of $F$, and let
$B$ be a Borel subgroup with unipotent radical $U$.
Let
$\psi \colon U(F) \to \mu_{p^{\infty}} \subseteq \mathbb{Z}[\mu_{p^{\infty}}, \frac{1}{p}]^{\times}$
be a nondegenerate smooth character.
Choose a maximal split torus $S\subseteq B$ and an absolutely
special point $\fw\in\cA(G,S,F)$ adapted to $(U,\psi)$, and use the notation $\delta$, $\fw_t$, and $\overline B$ as in
Section~\ref{subsec:coefficients-and-points}.
In this section, all characters are smooth and take values
in $\mu_{p^{\infty}}$.
For a smooth character 
$
\chi \colon H \to \mu_{p^{\infty}} \subseteq \mathbb{Z}[\mu_{p^{\infty}}, \frac{1}{p}]^{\times}
$
of a locally profinite group $H$, we use the same symbol $\chi$ for its scalar extension to $R^\times$.
We note the following.
\begin{lemma}
\label{lemma:basechangeofnontrivialcharacter}
Let $H$ be a locally profinite group and let
$\chi:H\to\mu_{p^\infty}\subseteq \mathbb{Z}[\mu_{p^{\infty}}, \frac{1}{p}]^\times$ be a smooth character.
Suppose that $\chi(h) \neq 1$ for $h \in H$.
Then the element $1 - \chi(h)$ is invertible in $\mathbb{Z}[\mu_{p^{\infty}}, \frac{1}{p}]$ and $R$.
In particular, if $\chi$ is non-trivial, its extension to $R^\times$ is also non-trivial.
\end{lemma}
\begin{proof}
Write $\zeta = \chi(h) \in \mu_{p^{\infty}} \smallsetminus \{1\}$.
Suppose that $\zeta$ has order $p^m$ for $m \ge 1$.
Then we have 
\[
\prod_{\substack{1\le a\le p^m\\(a,p)=1}}(1-\zeta^a)=p.
\]
Hence, $1-\zeta$ is a unit in $\mathbb{Z}[\mu_{p^{\infty}}, \frac{1}{p}]$ and in $R$.
In particular, we obtain that $\chi(h) \neq 1$ in $R$.
\end{proof}

Let $H$ be a pro-$p$ group.
For a smooth $R$-representation $(\pi, V)$ of $H$ and a smooth character $\theta$ of $H$, we define a map $p_{(H, \pi, \theta)} \colon V \to V^{(H,\theta)}$ as 
\[
p_{(H, \pi, \theta)}(v)
= 
\int_{H} \theta(h)^{-1} \cdot \pi(h)(v) \,dh
:= \frac{1}{[H:H']}\sum_{h\in H/H'}\theta(h)^{-1} \cdot \pi(h)(v), 
\]
where $H'$ is any sufficiently small open normal subgroup of $H$ fixing $v$ and contained in $\ker\theta$.
Since $p \in R^{\times}$, this is independent of $H'$.
It is an idempotent and induces an isomorphism $V_{(H,\theta)} \simeq V^{(H,\theta)}$.
In particular, the functor $V \mapsto V^{(H, \theta)}$ is exact and commutes with direct sums.

For $r\ge0$, let $\Rep_R^{\le r}(G(F))$ denote the
depth-$\le r$ direct factor of $\Rep_R(G(F))$, and write
$V^{\le r}$ for the projection of $V$ to this factor.
Hence,
\[
V\in\Rep^{\le r}_{R}(G(F))
\quad\Longleftrightarrow\quad
V=\sum_{x\in\cB(G,F)} V^{G(F)_{x,r+}},
\]
see \cite[Appendix~A]{MR2485794} for the depth decomposition over
$\mathbb{Z}[1/p]$-algebras. 

\subsection{A description of the depth filtration}
\label{subsec:A description of the depth filtration}

In this subsection, we describe the depth filtration on the Gelfand--Graev representation $W_{\psi} = \ind_{U(F)}^{G(F)}(\psi)$ following \cite[Section~6]{MR4464221}.
For $t \ge 0$, we define an open subgroup $U^{\DY}_{t}$ of $G(F)$ as
\[
U^{\DY}_{t} = \left(
G(F)_{\fw_{t}, 0} \cap U(F)
\right) \cdot \left(
G(F)_{\fw_{t}, t+} \cap \overline{B}(F)
\right).
\]
By the Iwahori decomposition of $G(F)_{\fw_t,t+}$, we also have
\[
 U_t^{\DY}
 =
 \bigl(G(F)_{\fw_t,0}\cap U(F)\bigr)
 G(F)_{\fw_t,t+}.
\]
The first factor is pro-$p$ and normalizes the second,
so $U_t^{\DY}$ is an open pro-$p$ subgroup of $G(F)$.
We define a character $\psi^{\DY}_{t}$ of $U^{\DY}_{t}$ as follows.

\begin{lemma}
There exists a unique character $\psi^{\DY}_{t}$ of $U^{\DY}_{t}$ such that $\psi^{\DY}_{t}$ is trivial on $G(F)_{\fw_{t}, t+}$, and we have
\[
\psi^{\DY}_{t} \restriction_{G(F)_{\fw_{t}, 0} \cap U(F)} = \psi \restriction_{G(F)_{\fw_{t}, 0} \cap U(F)}.
\]
\end{lemma}
\begin{proof}
The claim follows from the isomorphism
\[
U_t^{\DY}/G(F)_{\fw_t,t+}
\simeq
\bigl(G(F)_{\fw_t,0}\cap U(F)\bigr)/
\bigl(G(F)_{\fw_t,t+}\cap U(F)\bigr)
\]
and the fact that $\psi$ is trivial on $G(F)_{\fw_t,t+}\cap U(F)$.
\end{proof}

We say that $t \ge 0$ is a jump locus if for any $0\le t' < t$, we have $U^{\DY}_{t'} \neq U^{\DY}_{t}$.
The jump loci form a locally finite subset of $\mathbb R_{\ge0}$.
For consecutive jump loci $t_1<t_2$, the pair
$(U_t^{\DY},\psi_t^{\DY})$ is constant for $t_1\le t<t_2$.
Let $t_1 < t_2$ be two consecutive jump loci.
We define
\[
U^{\DY}_{t_1, t_2} := U^{\DY}_{t_1} \cap U^{\DY}_{t_2} = \left(
G(F)_{\fw_{t_1}, 0} \cap U(F)
\right) \cdot
\left(
G(F)_{\fw_{t_2}, t_{2}+} \cap \overline{B}(F)
\right),
\]
and let $\psi^{\DY}_{t_1, t_2}$ denote the restriction of $\psi^{\DY}_{t_1}$ to $U^{\DY}_{t_1, t_2}$, which agrees with the restriction of $\psi^{\DY}_{t_2}$ to $U^{\DY}_{t_1, t_2}$.
Since $t_1$ and $t_2$ are consecutive jump loci, we have
\begin{align*}
G(F)_{\fw_{t_1},0}\cap U(F)
&=G(F)_{\fw_{t_2},0+}\cap U(F),\\
G(F)_{\fw_{t_1},t_1+}\cap\overline B(F)
&=G(F)_{\fw_{t_2},t_2}\cap\overline B(F).
\end{align*}
We write $\overline{U}^{\DY}_{t_k} = U^{\DY}_{t_k}/U^{\DY}_{t_1, t_2}$ for $k = 1, 2$.
For a smooth representation $(\pi, V)$ of $G(F)$, we define a map
\[
\iota_{t_1, t_2}(V) \colon V^{(U^{\DY}_{t_1}, \psi^{\DY}_{t_1})} \rightarrow V^{(U^{\DY}_{t_2}, \psi^{\DY}_{t_2})}
\]
as the restriction of the map
\[
p_{(U^{\DY}_{t_2}, \pi, \psi^{\DY}_{t_2})} \colon V \to V^{(U^{\DY}_{t_2}, \psi^{\DY}_{t_2})}
\]
to $V^{(U^{\DY}_{t_1}, \psi^{\DY}_{t_1})}$.
 For each $t \ge 0$, we also define a map
 \[
 \iota_{t}(V) \colon V^{(U^{\DY}_t, \psi^{\DY}_t)} \to V_{(U(F), \psi)}
 \]
 as the composition of the inclusion $V^{(U^{\DY}_t, \psi^{\DY}_t)} \subseteq V$ and the natural surjection $V \twoheadrightarrow V_{(U(F), \psi)}$.
 We prove the following proposition, which is an analogue of \cite[Theorem~6.3]{MR4464221} for smooth $R$-representations of $p$-adic groups.
\begin{proposition}[{\cite[Theorem~6.3]{MR4464221}}]
\label{prop:depthlessthanrpartofcoinvariant}
    Let $r \ge 0$ and suppose that $V \in \Rep^{\le r}_{R}(G(F))$.
    Then the map $\iota_{r}(V)$ is an isomorphism.
\end{proposition}

We first prove an analogue of
\cite[Lemma~2.4.1]{MR4273643}
in our setting.

\begin{lemma}[{\cite[Lemma~2.4.1]{MR4273643}}]
\label{lemma:lemma2.4.1ofRas21}
    For a smooth representation $(\pi, V)$ of $G(F)$,
    the maps $\iota_{t}(V)$ induce an isomorphism
    \[
     \varinjlim_{\iota_{t_1, t_2}(V)} V^{(U^{\DY}_{t}, \psi^{\DY}_{t})} \isoarrow V_{(U(F), \psi)},
    \]
    where the left-hand side is the colimit of $V^{(U^{\DY}_{t}, \psi^{\DY}_{t})}$ taken over all jump loci $t$ with respect to the transition maps $\iota_{t_1, t_2}(V)$.
\end{lemma}
\begin{proof}
As $t$ tends to infinity through the jump loci,
the group $G(F)_{\fw_t,0}\cap U(F)$ increases to $U(F)$ while
$G(F)_{\fw_t,t+}\cap\overline B(F)$ decreases to the identity.
For $s\le t$ and $v\in V^{(U_s^{\DY},\psi_s^{\DY})}$, the definition
of $U_t^{\DY}$ and the inclusion
$G(F)_{\fw_t,t+}\cap\overline B(F)\subseteq
 G(F)_{\fw_s,s+}\cap\overline B(F)$ imply that
\[
\int_{U_t^{\DY}}\psi_t^{\DY}(u)^{-1} \cdot \pi(u)(v)\,du
=
\int_{G(F)_{\fw_t,0}\cap U(F)}\psi(u)^{-1} \cdot \pi(u)(v)\,du.
\]
The image of the right-hand side via the projection to $V_{(U(F),\psi)}$ agrees with the image of $v$ in $V_{(U(F),\psi)}$.
Thus, the maps $\iota_t(V)$ are compatible with the transition maps.
For jump loci $s\le t$, write $\iota_{s,t}(V)$ for the composite of the
adjacent transition maps (and for the identity if $s=t$).
By the above observation, we have
\[
\iota_{s,t}(V)
=p_{(U_t^{\DY},\pi,\psi_t^{\DY})}
 \restriction_{V^{(U_s^{\DY},\psi_s^{\DY})}}.
\]

For any $v\in V$, the group
$G(F)_{\fw_t,t+}\cap\overline B(F)$ fixes $v$ for sufficiently large $t$.
We define $v_{t} \in V^{(U_t^{\DY},\psi_t^{\DY})}$ as $v_{t} = p_{(U_t^{\DY},\pi, \psi_t^{\DY})}(v)$.
Since $G(F)_{\fw_t,t+}\cap\overline B(F)$ fixes $v$, we have
\[
v_{t} = \int_{U_t^{\DY}} \psi_t^{\DY}(u)^{-1} \cdot \pi(u)(v)\,du = \int_{G(F)_{\fw_t,0}\cap U(F)}\psi(u)^{-1} \cdot \pi(u)(v)\,du.
\]
Hence, the image of $v_{t}$ via the projection to $V_{(U(F),\psi)}$ agrees with the image of $v$ in $V_{(U(F),\psi)}$.
This proves the surjectivity of the map $\varinjlim_{\iota_{t_1, t_2}(V)} V^{(U^{\DY}_{t}, \psi^{\DY}_{t})} \to V_{(U(F), \psi)}$.

We prove the injectivity of the map.
Suppose that $v\in V^{(U_s^{\DY},\psi_s^{\DY})}$ has zero image in $V_{(U(F),\psi)}$.
Write
\[
v=\sum_{i=1}^{m}\bigl(\pi(u_i)(v_i)-\psi(u_i) \cdot v_i\bigr),
\qquad u_i\in U(F),\quad v_i\in V.
\]
Choose a jump locus $t\ge s$ for which all $u_i$ belong to
$G(F)_{\fw_t,0}\cap U(F)$. 
Then we have 
\[
\iota_{s,t}(V)(v) = p_{(U_t^{\DY},\pi, \psi_t^{\DY})}(v) = 0.
\]
Here, each summand is killed since
$p_{(U_t^{\DY},\pi,\psi_t^{\DY})}\pi(u_i)
=\psi(u_i) \cdot p_{(U_t^{\DY},\pi,\psi_t^{\DY})}$.
Thus, we obtain that $v = 0$ in $\varinjlim_{\iota_{t_1, t_2}(V)} V^{(U^{\DY}_{t}, \psi^{\DY}_{t})}$.
\end{proof}

By Lemma~\ref{lemma:lemma2.4.1ofRas21}, in order to prove Proposition~\ref{prop:depthlessthanrpartofcoinvariant}, it suffices to show the following claim, which is an analogue of \cite[Theorem~6.4]{MR4464221} in our setting.
\begin{proposition}[{\cite[Theorem~6.4]{MR4464221}}]
\label{thm6.4ifYan22}
Let $t_1 < t_2$ be two consecutive jump loci and $(\pi, V)$ be a smooth representation of $G(F)$.
Then the map $\iota_{t_1, t_2}(V)$ is injective.
Moreover, if $(\pi, V) \in \Rep^{\le r}_{R}(G(F))$ for some $r < t_2$, the map $\iota_{t_1, t_2}(V)$ is an isomorphism.
\end{proposition}

We prove Proposition~\ref{thm6.4ifYan22} below by an argument different from that in \cite{MR4464221}.
We note that
\begin{align*}
U^{\DY}_{t_1} &= \left(
G(F)_{\mathfrak{w}_{t_1}, 0} \cap U(F)
\right) \cdot \left(
G(F)_{\mathfrak{w}_{t_1}, t_1 +} \cap \overline{B}(F)
\right) \\
&= \left(
G(F)_{\fw_{t_2},0+}\cap U(F)
\right) \cdot \left(
G(F)_{\mathfrak{w}_{t_2}, t_2} \cap \overline{B}(F)
\right) \\
&\supseteq
\left(
G(F)_{\fw_{t_2}, t_2} \cap U(F)
\right) \cdot \left(
G(F)_{\fw_{t_2}, t_2} \cap \overline{B}(F)
\right) = G(F)_{\fw_{t_2}, t_2}.
\end{align*}
Moreover, the character $\psi^{\DY}_{t_1}$ is trivial on $G(F)_{\fw_{t_2}, t_2 +}$ by definition.
We write $\eta$ for the character of $G(F)_{\fw_{t_2},t_2:t_2+}$
induced by $\psi^{\DY}_{t_1}\restriction_{G(F)_{\fw_{t_2},t_2}}$.
We also regard $\eta$ as a character of $\mathfrak{g}(F)_{\mathfrak{w}_{t_2},t_2:t_2+}$ via the Moy--Prasad isomorphism
\[
G(F)_{\mathfrak{w}_{t_2},t_2:t_2+}\simeq
\mathfrak{g}(F)_{\mathfrak{w}_{t_2},t_2:t_2+}
\]
(see \cite[Section~1.5 and Proposition~1.6.5]{MR1653184}).
Let $\mathsf S^\circ$ be the split torus in
$\sfG^\circ_{\fw_{t_2}}$ induced by $S$, and let $\mathsf B$ and
$\overline{\mathsf B}$ be the opposite Borel subgroups induced by $B$ and
$\overline B$. 
We also denote by $\mathsf{U}$ (resp.\ $\overline{\mathsf{U}}$) the unipotent radical of $\mathsf{B}$ (resp.\ $\overline{\mathsf B}$).
Let $\mathcal{X}$ be the set of characters $\chi$ of $\mathfrak{g}(F)_{\mathfrak{w}_{t_2},t_2:t_2+}$ such that $\chi$ is trivial on ${}^{\delta}_{\le0}
\mathfrak{g}(F)_{\mathfrak{w}_{t_2},t_2:t_2+}$ and is non-trivial on $\mathfrak{g}_{\alpha}(F)_{\mathfrak{w}_{t_2}, t_2 : t_2 +}$ for each $\alpha \in \Delta(G, S)$.
By the definition of $\psi^{\DY}_{t_1}$ and the fact that $\fw$ is adapted to $(U, \psi)$, we have $\eta \in \mathcal{X}$.
The following lemma is used to prove that $\iota_{t_1, t_2}(V)$ is injective.

\begin{lemma}
\label{lemma:stabilizerofeta}
Suppose that $g \in \sfG^{\circ}_{\mathfrak{w}_{t_2}}(\ff)$ normalizes $\eta$.
Then we have $g \in \overline{\mathsf{B}}(\ff)$.
\end{lemma}
\begin{proof}
By the Bruhat decomposition, we may write $g = b_1 n b_2$ for some $b_1, b_2 \in \overline{\mathsf{B}}(\ff)$ and $n \in N_{\sfG^{\circ}_{\mathfrak{w}_{t_2}}}(\mathsf{S}^{\circ})(\ff)$.
Only in this proof, we write $\eta_1 = {^{{b_1}^{-1}} \eta}$ and $\eta_2 = {^{b_2} \eta}$.
Then we have ${^n \eta_2} = \eta_1$.
The group $\overline{\mathsf B}(\ff)$ preserves $\mathcal X$.
Indeed, for $b\in\overline{\mathsf U}(\ff)$, we have
\[
{}^b\left(
{}^\delta_{\le0}
\mathfrak g(F)_{\fw_{t_2},t_2:t_2+}
\right)
=
{}^\delta_{\le0}
\mathfrak g(F)_{\fw_{t_2},t_2:t_2+},
\]
and
\[
{}^bX-X
\in
{}^\delta_{\le0}
\mathfrak g(F)_{\fw_{t_2},t_2:t_2+}
\qquad
\left(
X\in\mathfrak g_\alpha(F)_{\fw_{t_2},t_2:t_2+},
\quad \alpha\in\Delta(G,S)
\right).
\]
The latter inclusion follows because subtracting a nonzero
sum of positive roots from a simple root cannot produce
a positive root.
Hence, we obtain that for $\chi \in \mathcal{X}$, the character ${^b \chi}$ is trivial on ${}^{\delta}_{\le0}
\mathfrak{g}(F)_{\mathfrak{w}_{t_2},t_2:t_2+}$ and is non-trivial on $\mathfrak{g}_{\alpha}(F)_{\mathfrak{w}_{t_2}, t_2 : t_2 +}$ for each $\alpha \in \Delta(G, S)$.
Thus, we have ${^b \chi} \in \mathcal{X}$.
Moreover, the torus factor of $\overline{\mathsf B}$ preserves
the root subspaces and acts invertibly on each root subspace.
Hence, it also preserves $\mathcal X$.
Thus, we conclude that $\overline{\mathsf B}(\ff)$ preserves $\mathcal X$.
In particular, we have $\eta_1, \eta_2 \in \mathcal{X}$.
We denote by $w$ the image of $n$ in $W_{\sfG^{\circ}_{\mathfrak{w}_{t_2}}}(\mathsf{S}^{\circ})(\ff)$.
Suppose that $w \neq 1$.
Then there exists a simple root $\alpha \in \Delta(G, S)$ such that $w^{-1} \alpha \in \Phi(G, S)^{-}$.
Since $\alpha \in \Delta(G, S)$ and $\eta_1 \in \mathcal{X}$, the character $\eta_1$ is non-trivial on $\mathfrak{g}_{\alpha}(F)_{\mathfrak{w}_{t_2}, t_2 : t_2 +}$.
On the other hand, since $w^{-1} \alpha \in \Phi(G, S)^{-}$ and $\eta_2 \in \mathcal{X}$, the character $\eta_2$ is trivial on $\mathfrak{g}_{w^{-1} \alpha}(F)_{\mathfrak{w}_{t_2}, t_2 : t_2 +}$.
Hence, $\eta_1 = {^n \eta_2}$ is trivial on
\[
{^n\mathfrak{g}_{w^{-1} \alpha}(F)_{\mathfrak{w}_{t_2}, t_2 : t_2 +}} = \mathfrak{g}_{\alpha}(F)_{\mathfrak{w}_{t_2}, t_2 : t_2 +},
\]
a contradiction.
Thus, we obtain that $w = 1$ and $g = b_1 n b_2 \in \overline{\mathsf{B}}(\ff)$.
\end{proof}

Next, we record a lemma that will be used to show that the map $\iota_{t_1, t_2}(V)$ is surjective if $(\pi, V) \in \Rep^{\le r}_{R}(G(F))$ for some $r < t_2$.
For later use, we state the lemma in a slightly more general setting.
For $0<t$, we define a character $\eta_{t}$ of $G(F)_{\fw_{t},t:t+} \simeq \mathfrak{g}(F)_{\mathfrak{w}_{t},t:t+}$ by
\[
\eta_{t} \restriction_{G(F)_{\fw_{t},t}\cap U(F)} = \psi \restriction_{G(F)_{\fw_{t},t}\cap U(F)}
\qquad
\text{and}
\qquad
\eta_{t} \restriction_{G(F)_{\fw_{t},t}\cap\overline B(F)} = 1.
\]
In particular, $\eta_{t_2}=\eta$ on
$G(F)_{\fw_{t_2},t_2:t_2+} \simeq \fg(F)_{\fw_{t_2},t_2:t_2+}$.

\begin{lemma}
\label{lemma:lowdepthcharacters}
    Let $0\le r<t$ and $(\pi,V)\in\Rep^{\le r}_{R}(G(F))$.
    Let $\chi$ be a character of $G(F)_{\mathfrak{w}_{t},t : t +}$
    occurring in its action on
    $V^{G(F)_{\mathfrak{w}_{t},t+}}$.
    Suppose that
    \[
    \chi\restriction_{G(F)_{\mathfrak{w}_{t},t}\cap U(F)}
    =
    \psi\restriction_{G(F)_{\mathfrak{w}_{t},t}\cap U(F)}.
    \]
    Then $\chi$ is
    $(G(F)_{\mathfrak{w}_{t},0}\cap U(F))$-conjugate to
    $\eta_{t}$.
\end{lemma}

\begin{proof}
In this proof, we use the notation above with $t$ in place of $t_2$.
Since $V\in\Rep^{\le r}_{R}(G(F))$, it is a quotient of a direct sum
of representations $\ind_{G(F)_{x,r+}}^{G(F)}(1)$, with $x$ varying
in $\cB(G,F)$ and with repetitions allowed.
Hence, there exists $x\in\cB(G,F)$ such that
\[
\left(\ind_{G(F)_{x,r+}}^{G(F)}(1)\right)^{(G(F)_{\mathfrak{w}_{t}, t},\chi)}\ne\{0\}.
\]
By Mackey decomposition and Frobenius reciprocity, we have
\[
\Hom_{G(F)_{\fw_t,t}}\left(
  \chi,\ind_{G(F)_{x,r+}}^{G(F)}(1)
\right) \simeq
\bigoplus_{g\in
G(F)_{\fw_t,t}\backslash G(F)/G(F)_{x,r+}}
\Hom_{G(F)_{\fw_t,t}\cap G(F)_{gx,r+}}(\chi,1).
\]
Note that since $G(F)_{\mathfrak{w}_{t}, t}\cap{}^gG(F)_{x,r+}$ has finite index in $G(F)_{\mathfrak{w}_{t}, t}$, the compact induction functor is both a left and a right adjoint to the restriction functor.
We take $g \in G(F)$ such that
\[
\Hom_{G(F)_{\mathfrak{w}_{t}, t}\cap G(F)_{gx,r+}}(\chi,1) \neq \{0\}.
\]
By Lemma~\ref{lemma:basechangeofnontrivialcharacter}, we have
$\chi\restriction_{G(F)_{\mathfrak{w}_{t}, t}\cap G(F)_{gx,r+}}=1$.
We set $y = gx$.
Let $S'$ be a maximal split torus of $G$ such that $\mathfrak{w}_{t}, y \in \cA(G, S', F)$.
Since $\mathfrak{w}_{t} \in \cA(G, S, F) \cap \cA(G, S', F)$, there exists $k \in G(F)_{\mathfrak{w}_{t}, 0}$ such that $k S k^{-1} = S'$.
We denote by $\overline{k}$ the image of $k$ in $\sfG^{\circ}_{\mathfrak{w}_{t}}(\ff)$.

Let $\nu \in X_{*}(S)$ with the same signs as $k^{-1}y  - \mathfrak{w}_{t}$ on every $\alpha \in \Phi(G, S)$ including the zero signs.
Then for $\alpha \in \Phi(G, S)$ with $\langle \alpha, \nu \rangle \ge 0$, we have
\begin{align*}
{^k\mathfrak g_\alpha(F)_{\mathfrak w_{t},t}}
&={^k\mathfrak g_\alpha(F)_{k^{-1}y ,t+\langle\alpha,k^{-1}y -\mathfrak w_{t}\rangle}}\\
&\subseteq {^k\mathfrak g_\alpha(F)_{k^{-1}y ,t}}
 \subseteq {^k\mathfrak g_\alpha(F)_{k^{-1}y ,r+}}\\
&\subseteq {^k\mathfrak g(F)_{k^{-1}y ,r+}}=\mathfrak g(F)_{y,r+}.
\end{align*}
The same inclusion holds for the toral part since its
filtration is independent of the point in the apartment.
Thus, we obtain that ${}^{\overline{k}}\left(
{}^{\nu}_{\ge0}\mathfrak{g}(F)_{\mathfrak{w}_{t},t:t+}
\right)$ is contained in the image of $G(F)_{\mathfrak{w}_{t}, t}\cap G(F)_{y,r+}$ in $G(F)_{\mathfrak{w}_{t}, t : t +} \simeq \mathfrak{g}(F)_{\mathfrak{w}_{t}, t : t +}$.
Consequently, $\chi$ is trivial on
${}^{\overline{k}}\left(
{}^{\nu}_{\ge0}\mathfrak{g}(F)_{\mathfrak{w}_{t},t:t+}
\right)$.

Choose an $\ff$-Borel subgroup $\mathsf{B}'$ of
$\sfG^{\circ}_{\mathfrak{w}_{t}}$ containing $\mathsf{S}^{\circ}$
such that $\nu$ is dominant with respect to $\mathsf{B}'$.
By the Bruhat decomposition for $\sfG^{\circ}_{\mathfrak{w}_{t}}$, we may write
\[
\overline{k} = unb, \qquad u \in \mathsf{U}(\ff), n \in N_{\sfG^{\circ}_{\mathfrak{w}_{t}}}(\mathsf{S}^{\circ})(\ff), b \in \mathsf{B}'(\ff).
\]
Since $\nu$ is dominant with respect to $\mathsf{B}'$, we have $^b({}^{\nu}_{\ge 0}\mathfrak{g}(F)_{\mathfrak{w}_{t}, t : t+}) = {}^{\nu}_{\ge 0}\mathfrak{g}(F)_{\mathfrak{w}_{t}, t : t+}$.
Choose a lift
$\widetilde{u}\in G(F)_{\mathfrak{w}_{t},0}\cap U(F)$ of $u$,
and define a character $\chi'$ of $G(F)_{\mathfrak{w}_{t}, t : t +}$ as $\chi' = {^{\widetilde{u}^{-1}} \chi}$.
Then $\chi'$ is trivial on $^{nb}({}^{\nu}_{\ge 0}\mathfrak{g}(F)_{\mathfrak{w}_{t}, t : t+}) = {}^{w \nu}_{\ge 0}\mathfrak{g}(F)_{\mathfrak{w}_{t}, t : t+}$, where $w$ is the image of $n$ in $W_{\sfG^{\circ}_{\mathfrak{w}_{t}}}(\mathsf{S}^{\circ})(\ff)$.

We prove that $\chi' = \eta_{t}$.
Since $\psi$ is a character of $U(F)$, the assumption of the lemma implies that for $x \in G(F)_{\mathfrak{w}_{t},t}\cap U(F)$, we have
\[
\chi'(x) = \chi(\widetilde{u} x \widetilde{u}^{-1})
= \psi(\widetilde{u} x \widetilde{u}^{-1})
= \psi(x) =\eta_{t}(x).
\]
Thus, $\chi'$ and $\eta_{t}$ agree on ${}^{\delta}_{>0}
\mathfrak{g}(F)_{\mathfrak{w}_{t},t:t+}$.
We claim that
$\langle\alpha,w\nu\rangle<0$ for every
$\alpha\in\Delta(G,S)$.
Indeed, if $\langle\alpha,w\nu\rangle\ge0$, then
\[
\mathfrak{g}_{\alpha}(F)_{\mathfrak{w}_{t},t:t+}
\subseteq
{}^{w\nu}_{\ge0}
\mathfrak{g}(F)_{\mathfrak{w}_{t},t:t+},
\]
so $\chi'$ is trivial on this root subspace.
On the other hand, the character $\psi$ is non-trivial on $\mathfrak{g}_{\alpha}(F)_{\mathfrak{w}_{t},t:t+} = \mathfrak{g}_{\alpha}(F)_{\mathfrak{w},0:0+}$.
Since $\chi'$ agrees with $\psi$ on ${}^{\delta}_{>0}
\mathfrak{g}(F)_{\mathfrak{w}_{t},t:t+}$, $\chi'$ is non-trivial on this root subspace, a contradiction.
Hence, we obtain that
\[
{}^{w\nu}_{\ge0}
\mathfrak{g}(F)_{\mathfrak{w}_{t},t:t+}
=
{}^{\delta}_{\le0}
\mathfrak{g}(F)_{\mathfrak{w}_{t},t:t+}.
\]
Thus, $\chi'$ is trivial on ${}^{\delta}_{\le0}
\mathfrak{g}(F)_{\mathfrak{w}_{t},t:t+}$.
By the definition of $\eta_{t}$, its restriction to ${}^{\delta}_{\le0}
\mathfrak{g}(F)_{\mathfrak{w}_{t},t:t+}$ is also trivial.
Since
\[
\mathfrak{g}(F)_{\mathfrak{w}_{t},t:t+}
=
{}^{\delta}_{>0}
\mathfrak{g}(F)_{\mathfrak{w}_{t},t:t+}
\oplus
{}^{\delta}_{\le0}
\mathfrak{g}(F)_{\mathfrak{w}_{t},t:t+},
\]
we obtain that $\chi' = \eta_{t}$, as desired.
\end{proof}

We record a brief corollary of Lemma~\ref{lemma:lowdepthcharacters} that will be used in Section~\ref{sec:Kos}.

\begin{corollary}\label{lem:Whittaker-lowdepth-vanishing}
Let $0 \le r < t$ and $\chi$ be a character of $G(F)_{\fw_{t}, t:t+}$ that agrees with $\psi$ on $G(F)_{\fw_{t}, t} \cap U(F)$ and is not conjugate to $\eta_{t}$ under $G(F)_{\fw_{t},0}\cap U(F)$.
Then we have 
\[
 \left(\ind_{G(F)_{\fw_{t}, t}}^{G(F)}\chi\right)^{\le r}=0.
\]
\end{corollary}
\begin{proof}
Put $V=(\ind_{G(F)_{\fw_{t}, t}}^{G(F)}\chi)^{\le r}$.
If $V\ne0$, the projection $\ind_{G(F)_{\fw_{t}, t}}^{G(F)}\chi\longrightarrow V$
is nonzero. 
Hence, we obtain from Frobenius reciprocity that $V^{(G(F)_{\fw_{t}, t},\chi)}\ne0$.
Thus, we obtain from Lemma~\ref{lemma:lowdepthcharacters} that $\chi$ is conjugate to $\eta_t$ under $G(F)_{\fw_{t},0}\cap U(F)$, a contradiction.
\end{proof}

We now prove Proposition~\ref{thm6.4ifYan22}.

\begin{proof}[Proof of Proposition~\ref{thm6.4ifYan22}]
    We write $W = V^{(U^{\DY}_{t_1, t_2}, \psi^{\DY}_{t_1, t_2})}$.
    Since
    \begin{align*}
    U^{\DY}_{t_1,t_2} &= \left(
G(F)_{\fw_{t_1}, 0} \cap U(F)
\right) \cdot
\left(
G(F)_{\fw_{t_2}, t_{2}+} \cap \overline{B}(F)
\right) \\
&= \left(
G(F)_{\fw_{t_2}, 0+} \cap U(F)
\right) \cdot
\left(
G(F)_{\fw_{t_2}, t_{2}+} \cap \overline{B}(F)
\right),
    \end{align*}
    we have
    \[
    G(F)_{\fw_{t_2}, t_{2}+} \subseteq U^{\DY}_{t_1,t_2} \subseteq G(F)_{\fw_{t_2}, 0+}.
    \]
    In particular, we have 
    \[
    [U^{\DY}_{t_1,t_2},G(F)_{\fw_{t_2},t_2}]
    \subseteq 
    [G(F)_{\fw_{t_2},0+},G(F)_{\fw_{t_2},t_2}]
      \subseteq G(F)_{\fw_{t_2},t_2+}.
    \]
    Since $\psi^{\DY}_{t_1,t_2}$ is trivial on $G(F)_{\fw_{t_2},t_2+}$, the group $G(F)_{\fw_{t_2},t_2}$ normalizes $U^{\DY}_{t_1,t_2}$ and $\psi^{\DY}_{t_1,t_2}$.
    Hence, $G(F)_{\mathfrak w_{t_2},t_2:t_2+}$ acts on $W$.
    For each character $\chi$ of
    $G(F)_{\mathfrak w_{t_2},t_2:t_2+}$, set
    \[
    p_\chi=
    \frac{1}{|G(F)_{\mathfrak w_{t_2},t_2:t_2+}|}
    \sum_{g \in G(F)_{\mathfrak w_{t_2},t_2:t_2+}}
            \chi(g)^{-1} \cdot \pi(g).
    \]
    By character orthogonality, the operators $p_\chi$ are
mutually orthogonal idempotents summing to $\Id_W$,
with images the $\chi$-isotypic subspaces $W_\chi$ of $W$. 
Hence, we have 
\[
 W=\bigoplus_\chi W_\chi.
\]
    We note that $V^{(U^{\DY}_{t_1}, \psi^{\DY}_{t_1})} = W_{\eta}$ since 
    \[
    U^{\DY}_{t_1} =\left(
G(F)_{\fw_{t_1}, t_{1}+} \cap \overline{B}(F)
\right) \cdot U^{\DY}_{t_1,t_2} = \left(
G(F)_{\fw_{t_2}, t_{2}} \cap \overline{B}(F)
\right) \cdot U^{\DY}_{t_1,t_2} = G(F)_{\fw_{t_2}, t_{2}} \cdot U^{\DY}_{t_1,t_2}.
    \]

    We identify
    \[
    \overline U^{\DY}_{t_2}
    \simeq
    \frac{G(F)_{\mathfrak w_{t_2},0}\cap U(F)}
         {G(F)_{\mathfrak w_{t_2},0+}\cap U(F)}
    =\mathsf U(\ff).
    \]
    Note that the group $G(F)_{\fw_{t_2},0}\cap U(F)$ normalizes
    $U^{\DY}_{t_1,t_2}=(G(F)_{\fw_{t_2},0+}\cap U(F))
    \cdot G(F)_{\fw_{t_2},t_2+}$ and $\psi^{\DY}_{t_1, t_2}$ by the definition of $\psi^{\DY}_{t_1, t_2}$ and the fact that $\psi$ is a character of $U(F)$.
    For $\bar u\in\overline U^{\DY}_{t_2}$, choose a representative
    $u\in G(F)_{\mathfrak w_{t_2},0}\cap U(F)$ and put
    \[
    \overline\pi(\bar u)=\psi(u)^{-1} \cdot \pi(u)\restriction_W.
    \]
    Since the group $G(F)_{\mathfrak w_{t_2},0+}\cap U(F) \subseteq U^{\DY}_{t_1,t_2}$ acts on $W$ by $\psi$, the operator $\overline\pi(\bar u)$ is independent of the representative.
    It defines an action of $\overline U^{\DY}_{t_2}$ on $W$, with
    \[
    \overline\pi(\bar u)(W_\chi)=W_{{}^u\chi}
    \qquad
    \text{and}
    \qquad
    W^{\overline U^{\DY}_{t_2}}
      =V^{(U^{\DY}_{t_2},\psi^{\DY}_{t_2})}.
    \]
Using this action, we can write
    \[
    \iota_{t_1,t_2}(V)(v)
      =\frac{1}{d} \sum_{\bar u\in\overline U^{\DY}_{t_2}}
                      \overline\pi(\bar u)(v),
    \qquad v\in W_\eta,
    \]
    where $d = \abs{\overline U^{\DY}_{t_2}}$, a power of $p$ and hence a unit in $R$.
    By Lemma~\ref{lemma:stabilizerofeta}, if ${}^u\eta=\eta$, the image
    of $u$ in $\sfG^{\circ}_{\mathfrak w_{t_2}}(\ff)$ belongs to
    $\overline{\mathsf B}(\ff)$.
    It also belongs to $\mathsf U(\ff)$, whose
    intersection with $\overline{\mathsf B}(\ff)$ is trivial.
    Hence, the $\overline U^{\DY}_{t_2}$-orbit of $\eta$ is free.
    Thus, we obtain that
    \[
    p_\eta (\iota_{t_1,t_2}(V)(v)) = 
   \frac{1}{d} \sum_{\bar u\in\overline U^{\DY}_{t_2}}
                      p_{\eta}(\overline\pi(\bar u)(v)) =  
    d^{-1}v
    \]
    for 
    $
    v \in V^{(U^{\DY}_{t_1}, \psi^{\DY}_{t_1})} = W_{\eta}
    $.
    This implies that $\iota_{t_1,t_2}(V)$ is injective with a left inverse $d \cdot p_\eta$.

    We now suppose that $V\in\Rep^{\le r}_{R}(G(F))$ with $r<t_2$.
    Let $\chi$ be a character of $G(F)_{\mathfrak{w}_{t_2}, t_2 : t_2 +}$ such that $W_{\chi} \neq \{0\}$.
    Then for $u \in G(F)_{\mathfrak w_{t_2},t_2}\cap U(F) \subseteq U^{\DY}_{t_1,t_2}$ and $v\in W_\chi$, we have
    \[
    (\chi(u)-\psi(u)) \cdot v=0.
    \]
    Choose $v\ne0$. 
    Then according to Lemma~\ref{lemma:basechangeofnontrivialcharacter}, we have $\chi(u)=\psi(u)$. Hence, we obtain that
    \[
    \chi\restriction_{G(F)_{\mathfrak w_{t_2},t_2}\cap U(F)}
     =\psi\restriction_{G(F)_{\mathfrak w_{t_2},t_2}\cap U(F)}.
     \]
    According to Lemma~\ref{lemma:lowdepthcharacters}, $\chi$ is
    $(G(F)_{\mathfrak{w}_{t_2},0}\cap U(F))$-conjugate to $\eta$.
    Hence, we have
    \[
    W=\bigoplus_{\bar u\in\overline U^{\DY}_{t_2}}W_{{}^u\eta}.
    \]
    Thus, for $w \in V^{(U^{\DY}_{t_2},\psi^{\DY}_{t_2})} = W^{\overline U^{\DY}_{t_2}}$, we obtain that
    \begin{align*}
    w &= \sum_{\bar u\in\overline U^{\DY}_{t_2}} p_{{}^u\eta}(w) \\
    &= \sum_{\bar u\in\overline U^{\DY}_{t_2}} (\overline{\pi}(\bar u) \circ p_{\eta} \circ \overline{\pi}(\bar u^{-1}))(w) \\
    &=\sum_{\bar u\in\overline U^{\DY}_{t_2}}
                      \overline\pi(\bar u)(p_\eta(w))
      =\iota_{t_1,t_2}(V)(d \cdot p_\eta (w)).
    \end{align*}
This proves the surjectivity of $\iota_{t_1,t_2}(V)$.
\end{proof}

For $r\ge0$, let $t\le r$ be the last jump locus not exceeding $r$.
Then we have $(U_r^{\DY},\psi_r^{\DY}) = (U_t^{\DY},\psi_t^{\DY})$.
According to Proposition~\ref{thm6.4ifYan22}, all transition maps
from $t$ onward are isomorphisms on $\Rep_R^{\le r}(G(F))$.
Thus, Proposition~\ref{prop:depthlessthanrpartofcoinvariant} follows from 
Lemma~\ref{lemma:lemma2.4.1ofRas21}.
Finally, we describe the projection of the Gelfand--Graev representation $\ind_{U(F)}^{G(F)}(\psi)$ to the direct factor category $\Rep^{\le r}_{R}(G(F))$.

\begin{corollary}
\label{cor:depthfiltrationofGGrep}
Let $r \ge 0$.
Then we have an isomorphism 
    \[
    \ind_{U^{\DY}_{r}}^{G(F)}(\psi^{\DY}_r) \isoarrow \ind_{U(F)}^{G(F)}(\psi)^{\le r}.
    \]
\end{corollary}
\begin{proof}
We define a $G(F)\times G(F)$-action on the $R$-module
$C_{\cpt}^{\infty}(G(F))$ of compactly supported locally
constant $R$-valued functions on $G(F)$ as
\[
\left(
(g_1, g_2)(f)
\right)(x) = f(g_{1}^{-1} x g_{2}) \quad (g_1, g_2, x \in G(F), f \in C_{\cpt}^{\infty}(G(F))).
\]
The depth-$\le r$ summands for the two regular actions on
$C_{\cpt}^{\infty}(G(F))$ coincide.
Indeed, the characteristic function of a coset $G(F)_{x,r+}g$
is fixed under left translation by $G(F)_{x,r+}$ and
under right translation by $G(F)_{g^{-1}x,r+}$,
and such functions span the respective depth-$\le r$ summands.
We identify $U(F)$ (resp.\ $U^{\DY}_{r}$) as the subgroup $U(F) \times \{1\}$ (resp.\ $U^{\DY}_{r} \times \{1\}$)
of $G(F) \times G(F)$.
Then we have an isomorphism
\[
\left(
C_{\cpt}^{\infty}(G(F))
\right)_{(U(F), \psi^{-1})} \isoarrow \ind_{U(F)}^{G(F)}(\psi)
\]
defined as
\[
f \mapsto \left[g \mapsto \int_{U(F)} \psi(u)^{-1} f(ug) du\right],
\]
where $du$ is the $R$-valued Haar measure on $U(F)$ normalized to give volume $1$ to a fixed compact open pro-$p$ subgroup.
The map is $G(F)$-equivariant with respect to the
$G(F)\simeq\{1\}\times G(F)$-action on the left-hand side and the usual
$G(F)$-action on the right-hand side.
Since $G(F)_{\fw_r,r+}\subseteq U_r^{\DY}$ and
$\psi_r^{\DY}$ is trivial on $G(F)_{\fw_r,r+}$,
every $(U_r^{\DY},(\psi_r^{\DY})^{-1})$-eigenvector
for the left regular action belongs to
$C_{\cpt}^{\infty}(G(F))^{\le r}$.
Thus, applying Proposition~\ref{prop:depthlessthanrpartofcoinvariant} with
$\psi^{-1}$ in place of $\psi$, we obtain that 
\begin{align*}
\ind_{U(F)}^{G(F)}(\psi)^{\le r}
&\simeq
\left(C_{\cpt}^{\infty}(G(F))^{\le r}\right)_{(U(F),\psi^{-1})}\\
&\simeq
\left(C_{\cpt}^{\infty}(G(F))^{\le r}\right)^{(U_r^{\DY},(\psi_r^{\DY})^{-1})}\\
&=C_{\cpt}^{\infty}(G(F))^{(U_r^{\DY},(\psi_r^{\DY})^{-1})}\\
&=\ind_{U_r^{\DY}}^{G(F)}(\psi_r^{\DY}).
\qedhere
\end{align*}
\end{proof}

\section{Technical lemmas}
\label{sec:techinicallemma}

In this section, we record several technical lemmas that will be used in Section~\ref{sec:Kos}.
Readers may skip this section on a first reading and return to it as needed.
We keep the notation and conventions in Section~\ref{subsec:depth-GG-setup}. 
For a finite abelian $p$-group $P$, we write
\[
 \widehat{P} = \Hom(P,\mu_{p^\infty}).
\]
We regard each element of $\widehat{P}$ as an $R^\times$-valued character by scalar extension.

For two smooth representations $\pi_1,\pi_2$ of the same group, we write
\[
 \pi_1\psimeq\pi_2
\]
if $\pi_1^{\oplus p^a}\simeq\pi_2^{\oplus p^b}$ for some
$a,b\in\mathbb Z_{\ge0}$. 
In this case, we say that $\pi_1$ and $\pi_2$ are
\emph{$p^\infty$-equivalent}. 
We use the same terminology and notation for modules.
This relation is transitive and is preserved
by additive functors. In particular, it is preserved by compact induction
and by projection onto a direct factor category.

\subsection{Compact inductions of characters}
\label{subsec:Comparison of the compact inductions of characters}

Let $e$ be a central idempotent acting on $\Rep_R(G(F))$.
We will use the following proposition in Section~\ref{sec:Kos} to compare the compactly induced
representations attached to two subgroups with a common character
on their intersection.

\begin{proposition}\label{prop:one-orbit-induction}
Let $K_{2} \triangleleft K_{1}$ be open pro-$p$ subgroups of $G(F)$ such
that $K_1/K_2$ is abelian. Let $\theta_{1}$ be a character of $K_{1}$, and put $\theta_{2} = \theta_{1} \restriction_{K_{2}}$.
Suppose that there exists a pro-$p$
subgroup $\widetilde{K}$ of $G(F)$ that normalizes $K_{1}$, $K_{2}$, and $\theta_{2}$, and we have 
\[
 e\left(\ind_{K_{1}}^{G(F)}(\theta')\right)=0
\]
for every extension $\theta'$ of $\theta_{2}$ to $K_{1}$ that is not
$\widetilde{K}$-conjugate to $\theta_{1}$. Then, for some $a\in\mathbb Z_{\ge0}$, we have
\[
 e\left(\ind_{K_{2}}^{G(F)}(\theta_{2})\right)
 \simeq\left(e\left(\ind_{K_{1}}^{G(F)}(\theta_{1})\right)\right)^{\oplus p^a},
 \qquad p^a= \abs{\widetilde{K} \cdot\theta_1}.
\]
In particular, we have $e\left(\ind_{K_{1}}^{G(F)}(\theta_{1})\right) \psimeq e\left(\ind_{K_{2}}^{G(F)}(\theta_{2})\right)$.
\end{proposition}

\begin{proof}
Since $\theta_{1}$ is an extension of $\theta_{2}$, we have 
\[
 e\left(\ind_{K_{2}}^{G(F)}(\theta_{2})\right)
 \simeq \bigoplus_{\chi \in\widehat{K_{1}/K_{2}}}
                e\left(\ind_{K_{1}}^{G(F)}(\theta_{1} \chi)\right).
\]
By the assumption, a summand is zero unless $\theta_{1}\chi \in \widetilde{K} \cdot \theta_{1}$.
For $k \in \widetilde{K} $, we have an isomorphism 
\[
 \ind_{K_{1}}^{G(F)}({}^k\theta_{1}) \simeq \ind_{K_{1}}^{G(F)}(\theta_{1}), \qquad f \mapsto [g \mapsto f(kg)].
\]
Hence, we obtain that 
\[
 e\left(\ind_{K_{2}}^{G(F)}(\theta_{2})\right)
 \simeq e\left(\ind_{K_{1}}^{G(F)}(\theta_{1})\right)^{\oplus \abs{\widetilde{K}  \cdot \theta_{1}}}.
\]
Since $\widetilde{K} $ is a pro-$p$ group, $\abs{\widetilde{K}  \cdot \theta_{1}}$ is a
power of $p$.
Thus, we obtain the second claim.
\end{proof}

We next give a criterion for the vanishing assumption in
Proposition~\ref{prop:one-orbit-induction}.
Let $e_{\mathcal{L}}$ be a central projection on $\Rep_R(G(F))$ whose image is generated by a family of compact projective objects
\[
 \mathcal P_\lambda=\ind_{K_\lambda}^{G(F)} (\theta_\lambda)
 \qquad(\lambda\in\mathcal L),
\]
where $K_\lambda$ is an open pro-$p$ subgroup of $G(F)$, and $\theta_\lambda$ is a character of $K_{\lambda}$ with values in $\mu_{p^\infty}$. 
For instance, we will take the family in \cite[Theorem~2.7.1]{2026arXiv260212333D}.

\begin{lemma}\label{lem:projection-Mackey-detection}
Let $K$ be an open pro-$p$ subgroup of $G(F)$ and $\theta$ a character of $K$. Then we have
\[
 e_{\mathcal{L}} \left(
 \ind_K^{G(F)}(\theta)
 \right)
  \ne0
\]
if and only if there exist $\lambda\in\mathcal L$ and $g\in G(F)$ such that
\[
 \theta_\lambda \restriction_{K_\lambda\cap{}^gK}
  ={}^g\theta \restriction_{K_\lambda\cap{}^gK}.
\]
\end{lemma}
\begin{proof}
The generating property implies that 
\[
e_{\mathcal{L}} \left(
 \ind_K^{G(F)}(\theta)
 \right) \neq 0 \quad\Longleftrightarrow\quad
 \Hom_{G(F)}\left(
 \mathcal P_\lambda, \ind_K^{G(F)}(\theta)
 \right) \neq \{0\}\text{ for some }\lambda.
\]
By Frobenius reciprocity and the Mackey decomposition, we have 
\[
 \Hom_{G(F)}\left(\mathcal P_\lambda,
                         \ind_K^{G(F)}(\theta)\right) \simeq
 \bigoplus_{g\in K_\lambda\backslash G(F)/K}
 \Hom_{K_\lambda\cap{}^gK}(\theta_\lambda,{}^g\theta).
\]
Thus, we obtain the claim by Lemma~\ref{lemma:basechangeofnontrivialcharacter}.
\end{proof}

By Lemma~\ref{lem:projection-Mackey-detection}, the vanishing
hypothesis of Proposition~\ref{prop:one-orbit-induction} for $e_{\mathcal L}$
holds if for every $\lambda\in\mathcal L$, $g\in G(F)$, and every extension $\theta'$ of $\theta_2$ to $K_1$
outside $\widetilde K\cdot\theta_1$, we have
\[
 \theta_\lambda\restriction_{K_\lambda\cap{}^gK_1}
 \ne{}^g\theta'\restriction_{K_\lambda\cap{}^gK_1}.
\]
We will use this criterion in Section~\ref{sec:Kos}.

We will also use the following result on Heisenberg representations.

\begin{lemma}\label{lem:Heisenberg-p-power}
Let $K_{2} \triangleleft K_{1}$ be pro-$p$ subgroups of $G(F)$ such that $K_{1}/K_{2}$ is finite abelian.
Let $\theta$ be a $K_{1}$-invariant character of $K_{2}$. 
Suppose that the pairing 
\[
K_{1}/K_{2} \times K_{1}/K_{2} \to \mu_{p^{\infty}}, \, (k, k') \mapsto \theta(k k' k^{-1} (k')^{-1})
\]
is perfect. 
Let $L/K_{2}$ be a  maximal isotropic subgroup of $K_{1}/K_{2}$ and suppose that $\theta$ extends to a character $\nu$ of $L$. 
Put $\kappa = \ind_L^{K_1} (\nu)$. Then we have 
\[
\ind_{K_2}^{K_1} (\theta) \simeq \kappa^{\oplus[L:K_{2}]}.
\]
In particular, we have $\ind_{K_2}^{K_1} (\theta) \psimeq \kappa$.
\end{lemma}
\begin{proof}
The perfect pairing identifies $K_{1}/L$ with the character group of $L/K_{2}$.
Hence, the extensions of $\theta$ to $L$ form a single orbit under the conjugation action of $K_{1}$.
Thus, we obtain that 
\[
\ind_{K_{2}}^{K_1} (\theta)
\simeq \bigoplus_{\xi\in\widehat{L/K_{2}}} \ind_{L}^{K_1}(\nu\xi)
\simeq\kappa^{\oplus[L:K_{2}]}.
\qedhere
\]
\end{proof}

\subsection{The image of a depth-zero Gelfand--Graev representation via the Dat--Fintzen functor}
\label{subsec:DF-functor}

In this subsection, we study the image of the depth-zero part of a Gelfand--Graev representation via the functor $I_{\mathcal W_\iota}$ of \cite{2026arXiv260212333D}.
We first briefly recall the setting of \cite{2026arXiv260212333D}.
Throughout this subsection, we impose
Assumption~\ref{hyp:P}.
Let $R$ be a nonzero commutative algebra over
$\mathbb Z[\mu_{4p^\infty},1/\sqrt p]$.
We fix a pair $(\phi,I)$ as in
\cite{2026arXiv260212333D} and an embedding $\iota\in I$.
More precisely, $\iota:S_\phi\hookrightarrow G$ is the fixed $F$-rational
Levi-center-embedding in the class $I$, where $S_\phi$ is the torus
attached to $\phi$ in \cite[Section~2.2.3]{2026arXiv260212333D}.
We write $G^0=G_\iota=Z_G(\iota(S_\phi))$.
Following \cite[Section~2.4.6]{2026arXiv260212333D}, we use
the common image $\cB_\iota\subseteq \cB(G,F)$ of the admissible
embeddings of $\cB(G^0,F)$ as a realization of $\cB(G^0,F)$.

 We fix a Heisenberg--Weil coefficient system
$\mathcal W_\iota$, and let
\[
I_{\mathcal W_\iota}:\Rep_R^1(G^0(F))
 \isoarrow\Rep_R^{\phi,I}(G(F))
\]
be the corresponding equivalence from \cite[Theorem~3.4.11]{2026arXiv260212333D}. Here,
$\Rep_R^1(G^0(F))$ denotes the depth-zero summand of $\Rep_R(G^0(F))$.  
We write $e_{\phi,I}$ for the central projection $\Rep_R(G(F)) \to \Rep_R^{\phi,I}(G(F))$.
We recall a property of the equivalence $I_{\mathcal W_\iota}$.
For $x\in\cB(G^0,F)$, let $K^+_{\iota,x}$ and
$K^\dagger_{\iota,x}$ be the subgroups of
\cite[Sections~2.4.7 and~2.5.1]{2026arXiv260212333D}, and put
$K_{\iota,x}=G^0(F)_{[x]_G} \cdot K^\dagger_{\iota,x}$.
More precisely, we have
\[
\begin{aligned}
K^+_{\iota,x}&=G^0(F)_{x,0+}\prod_{j=1}^dG^j(F)_{x,r_{j-1}/2+},\\
 K^{\dagger}_{\iota,x}&=G^0(F)_{x,0+}\prod_{j=1}^dG^j(F)_{x,r_{j-1}/2},\\
 K_{\iota,x}&=G^0(F)_{[x]_G} \prod_{j=1}^dG^j(F)_{x,r_{j-1}/2}.
\end{aligned}
\]
Here, $G^0\subset G^1\subset\cdots\subset G^d=G$ and
$0<r_0<\cdots<r_{d-1}$ are the twisted Levi sequence and
the depths defined in \cite[Section~2.3.4]{2026arXiv260212333D}.
Our $G^j$ is denoted by $G^j_\iota$ there.
We use the analogous realizations of $\cB(G^i,F)$ inside
$\cB(G,F)$ for all $0\le i\le d$.
Let $\check\phi^+_{\iota,x}$ denote the character of
$K^+_{\iota,x}$ defined in \cite[Section~2.4.7]{2026arXiv260212333D} and $\mathcal W_{\iota,x}$ denote the smooth representation of $K_{\iota,x}$ determined by the coefficient system $\mathcal W_\iota$ as in \cite[Corollary~3.4.14]{2026arXiv260212333D}.
By \cite[Definition~3.3.5(1)]{2026arXiv260212333D},
$\mathcal W_{\iota,x}\restriction_{K^\dagger_{\iota,x}}$
is a Heisenberg representation for the triple
$(K^\dagger_{\iota,x},K^+_{\iota,x},\check\phi^+_{\iota,x})$.
In particular, $K^+_{\iota,x}$ acts on $\mathcal W_{\iota,x}$
through $\check\phi^+_{\iota,x}$.
For a smooth $R$-representation $\rho$ of $G^0(F)_{[x]_G}$ that is
trivial on $G^0(F)_{x,0+}$, we obtain from
\cite[Corollary~3.4.14]{2026arXiv260212333D} that
\begin{equation}\label{eq:DF-compact-induction}
I_{\mathcal W_\iota}\left(\ind_{G^0(F)_{[x]_G}}^{G^0(F)}(\rho)\right)
\simeq\ind_{K_{\iota,x}}^{G(F)}
 \left(\mathcal W_{\iota,x}\otimes_R\inf(\rho)\right),
\end{equation}
where $\inf(\rho)$ denotes the inflation of $\rho$ to $K_{\iota, x}$ via the map
\[
K_{\iota, x} \twoheadrightarrow K_{\iota, x}/K^{\dagger}_{\iota, x} \simeq G^0(F)_{[x]_G}/G^0(F)_{x, 0+}.
\]

We now suppose that $G^0$ is quasi-split. We fix a Whittaker datum $(U^0,\psi^0)$ for $G^0$, and let $\fw^0$ be an absolutely special point adapted to $(U^0,\psi^0)$.
We describe the image of $(W_{\psi^0})^{\le0} \in \Rep_R^1(G^0(F))$ via the equivalence $I_{\mathcal W_\iota}$.
We use $(U^{0,\DY}_0,\psi^{0,\DY}_0)$ for the pair of Section~\ref{sec:depth-GG} applied to $G^0$, $(U^0,\psi^0)$, and $\fw^0$.
We set $\sigma^0=\ind_{U^{0,\DY}_0}^{G^0(F)_{[\fw^0]_G}}(\psi^{0,\DY}_0)$.
Since $G^0(F)_{\fw^0, 0+} \subseteq U^{0, \DY}_{0}$, $G^0(F)_{\fw^0, 0+}$ is normal in $G^0(F)_{[\fw^0]_G}$, and $\psi^{0,\DY}_0$ is trivial on $G^0(F)_{\fw^0, 0+}$, the representation $\sigma^0$ is trivial on $G^0(F)_{\fw^0, 0+}$.

\begin{proposition}\label{prop:DF-initial-GG}
There is an isomorphism
\[
I_{\mathcal W_\iota}\left(
(W_{\psi^0})^{\le0}
\right)
\simeq
\ind_{K_{\iota,\fw^0}}^{G(F)}
 \left(\mathcal W_{\iota,\fw^0}\otimes_R\inf(\sigma^0)\right).
\]
\end{proposition}
\begin{proof}
Applying Corollary~\ref{cor:depthfiltrationofGGrep} to $G^0$ at $r=0$, we have
\[
(W_{\psi^0})^{\le0} \simeq \ind_{U^{0,\DY}_0}^{G^0(F)}(\psi^{0,\DY}_0) 
\simeq \ind_{G^0(F)_{[\fw^0]_G}}^{G^0(F)}\left(
\ind_{U^{0,\DY}_0}^{G^0(F)_{[\fw^0]_G}}(\psi^{0,\DY}_0) 
\right) = \ind_{G^0(F)_{[\fw^0]_G}}^{G^0(F)}(\sigma^0).
\]
Thus, the claim follows from \eqref{eq:DF-compact-induction}.
\end{proof}

From now on, we impose an assumption on the Heisenberg--Weil coefficient system $\mathcal W_\iota$.
Let $\delta^0$ be the rational cocharacter used in
Section~\ref{subsec:coefficients-and-points} applied to $G^0$ and
$(U^0,\psi^0)$. 
We choose $\epsilon>0$ sufficiently small and write
$\fw^0_\epsilon=\fw^0+\epsilon\delta^0$.
More precisely, we choose $\epsilon$ so that in the subdivision used for $\mathcal W_\iota$
(see \cite[Sections~2.7.3, 2.7.4]{2026arXiv260212333D} and the first sentence in \S3.2 {\it loc. cit.}),
the points $\fw^0+t\delta^0$ for $0<t\le\epsilon$ lie in a
single facet whose closure contains the facet containing $\fw^0$. 
Then the groups
$K^\dagger_{\iota,\fw^0+t\delta^0}$,
$K^+_{\iota,\fw^0+t\delta^0}$, and
$K_{\iota,\fw^0+t\delta^0}$
are constant for $0<t\le\epsilon$ by
\cite[Proposition~2.6.8(ii) and Section~3.3.1]{2026arXiv260212333D}.
Let
\[
 L_\epsilon/K^+_{\iota,\fw^0_\epsilon}
 \subseteq
 K^\dagger_{\iota,\fw^0_\epsilon}/K^+_{\iota,\fw^0_\epsilon}
\]
be a maximal isotropic subgroup for the commutator pairing,
and choose a character
$\nu_\epsilon:L_\epsilon\to\mu_{p^\infty}$
extending $\check\phi^+_{\iota,\fw^0_\epsilon}$, as in the proof of
\cite[Lemma~3.5.2]{2026arXiv260212333D}.
We assume the following.
\begin{assumption}
\label{assumption:HW-initial-normalization}
The Heisenberg--Weil coefficient system $\mathcal W_\iota$ satisfies 
\[
\mathcal W_{\iota,\fw^0_\epsilon}
 \restriction_{K^\dagger_{\iota,\fw^0_\epsilon}}
 \simeq
 \ind_{L_\epsilon}^{K^\dagger_{\iota,\fw^0_\epsilon}}
 (\nu_\epsilon).
\]
\end{assumption}
Such a choice is possible by
\cite[Definition~3.6.8 and Corollary~3.7.11]{2026arXiv260212333D}.
For any other Heisenberg--Weil coefficient system $\mathcal W'_\iota$,
we obtain from \cite[Lemma~3.5.2 and Section~3.5.4]{2026arXiv260212333D} that
\[
 \mathcal W'_{\iota,\fw^0_\epsilon}
 \restriction_{K^\dagger_{\iota,\fw^0_\epsilon}}
 \simeq
 \ind_{L_\epsilon}^{K^\dagger_{\iota,\fw^0_\epsilon}}
 (\nu_\epsilon)\otimes_R P
\]
for some invertible $R$-module $P$ on which
$K^\dagger_{\iota,\fw^0_\epsilon}$ acts trivially.
Thus, if $\mathrm{Pic}(R)$ is trivial, Assumption~\ref{assumption:HW-initial-normalization} is satisfied for every Heisenberg--Weil coefficient system.
Under Assumption~\ref{assumption:HW-initial-normalization}, we describe the $p^{\infty}$-equivalence class of the compactly induced representation $\ind_{K_{\iota,\fw^0}}^{G(F)}
 \left(\mathcal W_{\iota,\fw^0}\otimes_R\inf(\sigma^0)\right)$ using Lemma~\ref{lem:Heisenberg-p-power}.

By the choice of $\epsilon$, we have
\[
G^0(F)_{\fw^0, 0+} \subseteq G^0(F)_{\fw^0_\epsilon,0+}  = G^0(F)_{\fw^0_{\epsilon},\epsilon}=U^{0,\DY}_0 \subseteq G^0(F)_{\fw^0, 0}
\]
and, by \cite[Section~3.3.1]{2026arXiv260212333D}, we have
\[
K^+_{\iota,\fw^0_{\epsilon}} \subseteq K^{\dagger}_{\iota,\fw^0_{\epsilon}}\subseteq U^{0,\DY}_0\cdot K^{\dagger}_{\iota,\fw^0}.
\]
We denote by $\inf(\psi^{0,\DY}_0)$ the inflation of $\psi^{0,\DY}_0$ to $U^{0,\DY}_0\cdot K^{\dagger}_{\iota,\fw^0}$ via the map
\[
U^{0,\DY}_0\cdot K^{\dagger}_{\iota,\fw^0} \twoheadrightarrow (U^{0,\DY}_0\cdot K^{\dagger}_{\iota,\fw^0})/K^{\dagger}_{\iota,\fw^0}
\simeq U^{0,\DY}_0/G^0(F)_{\fw^0,0+}.
\]
We define a character $\rho_{\epsilon}$ of $K^+_{\iota,\fw^0_{\epsilon}}$ as
\[
\rho_{\epsilon}=\inf(\psi^{0,\DY}_0)\restriction_{K^+_{\iota,\fw^0_{\epsilon}}}
 \otimes\check\phi^+_{\iota,\fw^0_{\epsilon}}.
\]

\begin{lemma}\label{lem:initial-Heisenberg-comparison}
We have
\[
\ind_{K_{\iota,\fw^0}}^{G(F)}
 \left(\mathcal W_{\iota,\fw^0}\otimes_R\inf(\sigma^0)\right)
\psimeq \ind_{K^+_{\iota,\fw^0_{\epsilon}}}^{G(F)}(\rho_{\epsilon}).
\]
\end{lemma}
\begin{proof}
By the definition of $\sigma^0$ and the transitivity of compact induction, we have
\begin{align*}
&\qquad \ind_{K_{\iota,\fw^0}}^{G(F)}
 \left(\mathcal W_{\iota,\fw^0}\otimes_R\inf(\sigma^0)\right) \\
&\simeq 
 \ind_{K_{\iota,\fw^0}}^{G(F)}
 \left(\mathcal W_{\iota,\fw^0}\otimes_R \inf\left(
 \ind_{U^{0,\DY}_0}^{G^0(F)_{[\fw^0]_G}}(\psi^{0,\DY}_0) 
 \right)
 \right)  \\
&\simeq 
  \ind_{K_{\iota,\fw^0}}^{G(F)}
 \left(\mathcal W_{\iota,\fw^0}\otimes_R \ind_{U^{0,\DY}_0\cdot K^{\dagger}_{\iota,\fw^0}}^{K_{\iota,\fw^0}}\left(
 \inf(\psi^{0,\DY}_0)
 \right)
 \right) \\
&\simeq 
  \ind_{K_{\iota,\fw^0}}^{G(F)}
 \left(
 \ind_{U^{0,\DY}_0\cdot K^{\dagger}_{\iota,\fw^0}}^{K_{\iota,\fw^0}}\left(
 \mathcal W_{\iota,\fw^0} \restriction_{U^{0,\DY}_0\cdot K^{\dagger}_{\iota,\fw^0}}\otimes_R 
 \inf(\psi^{0,\DY}_0)
 \right)
 \right)  \\
&\simeq 
  \ind_{U^{0,\DY}_0\cdot K^{\dagger}_{\iota,\fw^0}}^{G(F)}\left(
 \mathcal W_{\iota,\fw^0} \restriction_{U^{0,\DY}_0\cdot K^{\dagger}_{\iota,\fw^0}}\otimes_R 
 \inf(\psi^{0,\DY}_0)
 \right).
\end{align*}
According to \cite[Proposition~3.3.6]{2026arXiv260212333D}, we have an isomorphism
\[
\mathcal W_{\iota,\fw^0} \restriction_{U^{0,\DY}_0\cdot K^{\dagger}_{\iota,\fw^0}}
 \simeq\ind_{K^{\dagger}_{\iota,\fw^0_{\epsilon}}}^{U^{0,\DY}_0\cdot K^{\dagger}_{\iota,\fw^0}}
 \left(\mathcal W_{\iota,\fw^0_{\epsilon}}
       \restriction_{K^{\dagger}_{\iota,\fw^0_{\epsilon}}}\right).
\]
By Assumption~\ref{assumption:HW-initial-normalization} and
Lemma~\ref{lem:Heisenberg-p-power}, we have
\[
\ind_{K^+_{\iota,\fw^0_{\epsilon}}}^{K^{\dagger}_{\iota,\fw^0_{\epsilon}}}
 (\check\phi^+_{\iota,\fw^0_{\epsilon}})
 \simeq
 \left(\mathcal W_{\iota,\fw^0_{\epsilon}}
       \restriction_{K^{\dagger}_{\iota,\fw^0_{\epsilon}}}\right)^{\oplus p^a}
\]
for some $a\in\mathbb Z_{\ge0}$.
Combining the isomorphisms above, we obtain the claim.
\end{proof}

Combining this lemma with
Proposition~\ref{prop:DF-initial-GG},
we obtain a description of
$I_{\mathcal W_\iota}((W_{\psi^0})^{\le0})$
as the compact induction of a character up to
$p^\infty$-equivalence.

\subsection{Discussion on intertwining conditions}\label{subsec:intertwining}

In this subsection, we establish an intertwining criterion for the
representations used in Section~\ref{sec:Kos}. 
We retain the Dat--Fintzen data and the coefficient ring
of Section~\ref{subsec:DF-functor}, and impose
Assumption~\ref{hyp:P}.
In particular, we have the twisted Levi sequence
$G^0\subset\cdots\subset G^d=G$ and the depths
$r_0,\ldots,r_{d-1}$.
Choose characters $\check\varphi_i:G^i(F)\to\mu_{p^\infty}$ for $0 \le i \le d$ as in
\cite[Section~2.4.5]{2026arXiv260212333D}, and put
\[
 \phi_i=\check\varphi_i\cdot
 \left(\check\varphi_{i+1}\restriction_{G^i(F)}\right)^{-1}
 \quad(0\le i<d),
 \qquad
 \phi_d=\check\varphi_d.
\]
These characters are denoted by $\psi_i$ in
\cite[Section~2.4.5]{2026arXiv260212333D}.
In this paper, we use $\phi_i$ for these characters to avoid confusion
with the characters in the Whittaker data.
For each $0\le i<d$, choose a $G^{i+1}$-generic element
$X_i^*\in((\mathfrak g^i)^*)^{G^i}(F)$ of depth $-r_i$ that realizes
$\phi_i\restriction_{G^i(F)_{y,r_i:r_i+}}$ for every
$y\in\cB(G^i,F)$, as in
\cite[Lemma~2.5.7]{2026arXiv260212333D}.
More explicitly, for
$y\in\cB(G^i,F)$ and $g\in G^i(F)_{y,r_i}$, we have 
\[
 \phi_i(g)=\Psi(\langle X_i^*,Z\rangle),
\]
where the images of $g$ and $Z\in \fg^i(F)_{y,r_i}$ correspond under the
Moy--Prasad isomorphism $G^i(F)_{y,r_i : r_{i}+} \simeq \fg^i(F)_{y,r_i : r_{i}+}$.
For $0\le i\le d$, let
$\operatorname{pr}_i:\fg\to\fg^i$
be the projection along the nonzero weight spaces
for the connected center of $G^i$.
We regard $(\fg^i)^*$ as a subspace of $\fg^*$
by dualizing $\operatorname{pr}_i$.
For $y\in\cB(G^i,F)$ and $t\in\mathbb R$, we have
\[
 \operatorname{pr}_i(\fg(F)_{y,t})
 =\fg^i(F)_{y,t},
 \qquad
 \operatorname{pr}_i(\fg(F)_{y,t+})
 =\fg^i(F)_{y,t+}.
\]
The main result of this subsection is
Proposition~\ref{prop:intertwiningconditionsforKimYuconstruction}. 
It reduces an intertwining condition for $G(F)$ to one for $G^i(F)$.

Let $0 \le i \le d-1$, $y \in \cB(G^i, F)$, and $0 < t < r_{i}$.
Using the notation in \cite[Section~2]{Yu01}, we define open pro-$p$ subgroups $J^{i+1}_{y, \frac{r_{i} - t}{2}+}$ and $J^{i+1}_{y, \frac{r_i + t}{2}}$ of $G^{i+1}(F)$ as
\[
J^{i+1}_{y, \frac{r_{i} - t}{2}+} = (G^i, G^{i+1})(F)_{y, \left((r_{i} - t)+, \frac{r_i - t}{2}+\right)}
\qquad
\text{and}
\qquad
J^{i+1}_{y, \frac{r_i + t}{2}} = (G^i, G^{i+1})(F)_{y, \left(r_{i}, \frac{r_i + t}{2}\right)}.
\]
Note that for sufficiently small $t>0$, we have
\[
 J^{i+1}_{y,\frac{r_i-t}{2}+}=(G^i,G^{i+1})(F)_{y,(r_i,r_i/2)}
 \qquad
 \text{and}
 \qquad
 J^{i+1}_{y,\frac{r_i+t}{2}}=(G^i,G^{i+1})(F)_{y,(r_i,r_i/2+)}.
\]
For $y\in\cB(G^0,F)$, the groups on the right are denoted by
$J^{i+1}_{\iota,y}$ and $J^{i+1,+}_{\iota,y}$ in
\cite[Section~2.5.8]{2026arXiv260212333D}, respectively.

\begin{lemma}
\label{lemma:commutatorofJandJ+}
We have
\[
\left[
J^{i+1}_{y, \frac{r_{i} - t}{2}+}, J^{i+1}_{y, \frac{r_i + t}{2}}
\right] \subseteq (G^{i}, G^{i+1})(F)_{y, \left(
r_{i}+, \frac{r_i + t}{2}+
\right)}.
\]
In particular, the group $J^{i+1}_{y, \frac{r_{i} - t}{2}+}$ normalizes the group $J^{i+1}_{y, \frac{r_i + t}{2}}$.
\end{lemma}
\begin{proof}
The claim follows from the definition of the groups and \cite[6.4.44]{BT72}.
\end{proof}

For $0 \le i \le d-1$ and $y \in \cB(G^i, F)$, let $\widehat{\phi}_{i, y}$ denote the character of $G^{i}(F)_{y,0+} \cdot G(F)_{y, \frac{r_{i}}{2} +}$ obtained from $\phi_i$ by the construction recalled in \cite[Section~2.4.7]{2026arXiv260212333D}.
More precisely, $\widehat{\phi}_{i, y}$ is the character of $G^{i}(F)_{y,0+} \cdot G(F)_{y, \frac{r_{i}}{2} +}$
that is trivial on $(G^{i}, G)(F)_{y, (r_i+ , \frac{r_i}{2}+)}$ and agrees with $\phi_i$ on $G^i(F)_{y,0+}$.
For $y\in\cB(G^0,F)$, it is the character denoted by
$\psi^+_{i,y}$ in \cite[Section~2.4.7]{2026arXiv260212333D}.
Using these characters, the character $\check\phi^+_{\iota,y}$ introduced in
Section~\ref{subsec:DF-functor} is given by
\[
 \check\phi^+_{\iota,y}
 =
 \left(
 \prod_{j=0}^{d-1}
 \widehat\phi_{j,y}\restriction_{K^+_{\iota,y}}
 \right)
 \cdot\phi_d\restriction_{K^+_{\iota,y}}
 \qquad(y\in\cB(G^0,F)).
\]

We will generalize \cite[Lemma~9.3 and Theorem~9.4]{Yu01}
by allowing two possibly distinct points
$x_1,x_2\in\cB(G^i,F)$.
We begin with the generalization of \cite[Lemma~9.3]{Yu01}.
\begin{lemma}
\label{lemma:G^iintertwinesphii}
Let $0 \le i \le d-1$, $x_1, x_2 \in \cB(G^i, F)$, and $g \in G^i(F)$.
Then we obtain that
\begin{align*}
&\qquad {^g\left(
G^i(F)_{x_1,0+} \cdot G(F)_{x_1, \frac{r_i}{2}+}
\right)} \cap G^i(F)_{x_2,0+} \cdot G(F)_{x_2, \frac{r_i}{2}+} \\
&=
\left(
{^g G^i(F)_{x_1,0+}} \cap G^i(F)_{x_2,0+}
\right) \cdot \left(
{^g (G^{i}, G)(F)_{x_1, (r_i+ , \frac{r_i}{2}+)}} \cap (G^{i}, G)(F)_{x_2, (r_i+ , \frac{r_i}{2}+)}
\right).
\end{align*}
Hence, we have ${^g\widehat{\phi}_{i, x_1}} = \widehat{\phi}_{i, x_2}$ on
\[
{^g\left(
G^i(F)_{x_1,0+} \cdot G(F)_{x_1, \frac{r_i}{2}+}
\right)} \cap G^i(F)_{x_2,0+} \cdot G(F)_{x_2, \frac{r_i}{2}+}.
\]
In particular, $G^i(F)_{x_1}$ normalizes $\widehat\phi_{i,x_1}$.
\end{lemma}
\begin{proof}
We prove the first claim by the argument of
\cite[Lemma~13.7]{Yu01}.
Let $E/F$ be a finite tamely ramified Galois extension such that $G^i_{E}$ is a Levi subgroup of $G_{E}$.
We fix a parabolic subgroup $P$ of $G_{E}$ with Levi factor $G^i_{E}$ and denote by $U$ the unipotent radical of $P$. Let $\overline{U}$ be the unipotent radical of the opposite parabolic subgroup $\overline{P}$ to $P$.
Then for $y \in \{x_1, x_2\}$, the multiplication map
\[
G^i(E)_{y,0+} \times \left(
G(E)_{y, \frac{r_{i}}{2}+} \cap U(E)
\right) \times \left(
G(E)_{y, \frac{r_{i}}{2}+} \cap \overline{U}(E)
\right) \to G^i(E)_{y,0+} \cdot G(E)_{y, \frac{r_i}{2}+}
\]
is bijective.
Hence, for any element
\[
x \in {^g\left(
G^i(E)_{x_1,0+} \cdot G(E)_{x_1, \frac{r_i}{2}+}
\right)} \cap G^i(E)_{x_2,0+} \cdot G(E)_{x_2, \frac{r_i}{2}+},
\]
there exist
\[
\begin{aligned}
g_1 &\in G^i(E)_{x_1,0+},
&\qquad g'_1 &\in G^i(E)_{x_2,0+},\\
g_2 &\in G(E)_{x_1,\frac{r_i}{2}+} \cap U(E),
&\qquad g'_2 &\in G(E)_{x_2,\frac{r_i}{2}+} \cap U(E),\\
g_3 &\in G(E)_{x_1,\frac{r_i}{2}+} \cap \overline{U}(E),
&\qquad g'_3 &\in G(E)_{x_2,\frac{r_i}{2}+} \cap \overline{U}(E)
\end{aligned}
\]
such that
\[
x = (g g_1 g^{-1}) (g g_2 g^{-1}) (g g_3 g^{-1}) = g'_1 g'_2 g'_3.
\]
Since $g \in G^i(E)$ normalizes $G^i(E)$, $U(E)$, and $\overline{U}(E)$, and the multiplication map
\[
G^i(E) \times U(E) \times \overline{U}(E) \to G(E)
\]
is injective, we obtain that
\[
g g_1 g^{-1} = g'_1 \in {^g G^i(E)_{x_1,0+}} \cap G^i(E)_{x_2,0+}
\]
and
\[
(g g_2 g^{-1})(g g_3 g^{-1}) = g'_2 g'_3 \in {^g (G^{i}, G)(E)_{x_1, (r_i+ , \frac{r_i}{2}+)}} \cap (G^{i}, G)(E)_{x_2, (r_i+ , \frac{r_i}{2}+)}.
\]
Thus, we obtain that
\begin{align*}
&\qquad {^g\left(
G^i(E)_{x_1,0+} \cdot G(E)_{x_1, \frac{r_i}{2}+}
\right)} \cap G^i(E)_{x_2,0+} \cdot G(E)_{x_2, \frac{r_i}{2}+} \\
&=
\left(
{^g G^i(E)_{x_1,0+}} \cap G^i(E)_{x_2,0+}
\right) \cdot \left(
{^g (G^{i}, G)(E)_{x_1, (r_i+ , \frac{r_i}{2}+)}} \cap (G^{i}, G)(E)_{x_2, (r_i+ , \frac{r_i}{2}+)}
\right).
\end{align*}
According to \cite[Proposition~13.4]{Yu01}, the equality descends to $F$.

We prove the second claim.
Since $g \in G^i(F)$, we have
\[
{^g\widehat{\phi}_{i, x_1}}\restriction_{{^g G^i(F)_{x_1,0+}} \cap G^i(F)_{x_2,0+}} = \widehat{\phi}_{i, x_2} \restriction_{{^g G^i(F)_{x_1,0+}} \cap G^i(F)_{x_2,0+}} = \phi_{i} \restriction_{{^g G^i(F)_{x_1,0+}} \cap G^i(F)_{x_2,0+}}.
\]
Moreover, we have
\[
{^g\widehat{\phi}_{i, x_1}} = \widehat{\phi}_{i, x_2} = 1
\]
on
\[
{^g (G^{i}, G)(F)_{x_1, (r_i+ , \frac{r_i}{2}+)}} \cap (G^{i}, G)(F)_{x_2, (r_i+ , \frac{r_i}{2}+)}
\]
by definition.
Thus, the second claim follows from the first claim.
\end{proof}

We also note the following.
\begin{lemma}
\label{lemma:J-normalizesphii}
The group $J^{i+1}_{y, \frac{r_i - t}{2}+}$ normalizes the character $\widehat{\phi}_{i, y} \restriction_{J^{i+1}_{y, \frac{r_i + t}{2}}}$.
\end{lemma}
\begin{proof}
The claim follows from Lemma~\ref{lemma:commutatorofJandJ+} and the fact that $\widehat{\phi}_{i, y}$ is trivial on
\[
(G^i, G^{i+1})(F)_{y, (r_i+ , \frac{r_i}{2}+)} \supseteq (G^{i}, G^{i+1})(F)_{y, \left(
r_{i}+, \frac{r_i + t}{2}+
\right)}.
\qedhere
\]
\end{proof}

The following lemma is a generalization of \cite[Theorem~9.4]{Yu01}.

\begin{lemma}
\label{lemma:generalizationofYuThm9.4}
Let $0 \le i \le d-1$, $x_1, x_2 \in \cB(G^{i}, F)$, and $g \in G^{i+1}(F)$.
Let $0 < t_1,t_2 < r_{i}$.
Then we have
\[
\Hom_{{^g\left(J^{i+1}_{x_1, \frac{r_i + t_1}{2}}\right)} \cap J^{i+1}_{x_2, \frac{r_i + t_2}{2}}}\left(
{^g \widehat{\phi}_{i, x_1}}, \widehat{\phi}_{i, x_2}
\right) \neq \{0\}
\]
if and only if $g \in J^{i+1}_{x_2, \frac{r_i - t_2}{2}+} G^i(F) J^{i+1}_{x_1, \frac{r_i - t_1}{2}+}$.
\end{lemma}
\begin{proof}
We follow the proof of \cite[Theorem~9.4]{Yu01}, allowing two
possibly distinct points $x_1$ and $x_2$.

Suppose that the Hom space in the statement is nonzero.
By Lemma~\ref{lemma:basechangeofnontrivialcharacter}, we have 
\[
{^g \widehat{\phi}_{i, x_1}}\restriction_{{^g\left(J^{i+1}_{x_1, \frac{r_i + t_1}{2}}\right)} \cap J^{i+1}_{x_2, \frac{r_i + t_2}{2}}} = \widehat{\phi}_{i, x_2}\restriction_{{^g\left(J^{i+1}_{x_1, \frac{r_i + t_1}{2}}\right)} \cap J^{i+1}_{x_2, \frac{r_i + t_2}{2}}}.
\]
For $k\in\{1,2\}$, we have
\[
 G^{i+1}(F)_{x_k,r_i+}
 \subseteq J^{i+1}_{x_k,(r_i+t_k)/2}
 \subseteq G^{i+1}(F)_{x_k,(r_i/2)+}.
\]
Hence, we obtain elements 
\[
\begin{gathered}
Y^{*}_{x_1} \in X^{*}_{i} + (\mathfrak{g}^{i, *}, \mathfrak{g}^{i+1, *})(F)_{x_1, \left((-r_i)+, (-\frac{r_{i} + t_1}{2})+\right)}\\
Y^{*}_{x_2} \in X^{*}_{i} + (\mathfrak{g}^{i, *}, \mathfrak{g}^{i+1, *})(F)_{x_2, \left((-r_i)+, (-\frac{r_{i} + t_2}{2})+\right)}
\end{gathered}
\]
such that $\Ad^*(g) Y^{*}_{x_1} = Y^{*}_{x_2}$ by \cite[Lemma~2.5.5]{2026arXiv260212333D}.
According to \cite[Lemma~8.6]{Yu01}, there exist $k_1 \in G^{i+1}(F)_{x_1, \frac{r_{i}-t_1}{2}+}$ and $k_2 \in G^{i+1}(F)_{x_2, \frac{r_i - t_2}{2}+}$ such that
\[
\Ad^*(k_1) Y^{*}_{x_1} \in X^{*}_{i} + \mathfrak{g}^{i, *}(F)_{x_1, (-r_i)+}
\qquad
\text{and}
\qquad
\Ad^*(k_2) Y^{*}_{x_2} \in X^{*}_{i} + \mathfrak{g}^{i, *}(F)_{x_2, (-r_i)+}.
\]
Then the element $g' := k_2 g (k_1)^{-1}$ satisfies
\[
\Ad^*(g')(\Ad^*(k_1) Y^{*}_{x_1}) = \Ad^*(k_2) Y^{*}_{x_2}.
\]
Hence, according to \cite[Lemma~5.16]{MR2431732}, which is based on \cite[Lemma~2.2.4]{MR2018660}, we obtain that $g' \in G^i(F)$.
Thus, we conclude that
\[
g = (k_2)^{-1} g' k_1 \in G^{i+1}(F)_{x_2, \frac{r_i - t_2}{2}+} G^i(F) G^{i+1}(F)_{x_1, \frac{r_i - t_{1}}{2}+} = J^{i+1}_{x_2, \frac{r_i - t_2}{2}+} G^i(F) J^{i+1}_{x_1, \frac{r_i - t_1}{2}+},
\]
as desired.

The reverse implication follows from Lemmas~\ref{lemma:G^iintertwinesphii} and \ref{lemma:J-normalizesphii}.
\end{proof}

We now combine the preceding one-step constructions along the twisted Levi sequence.
We fix $0 \le i \le d-1$ and $x_1, x_2 \in \cB(G^i, F)$.
Let $0 < t_1,t_2 < r_{i}$.
For $k\in\{1,2\}$, put
\[
\begin{aligned}
 K^{\ge i}_{x_k,t_k}
 &=
 G^i(F)_{x_k,t_k}
 J^{i+1}_{x_k,(r_i+t_k)/2}
 \cdots
 J^d_{x_k,(r_{d-1}+t_k)/2},\\
 \widetilde K^{\ge i}_{x_k,t_k}
 &=
 J^{i+1}_{x_k,(r_i-t_k)/2+}
 \cdots
 J^d_{x_k,(r_{d-1}-t_k)/2+}.
\end{aligned}
\]

\begin{lemma}
\label{lemma:^gGJcapGJdecomposition}
Let $g \in G^i(F)$.
Then we have
\begin{align*}
&\qquad {^gK^{\ge i}_{x_1,t_1}}\cap K^{\ge i}_{x_2,t_2}\\
&=\left({^gG^i(F)_{x_1,t_1}}\cap G^i(F)_{x_2,t_2}\right)\cdot
\left({^g\left(J^{i+1}_{x_1,(r_i+t_1)/2}\cdots
 J^d_{x_1,(r_{d-1}+t_1)/2}\right)}\cap
 J^{i+1}_{x_2,(r_i+t_2)/2}\cdots J^d_{x_2,(r_{d-1}+t_2)/2}\right).
\end{align*}
\end{lemma}
\begin{proof}
The claim follows by repeating the argument in the proof of Lemma~\ref{lemma:G^iintertwinesphii}.
\end{proof}

For $k \in \{1,2\}$, let $\rho^{i}_{x_k}$ be a finite free smooth $R$-representation of $G^i(F)_{x_k, t_k}$ that is trivial on $G^i(F)_{x_{k}, r_{i}}$.
We inflate $\rho^i_{x_k}$ to a smooth representation $\inf(\rho^i_{x_k})$ of $K^{\ge i}_{x_k, t_{k}}$ via the surjection
\[
K^{\ge i}_{x_k, t_{k}} \twoheadrightarrow K^{\ge i}_{x_k, t_{k}}/\left(
J^{i+1}_{x_k, \frac{r_i + t_k}{2}} \cdots J^{d}_{x_k, \frac{r_{d-1} + t_k}{2}}
\right)
\simeq G^i(F)_{x_k, t_{k}}/G^i(F)_{x_{k}, r_{i}}.
\]
We define a smooth representation $\rho_{x_k, t_{k}}$ of $K^{\ge i}_{x_k, t_{k}}$ as
\[
\rho_{x_k, t_k}
 =\inf(\rho^i_{x_k})\otimes
 \left(\prod_{j=i}^{d-1}\widehat{\phi}_{j,x_k}\restriction_{K^{\ge i}_{x_k,t_k}}\right) \otimes \phi_d
 \restriction_{K^{\ge i}_{x_k,t_k}}.
\]

\begin{lemma}
\label{lemma:tildeKnormalizesKandrho}
Let $k \in \{1,2\}$.
The group $\widetilde{K}^{\ge i}_{x_k, t_k}$ normalizes $K^{\ge i}_{x_k, t_{k}}$ and $\rho_{x_k, t_{k}}$.
\end{lemma}
\begin{proof}
It suffices to show that for each $i \le j \le d-1$, the group $J^{j+1}_{x_k, \frac{r_{j} - t_{k}}{2}+}$ normalizes $K^{\ge i}_{x_k, t_{k}}$ and $\rho_{x_k, t_{k}}$.
According to \cite[6.4.44]{BT72}, we have
\[
\left[
J^{j+1}_{x_k, \frac{r_{j} - t_{k}}{2}+}, K^{\ge i}_{x_k, t_{k}}
\right] \subseteq \left(
G^{j}, G^{j+1},G^{j+2},  \ldots, G^{d}
\right)(F)_{x_{k}, \left(
r_{j}+, \frac{r_{j} + t_{k}}{2}+, \frac{r_{j+1} + t_{k}}{2}+, \ldots, \frac{r_{d-1} + t_{k}}{2}+
\right)}.
\]
Hence, $J^{j+1}_{x_k, \frac{r_{j} - t_{k}}{2}+}$ normalizes the group $K^{\ge i}_{x_k, t_{k}}$, the representation $\inf(\rho^i_{x_k})$, and the characters $\widehat{\phi}_{j', x_{k}} \restriction_{K^{\ge i}_{x_k, t_{k}}}$ for all $i \le j' \le j$.
Moreover, since
$J^{j+1}_{x_k, \frac{r_j-t_k}{2}+}
 \subseteq G^{j+1}(F)_{x_k,0+}$, according to Lemma~\ref{lemma:G^iintertwinesphii}, the group $J^{j+1}_{x_k, \frac{r_{j} - t_{k}}{2}+}$ normalizes the characters $\widehat{\phi}_{j', x_{k}} \restriction_{K^{\ge i}_{x_k, t_{k}}}$ for all $j+1 \le j' \le d-1$.
The remaining factor $\phi_d$ is fixed under conjugation by $G(F)$.
Thus, we obtain the claim.
\end{proof}

We now give an intertwining criterion for the representations
$\rho_{x_k,t_k}$, using the one-step result of
Lemma~\ref{lemma:generalizationofYuThm9.4}.

\begin{proposition}
\label{prop:intertwiningconditionsforKimYuconstruction}
Let $g \in G(F)$.
We suppose that
\[
\Hom_{{^gK^{\ge i}_{x_1, t_1}} \cap K^{\ge i}_{x_2, t_2}}({^g\rho_{x_1, t_1}}, \rho_{x_2, t_2}) \neq \{0\}.
\]
Then we have $g \in \widetilde{K}^{\ge i}_{x_2, t_2} G^i(F) \widetilde{K}^{\ge i}_{x_1, t_1}$.
Moreover, for $g \in G^i(F)$, we have
\[
\Hom_{{^gK^{\ge i}_{x_1, t_1}} \cap K^{\ge i}_{x_2, t_2}}({^g\rho_{x_1, t_1}}, \rho_{x_2, t_2}) \neq \{0\}
\]
if and only if
\[
\Hom_{{^gG^i(F)_{x_1, t_1}} \cap G^i(F)_{x_2, t_2}}({^g\rho^i_{x_1}}, \rho^i_{x_2}) \neq \{0\}.
\]
\end{proposition}
\begin{proof}
We first cancel the common factor $\phi_d$, which is fixed under
conjugation by $G(F)$.
The first claim follows from Lemma~\ref{lemma:generalizationofYuThm9.4} by the same argument as in the proof of \cite[Proposition~4.1]{Yu01}.
We prove the second claim.
Let $g \in G^i(F)$.
According to Lemma~\ref{lemma:G^iintertwinesphii}, we have
\[
{^g\left(\prod_{j = i}^{d-1} \widehat{\phi}_{j, x_{1}} \restriction_{K^{\ge i}_{x_1, t_{1}}}\right)}
= \prod_{j = i}^{d-1} \widehat{\phi}_{j, x_{2}} \restriction_{K^{\ge i}_{x_2, t_{2}}}
\qquad
\text{on}
\qquad
{^gK^{\ge i}_{x_1, t_1}} \cap K^{\ge i}_{x_2, t_2}.
\]
Hence, the condition $\Hom_{{^gK^{\ge i}_{x_1, t_1}} \cap K^{\ge i}_{x_2, t_2}}({^g\rho_{x_1, t_1}}, \rho_{x_2, t_2}) \neq \{0\}$ is equivalent to the condition
\[
\Hom_{{^gK^{\ge i}_{x_1, t_1}} \cap K^{\ge i}_{x_2, t_2}}\left({^g\inf(\rho^i_{x_1})}, \inf(\rho^i_{x_2})\right) \neq \{0\},
\]
which is equivalent to the condition $\Hom_{{^gG^i(F)_{x_1, t_1}} \cap G^i(F)_{x_2, t_2}}({^g\rho^i_{x_1}}, \rho^i_{x_2}) \neq \{0\}$
by Lemma~\ref{lemma:^gGJcapGJdecomposition} and the definition of $\inf(\rho^i_{x_k})$.
\end{proof}

\begin{samepage}
 \begin{corollary}
 \label{cor:intertwiningconditionsforKimYuconstruction}
We have
 \[
 \Hom_{G(F)}\left(
\ind_{K^{\ge i}_{x_1, t_1}}^{G(F)}(\rho_{x_1, t_1}), \ind_{K^{\ge i}_{x_2, t_2}}^{G(F)}(\rho_{x_2, t_2})
 \right) \neq \{0\}
 \]
if and only if
 \[
 \Hom_{G^i(F)}\left(
\ind_{G^i(F)_{x_1, t_1}}^{G^i(F)}(\rho^i_{x_1}), \ind_{G^i(F)_{x_2, t_2}}^{G^i(F)}(\rho^i_{x_2})
 \right) \neq \{0\}.
 \]
 \end{corollary}
\end{samepage}
\begin{proof}
Since the groups $K^{\ge i}_{x_k,t_k}$ are compact open and
the representations $\rho_{x_k,t_k}$ are finite free over $R$, we obtain from Frobenius reciprocity and Mackey decomposition that
\[
 \Hom_{G(F)}\left(
\ind_{K^{\ge i}_{x_1, t_1}}^{G(F)}(\rho_{x_1, t_1}), \ind_{K^{\ge i}_{x_2, t_2}}^{G(F)}(\rho_{x_2, t_2})
 \right)
 \simeq
 \bigoplus_{g\in K^{\ge i}_{x_2, t_2}\backslash G(F)/K^{\ge i}_{x_1, t_1}}
\Hom_{{^gK^{\ge i}_{x_1, t_1}} \cap K^{\ge i}_{x_2, t_2}}({^g\rho_{x_1, t_1}}, \rho_{x_2, t_2}).
\]
By Proposition~\ref{prop:intertwiningconditionsforKimYuconstruction}
and Lemma~\ref{lemma:tildeKnormalizesKandrho},
a nonzero summand exists if and only if one exists with
$g\in G^i(F)$.
For $g\in G^i(F)$, the second assertion of
Proposition~\ref{prop:intertwiningconditionsforKimYuconstruction}
implies that the corresponding summand is nonzero if and only if
\[
 \Hom_{{}^gG^i(F)_{x_1,t_1}\cap G^i(F)_{x_2,t_2}}
 \left({}^g\rho^i_{x_1},\rho^i_{x_2}\right)\ne0.
\]
Applying the same Mackey argument in $G^i(F)$, we obtain the claim.
\end{proof}

\subsection{Lemmas for Lie algebras}

In this subsection, we record several results on Lie algebras and their duals that will be used in the arguments involving
Whittaker data in Section~\ref{sec:Kos}.
Throughout this subsection, we impose Assumption~\ref{hyp:P}.
The following lemma will be used in the arguments below to identify adjoint and coadjoint
representations.
\begin{lemma}\label{lem:invariant-pairing}
Let $A$ be a field or a discrete valuation ring, and let
$H$ be a split connected reductive group over $A$.
Suppose that the order of the absolute Weyl group of $H$ is
invertible in $A$.
Then $\Lie(H)$ admits a perfect $H$-invariant symmetric
$A$-bilinear form.
If $A$ is an infinite field, the splitness assumption on $H$
may be omitted.
If $A=F$ and Assumption~\ref{hyp:P} holds with $H$ in
place of $G$, the form can moreover be chosen so that
the induced identification $\fh(F)\simeq\fh^*(F)$ maps
$\fh(F)_{x,r}$ onto $\fh^*(F)_{x,r}$
for every $x\in\cB(H,F)$ and $r\in\mathbb R$.
In this case, its restriction to the Lie algebra of every
twisted Levi subgroup of $H$ is nondegenerate.
\end{lemma}

\begin{proof}
In the split case, the natural central isogeny from the
product of the simply connected cover of the derived group
and the connected center has degree invertible in $A$.
Hence, it induces an isomorphism of Lie algebras.
Thus, the assertion follows from \cite[Lemma~4.2.3]{Ric17} together with a perfect symmetric form
on the Lie algebra of the split central torus.

Suppose that $A$ is an infinite field.
By the split case over an algebraic closure, nondegeneracy defines a nonempty open subset of the space
of invariant symmetric forms on $\Lie(H)$.
Since $A$ is infinite, such a form exists over $A$.

The additional assertion over $F$ follows from
\cite[Proposition~4.1]{AR00} (see also \cite[Remark~3.10]{Fin21c}).
\end{proof}

For a quasi-split group $G$, a \emph{Whittaker quadruple}
$(n^*,S,\fw,\delta)$ consists of the following data:
\begin{enumerate}[label=(\roman*)]
\item a regular nilpotent element $n^*\in\fg^*(F)$;
\item a maximal split torus $S$ contained in an $F$-Borel subgroup
$B=Z_G(S)U$;
\item an absolutely special point $\fw\in\cA(G,S,F)$ such that $n^*\in\fg^*(F)_{\fw,0}$;
\item a rational cocharacter
$\delta\in X_*(S\cap G^{\der})\otimes_{\mathbb Z}\mathbb Q$ such that
\[
 \langle\alpha,\delta\rangle=1\quad(\alpha\in\Delta(G,S)_B)
 \qquad
 \text{and}
 \qquad n^*\in {}^\delta_{-1}\fg^*(F).
\]
\end{enumerate}
Using the identifications
\[
 U(F)/[U,U](F)\simeq\Lie(U/[U,U])(F)\simeq{}^\delta_1\fg(F),
\]
we define a character
$\psi:U(F)\to\mu_{p^\infty}$ by
\[
 \psi(u)=\Psi\bigl(\langle n^*,\bar u\rangle\bigr)
 \qquad(u\in U(F)),
\]
where $\bar u$ denotes the image of $u$ in ${}^\delta_1\fg(F)$.
Since $n^*\in\fg^*(F)_{\fw,0}$ and $\Psi$ is trivial on $\mathfrak{p}_{F}$, the character $\psi$ is trivial on $U(F)\cap G(F)_{\fw,0+}$.
We further require that for each $\alpha \in \Delta(G,S)_B$, the character $\psi$ is non-trivial on $U_{\alpha}(F)\cap G(F)_{\fw,0}$.
Hence, $(U, \psi)$ is a Whittaker datum for $G$.
In this case, we say that the Whittaker datum $(U,\psi)$
is represented by $(n^*,S,\fw,\delta)$, or simply by $n^*$.

\begin{lemma}
\label{lem:Whittaker-data-and-nilpotent-orbits}
Suppose that $G$ is quasi-split.
Every Whittaker datum for $G$ is represented by a
Whittaker quadruple.
For the fixed additive character $\Psi$, assigning to
a Whittaker datum the $G(F)$-orbit of its representing
element $n^*$ induces a bijection between the
$G(F)$-conjugacy classes of Whittaker data for $G$ and
the regular nilpotent $G(F)$-orbits in $\fg^*(F)$.
\end{lemma}

\begin{proof}
Fix an $F$-Borel subgroup $B=TU$, let $S$ be the maximal
split subtorus of $T$, and choose $\delta$ as above.
Via the fixed character $\Psi$, the identification
\[
 U(F)/[U,U](F)\simeq{}^\delta_1\fg(F)
\]
identifies nondegenerate characters of $U(F)$ with
regular nilpotent elements of ${}^\delta_{-1}\fg^*(F)$.

Let $T_{\mathrm{ad}}$ be the image of $T$ in the adjoint
group $G_{\mathrm{ad}}$ of $G$.
The group $T_{\mathrm{ad}}(F)$ acts transitively on the set of nondegenerate characters of $U(F)$.
Combining this with
\cite[Lemma~G.2 and Lemma~H.1(3)]{KalethaSupercuspidal},
we obtain that every such character admits an adapted
absolutely special point $\fw\in\cA(G,S,F)$.
Since $n^*\in\fg^*(F)_{\fw,0}$, the quadruple $(n^*,S,\fw,\delta)$ is a Whittaker quadruple.

The asserted bijection follows from the usual correspondence
between Whittaker data and regular nilpotent orbits (see
\cite[Lemma~4.1, Section~4.5]{DR10}).
The orbit argument in \cite{DR10} also applies in positive characteristic
under Assumption~\ref{hyp:P} since the 
centralizers of regular nilpotent elements in $G_{\mathrm{ad}}$ are smooth $F$-split
unipotent groups (see
\cite[Theorem~28, Corollary~29, and Proposition~30(1)]{McN04}).
\end{proof}

For a Whittaker quadruple $(n^*,S,\fw,\delta)$ for a
quasi-split group $G$, we say that $Y^*\in\fg^*(F)$ is
\emph{$n^*$-generic} if its $G(F)$-orbit meets $n^*+{}^\delta_{\ge0}\fg^*(F)$.
This condition depends only on the $G(F)$-conjugacy class
of the Whittaker datum represented by $n^*$.

For a tame twisted Levi subgroup $H\subseteq G$,
we regard $\Lie^*(H) = \fh^*$ as a subspace of $\fg^*$
by extending functionals by zero on the nonzero
weight spaces for the connected center of $H$.

\begin{lemma}
\label{lem:Whittaker-good-stratum-descent}
Let $G$ be quasi-split and satisfy Assumption~\ref{hyp:P}.
Let $H\subseteq G$ be a tame twisted Levi subgroup.
Let $X^*\in(\fh^*)^H(F)$ be a $G$-generic element of depth $-r$ for some $r>0$.
Let $(n^*,S,\fw,\delta)$ be a Whittaker quadruple for $G$.
Suppose that
\[
 Y^*\in n^*+{}^\delta_{\ge0}\fg^*(F)_{\fw+r\delta,-r}
\]
and that, for some $y\in\cB(H,F)$ and $g\in G(F)$, we have
\[
 \bigl(Y^*+\fg^*(F)_{\fw+r\delta,(-r)+}\bigr)
 \cap
 \Ad^*(g)\bigl(X^*+\fg^*(F)_{y,(-r)+}\bigr)
 \ne\emptyset.
\]
Then $H$ is quasi-split.
Moreover, there exist $h\in G(F)$ and a Whittaker quadruple
$(n_H^*,S_H,\fw_H,\delta_H)$ for $H$ such that
\[
 h(\fw+r\delta)=\fw_H+r\delta_H,
\]
\[
 \Ad^*(h^{-1})(X^*+n_H^*)
 \in n^*+{}^\delta_{\ge0}\fg^*(F)_{\fw+r\delta,-r},
\]
and
\[
 \Ad^*(h^{-1})(X^*+n_H^*)-Y^*
 \in\fg^*(F)_{\fw+r\delta,(-r)+}.
\]
\end{lemma}
\begin{proof}
The lemma is proved in Appendix~\ref{appendix:inductionforwhittakerquadruples} after Corollary~\ref{cor:generic-reduction}.
\end{proof}

For a connected reductive group $H$ over a field $k$,
we write
\[
 \Lie^*(H)/\!/H
 =
 \operatorname{Spec}\bigl(k[\Lie^*(H)]^H\bigr)
\]
for its coadjoint quotient.

\begin{lemma}
\label{lem:Kostant-rational-orbit}
Suppose that $G$ is quasi-split and satisfies
Assumption~\ref{hyp:P}.
Fix a Whittaker quadruple $(n^*,S,\fw,\delta)$ for $G$.
Let $X^*\in\fg^*(F)$ be semisimple, and suppose that
$Z_G(X^*)$ is a tame twisted Levi subgroup of $G$.
Then there is a unique $G(F)$-conjugacy class of pairs
$(s^*,n_0^*)$ such that
\[
 s^*\in\fg^*(F),\qquad
 n_0^*\in\Lie^*(Z_G(s^*))(F),
\]
$s^*$ is $G(\overline F)$-conjugate to $X^*$,
$n_0^*$ is regular nilpotent in $\Lie^*(Z_G(s^*))$, and
\[
 s^*+n_0^*\quad\text{is $n^*$-generic}.
\]
Moreover, $Z_G(s^*)$ is quasi-split.
\end{lemma}

\begin{proof}
Put $U={}^{\delta}_{>0}G$.
Choose a Kostant section
$\mathcal S\subseteq n^*+{}^\delta_{\ge0}\fg^*$
defined over $F$.
By \cite[Proposition~3.2.1 and Theorem~3.2.2]{Ric17},
applied after base change to $\overline F$,
the coadjoint action and the quotient map induce
isomorphisms over $F$
\[
 U\times\mathcal S
 \isoarrow n^*+{}^\delta_{\ge0}\fg^*,
 \qquad
 \mathcal S\isoarrow\fg^*/\!/G.
\]
In particular, there is a regular element
$Y^*\in\mathcal S(F)$ with the same image as $X^*$
in the coadjoint quotient.
We write the Jordan decomposition over $\overline F$ as
\[
 Y^*=s^*+n_0^*.
\]
In a faithful $F$-representation of $G$, the elements
$Y^*$ and $X^*$ have the same characteristic polynomial.
Since $X^*$ is semisimple, all irreducible factors of this
polynomial are separable.
Hence $s^*,n_0^*\in\fg^*(F)$ by
\cite[Theorem~1]{CEZ11}.
Since $s^*$ and $X^*$ are semisimple and have the same
image in $\fg^*/\!/G$, they are
$G(\overline F)$-conjugate.
Moreover, since $Y^*$ is regular and $Z_G(Y^*)=Z_{Z_G(s^*)}(n_0^*)$,
the element $n_0^*$ is regular nilpotent in
$\Lie^*(Z_G(s^*))$.
The corresponding regular nilpotent element in $\Lie(Z_{G}(s^{*}))$ determines
a unique Borel subgroup of $Z_G(s^*)$, which is defined
over $F$.
Thus $Z_G(s^*)$ is quasi-split.
The sum $s^*+n_0^*=Y^*$ is $n^*$-generic by construction.

We prove the uniqueness assertion.
Suppose that $(s^*,n_0^*)$ satisfies the stated conditions.
Then $s^{*}$ and $s^{*} + n_0^{*}$ have the same image as $X^{*}$ in $\fg^*/\!/G$.
Moreover, the  $G(F)$-orbit of $s^{*} + n_0^{*}$ meets
$n^*+{}^\delta_{\ge0}\fg^*(F)$.
The two isomorphisms above imply that the $F$-points of
each fibre in $n^*+{}^\delta_{\ge0}\fg^*(F)$ form a single
$U(F)$-orbit.
Thus, any two such sums are $G(F)$-conjugate.
The uniqueness of Jordan decomposition then implies that
the corresponding pairs are $G(F)$-conjugate.
\end{proof}

\begin{lemma}
\label{lem:generic-chain-compatibility}
Suppose that Assumption~\ref{hyp:P} holds.
Retain the twisted Levi sequence, the depths, and the generic elements $X_i^*$ of Section~\ref{subsec:intertwining}.
Let $n^{0,*}\in(\fg^0)^*(F)$ and $n^*\in\fg^*(F)$
be regular nilpotent elements representing Whittaker
data for $G^0$ and $G$, respectively.
Then
\[
 \sum_{i=0}^{d-1}X_i^*+n^{0,*}
\]
is $n^*$-generic if and only if the groups $G^i$ admit
Whittaker quadruples
\[
 (n^{i,*},S^i,\fw^i,\delta^i)
 \qquad(0\le i\le d)
\]
with the prescribed $n^{0,*}$ and with $n^{d,*}$
$G(F)$-conjugate to $n^*$, such that, for every
$0\le i<d$,
\[
 \fw^i+r_i\delta^i
 =
 \fw^{i+1}+r_i\delta^{i+1}
\]
and
\[
 X_i^*+n^{i,*}
 \in
 n^{i+1,*}
 +{}^{\delta^{i+1}}_{\ge0}(\fg^{i+1})^*(F)_{
       \fw^{i+1}+r_i\delta^{i+1},-r_i}.
\]
\end{lemma}
\begin{proof}
Apply Corollary~\ref{cor:generic-chain-compatibility-proof}
in Appendix~\ref{appendix:inductionforwhittakerquadruples},
using the identification in
Lemma~\ref{lem:invariant-pairing} and reversing the signs
of the depth parameters.
\end{proof}

\section{Comparison of Gelfand--Graev representations}\label{sec:Kos}

In this section, we compare the image of the depth-zero part of the Gelfand--Graev representation $(W_{\psi^0})^{\le0}$ for $G^0$ via the functor $I_{\mathcal W_\iota}$ of \cite{2026arXiv260212333D} with the projection of the Gelfand--Graev representation $W_\psi$ to the category $\Rep_R^{\phi,I}(G(F))$ (see Theorem~\ref{thm:chain-p-equivalence}).
We also deduce the preservation of genericity and
describe the Whittaker data for which a representation
in $\Rep_R^{\phi,I}(G(F))$ is generic
in Section~\ref{subsec:genericity}.

We retain the notation and assumptions of
Sections~\ref{subsec:DF-functor} and~\ref{subsec:intertwining}.
In particular, $R$ is a nonzero commutative algebra over
$\mathbb Z[\mu_{4p^\infty},1/\sqrt p]$,
and $\mathcal W_\iota$ satisfies
Assumption~\ref{assumption:HW-initial-normalization}.
We further assume that $G$ is quasi-split.

\subsection{Statement of the main result}
\label{subsec:moving-pairs}

In this subsection, we state the main result of this section,
Theorem~\ref{thm:chain-p-equivalence}.
We use the tame twisted Levi
sequence and depths
\[
 G^0\subset G^1\subset\cdots\subset G^d=G,
 \qquad 0<r_0<\cdots<r_{d-1},
\]
from Section~\ref{subsec:DF-functor}.
We put $r_{-1}=0$. 
We use the characters $\phi_i$, their extensions
$\widehat\phi_{i,y}$, and the realizing elements $X_i^*$
fixed in Section~\ref{subsec:intertwining}.

We retain the Whittaker datum $(U^0,\psi^0)$ fixed in
Section~\ref{subsec:DF-functor} and fix a Whittaker datum
$(U,\psi)$ for $G$.
We make the following assumption.

\begin{assumption}\label{cond:Whittaker-compatibility}
The groups $G^i$ are quasi-split and admit
Whittaker quadruples
$(n^{i,*},S^i,\fw^i,\delta^i)$ for $0\le i\le d$,
with the quadruples for $i=0$ and $i=d$ representing
the fixed Whittaker data for $G^0$ and $G$, respectively,
such that, for every $0\le i<d$,
\[
 \fw^i+r_i\delta^i=\fw^{i+1}+r_i\delta^{i+1}
\]
and
\[
 X_i^*+n^{i,*}
 \in n^{i+1,*}
 +{}^{\delta^{i+1}}_{\ge0}(\fg^{i+1})^*(F)_{
       \fw^{i+1}+r_i\delta^{i+1},-r_i}.
\]
For $i=0$, we use the Whittaker datum, point $\fw^0$, and
cocharacter $\delta^0$ fixed in
Section~\ref{subsec:DF-functor}.
\end{assumption}

We fix such quadruples for the proof of
Theorem~\ref{thm:chain-p-equivalence} below.
We will later show that, if $e_{\phi,I}(W_\psi)\ne0$,
one can choose the Whittaker datum for $G^0$ and the
associated quadruples for $G^i$ so that
Assumption~\ref{cond:Whittaker-compatibility} holds,
after replacing $(U,\psi)$ by a $G(F)$-conjugate.

We denote the associated Whittaker datum
by $(U^i,\psi^i)$, where
\[
 \psi^i(u)=\Psi(\langle n^{i,*},\bar u\rangle),
 \qquad
 \bar u\in U^i(F)/[U^i,U^i](F)\simeq{}^{\delta^i}_1\fg^i(F).
\]
We write
\[
 T^i=Z_{G^i}(S^i),\qquad
 U^i={}^{\delta^i}_{>0}G^i,\qquad
 B^i=T^iU^i.
\]
We denote by $\overline B^i$ the Borel subgroup opposite to $B^i$ with
respect to $T^i$, and by $\overline U^i$ its unipotent radical.
For $i=d$, we omit the superscript $d$ from the notation.

The purpose of this section is to prove the following statement.
\begin{theorem}\label{thm:chain-p-equivalence}
Under Assumptions~\ref{hyp:P}, \ref{assumption:HW-initial-normalization} and \ref{cond:Whittaker-compatibility}, we have
\[
I_{\mathcal W_\iota}\left((W_{\psi^0})^{\le0}\right)
\psimeq e_{\phi,I}(W_\psi).
\]
\end{theorem}

We first reduce the proof of
Theorem~\ref{thm:chain-p-equivalence} to the case $\phi_d=1$.
For a smooth character $\chi:G(F)\to R^\times$, we define
a functor
\[
 T_\chi:\Rep_R(G(F))\to\Rep_R(G(F))
\]
by $T_\chi(V)=\chi\otimes_R V$.
As in \cite[Section~2.5.9]{2026arXiv260212333D}, twisting
the Dat--Fintzen data fixed in
Section~\ref{subsec:intertwining} by $\phi_d^{-1}$ makes
the final character trivial while leaving the groups $G^i$,
the depths $r_i$ for $i<d$, and the characters $\phi_i$
for $i<d$ unchanged.
We keep the same $X_i^*$ for $0\le i<d$ and take
the Heisenberg--Weil coefficient system
\[
 \mathcal W'_\iota=\phi_d^{-1}\otimes_R\mathcal W_\iota.
\]
Assumption \ref{assumption:HW-initial-normalization} is
preserved upon replacing $\nu_\epsilon$ by
$\nu_\epsilon(\phi_d\restriction_{L_\epsilon})^{-1}$.
By the construction of the functor in
\cite[Section~3.4]{2026arXiv260212333D}, we have
\[
 I_{\mathcal W'_\iota}
 \simeq T_{\phi_d^{-1}}\circ I_{\mathcal W_\iota}.
\]
The central projection associated with the twisted data is
$T_{\phi_d^{-1}}\circ e_{\phi,I}\circ T_{\phi_d}$.
Moreover, since $U(F)$ is contained in the image of the
simply connected cover of $G^{\der}$, we have
$\phi_d\restriction_{U(F)}=1$ by
\cite[Lemma~2.4.1]{2026arXiv260212333D}.
Thus, we obtain that $T_{\phi_d}(W_\psi)\simeq W_\psi$.
Therefore, the statement of
Theorem~\ref{thm:chain-p-equivalence} for the original data
is equivalent to that for the twisted data.
For the remainder of this section, we use the original notation
for the twisted data and assume $\phi_d=1$.
If $d=0$, then $G^0=G$, and the theorem follows from
Proposition~\ref{prop:DF-initial-GG},
Lemma~\ref{lem:initial-Heisenberg-comparison}, and
Corollary~\ref{cor:depthfiltrationofGGrep}.
We therefore assume $d\ge1$ for the remainder of the proof.
In the comparisons below, all characters and their extensions
take values in $\mu_{p^\infty}$ and are viewed over $R$
by scalar extension.

By \cite[Theorem~2.7.1]{2026arXiv260212333D}, there is a
finite family of points
$(y_\lambda)_{\lambda\in\mathcal L}$ in $\cB(G^0,F)$ such
that the representations
\[
 \mathcal P_\lambda=
 \ind_{K^+_{\iota,y_\lambda}}^{G(F)}
       (\check\phi^+_{\iota,y_\lambda})
 \qquad(\lambda\in\mathcal L)
\]
form a generating family of compact projective objects
of $\Rep_R^{\phi,I}(G(F))$.
Indeed, since every embedding in $I$ is $G(F)$-conjugate
to $\iota$, each compactly induced representation in
\cite[Theorem~2.7.1]{2026arXiv260212333D} is isomorphic to a representation of the
form displayed above.
Under Assumption~\ref{hyp:P}, $\Rep_R^{\phi,I}(G(F))$ is a direct factor by
\cite[Theorem~2.8.4]{2026arXiv260212333D}, and
\[
 e_{\mathcal L}=e_{\phi,I},\qquad
 e_{\phi,I}(V)\neq0\ \Longleftrightarrow\
 V^{(K^+_{\iota,y_\lambda},\check\phi^+_{\iota,y_\lambda})}\neq0
 \quad\text{for some }\lambda\in\mathcal L.
\]

To prove Theorem~\ref{thm:chain-p-equivalence}, we define a pair $(K_{t}, \rho_{t})$ of an open pro-$p$ subgroup $K_{t}$ of $G(F)$ and its character $\rho_{t}$ indexed by $t > 0$.
For $0\le i<d$ and $t\in[r_{i-1},r_i]$, we set
$\fw_t=\fw^i+t\delta^i$.
We also write $\fw_{t} = \fw^d + t \delta^d$ for $r_{d-1} < t$.
Assumption~\ref{cond:Whittaker-compatibility} makes this a continuous path on $[0, \infty)$.
For $0\le i<d$ and $t\in[r_{i-1},r_i]$ with $t>0$,
we define a character $\eta^{i}_{t}$ of $G(F)_{\fw_{t},t}$ as follows.
We extend $n^{i,*}$ to $\fg^*(F)$ by $n^{i,*}\circ\operatorname{pr}_i$,
using the same symbol for this extension. Since $n^{i,*} \in {}^{\delta^i}_{-1}(\fg^i)^*(F) \cap (\fg^i)^*(F)_{\fw^i,0}$, we have 
\[
 n^{i,*}\in(\fg^i)^*(F)_{\fw_t,-t}\subseteq \fg^*(F)_{\fw_t,-t}.
\]
We define the character $\eta^{i}_{t}$ of
$G(F)_{\fw_t,t}$ that is trivial on $G(F)_{\fw_t,t+}$ by
\begin{equation}\label{eq:definition-nbar-character}
 \eta^{i}_{t}(g)=\Psi\bigl(\langle n^{i,*},Z\rangle\bigr)
\end{equation}
where $Z \in \fg(F)_{\fw_{t}, t}$ is an element such that $Z+\fg(F)_{\fw_{t},t+}$ corresponds to $g G(F)_{\fw_{t}, t+}$ via the Moy--Prasad isomorphism.
Since $\Psi$ is trivial on $\mathfrak{p}_{F}$, the character $\eta^{i}_{t}$ is independent of $Z$.
Note that the restriction of $\eta^{i}_{t}$ to $G^i(F)_{\fw_t,t}$ is the character
$\eta_t$ of Section~\ref{subsec:A description of the depth filtration}, applied to $G^i$ and
$(U^i,\psi^i)$. 
Hence, we have
\[
 \eta_t^i\restriction_{G^i(F)_{\fw_t,t}\cap U^i(F)}
   =\psi^i\restriction_{G^i(F)_{\fw_t,t}\cap U^i(F)}
   \qquad
   \text{and}
   \qquad
 \eta_t^i\restriction_{G^i(F)_{\fw_t,t}\cap\overline B^i(F)}=1.
\]
For $r_{d-1}\le t$, we define $\eta_t=\eta_t^d$ on
$G(F)_{\fw_t,t}$ by \eqref{eq:definition-nbar-character} with $i=d$.
For $0\le i<d$ and $r_{i-1}<t\le r_i$, we define the open pro-$p$ subgroup $K_{t}$ of $G(F)$ and its character $\rho_{t}$ as
\[
 K_t=G^i(F)_{\fw_t,t}
       \prod_{j=i+1}^{d}G^j(F)_{\fw_t,(r_{j-1}+t)/2}
\qquad
\text{and}
\qquad
 \rho_t=\eta_t^i\restriction_{K_t}\otimes
       \prod_{j=i}^{d-1}\widehat\phi_{j,\fw_t}\restriction_{K_t}.
\]
For $r_{d-1}<t$, we also set
\[
 K_t=G(F)_{\fw_t,t}
 \qquad\text{and}\qquad
 \rho_t=\eta_t^d.
\]

We relate $I_{\mathcal W_\iota}\left((W_{\psi^0})^{\le 0}\right)$ to $e_{\phi, I}\left(\ind_{K_t}^{G(F)}(\rho_t)\right)$ for sufficiently small $t$.
For sufficiently small $\epsilon>0$, the definition of $(K_{t}, \rho_{t})$ and the assumption $\phi_d=1$ imply that
\[
 K_\epsilon=K^+_{\iota,\fw^0_\epsilon},\qquad
 \rho_\epsilon=
 \inf(\psi^{0,\DY}_0)\restriction_{K_\epsilon}
 \otimes\check\phi^+_{\iota,\fw^0_\epsilon},
\]
where the right-hand sides are defined in Sections~\ref{subsec:DF-functor} and~\ref{subsec:intertwining}.
Thus, we obtain the following description of $I_{\mathcal W_\iota}\left((W_{\psi^0})^{\le 0}\right)$.

\begin{lemma}\label{lem:first-positive-endpoint}
We have 
\[
 I_{\mathcal W_\iota}\left((W_{\psi^0})^{\le 0}\right) \psimeq e_{\phi, I}\left(\ind_{K_\epsilon}^{G(F)}(\rho_\epsilon)\right).
\]
\end{lemma}
\begin{proof}
The claim follows by applying $e_{\phi,I}$ to the
$p^\infty$-equivalence obtained from
Proposition~\ref{prop:DF-initial-GG} and
Lemma~\ref{lem:initial-Heisenberg-comparison}.
\end{proof}

From now on, we compare the representations
$e_{\phi,I}\left(\ind_{K_t}^{G(F)}(\rho_t)\right)$
as $t>0$ varies.
We first specify the comparison parameters.
A number $\tau>0$ is called a \emph{jump} of the family
$(K_t)_t$ if $K_t$ is not constant on any open interval
containing $\tau$.
By the discreteness of the root subgroup and torus
filtrations, only finitely many jumps occur in any
bounded interval.
Choose $\epsilon_0>0$ sufficiently small that
$(r_{d-1},r_{d-1}+\epsilon_0]$ contains no jump, and put
\[
 t_{\mathrm{end}}=r_{d-1}+\epsilon_0.
\]
For the comparisons on $(0,t_{\mathrm{end}}]$, we take
all jumps in $(0,t_{\mathrm{end}})$ as comparison parameters
and include every $r_i$ for $0\le i<d$, whether or not it
is a jump, since the formula for $\rho_t$ changes there.
We call each $r_i$ a \emph{critical jump}.
On each complementary open interval in
$(0,t_{\mathrm{end}})$, both $K_t$ and $\rho_t$ are
constant by \eqref{eq:definition-nbar-character} and
Lemma~\ref{lemma:G^iintertwinesphii}, applied with $g=1$.
For each comparison parameter $t$, choose $\epsilon>0$
such that
$[t-\epsilon,t+\epsilon]\subset(0,t_{\mathrm{end}}]$
and this interval contains no other comparison parameter.
We will decrease $\epsilon$ whenever needed below.

We prove that the representations $e_{\phi, I}\left(\ind_{K_t}^{G(F)}(\rho_t)\right)$ are $p^\infty$-equivalent for $0<t\le t_{\mathrm{end}}$ by comparing a representation $e_{\phi, I}\left(\ind_{K_t}^{G(F)}(\rho_t)\right)$ with $e_{\phi, I}\left(\ind_{K_{t\pm \epsilon}}^{G(F)}(\rho_{t \pm \epsilon})\right)$ for sufficiently small $\epsilon$.
We first record the common filtration calculation before treating the individual comparisons.

\begin{lemma}\label{lem:moving-root-filtrations}
Let $0\le i\le d$, let $E/F$ be a finite tamely ramified
Galois extension splitting $T^i$, and let
$x\in\cA(G^i,S^i,F)$.
For $\alpha\in\Phi(G,T^i)$, fixed $a,b\in\mathbb R$, and sufficiently
small $\epsilon>0$, we have
\[
 U_\alpha(E)_{x-\epsilon\delta^i,a-b\epsilon}
 =\begin{cases}
 U_\alpha(E)_{x,a},&\langle\alpha,\delta^i\rangle\le b,\\
 U_\alpha(E)_{x,a+},&\langle\alpha,\delta^i\rangle>b,
 \end{cases}
\]
and
\[
 U_\alpha(E)_{x+\epsilon\delta^i,a+b\epsilon}
 =\begin{cases}
 U_\alpha(E)_{x,a},&\langle\alpha,\delta^i\rangle\ge b,\\
 U_\alpha(E)_{x,a+},&\langle\alpha,\delta^i\rangle<b.
 \end{cases}
\]
We also have
\[
 U_\alpha(E)_{x-\epsilon\delta^i,(a-b\epsilon)+}
 =\begin{cases}
 U_\alpha(E)_{x,a},&\langle\alpha,\delta^i\rangle<b,\\
 U_\alpha(E)_{x,a+},&\langle\alpha,\delta^i\rangle\ge b,
 \end{cases}
\]
and
\[
 U_\alpha(E)_{x+\epsilon\delta^i,(a+b\epsilon)+}
 =\begin{cases}
 U_\alpha(E)_{x,a},&\langle\alpha,\delta^i\rangle>b,\\
 U_\alpha(E)_{x,a+},&\langle\alpha,\delta^i\rangle\le b.
 \end{cases}
\]
In particular, for $0 < t$ and sufficiently
small $\epsilon>0$, we have
\[
 K_{t-\epsilon}\subseteq K_t
 \qquad\text{and}\qquad
 K_{t+\epsilon}\subseteq K_t.
\]
We also have
\[
\begin{aligned}
 G^i(F)_{x,0}\cap\overline U^i(F)
 &\subseteq G^i(F)_{x-\epsilon\delta^i,0+},\\
 G^i(F)_{x,0}\cap U^i(F)
 &\subseteq G^i(F)_{x+\epsilon\delta^i,0+}.
\end{aligned}
\]
\end{lemma}
\begin{proof}
For $\alpha\in\Phi(G,T^i)$ and $e,t\in\mathbb R$, we have
\[
 U_\alpha(E)_{x+e\delta^i,t}
 =U_\alpha(E)_{x,t-e\langle\alpha,\delta^i\rangle}.
\]
In particular, we have
\[
\begin{aligned}
 U_\alpha(E)_{x-\epsilon\delta^i,a-b\epsilon}
 &=U_\alpha(E)_{x,a+\epsilon(\langle\alpha,\delta^i\rangle-b)},\\
 U_\alpha(E)_{x+\epsilon\delta^i,a+b\epsilon}
 &=U_\alpha(E)_{x,a-\epsilon(\langle\alpha,\delta^i\rangle-b)}.
\end{aligned}
\]
By discreteness of the root filtrations, we obtain the first two equalities.
The equalities for $U_\alpha(E)_{x \pm \epsilon\delta^i,(a \pm b\epsilon)+}$ are similar.
We also note that for $a,b>0$ and sufficiently small $\epsilon>0$,
we have
\[
 T^i(E)_{a-b\epsilon}=T^i(E)_a
 \qquad\text{and}\qquad
 T^i(E)_{a+b\epsilon}=T^i(E)_{a+}.
\]

We now prove the inclusions for $K_t$.
First, consider the case $r_{i-1}<t<r_i$ for some $0 \le i \le d-1$.
In this case, the claim follows from the above equalities with $x=\fw_t$,
$a=t$, and $b=1$ for roots in $G^i$, and with
$a=(r_{j-1}+t)/2$ and $b=1/2$ for
$\alpha\in\Phi(G^j,T^i)\smallsetminus\Phi(G^{j-1},T^i)$ for $j>i$,
together with the torus equalities and the description in
\cite[Lemma~2.10]{Yu01}.
For $t>r_{d-1}$, take $\epsilon<t-r_{d-1}$.
By the first claim with $i=d$, $x=\fw_t$, $a=t$, and $b=1$ together with the torus equalities and tame descent, we obtain that
\[
 K_{t-\epsilon}\subseteq K_t
 \qquad\text{and}\qquad
 K_{t+\epsilon}\subseteq K_t.
\]
Suppose that $t=r_i$ is a critical jump.
By the same calculation with $x=\fw_{r_i}$ and direction $\delta^i$, we have $K_{r_i-\epsilon}\subseteq K_{r_i}$.
For the right-hand inclusion, we have
$\fw_{r_i+\epsilon}=\fw_{r_i}+\epsilon\delta^{i+1}$.
Since $G^i(F)_{\fw_{r_i},r_i}\subseteq
G^{i+1}(F)_{\fw_{r_i},r_i}$, the first two factors in the
definition of $K_{r_i}$ combine into
$G^{i+1}(F)_{\fw_{r_i},r_i}$.
Applying the first claim with direction $\delta^{i+1}$,
$a=r_i$, and $b=1$ for roots in $G^{i+1}$, and with
$a=(r_{j-1}+r_i)/2$ and $b=1/2$ for the remaining roots, we obtain that
\[
\begin{aligned}
 K_{r_i+\epsilon}
 &=G^{i+1}(F)_{\fw_{r_i+\epsilon},r_i+\epsilon}
   \prod_{j=i+2}^{d}
   G^j(F)_{\fw_{r_i+\epsilon},(r_{j-1}+r_i+\epsilon)/2}\\
 &\subseteq
   G^{i+1}(F)_{\fw_{r_i},r_i}
   \prod_{j=i+2}^{d}G^j(F)_{\fw_{r_i},(r_{j-1}+r_i)/2} =K_{r_i}.
\end{aligned}
\]
Here, as above, we use the torus equalities and tame descent.

We prove the last two inclusions.
For $\alpha\in\Phi(G^i,T^i)$ with
$\langle\alpha,\delta^i\rangle<0$, we have
\[
 U_\alpha(E)_{x,0}
 =U_\alpha(E)_{x-\epsilon\delta^i,
     -\epsilon\langle\alpha,\delta^i\rangle}
 \subseteq G^i(E)_{x-\epsilon\delta^i,0+},
\]
since $-\epsilon\langle\alpha,\delta^i\rangle>0$.
Similarly, for $\langle\alpha,\delta^i\rangle>0$, we have
\[
 U_\alpha(E)_{x,0}
 =U_\alpha(E)_{x+\epsilon\delta^i,
     \epsilon\langle\alpha,\delta^i\rangle}
 \subseteq G^i(E)_{x+\epsilon\delta^i,0+}.
\]
Taking products over the negative and positive roots of $G^i$,
respectively, and descending to $F$ proves the last two inclusions.
\end{proof}

At each comparison parameter $t$, we will also prove the character equalities
\[
 \rho_t\restriction_{K_{t-\epsilon}}=\rho_{t-\epsilon}
 \qquad\text{and}\qquad
 \rho_t\restriction_{K_{t+\epsilon}}=\rho_{t+\epsilon}.
\]
The left-hand equality will be proved in
Lemma~\ref{lem:left-character-restriction}, and
the right-hand equality will be proved in
Lemma~\ref{lem:right-character-restriction}.
Then we will use Proposition~\ref{prop:one-orbit-induction} to prove that $e_{\phi, I}\left(\ind_{K_t}^{G(F)}(\rho_t)\right)$ and $e_{\phi, I}\left(\ind_{K_{t\pm \epsilon}}^{G(F)}(\rho_{t \pm \epsilon})\right)$ are $p^\infty$-equivalent.

\subsection{Lemmas for comparisons}
\label{subsec:comparison-preliminaries}

In Section~\ref{subsec:left-comparison}, we will compare the compact inductions
$\ind_{K_{\tau - \epsilon}}^{G(F)}(\rho_{\tau-\epsilon})$ and
$\ind_{K_{\tau}}^{G(F)}(\rho_\tau)$, and in
Section~\ref{subsec:right-comparison}, we will compare the compact inductions
$\ind_{K_{\tau + \epsilon}}^{G(F)}(\rho_{\tau+\epsilon})$ and
$\ind_{K_{\tau}}^{G(F)}(\rho_\tau)$.
In this subsection, we record arguments that will be used in both
Sections~\ref{subsec:left-comparison} and \ref{subsec:right-comparison}.
We begin with a lemma for a regular nilpotent element.

\begin{lemma}
\label{lem:principal-lattice-tame}
Let $(n^*,S,\fw,\delta)$ be a Whittaker quadruple. For every
$m\ge1$ and $q\in\mathbb R$, the map
\begin{equation}\label{eq:principal-lattice-at-w}
\begin{aligned}
 {}^\delta_{1-m}\fg(F)_{\fw,q:q+}
 &\longrightarrow{}^\delta_{-m}\fg^*(F)_{\fw,q:q+},\\
 Z&\longmapsto\ad^*(Z)n^*
\end{aligned}
\end{equation}
is surjective.
\end{lemma}
\begin{proof}
Suppose first that $G$ is split and $\fw$ is hyperspecial.
Both quotients in
\eqref{eq:principal-lattice-at-w} vanish unless $q\in\mathbb Z$.
For integral $q$, multiplication by $\varpi^{-q}$ reduces the assertion
to $q=0$, where $\varpi$ is a uniformizer of $F$.

In this proof, write ${}_j\fg(\ff)$ for the
$\delta$-weight-$j$ subspace of the reduced Lie algebra
$\fg(\ff) := \fg(F)_{\fw,0:0+}$, suppressing $\delta$ from the notation, and
${}_j\fg(\overline\ff)$ for its scalar extension to $\overline\ff$.
We also write ${}_j\fg^*(\ff)$ for the weight-$j$ subspace of the dual. Let $\bar n^*\in{}_{-1}\fg^*(\ff)$
be the image of $n^*$.

Since $p\nmid|W_{\mathrm{abs}}(G)|$, the reductive quotient
$\sfG^\circ_{\fw}$ satisfies condition
\textup{(C2)} of \cite[Section~2.2]{Ric17}.
By Lemma~\ref{lem:invariant-pairing}, choose a nondegenerate
symmetric invariant form $\kappa$ on $\fg(\ff)$.
We define $\bar n\in{}_{-1}\fg(\ff)$ by $\langle \bar n^*, Y \rangle=\kappa(\bar n,Y)$ for $Y \in \fg(\ff)$. 
Since $(n^*,S,\fw,\delta)$ is a Whittaker quadruple,
$\bar n$ has a nonzero component in $\fg_{-\alpha}(F)_{\fw,0:0+}$ for each $\alpha \in \Delta(G,S)_B$.
According to \cite[Lemma~3.1.2]{Ric17}, the map
\[
 [\bar n,-]:{}_m\fg(\overline\ff)\longrightarrow{}_{m-1}\fg(\overline\ff)
\]
is injective for every $m\ge1$. 
Since this map is defined over $\ff$,
the map $[\bar n,-]:{}_m\fg(\ff)\to{}_{m-1}\fg(\ff)$ is also injective.
For $Z\in{}_{1-m}\fg(\ff)$ and $Y\in{}_m\fg(\ff)$, we have
\[
 \bigl\langle\ad^*(Z)\bar n^*,Y\bigr\rangle
 =- \langle \bar n^*, [Z,Y] \rangle
 = - \kappa(\bar{n}, [Z, Y])
 =\kappa(Z,[\bar n,Y]).
\]
The form $\kappa$ and restriction of functionals induce
the identifications
\[
 {}_{1-m}\fg(\ff)
 \simeq \Hom_{\ff}({}_{m-1}\fg(\ff),\ff)
 \qquad
 \text{and}
 \qquad
 {}_{-m}\fg^*(\ff)
 \simeq \Hom_{\ff}({}_m\fg(\ff),\ff).
\]
Under these identifications, the preceding equality shows that
$Z\mapsto\ad^*(Z)\bar n^*$ is the transpose of
$[\bar n,-]:{}_m\fg(\ff)\to{}_{m-1}\fg(\ff)$.
Hence, it is surjective.
This proves the assertion for split $G$.

We now consider the general case.
Choose a finite tamely ramified Galois extension $E/F$
splitting $G$ and $T=Z_G(S)$. Since $\fw$ is absolutely special,
its image in $\cB(G,E)$ is hyperspecial. 
We put $\Gamma=\Gal(E/F)$.
For $Y^*\in\fg^*(F)$, let $Y_E^*$ denote its $E$-linear extension
to $\fg(E)=\fg(F)\otimes_F E$.
According to \cite[\S2, p.~586]{Yu01}, for every $t \in\mathbb R$, we have
\begin{equation}\label{eq:tame-L-Lie-intersection}
 \fg(F)_{\fw,t}=\fg(F)\cap\fg(E)_{\fw,t},\qquad
 \fg(F)_{\fw,t+}=\fg(F)\cap\fg(E)_{\fw,t+},
\end{equation}
and
\begin{equation}\label{eq:tame-L-dual-intersection}
 \fg^*(F)_{\fw,t}=\fg^*(F)\cap\fg^*(E)_{\fw,t},\qquad
 \fg^*(F)_{\fw,t+}=\fg^*(F)\cap\fg^*(E)_{\fw,t+}.
\end{equation}
The absolute simple-root coefficients of $n_E^*$ at $\fw$ are
integral and have constant valuation on each Galois orbit.
A positive valuation on an orbit would make $\psi$ trivial on
$U_\alpha(F)\cap G(F)_{\fw,0}$ for the corresponding relative simple
root $\alpha$, contrary to the assumption. Hence all these
coefficients are units, and the split case applies to $n_E^*$.

Let $Y^*\in{}^\delta_{-m}\fg^*(F)_{\fw,q}$.
By the split case, there exists
$Z_E\in{}^\delta_{1-m}\fg(E)_{\fw,q}$ such that
\[
 \ad^*(Z_E)n_E^*-Y_E^*\in{}^\delta_{-m}\fg^*(E)_{\fw,q+}.
\]
Since $E/F$ is tame, choose $c\in\cO_E$ with $\Tr_{E/F}(c)=1$, and put
\[
 Z=\sum_{\gamma\in\Gamma}\gamma(cZ_E).
\]
Then we obtain from \eqref{eq:tame-L-Lie-intersection} that
$Z\in{}^\delta_{1-m}\fg(F)_{\fw,q}$.
Since $n_E^*$ and $Y_E^*$ are $\Gamma$-invariant,
\eqref{eq:tame-L-dual-intersection} implies that
\[
 \ad^*(Z)n^*-Y^*
 =\sum_{\gamma\in\Gamma}
   \gamma\bigl(c(\ad^*(Z_E)n_E^*-Y_E^*)\bigr)
 \in{}^\delta_{-m}\fg^*(F)_{\fw,q+}.
\]
This proves the required surjectivity.
\end{proof}

For $m\ge1$, $t>0$, and $a \in\mathbb R$, we apply
Lemma~\ref{lem:principal-lattice-tame} with $q=mt-a$. Shifting the
point by $t\delta$, we obtain the surjective map
\begin{equation}\label{eq:principal-lattice-shifted}
 {}^\delta_{1-m}\fg(F)_{\fw+t\delta,t-a:(t-a)+}
 \xrightarrow{\ Z\mapsto\ad^*(Z)n^*\ }
 {}^\delta_{-m}\fg^*(F)_{\fw+t\delta,-a:(-a)+}.
\end{equation}
Indeed, both quotients identify with the corresponding weight spaces
at depth $mt-a$ at $\fw$.

We now fix $0\le i<d$, $\tau>0$, 
$\sigma\in\{+,-\}$, with
\[
\begin{cases}
 r_{i-1}<\tau\le r_i,&\sigma=-,\\
 r_{i-1}\le\tau<r_i,&\sigma=+.
\end{cases}
\]
We also allow $(i,\tau,\sigma)=(d,r_{d-1},+)$ for the last comparison.
The upper and lower signs in $\pm$ below correspond to
$\sigma=+$ and $\sigma=-$, respectively.
Choose $\epsilon>0$ sufficiently small and put
\[
 K=K_\tau
 \qquad\text{and}\qquad
 K_\sigma=K_{\tau\pm\epsilon}.
\]
More precisely, for $i<d$, we choose $\epsilon$ so that
$r_{i-1}<\tau\pm\epsilon<r_i$ and no jump lies strictly
between $\tau$ and $\tau\pm\epsilon$.
For $i=d$, we take $\epsilon=\epsilon_0$, so that
$\tau+\epsilon=t_{\mathrm{end}}$.
In either case, we have
\[
 \fw_{\tau\pm\epsilon}=\fw_\tau\pm\epsilon\delta^i.
\]
Using the notation of Section~\ref{subsec:intertwining}, we put
\[
 \widetilde K_{j,\sigma}
 =J^j_{\fw_{\tau\pm\epsilon},\frac{r_{j-1}-(\tau \pm \epsilon)}{2}+}
 \quad(i<j\le d)
 \qquad\text{and}\qquad
 \widetilde K_\sigma=\prod_{j=i+1}^{d}\widetilde K_{j,\sigma}.
\]
Hence, for $i<d$, we have
\[
\begin{aligned}
 \widetilde K_\sigma
 &=\widetilde K^{\ge i}_{\fw_{\tau\pm\epsilon},\tau\pm\epsilon}\\
 &=(G^i,G^{i+1},\ldots,G^d)(F)_{\fw_{\tau\pm\epsilon},
 ((r_i-(\tau\pm\epsilon))+,(r_i-(\tau\pm\epsilon))/2+,\ldots,(r_{d-1}-(\tau\pm\epsilon))/2+)}.
\end{aligned}
\]
For $i=d$, the product is empty and $\widetilde K_+=\{1\}$.
Decreasing $\epsilon$ if necessary, we assume that, for every
$i<j\le d$, we have
\[
 \widetilde K_{j,\sigma}
 \subseteq
 (G^{j-1},G^j)(F)_{\fw_\tau,
 \left(r_{j-1}-\tau,\frac{r_{j-1}-\tau}{2}\right)}.
\]

We compare the groups $K_\sigma$ and $K$.
Recall that 
\[
 K = K_{\tau} = G^i(F)_{\fw_\tau,\tau}
       \prod_{j=i+1}^dG^j(F)_{\fw_\tau,\frac{r_{j-1}+\tau}{2}}.
\]
Note that we use the equality 
\[
 G^{i-1}(F)_{\fw_{r_{i-1}},r_{i-1}}G^i(F)_{\fw_{r_{i-1}},\frac{r_{i-1} + r_{i-1}}{2}}
 =G^i(F)_{\fw_{r_{i-1}},r_{i-1}}
\]
for $(i,\tau,\sigma) = (i, r_{i-1}, +)$.
We define an open pro-$p$ subgroup $K^{\mathrm{deep}}$ of $K$ by
\[
 K^{\mathrm{deep}}=G^i(F)_{\fw_\tau,\tau+}
       \prod_{j=i+1}^dG^j(F)_{\fw_\tau,\frac{r_{j-1}+\tau}{2}+}.
\]
According to \cite[Corollary~2.4, Lemma~2.10]{Yu01}, we have
\[
 K/K^{\mathrm{deep}}\simeq
 \fg^i(F)_{\fw_\tau,\tau:\tau+}
 \oplus\bigoplus_{j>i}\mathfrak g^{=j}(F)_{\fw_\tau,
 \frac{r_{j-1}+\tau}{2}:\frac{r_{j-1}+\tau}{2}+},
\]
where we set $\mathfrak g^{=j}
=\ker(\operatorname{pr}_{j-1}\restriction_{\fg^j})$ for $j>i$.
We also have the following.

\begin{lemma}\label{lem:comparison-quotients}
We have $K^{\mathrm{deep}}\subseteq K_\sigma\triangleleft K$.
For $\sigma=-$, we have
\[
 K_-/K^{\mathrm{deep}}
 ={}^{\delta^i}_{\le1}\fg^i(F)_{\fw_\tau,\tau:\tau+}
 \oplus\bigoplus_{j>i}{}^{\delta^i}_{\le1/2}
       \mathfrak g^{=j}(F)_{\fw_\tau,\frac{r_{j-1}+\tau}{2}:\frac{r_{j-1}+\tau}{2}+}.
\]
For $\sigma=+$, we have
\[
 K_+/K^{\mathrm{deep}}
 ={}^{\delta^i}_{\ge1}\fg^i(F)_{\fw_\tau,\tau:\tau+}
 \oplus\bigoplus_{j>i}{}^{\delta^i}_{\ge1/2}
       \mathfrak g^{=j}(F)_{\fw_\tau,\frac{r_{j-1}+\tau}{2}:\frac{r_{j-1}+\tau}{2}+}.
\]
\end{lemma}
\begin{proof}
Let $E/F$ be the splitting field of $T^i$.
We apply Lemma~\ref{lem:moving-root-filtrations} with $x=\fw_\tau$,
$a=\tau$, and $b=1$ for $\alpha\in\Phi(G^i,T^i)$, and with
$a=\frac{r_{j-1}+\tau}{2}$ and $b=1/2$ for
$\alpha\in\Phi(G^j,T^i)\smallsetminus\Phi(G^{j-1},T^i)$, for $j>i$.
Using also the torus filtration and tame descent, we obtain
$K^{\mathrm{deep}}\subseteq K_\sigma\subseteq K$ and the displayed
descriptions of $K_\sigma/K^{\mathrm{deep}}$.
Since $K/K^{\mathrm{deep}}$ is abelian, $K_\sigma$ is normal in $K$.
\end{proof}

We identify characters of a Lie algebra quotient with
characters of the corresponding group quotient via the
Moy--Prasad isomorphism, and use the same notation for their
pullbacks to the filtration subgroup.
We define $q$ by the composition
\[
\begin{aligned}
 q:\ K&\longrightarrow K/K^{\mathrm{deep}}\\
 &\simeq\fg^i(F)_{\fw_\tau,\tau:\tau+}
 \oplus\bigoplus_{j>i}\mathfrak g^{=j}(F)_{\fw_\tau,
 \frac{r_{j-1}+\tau}{2}:\frac{r_{j-1}+\tau}{2}+}\\
 &\longrightarrow\fg^i(F)_{\fw_\tau,\tau:\tau+},
 \qquad (Y_i,(Y_j)_{j>i})\longmapsto Y_i.
\end{aligned}
\]
For a character $\nu$ of $\fg^i(F)_{\fw_\tau,\tau:\tau+}$, we put $\inf(\nu)=\nu\circ q$.
We also write 
\[
 \theta^{\ge i}=\prod_{h=i}^{d-1}
        \widehat\phi_{h,\fw_\tau}\restriction_K.
\]
For $i=d$, the latter product is the trivial character.
The character $\rho_\tau(\theta^{\ge i})^{-1}$ factors through $q$.
More precisely, $\rho_\tau(\theta^{\ge i})^{-1}$ is the composition of $q$ with the character of $\fg^i(F)_{\fw_\tau,\tau:\tau+}$ represented by
\[
\begin{cases}
 n^{i,*},&r_{i-1}<\tau\le r_i\quad(i<d),\\
 X_{i-1}^*+n^{i-1,*},& \tau=r_{i-1}\quad(1\le i\le d)
\end{cases}
\]
under the pairing induced by $\Psi$.

\begin{lemma}\label{lem:comparison-normalizers}
For each $\sigma\in\{+,-\}$, the group $\widetilde K_\sigma$
normalizes $K$, $K^{\mathrm{deep}}$, and $K_\sigma$, and fixes
$\rho_{\tau\pm\epsilon}$.
For $\sigma=-$, the product
\[
 \bigl(G^i(F)_{\fw_\tau,0}\cap\overline U^i(F)\bigr)\widetilde K_-
\]
is a pro-$p$ subgroup normalizing $K$, $K^{\mathrm{deep}}$, and
$K_-$ and fixing $\rho_{\tau-\epsilon}$.
For $\sigma=+$, the product
\[
 \bigl(G^i(F)_{\fw_\tau,0}\cap U^i(F)\bigr)\widetilde K_+
\]
is a pro-$p$ subgroup normalizing $K$, $K^{\mathrm{deep}}$, and
$K_+$ and fixing $\rho_{\tau+\epsilon}$.
\end{lemma}
\begin{proof}
If $i<d$, we apply Lemma~\ref{lemma:tildeKnormalizesKandrho} with
$\eta_{\tau\pm\epsilon}^i\restriction_{G^i(F)_{\fw_{\tau\pm\epsilon},\tau\pm\epsilon}}$.
The hypothesis holds since $\tau\pm\epsilon<r_i$ and this character is trivial
on $G^i(F)_{\fw_{\tau\pm\epsilon},(\tau\pm\epsilon)+}$.
Here, $K^{\ge i}_{\fw_{\tau\pm\epsilon},\tau\pm\epsilon}=K_{\tau\pm\epsilon}=K_\sigma$, and the resulting
character is $\rho_{\tau\pm\epsilon}$.
Thus, $\widetilde K_\sigma$ normalizes $K_\sigma$ and fixes $\rho_{\tau\pm\epsilon}$.
For $i=d$, this holds because $\widetilde K_+=\{1\}$.

We prove that $\widetilde K_\sigma$ normalizes $K$ and
$K^{\mathrm{deep}}$.
For every $i<j\le d$, we obtain from 
\cite[6.4.44]{BT72} that
\[
\begin{aligned}
 [\widetilde K_{j,\sigma},K]
 &\subseteq
 \bigl[
 (G^{j-1},G^j)(F)_{\fw_\tau,
 \left(r_{j-1}-\tau,\frac{r_{j-1}-\tau}{2}\right)},K
 \bigr]\\
 &\subseteq
 (G^{j-1},G^j,\ldots,G^d)(F)_{\fw_\tau,
 \left(r_{j-1},\frac{r_{j-1}+\tau}{2},
 \ldots,\frac{r_{d-1}+\tau}{2}\right)}
 \subseteq K,
\end{aligned}
\]
and
\[
\begin{aligned}
 [\widetilde K_{j,\sigma},K^{\mathrm{deep}}]
 &\subseteq
 (G^{j-1},G^j,\ldots,G^d)(F)_{\fw_\tau,
 \left(r_{j-1}+,\frac{r_{j-1}+\tau}{2}+,
 \ldots,\frac{r_{d-1}+\tau}{2}+\right)}\\
 &\subseteq K^{\mathrm{deep}}.
\end{aligned}
\]
Here we use
\[
 (r_{j-1}-\tau)+\tau=r_{j-1}
 \qquad\text{and}\qquad
 \frac{r_{j-1}-\tau}{2}+\tau
 =\frac{r_{j-1}+\tau}{2},
\]
together with
\[
 \frac{r_{j-1}-\tau}{2}
 +\frac{r_{\ell-1}+\tau}{2}
 =\frac{r_{j-1}+r_{\ell-1}}{2}
 \ge\frac{r_{\ell-1}+\tau}{2}
 \qquad(j\le\ell\le d),
\]
since $\tau\le r_{j-1}$.
Hence, $\widetilde K_\sigma$ normalizes $K$ and
$K^{\mathrm{deep}}$.

We prove the last claims.
Lemma~\ref{lem:moving-root-filtrations} implies that
\[
\begin{aligned}
 G^i(F)_{\fw_\tau,0}\cap\overline U^i(F)
 &\subseteq G^i(F)_{\fw_{\tau-\epsilon},0+}
 \qquad(\sigma=-),\\
 G^i(F)_{\fw_\tau,0}\cap U^i(F)
 &\subseteq G^i(F)_{\fw_{\tau+\epsilon},0+}
 \qquad(\sigma=+).
\end{aligned}
\]
Hence, the group $G^i(F)_{\fw_\tau,0}\cap\overline U^i(F)$ (resp.\ $G^i(F)_{\fw_\tau,0}\cap U^i(F)$) normalizes $K$,
$K^{\mathrm{deep}}$, and $K_{-}$ (resp.\ $K_{+}$).
For $\sigma=-$, we have
\[
\begin{aligned}
 \bigl[
 G^i(F)_{\fw_\tau,0}\cap\overline U^i(F),K_-
 \bigr] &\subseteq
 \bigl[
 G(F)_{\fw_{\tau-\epsilon},0+},
 G(F)_{\fw_{\tau-\epsilon},\tau-\epsilon}
 \bigr]\\
 &\subseteq
 G(F)_{\fw_{\tau-\epsilon},(\tau-\epsilon)+}
 \subseteq\ker\eta_{\tau-\epsilon}^i.
\end{aligned}
\]
For $i\le h<d$, both $G^i(F)_{\fw_\tau,0}\cap\overline U^i(F)$ and $K_{-}$ lie in the domain of
$\widehat\phi_{h,\fw_{\tau - \epsilon}}$.
Hence, $G^i(F)_{\fw_\tau,0}\cap\overline U^i(F)$ fixes the character $\rho_{\tau - \epsilon}$.
Similarly, we can show that $G^i(F)_{\fw_\tau,0}\cap U^i(F)$ fixes the character $\rho_{\tau + \epsilon}$.
Since $G^i(F)_{\fw_{\tau\pm\epsilon},0+}$ normalizes every
$\widetilde K_{j,\sigma}$, 
both products in the statement are subgroups.
Since each is a product of compact subgroups of
$G(F)_{\fw_{\tau\pm\epsilon},0+}$, it is a pro-$p$ subgroup.
\end{proof}

We will show in Lemmas~\ref{lem:left-character-restriction} and
\ref{lem:right-character-restriction} that
\[
 \rho_\tau\restriction_{K_\sigma}=\rho_{\tau\pm\epsilon}.
\]
Assuming this equality, we describe the extensions of
$\rho_{\tau\pm\epsilon}$ to $K$ as follows.

\begin{proposition}\label{prop:comparison-tail-normal-form}
Suppose that $\rho_\tau\restriction_{K_\sigma}=\rho_{\tau\pm\epsilon}$.
Every character of $K$ extending $\rho_{\tau\pm\epsilon}$ is
$\widetilde K_\sigma$-conjugate to a character of the form
\begin{equation}\label{eq:comparison-tail-form}
 \inf(\nu)\otimes\theta^{\ge i},
\end{equation}
where $\nu$ is a character of $\fg^i(F)_{\fw_\tau,\tau:\tau+}$ satisfying
\[
 \inf(\nu)\restriction_{K_\sigma}
 =\bigl(\rho_{\tau\pm\epsilon}(\theta^{\ge i})^{-1}\bigr)
       \restriction_{K_\sigma}.
\]
\end{proposition}

We prove the proposition using the following three lemmas.
For these lemmas and the proof of the proposition, assume that
$\rho_\tau\restriction_{K_\sigma}=\rho_{\tau\pm\epsilon}$,
and put
\[
 i'=\begin{cases}
 i+1,& (i, \tau, \sigma) = (i, r_{i}, -),\\
 i,&\text{otherwise},
 \end{cases}
 \qquad\text{and}\qquad
 \widetilde K^{\ge i'}_\sigma
 =\prod_{j=i'+1}^{d}\widetilde K_{j,\sigma}.
\]
Thus, $j>i'$ is equivalent to $j>i$ and $\tau<r_{j-1}$.
We define a projection $q':K\to\fg^{i'}(F)_{\fw_\tau,\tau:\tau+}$ as follows.
If $i = i'$, we define $q' = q$.
If $(i, \tau, \sigma) = (i, r_{i}, -)$, we define $q'$ as the composition of the natural surjection $K \to K/K^{\mathrm{deep}}$ with the projection 
\begin{align*}
K/K^{\mathrm{deep}} &= \fg^i(F)_{\fw_{r_{i}},r_{i}:r_{i}+}
 \oplus\bigoplus_{j>i}\mathfrak g^{=j}(F)_{\fw_{r_i},
 \frac{r_{j-1}+r_{i}}{2}:\frac{r_{j-1}+r_{i}}{2}+} \\
 &\to \fg^i(F)_{\fw_{r_{i}},r_{i}:r_{i}+} \oplus \mathfrak g^{= i+1}(F)_{\fw_{r_i},
 \frac{r_{i}+r_{i}}{2}:\frac{r_{i}+r_{i}}{2}+} = \fg^{i+1}(F)_{\fw_{r_{i}},r_{i}:r_{i}+}.
\end{align*}
We put
\[
 \theta^{\ge i'}=\prod_{h=i'}^{d-1}
        \widehat\phi_{h,\fw_\tau}\restriction_K.
\]
Then the character $\rho_\tau(\theta^{\ge i'})^{-1}$ factors through $q'$.

When $i'<d$, write
\[
 \overrightarrow{G}=(G^{i'},G^{i'+1},\ldots,G^d)
 \qquad\text{and}\qquad
 \overrightarrow{\fg}=(\fg^{i'},\fg^{i'+1},\ldots,\fg^d).
\]
Let
\[
 \Pi_\sigma:\widetilde K^{\ge i'}_\sigma
 \longrightarrow
 \bigoplus_{j>i'}
 \mathfrak g^{=j}(F)_{\fw_\tau,\frac{r_{j-1}-\tau}{2}:\frac{r_{j-1}-\tau}{2}+}
\]
be the restriction to $\widetilde K^{\ge i'}_\sigma$ of the surjection
\[
 \overrightarrow{G}(F)_{\fw_\tau,\overrightarrow{a}}
 \twoheadrightarrow
 \overrightarrow{G}(F)_{\fw_\tau,\overrightarrow{a}:\overrightarrow{a}'}
 \isoarrow
 \overrightarrow{\fg}(F)_{\fw_\tau,\overrightarrow{a}:\overrightarrow{a}'}
 =\bigoplus_{j>i'}\mathfrak g^{=j}(F)_{\fw_\tau,\frac{r_{j-1}-\tau}{2}:\frac{r_{j-1}-\tau}{2}+}
\]
obtained by applying \cite[Corollary~2.4]{Yu01} to the admissible sequences
\[
 \overrightarrow{a}
 =\left(r_{i'}-\tau,\frac{r_{i'}-\tau}{2},\ldots,
          \frac{r_{d-1}-\tau}{2}\right)
          \quad
          \text{and}
          \quad
 \overrightarrow{a}'
 =\left(r_{i'}-\tau,\frac{r_{i'}-\tau}{2}+,\ldots,
          \frac{r_{d-1}-\tau}{2}+\right).
\]

\begin{lemma}\label{lem:comparison-positive-depth-conjugation}
Suppose that $i'<d$.
The group $\widetilde K^{\ge i'}_\sigma$ fixes every character
of $K$ factoring through $q'$ and fixes
$\theta^{\ge i'}\restriction_{K_\sigma}$.
For $u\in\widetilde K^{\ge i'}_\sigma$, write
$\Pi_\sigma(u)=(Z_j)_{j>i'}$.
If $k\in\ker q' \subseteq K$ has image $(0,(Y_j)_{j>i'})$
in $K/K^{\mathrm{deep}}$, then we have
\[
 \frac{{}^u\theta^{\ge i'}(k)}{\theta^{\ge i'}(k)}
 =\theta^{\ge i'}(u^{-1}kuk^{-1})
 =\Psi\left(-\sum_{j=i'+1}^{d}
            \langle X_{j-1}^*,[Z_j,Y_j]\rangle\right).
\]
\end{lemma}
\begin{proof}
For $i'<j\le d$, we have $\tau<r_{j-1}$ and
\[
 \widetilde K_{j,\sigma}
 \subseteq (G^{j-1},G^j)(F)_{\fw_\tau,
       \left(r_{j-1}-\tau,\frac{r_{j-1}-\tau}{2}\right)}
 \subseteq G^j(F)_{\fw_\tau,\frac{r_{j-1}-\tau}{2}}
 \subseteq G(F)_{\fw_\tau,0+}.
\]
Hence, we have
\[
 \widetilde K^{\ge i'}_\sigma
 =\prod_{j=i'+1}^d\widetilde K_{j,\sigma} \subseteq G(F)_{\fw_\tau,0+}.
\]
Thus, we obtain from Lemma~\ref{lem:comparison-normalizers} and
\cite[6.4.44]{BT72} that
\[
 [\widetilde K^{\ge i'}_\sigma,K]
 \subseteq K\cap[G(F)_{\fw_\tau,0+},G(F)_{\fw_\tau,\tau}]
 \subseteq K\cap G(F)_{\fw_\tau,\tau+} \subseteq \ker q'.
\]
Hence, $\widetilde K^{\ge i'}_\sigma$ fixes any character of $K$ that factors through $q'$.
In particular, $\widetilde K^{\ge i'}_\sigma$ fixes $\rho_\tau(\theta^{\ge i'})^{-1}$.
Since $\widetilde K^{\ge i'}_\sigma$ also fixes $\rho_\tau\restriction_{K_\sigma}$ by Lemma~\ref{lem:comparison-normalizers}, we obtain that $\widetilde K^{\ge i'}_\sigma$ fixes $\theta^{\ge i'}\restriction_{K_{\sigma}}$.
In particular, it fixes
$\theta^{\ge i'}\restriction_{K^{\mathrm{deep}}}$ since
$K^{\mathrm{deep}}\subseteq K_\sigma$.
We prove the displayed formula.
The group $\ker q'$ is generated by $K^{\mathrm{deep}}$ and $G^\ell(F)_{\fw_\tau,\frac{r_{\ell-1}+\tau}{2}}$ for $\ell>i'$.
According to \cite[6.4.44]{BT72}, for $j, \ell > i'$, we have
\begin{align*}
 [\widetilde K_{j,\sigma},G^\ell(F)_{\fw_\tau,\frac{r_{\ell-1}+\tau}{2}}]
 &\subseteq
 \bigl[(G^{j-1},G^j)(F)_{\fw_\tau,(r_{j-1}-\tau,\frac{r_{j-1}-\tau}{2})},
       G^\ell(F)_{\fw_\tau,\frac{r_{\ell-1}+\tau}{2}}\bigr]\\
 &\subseteq
 \begin{cases}
  G^\ell(F)_{\fw_\tau,\frac{r_{j-1}+r_{\ell-1}}{2}},&j\le\ell,\\
  (G^{j-1},G^j)(F)_{\fw_\tau,
       (r_{j-1}+\frac{r_{\ell-1}-\tau}{2},\frac{r_{j-1}+r_{\ell-1}}{2})},&j>\ell
 \end{cases} \\
 &\subseteq K^{\mathrm{deep}}.
\end{align*}
Since $\widetilde K^{\ge i'}_\sigma$ normalizes $K^{\mathrm{deep}}$
by Lemma~\ref{lem:comparison-normalizers}, we obtain that 
\[
[\widetilde K^{\ge i'}_\sigma, G^\ell(F)_{\fw_\tau,\frac{r_{\ell-1}+\tau}{2}}] \subseteq K^{\mathrm{deep}}
\qquad
\text{and}
\qquad
[\widetilde K^{\ge i'}_\sigma, \ker q'] \subseteq K^{\mathrm{deep}}.
\]
Combining this with the fact that $\theta^{\ge i'}\restriction_{K^{\mathrm{deep}}}$ is
$\widetilde K^{\ge i'}_\sigma$-invariant, we obtain that 
\[
\frac{{}^{u_1 u_2}\theta^{\ge i'}(k)}{\theta^{\ge i'}(k)} = \frac{{}^{u_1}\theta^{\ge i'}(k)}{\theta^{\ge i'}(k)} \cdot \frac{{}^{u_2}\theta^{\ge i'}(k)}{\theta^{\ge i'}(k)}
\]
for $u_1, u_2 \in \widetilde K^{\ge i'}_\sigma$.
We also have 
\[
\frac{{}^u\theta^{\ge i'}(k_1 k_2)}{\theta^{\ge i'}(k_1 k_2)} = \frac{{}^u\theta^{\ge i'}(k_1)}{\theta^{\ge i'}(k_1)} \cdot \frac{{}^u\theta^{\ge i'}(k_2)}{\theta^{\ge i'}(k_2)},
\]
for $k_1, k_2 \in \ker q'$, and $\frac{{}^u\theta^{\ge i'}(k)}{\theta^{\ge i'}(k)}$ only depends on the image of $k$ in $K/K^{\mathrm{deep}}$.
Thus, it suffices to show the equality for $u \in \widetilde K_{j,\sigma}$ and $k \in G^\ell(F)_{\fw_\tau,\frac{r_{\ell-1}+\tau}{2}}$ for each $j ,\ell > i'$.
For $j<\ell$ and $i'\le h<j$, we have
$\frac{r_{j-1}+r_{\ell-1}}{2}>r_{j-1}\ge r_h$. Hence
\[[\widetilde K_{j,\sigma},G^\ell(F)_{\fw_\tau,\frac{r_{\ell-1}+\tau}{2}}] \subseteq 
 G^\ell(F)_{\fw_\tau,\frac{r_{j-1}+r_{\ell-1}}{2}}
 \subseteq G(F)_{\fw_\tau,r_h+}
 \subseteq\ker\widehat\phi_{h,\fw_\tau}.
\]
For $j>\ell$ and $i'\le h<j$, we have
\[
 r_{j-1}+\frac{r_{\ell-1}-\tau}{2}>r_{j-1}\ge r_h
 \qquad\text{and}\qquad
 \frac{r_{j-1}+r_{\ell-1}}{2}>\frac{r_{j-1}+\tau}{2}>r_h/2.
\]
Thus, we have 
\begin{align*}
[\widetilde K_{j,\sigma},G^\ell(F)_{\fw_\tau,\frac{r_{\ell-1}+\tau}{2}}] &\subseteq (G^{j-1},G^j)(F)_{\fw_\tau,
       (r_{j-1}+\frac{r_{\ell-1}-\tau}{2},\frac{r_{j-1}+r_{\ell-1}}{2})}\\
 &\subseteq
 (G^h,G)(F)_{\fw_\tau,(r_h+,r_h/2+)}
 \subseteq\ker\widehat\phi_{h,\fw_\tau}.
\end{align*}
Thus, if $j\ne\ell$, every factor of $\theta^{\ge i'}$ of index
less than $j$ is trivial on
\[
 [\widetilde K_{j,\sigma},
  G^\ell(F)_{\fw_\tau,\frac{r_{\ell-1}+\tau}{2}}].
\]
Moreover, for $j \le h < d$, we have $\widetilde{K}_{j,\sigma} \subseteq G^j(F)_{\fw_\tau,0+}\subseteq G^h(F)_{\fw_\tau,0+}$.
Hence, both $\widetilde{K}_{j,\sigma}$ and $G^\ell(F)_{\fw_\tau,\frac{r_{\ell-1}+\tau}{2}}$ lie in the domain of
$\widehat\phi_{h,\fw_\tau}$.
Thus, we obtain that $\widehat\phi_{h,\fw_\tau}$ is trivial on $[\widetilde K_{j,\sigma},G^\ell(F)_{\fw_\tau,\frac{r_{\ell-1}+\tau}{2}}]$.
Combining the above observations, we conclude that $\theta^{\ge i'}$ is trivial on $[\widetilde K_{j,\sigma},G^\ell(F)_{\fw_\tau,\frac{r_{\ell-1}+\tau}{2}}]$ for $j \neq \ell$.
For $j=\ell$, only $\widehat\phi_{j-1,\fw_\tau}$ contributes.
Since $\frac{r_{j-1}-\tau}{2}>0$ and $\frac{r_{j-1}-\tau}{2}+\frac{r_{j-1}+\tau}{2}=r_{j-1}$, we obtain from the commutator formula
on the Moy--Prasad quotients (see \cite[Proposition~1.6.2]{MR1653184} and the proof of
\cite[Lemma~11.1]{Yu01}) that
\[
 \theta^{\ge i'}(u^{-1}kuk^{-1})
 =\widehat\phi_{j-1,\fw_\tau}(u^{-1}kuk^{-1})
 =\Psi(-\langle X_{j-1}^*,[Z_j,Y_j]\rangle)
\]
for $u\in\widetilde K_{j,\sigma}$ and
$k\in G^j(F)_{\fw_\tau,\frac{r_{j-1}+\tau}{2}}$.
Thus, we obtain the claim.
\end{proof}

The following lemma proves Proposition~\ref{prop:comparison-tail-normal-form} when $i = i'$.

\begin{lemma}\label{lem:comparison-positive-depth-reduction}
Let $\chi$ be a character of $K$ extending
$\rho_{\tau\pm\epsilon}$.
There exist $u\in\widetilde K^{\ge i'}_\sigma$ and
a character $\mu$ of
$\fg^{i'}(F)_{\fw_\tau,\tau:\tau+}$ such that
\[
 {}^{u^{-1}}\chi=(\mu\circ q')\otimes\theta^{\ge i'}.
\]
\end{lemma}
\begin{proof}
If $i'=d$, then $\theta^{\ge i'}=1$ and $q'$ identifies
$K/K^{\mathrm{deep}}$ with $\fg^d(F)_{\fw_\tau,\tau:\tau+}$.
Since $\rho_\tau$ is trivial on $K^{\mathrm{deep}}$ by its definition and $K^{\mathrm{deep}} \subseteq K_{\sigma}$, the character $\chi$ is also trivial on $K^{\mathrm{deep}}$.
Hence, we can take $u = 1$ in this case.

Suppose now that $i'<d$.
Write $\chi=\rho_\tau\xi$ for a character $\xi$ of $K/K_\sigma$.
According to Lemma~\ref{lem:comparison-quotients}, there exist
characters $\xi_{i'}$ of $\fg^{i'}(F)_{\fw_\tau,\tau:\tau+}$ and
$\xi_{>i'}$ of $\bigoplus_{j > i'}
 \mathfrak g^{=j}(F)_{\fw_\tau,\frac{r_{j-1}+\tau}{2}:\frac{r_{j-1}+\tau}{2}+}$ such that
\[
 \xi = \xi_{i'} \otimes \xi_{>i'},
\]
where we use the same symbols for their pullbacks to $K$ through
the projections of $K/K^{\mathrm{deep}}$ onto its direct summands.
The character $\xi_{i'}$ is trivial on $q'(K_\sigma)$, and
$\xi_{>i'}$ is trivial on
\[
 \begin{cases}
 \displaystyle
 \bigoplus_{j>i'}{}^{\delta^i}_{\ge1/2}
 \mathfrak g^{=j}(F)_{
   \fw_\tau,
   \frac{r_{j-1}+\tau}{2}:\frac{r_{j-1}+\tau}{2}+}
 & \text{if }\sigma=+,\\[6pt]
 \displaystyle
 \bigoplus_{j>i'}{}^{\delta^i}_{\le1/2}
 \mathfrak g^{=j}(F)_{
   \fw_\tau,
   \frac{r_{j-1}+\tau}{2}:\frac{r_{j-1}+\tau}{2}+}
 & \text{if }\sigma=-.
 \end{cases}
\]
To obtain a desired element $u$, it suffices to take $u \in \widetilde K^{\ge i'}_\sigma$ such that
$\chi({}^u\theta^{\ge i'})^{-1}$ factors through $q'$.
Indeed, for such a $u$, there is a character $\mu$ of
$\fg^{i'}(F)_{\fw_\tau,\tau:\tau+}$ satisfying
\[
 \chi=(\mu\circ q')\otimes{}^u\theta^{\ge i'}
      ={}^u\bigl((\mu\circ q')\otimes\theta^{\ge i'}\bigr),
\]
where the second equality follows from Lemma~\ref{lem:comparison-positive-depth-conjugation}.
We now construct such a $u$.
For $j>i'$ and
$\alpha\in\Phi(G^j,T^i)\smallsetminus\Phi(G^{j-1},T^i)$,
Lemma~\ref{lem:moving-root-filtrations}, with $a=\frac{r_{j-1}-\tau}{2}$ and $b=-1/2$,
implies that
\[
 U_\alpha(E)_{\fw_{\tau+\epsilon},(r_{j-1}-\tau-\epsilon)/2+}
 =\begin{cases}
 U_\alpha(E)_{\fw_\tau,\frac{r_{j-1}-\tau}{2}},&\langle\alpha,\delta^i\rangle>-1/2,\\
 U_\alpha(E)_{\fw_\tau,\frac{r_{j-1}-\tau}{2}+},&\langle\alpha,\delta^i\rangle\le-1/2,
 \end{cases}
\]
and
\[
 U_\alpha(E)_{\fw_{\tau-\epsilon},(r_{j-1}-\tau+\epsilon)/2+}
 =\begin{cases}
 U_\alpha(E)_{\fw_\tau,\frac{r_{j-1}-\tau}{2}},&\langle\alpha,\delta^i\rangle<-1/2,\\
 U_\alpha(E)_{\fw_\tau,\frac{r_{j-1}-\tau}{2}+},&\langle\alpha,\delta^i\rangle\ge-1/2,
 \end{cases}
\]
where $E$ is the splitting field of $T^i$.
Combining these with \cite[Proposition~13.4]{Yu01}, we obtain that
\[
 \Pi_+(\widetilde K^{\ge i'}_+)
 =\bigoplus_{j>i'} {}^{\delta^i}_{>-1/2}
     \mathfrak g^{=j}(F)_{\fw_\tau,\frac{r_{j-1}-\tau}{2}:\frac{r_{j-1}-\tau}{2}+}
\]
and
\[
 \Pi_-(\widetilde K^{\ge i'}_-)
 =\bigoplus_{j>i'} {}^{\delta^i}_{<-1/2}
     \mathfrak g^{=j}(F)_{\fw_\tau,\frac{r_{j-1}-\tau}{2}:\frac{r_{j-1}-\tau}{2}+}.
\]
According to \cite[Lemma~11.2]{Yu01}, the pairing
\[
\begin{gathered}
 \left(\bigoplus_{j>i'}
   \mathfrak g^{=j}(F)_{\fw_\tau,\frac{r_{j-1}-\tau}{2}:\frac{r_{j-1}-\tau}{2}+}\right)
 \times
 \left(\bigoplus_{j>i'}
   \mathfrak g^{=j}(F)_{\fw_\tau,\frac{r_{j-1}+\tau}{2}:\frac{r_{j-1}+\tau}{2}+}\right)
 \longrightarrow\mu_p,\\
 ((Z_j)_j,(Y_j)_j)\longmapsto
 \Psi\left(\sum_{j=i'+1}^{d}
       \langle X_{j-1}^*,[Z_j,Y_j]\rangle\right)
\end{gathered}
\]
is perfect. Indeed, by the cited lemma, the map
$Z\mapsto-\ad^*(Z)X_{j-1}^*$
identifies $\mathfrak g^{=j}(F)_{\fw_\tau,\frac{r_{j-1}-\tau}{2}:\frac{r_{j-1}-\tau}{2}+}$ with
$(\mathfrak g^{=j})^*(F)_{\fw_\tau,-\frac{r_{j-1}+\tau}{2}:(-\frac{r_{j-1}+\tau}{2})+}$.
Since $X_{j-1}^*$ has $\delta^i$-weight zero, the pairing restricts to the perfect pairings 
\[
 \left(\bigoplus_{j>i'} {}^{\delta^i}_{>-1/2}
       \mathfrak g^{=j}(F)_{\fw_\tau,\frac{r_{j-1}-\tau}{2}:\frac{r_{j-1}-\tau}{2}+}\right)
 \times
 \left(\bigoplus_{j>i'} {}^{\delta^i}_{<1/2}
       \mathfrak g^{=j}(F)_{\fw_\tau,\frac{r_{j-1}+\tau}{2}:\frac{r_{j-1}+\tau}{2}+}\right)
 \longrightarrow\mu_p,
\]
and 
\[
 \left(\bigoplus_{j>i'} {}^{\delta^i}_{<-1/2}
       \mathfrak g^{=j}(F)_{\fw_\tau,\frac{r_{j-1}-\tau}{2}:\frac{r_{j-1}-\tau}{2}+}\right)
 \times
 \left(\bigoplus_{j>i'} {}^{\delta^i}_{>1/2}
       \mathfrak g^{=j}(F)_{\fw_\tau,\frac{r_{j-1}+\tau}{2}:\frac{r_{j-1}+\tau}{2}+}\right)
 \longrightarrow\mu_p.
\]
Combining these with the description of $ \Pi_{\sigma}(\widetilde K^{\ge i'}_\sigma)$ above and the fact that $\xi_{>i'}$ is trivial on $\bigoplus_{j > i'} {}^{\delta^i}_{\ge1/2}\mathfrak g^{=j}(F)_{\fw_\tau,\frac{r_{j-1}+\tau}{2}:\frac{r_{j-1}+\tau}{2}+}$
(resp.\ $\bigoplus_{j > i'} {}^{\delta^i}_{\le1/2}\mathfrak g^{=j}(F)_{\fw_\tau,\frac{r_{j-1}+\tau}{2}:\frac{r_{j-1}+\tau}{2}+}$)
if $\sigma=+$ (resp.\ $\sigma=-$), we can choose $(Z_j)_j\in\Pi_\sigma(\widetilde K^{\ge i'}_\sigma)$ such that
\[
 \Psi\left(-\sum_{j=i'+1}^{d}
       \langle X_{j-1}^*,[Z_j,Y_j]\rangle\right)
 = \xi_{>i'}(Y)
\]
for every $ Y = (Y_j)_j\in\bigoplus_{j=i'+1}^{d}
\mathfrak g^{=j}(F)_{\fw_\tau,\frac{r_{j-1}+\tau}{2}:\frac{r_{j-1}+\tau}{2}+}$.
We choose $u\in\widetilde K^{\ge i'}_\sigma$ with
$\Pi_\sigma(u)=(Z_j)_j$.
By Lemma~\ref{lem:comparison-positive-depth-conjugation}
and the choice of $(Z_j)_j$, we have
\[
 \frac{{}^u\theta^{\ge i'}(k)}{\theta^{\ge i'}(k)}
 =\xi_{>i'}(k)
 \qquad(k\in\ker q').
\]
Since $\rho_\tau(\theta^{\ge i'})^{-1}$ and $\xi_{i'}$ are
trivial on $\ker q'$, we conclude that
\[
 \chi\restriction_{\ker q'}
 =(\rho_\tau\xi)\restriction_{\ker q'}
 =(\theta^{\ge i'}\xi_{>i'})\restriction_{\ker q'}
 ={}^u\theta^{\ge i'}\restriction_{\ker q'}.
\]
Hence, $\chi({}^u\theta^{\ge i'})^{-1}$ factors through a character
$\mu$ of $\fg^{i'}(F)_{\fw_\tau,\tau:\tau+}$, and
\[
 \chi=(\mu\circ q')\otimes{}^u\theta^{\ge i'}
      ={}^u\bigl((\mu\circ q')\otimes\theta^{\ge i'}\bigr),
\]
as desired.
\end{proof}

When $i' > i$, we need an additional lemma.

\begin{lemma}\label{lem:comparison-critical-left-reduction}
Suppose that $(i, \tau, \sigma) = (i, r_{i}, -)$.
Let $Y^*$ belong to
\begin{equation}\label{eq:critical-left-affine}
 \overline{X_i^*+n^{i,*}}
 +{}^{\delta^i}_{<-1}(\fg^i)^*(F)_{\fw_{r_i},-r_i:(-r_i)+}
 +{}^{\delta^i}_{<-1/2}(\mathfrak g^{=i+1})^*(F)_{
      \fw_{r_i},-r_i:(-r_i)+}.
\end{equation}
Here, the bar denotes the image in
$(\fg^{i+1})^*(F)_{\fw_{r_i},-r_i:(-r_i)+}$.
Then there exists
\[
 w\in\widetilde K_{i+1,-}\cap G^{i+1}(F)_{\fw_{r_i},0}
\]
such that
\[
 \Ad^*(w)Y^*\in\overline{X_i^*+n^{i,*}}
 +{}^{\delta^i}_{<-1}(\fg^i)^*(F)_{
      \fw_{r_i},-r_i:(-r_i)+}.
\]
\end{lemma}
\begin{proof}
Let $E/F$ be the splitting field of $T^i$.
For $m\in\frac12\mathbb Z$ with $m<-1/2$, let $\overline U_{\le m}$ be the subgroup of
${}^{\delta^i}_{<0}G^{i+1}$ generated over $E$ by the root subgroups
$U_\alpha$ satisfying
\[
\begin{cases}
 \langle\alpha,\delta^i\rangle\le m,
 &\alpha\in\Phi(G^{i+1},T^i)\smallsetminus\Phi(G^i,T^i),\\
 \langle\alpha,\delta^i\rangle< m ,
 &\alpha\in\Phi(G^i,T^i).
\end{cases}
\]
Let $\overline U_{<m}$ be defined by replacing $\le m$ with $<m$
in the first line. These root sets are Galois-stable and closed
under addition.
Hence, both groups are defined
over $F$. We put
\[
 \overline U_{\fw_{r_i},\le m}
 =G^{i+1}(F)_{\fw_{r_i},0}\cap\overline U_{\le m}(F)
 \qquad\text{and}\qquad
 \overline U_{\fw_{r_i},<m}
 =G^{i+1}(F)_{\fw_{r_i},0}\cap\overline U_{<m}(F).
\]
By \cite[Lemma~3.12]{Sch24}, we have an isomorphism
\[
 \frac{\overline U_{\fw_{r_i},\le m}}
 {\overline U_{\fw_{r_i},<m}\cdot
  \bigl(G^{i+1}(F)_{\fw_{r_i},0+}\cap\overline U_{\le m}(F)\bigr)}
 \simeq
 {}^{\delta^i}_m\mathfrak g^{=i+1}(F)_{\fw_{r_i},0:0+}.
\]
Note that we apply \cite[Lemma~3.12]{Sch24} replacing the point by
$\fw_{r_i}-a\delta^i$ and each depth $b$ at a root $\alpha$ by
$b-a\langle\alpha,\delta^i\rangle$, for sufficiently small $a>0$,
which leaves the root subgroups unchanged.
For every root $\alpha$ in the definition of $\overline U_{\le m}$,
we obtain from Lemma~\ref{lem:moving-root-filtrations} that
\[
\begin{aligned}
 U_\alpha(E)_{\fw_{r_i},0}
 &=U_\alpha(E)_{\fw_{r_i-\epsilon},
               -\epsilon\langle\alpha,\delta^i\rangle}\\
 &\subseteq
 \begin{cases}
 U_\alpha(E)_{\fw_{r_i-\epsilon},\epsilon/2+},
 &\alpha\in\Phi(G^{i+1},T^i)\smallsetminus\Phi(G^i,T^i),\\
 U_\alpha(E)_{\fw_{r_i-\epsilon},\epsilon+},
 &\alpha\in\Phi(G^i,T^i).
 \end{cases}
\end{aligned}
\]
Thus, we obtain that 
\[
 \overline U_{\fw_{r_i},\le m}
 \subseteq
 (G^i,G^{i+1})(F)_{\fw_{r_i-\epsilon},(\epsilon+,\epsilon/2+)}
 =\widetilde K_{i+1,-}.
\]
Let $w\in\overline U_{\fw_{r_i},\le m}$, and let
$Z\in{}^{\delta^i}_m\mathfrak g^{=i+1}(F)_{\fw_{r_i},0:0+}$
be its image under the above isomorphism.
Let $Y^{\prime,*}$ be an element in \eqref{eq:critical-left-affine}.
Then we have 
\[
Y^{\prime,*}-\overline{X_i^*} \in {}^{\delta^i}_{<0}(\fg^{i+1})^*(F)_{\fw_{r_i},-r_i:(-r_i)+},
\]
and
\[
\ad^{*}(Z)\left(
Y^{\prime,*}-\overline{X_i^*}
\right) \in {}^{\delta^i}_{<m}(\fg^{i+1})^*(F)_{
       \fw_{r_i},-r_i:(-r_i)+}.
\]
Thus, \cite[Proposition~1.2.5]{MR1653184} implies that
\[
 \Ad^*(w)Y^{\prime,*}
 \equiv Y^{\prime,*}+\ad^*(Z)X_i^*
 \pmod{{}^{\delta^i}_{<m}(\fg^{i+1})^*(F)_{
       \fw_{r_i},-r_i:(-r_i)+}}.
\]
Since $m\le-1$ and
\[
 \ad^*(Z)X_i^*
 \in{}^{\delta^i}_m(\mathfrak g^{=i+1})^*(F)_{
       \fw_{r_i},-r_i:(-r_i)+}
 \subseteq{}^{\delta^i}_{<-1/2}(\mathfrak g^{=i+1})^*(F)_{
       \fw_{r_i},-r_i:(-r_i)+},
\]
the preceding congruence implies that
$\Ad^*(w)Y^{\prime,*}$ belongs to
\eqref{eq:critical-left-affine}.

Let $m_1>\cdots>m_N$ be the weights less than $-1/2$ of
$(\mathfrak g^{=i+1})^*(F)_{\fw_{r_i},-r_i:(-r_i)+}$.
Since the map
\[
\begin{aligned}
 {}^{\delta^i}_m\mathfrak g^{=i+1}(F)_{\fw_{r_i},0:0+}
 &\longrightarrow
 {}^{\delta^i}_m(\mathfrak g^{=i+1})^*(F)_{
 \fw_{r_i},-r_i:(-r_i)+},\\
 Z&\longmapsto\ad^*(Z)X_i^*
\end{aligned}
\]
is an isomorphism by \cite[Lemma~11.2]{Yu01} for each $m = m_{k}$, 
we can choose
\[
 w_{m_k}\in\overline U_{\fw_{r_i},\le m_k}
 \qquad(1\le k\le N)
\]
inductively so that
\[
\begin{aligned}
 \Ad^*(w_{m_k}\cdots w_{m_1})Y^*
 \in{}&\overline{X_i^*+n^{i,*}}
 +{}^{\delta^i}_{<-1}(\fg^i)^*(F)_{
       \fw_{r_i},-r_i:(-r_i)+}\\
 &+{}^{\delta^i}_{<m_k}(\mathfrak g^{=i+1})^*(F)_{
       \fw_{r_i},-r_i:(-r_i)+}
 \qquad(1\le k\le N).
\end{aligned}
\]
Taking $w=w_{m_N}\cdots w_{m_1}\in\widetilde K_{i+1,-}$,
with the empty product understood as $1$, we obtain
\[
 \Ad^*(w)Y^*\in\overline{X_i^*+n^{i,*}}
 +{}^{\delta^i}_{<-1}(\fg^i)^*(F)_{
       \fw_{r_i},-r_i:(-r_i)+}.
\]
Since each $w_{m_k}$ belongs to
$G^{i+1}(F)_{\fw_{r_i},0}$, so does $w$.
\end{proof}

\begin{proof}[Proof of Proposition~\ref{prop:comparison-tail-normal-form}]
Let $\chi$ be a character of $K$ extending
$\rho_{\tau\pm\epsilon}$.
By Lemma~\ref{lem:comparison-positive-depth-reduction},
there exist $u\in\widetilde K^{\ge i'}_\sigma$ and a character
$\mu$ of $\fg^{i'}(F)_{\fw_\tau,\tau:\tau+}$ such that
\[
 {}^{u^{-1}}\chi=(\mu\circ q')\otimes\theta^{\ge i'}.
\]
If $i'=i$, we obtain \eqref{eq:comparison-tail-form} with
$\nu=\mu$. It remains to consider the case $(i, \tau, \sigma) = (i, r_{i}, -)$.
In this case,
Lemma~\ref{lem:comparison-normalizers} implies that
\[
\begin{aligned}
 (\mu\circ q')\restriction_{K_-}
 &=\bigl({}^{u^{-1}}\chi \cdot (\theta^{\ge i+1})^{-1}\bigr)
       \restriction_{K_-}\\
 &=\bigl(\rho_{r_i} \cdot (\theta^{\ge i+1})^{-1}\bigr)\restriction_{K_-}\\
 &=\bigl(\eta_{r_i}^i \cdot \widehat\phi_{i,\fw_{r_i}}\bigr)\restriction_{K_-}.
\end{aligned}
\]
According to Lemma~\ref{lem:comparison-quotients}, we have
\[
 q'(K_-)
 ={}^{\delta^i}_{\le1}\fg^i(F)_{\fw_{r_i},r_i:r_i+}
  \oplus{}^{\delta^i}_{\le1/2}\mathfrak g^{=i+1}(F)_{
       \fw_{r_i},r_i:r_i+}.
\]
By Equation~\eqref{eq:definition-nbar-character} and the realization of
$\widehat\phi_{i,\fw_{r_i}}$ by $X_i^*$, we have
\[
 \mu(Z)=\Psi\bigl(\langle\overline{X_i^*+n^{i,*}},Z\rangle\bigr)
 \qquad(Z\in q'(K_-)).
\]
Thus, $\mu$ is represented by an element $Y^*$
of \eqref{eq:critical-left-affine} via $\Psi$.
By Lemma~\ref{lem:comparison-critical-left-reduction}, there exists
$w\in\widetilde K_{i+1,-}\cap G^{i+1}(F)_{\fw_{r_i},0}$
such that
\[
 \Ad^*(w)Y^*\in\overline{X_i^*+n^{i,*}}
 +{}^{\delta^i}_{<-1}(\fg^i)^*(F)_{
      \fw_{r_i},-r_i:(-r_i)+}.
\]
Let $\nu$ be the character of $\fg^i(F)_{\fw_{r_i},r_i:r_i+}$
represented by $\Ad^*(w)Y^*-\overline{X_i^*}$, which is supported
on the $\fg^i$ summand.
Since $G^{i+1}(F)_{\fw_{r_i},0}$ fixes $\theta^{\ge i+1}$ by Lemma~\ref{lemma:G^iintertwinesphii}, we obtain that 
\[
 {}^{wu^{-1}}\chi
 = {^{w}}((\mu\circ q')\otimes\theta^{\ge i'})=
 \inf(\nu)\otimes\widehat\phi_{i,\fw_{r_i}}\restriction_K
       \otimes\theta^{\ge i+1}
 =\inf(\nu)\otimes\theta^{\ge i}.
\]
Thus, the character $\chi$ is conjugate to a character in \eqref{eq:comparison-tail-form} by the element $wu^{-1} \in \widetilde K_-$.

In every case we have obtained \eqref{eq:comparison-tail-form} by an
element of $\widetilde K_\sigma$.
Since $\widetilde K_\sigma$ normalizes $K_\sigma$ and $\rho_{\tau\pm\epsilon}$ by Lemma~\ref{lem:comparison-normalizers}, we have
\[
 \inf(\nu)\restriction_{K_\sigma}
 =\bigl(\rho_{\tau\pm\epsilon}(\theta^{\ge i})^{-1}\bigr)
       \restriction_{K_\sigma},
\]
as required.
\end{proof}

Finally, we record a description of the generators
$\mathcal P_\lambda$.
Recall that for $\lambda\in\mathcal L$, the corresponding generator is given by
\[
 \mathcal P_\lambda
 =\ind_{K^+_{\iota,y_\lambda}}^{G(F)}(\check\phi^+_{\iota,y_\lambda}),
\]
where $(K^+_{\iota,y_\lambda},\check\phi^+_{\iota,y_\lambda})$ is defined in
Sections~\ref{subsec:DF-functor} and~\ref{subsec:intertwining}.
We describe the corresponding construction for
$G^0\subset\cdots\subset G^j$ at an arbitrary point of $\cB(G^0,F)$.
For $y\in\cB(G^0,F)$ and $0\le j\le d$, put
\[
 K^{j,+}_{\iota,y}=\prod_{k=0}^{j}G^k(F)_{y,r_{k-1}/2+}
 \qquad\text{and}\qquad
 \theta_y^{<j}=\prod_{k=0}^{j-1}
       \widehat\phi_{k,y}\restriction_{K^{j,+}_{\iota,y}},
\]
and define
\[
 \sigma_y^j=\ind_{K^{j,+}_{\iota,y}}^{G^j(F)_{y,0+}}(\theta_y^{<j}).
\]
For $j=0$, we have $K^{0,+}_{\iota,y}=G^0(F)_{y,0+}$ and
$\theta_y^{<0}=1$.
For $j=d$, we have $K^{d,+}_{\iota,y}=K^+_{\iota,y}$ and
$\theta_y^{<d}=\check\phi^+_{\iota,y}$.
We also put \[
 K^{\ge j, +}_{\iota, y}
 =G^j(F)_{y,0+}\prod_{k=j+1}^{d}J^{k,+}_{\iota,y}.
\]

The following lemma depends only on the Dat--Fintzen data and does not require any Whittaker quadruples.
\begin{lemma}\label{lem:DF-truncated-generators}
For every $y\in\cB(G^0,F)$ and $0\le j\le d$, the representation
$\sigma_y^j$ is finite free over $R$ and trivial on
$G^j(F)_{y,r_{j-1}+}$. Hence, we have
\[
 \ind_{G^j(F)_{y,0+}}^{G^j(F)}(\sigma_y^j) \in\Rep_R^{\le r_{j-1}}(G^j(F)).
\]
If $0<j\le d$, then for every $g\in G^j(F)_{y,r_{j-1}}$, we have
\[
 \sigma_y^j(g)
 =\widehat\phi_{j-1,y}(g)\,\Id_{\sigma_y^j}
 =\Psi\bigl(\langle X_{j-1}^*,Z\rangle\bigr)
       \,\Id_{\sigma_y^j},
\]
where $Z\in\fg^j(F)_{y,r_{j-1}}$ is any element whose class
corresponds to $gG^j(F)_{y,r_{j-1}+}$ under the Moy--Prasad
isomorphism
$
 G^j(F)_{y,r_{j-1}:r_{j-1}+}
 \simeq
 \fg^j(F)_{y,r_{j-1}:r_{j-1}+}
$.

For $\lambda\in\mathcal L$ and $0\le j<d$, we have
\[
 \mathcal P_\lambda\simeq
 \ind_{K^{\ge j, +}_{\iota, y_{\lambda}}}^{G(F)}
 \left(
 \inf(\sigma_{y_{\lambda}}^j)\otimes
 \prod_{k=j}^{d-1}
       \widehat\phi_{k,y_{\lambda}}\restriction_{K^{\ge j, +}_{\iota, y_{\lambda}}}
 \right),
\]
where $\inf(\sigma_{y_{\lambda}}^j)$ denotes the inflation of $\sigma_{y_{\lambda}}^{j}$ to $K^{\ge j, +}_{\iota, y_{\lambda}}$ via the map of
Section~\ref{subsec:intertwining}
\[
 K^{\ge j, +}_{\iota, y_{\lambda}}
 \twoheadrightarrow
 K^{\ge j, +}_{\iota, y_{\lambda}}\Big/\Bigl(\prod_{k=j+1}^{d}J^{k,+}_{\iota,y_{\lambda}}\Bigr)
 \simeq G^j(F)_{y_{\lambda},0+}/G^j(F)_{y_{\lambda},r_j}.
\]
For $j=d$, we have $\mathcal P_\lambda\simeq \ind_{G(F)_{y_{\lambda},0+}}^{G(F)}(\sigma_{y_{\lambda}}^d)$.
In particular, the image of $e_{\phi,I}$ has depth at most $r_{d-1}$.
\end{lemma}
\begin{proof}
Since $K^{j,+}_{\iota,y}$ is an open subgroup of the compact group
$G^j(F)_{y,0+}$, its index
$[G^j(F)_{y,0+}:K^{j,+}_{\iota,y}]$ is finite.
Hence, $\sigma_y^j$ is finite free over $R$.
Since $G^j(F)_{y,r_{j-1}+}$ is normal in
$G^j(F)_{y,0+}$ and contained in $\ker\theta_y^{<j}$,
the representation $\sigma_y^j$ is trivial on
$G^j(F)_{y,r_{j-1}+}$.
In particular, we have
$\ind_{G^j(F)_{y,0+}}^{G^j(F)}(\sigma_y^j) \in\Rep_R^{\le r_{j-1}}(G^j(F))$.

Suppose that $0<j$.
Note that $G^j(F)_{y,r_{j-1}}\subseteq K^{j,+}_{\iota,y}$.
For $0\le k<j-1$, the character $\widehat\phi_{k,y}$ is trivial
on $G^j(F)_{y,r_{j-1}}$ since $r_k<r_{j-1}$.
Thus, $\theta_y^{<j}$ agrees with $\widehat\phi_{j-1,y}$ on
$G^j(F)_{y,r_{j-1}}$.
Since
\[
 [G^j(F)_{y,0+},G^j(F)_{y,r_{j-1}}]
 \subseteq G^j(F)_{y,r_{j-1}+}
 \subseteq\ker\widehat\phi_{j-1,y},
\]
the restriction of $\widehat\phi_{j-1,y}$ to
$G^j(F)_{y,r_{j-1}}$ is $G^j(F)_{y,0+}$-invariant.
Hence, the restriction of $\sigma_y^j$ to
$G^j(F)_{y,r_{j-1}}$ is $\widehat\phi_{j-1,y}$-isotypic.
The formula in the statement follows from the defining properties
of $\widehat\phi_{j-1,y}$ and the realization of $\phi_{j-1}$
by $X_{j-1}^*$.

For $\lambda\in\mathcal L$ and $0\le j<d$, we have
\[
 K^+_{\iota,y_{\lambda}}=K^{j,+}_{\iota,y_{\lambda}}\prod_{k=j+1}^{d}J^{k,+}_{\iota,y_{\lambda}} \subseteq K^{\ge j, +}_{\iota, y_{\lambda}}.
\]
Thus, we obtain that 
\begin{align*}
\mathcal P_\lambda &= \ind_{K^+_{\iota,y_{\lambda}}}^{G(F)}(\check\phi^+_{\iota,y_{\lambda}}) \\\displaybreak[1]
&\simeq \ind_{K^{\ge j, +}_{\iota, y_{\lambda}}}^{G(F)}\left(
\ind_{K^+_{\iota,y_{\lambda}}}^{K^{\ge j, +}_{\iota, y_{\lambda}}}\left(
\prod_{k=0}^{j-1}
       \widehat\phi_{k,y_{\lambda}}\restriction_{K^+_{\iota,y_{\lambda}}} \otimes \prod_{k=j}^{d-1} \widehat\phi_{k,y_{\lambda}}\restriction_{K^+_{\iota,y_{\lambda}}}
\right)
\right) \\\displaybreak[1]
&\simeq 
\ind_{K^{\ge j, +}_{\iota, y_{\lambda}}}^{G(F)}\left(
\ind_{K^+_{\iota,y_{\lambda}}}^{K^{\ge j, +}_{\iota, y_{\lambda}}}\left(
\prod_{k=0}^{j-1}
       \widehat\phi_{k,y_{\lambda}}\restriction_{K^+_{\iota,y_{\lambda}}} 
\right)\otimes \prod_{k=j}^{d-1} \widehat\phi_{k,y_{\lambda}}\restriction_{K^{\ge j, +}_{\iota, y_{\lambda}}}
\right) \\\displaybreak[1]
&\simeq 
\ind_{K^{\ge j, +}_{\iota, y_{\lambda}}}^{G(F)}\left(
\inf
\left(
\ind_{K^{j,+}_{\iota,y_{\lambda}}}^{G^{j}(F)_{y_{\lambda},0+}}\left(
\theta_{y_{\lambda}}^{<j} 
\right)
\right)
\otimes \prod_{k=j}^{d-1} \widehat\phi_{k,y_{\lambda}}\restriction_{K^{\ge j, +}_{\iota, y_{\lambda}}}
\right) \\\displaybreak[1]
&\simeq 
 \ind_{K^{\ge j, +}_{\iota, y_{\lambda}}}^{G(F)}
 \left(
 \inf(\sigma_{y_{\lambda}}^j)\otimes
 \prod_{k=j}^{d-1}
       \widehat\phi_{k,y_{\lambda}}\restriction_{K^{\ge j, +}_{\iota, y_{\lambda}}}
 \right).
\end{align*}
For $j=d$, we have $K^{d,+}_{\iota,y_{\lambda}}=K^+_{\iota,y_{\lambda}}$ and
$\theta_{y_{\lambda}}^{<d}=\check\phi^+_{\iota,y_{\lambda}}$.
Hence, transitivity of compact induction implies that
$\mathcal P_\lambda\simeq \ind_{G(F)_{y_{\lambda},0+}}^{G(F)}(\sigma_{y_{\lambda}}^d)$.
Since $\ind_{G(F)_{y_{\lambda},0+}}^{G(F)}(\sigma_{y_{\lambda}}^d) \in\Rep_R^{\le r_{d-1}}(G(F))$, the last assertion follows.
\end{proof}

\begin{corollary}\label{cor:comparison-core-detection}
Assume $\sigma=+$, so either $0\le i<d$ and
$r_{i-1}\le\tau<r_i$ with $\tau>0$, or $(i,\tau)=(d,r_{d-1})$.
Suppose that $\chi$ has the form \eqref{eq:comparison-tail-form} and
$e_{\phi,I}(\ind_K^{G(F)}(\chi))\ne0$.
Then there exists $\lambda\in\mathcal L$ such that
\[
 \Hom_{G^{i}(F)}\left(
 \ind_{G^{i}(F)_{y_\lambda,0+}}^{G^{i}(F)}(\sigma_{y_\lambda}^{i}),
 \ind_{G^{i}(F)_{\fw_\tau,\tau}}^{G^{i}(F)}(\nu)
 \right)\ne0.
\]
In particular,
\[
 \left(\ind_{G^{i}(F)_{\fw_\tau,\tau}}^{G^{i}(F)}(\nu)\right)^{\le r_{i-1}}\ne0.
\]
\end{corollary}
\begin{proof}
Since $e_{\phi,I}(\ind_K^{G(F)}(\chi))\ne0$, we have
\[
 \Hom_{G(F)}\left(\mathcal P_\lambda,
                 \ind_K^{G(F)}(\chi)\right)\ne0
\]
for some $\lambda\in\mathcal L$.
If $i=d$, the claim follows from Lemma~\ref{lem:DF-truncated-generators}.
Suppose that $i<d$.
According to Lemma~\ref{lem:DF-truncated-generators}, we have
\[
 \mathcal P_\lambda\simeq
 \ind_{K^{\ge i,+}_{\iota,y_\lambda}}^{G(F)}
 \left(
 \inf(\sigma_{y_\lambda}^{i})\otimes
 \prod_{k=i}^{d-1}
 \widehat\phi_{k,y_\lambda}
 \restriction_{K^{\ge i,+}_{\iota,y_\lambda}}
 \right).
 \]
On the other hand, we have $\tau<r_{i}$,
\[
 K=G^{i}(F)_{\fw_\tau,\tau}
       \prod_{j=i+1}^{d}G^j(F)_{\fw_\tau,(r_{j-1}+\tau)/2},
\]
and $\chi=\inf(\nu)\otimes\theta^{\ge i}$.
Both $\sigma_{y_\lambda}^{i}$ and $\nu$ are finite free over $R$
and trivial on $G^i(F)_{y_{\lambda},r_{i}}$ and $G^i(F)_{\fw_{\tau}, r_{i}}$, respectively.
Choose $0<s<r_i$ sufficiently small that
$G^i(F)_{y_\lambda,s}=G^i(F)_{y_\lambda,0+}$ and
$K^{\ge i}_{y_\lambda,s}=K^{\ge i,+}_{\iota,y_\lambda}$.
By applying Corollary~\ref{cor:intertwiningconditionsforKimYuconstruction}
with points $y_\lambda$ and $\fw_\tau$ and parameters $s$ and
$\tau$, we obtain that
\[
 \Hom_{G^{i}(F)}\left(
 \ind_{G^{i}(F)_{y_\lambda,0+}}^{G^{i}(F)}(\sigma_{y_\lambda}^{i}),
 \ind_{G^{i}(F)_{\fw_\tau,\tau}}^{G^{i}(F)}(\nu)
 \right)\ne0.
\]
Since 
\[
 \ind_{G^{i}(F)_{y_\lambda,0+}}^{G^{i}(F)}(\sigma_{y_\lambda}^{i})
 \in\Rep_R^{\le r_{i-1}}(G^{i}(F))
\]
by Lemma~\ref{lem:DF-truncated-generators}, we obtain the last claim.
\end{proof}

\subsection{Comparison from \texorpdfstring{$\tau-\epsilon$}{tau-epsilon}
 to \texorpdfstring{$\tau$}{tau}}
\label{subsec:left-comparison}

Fix $0\le i<d$ and $r_{i-1}<\tau\le r_i$.
We use the notation of Section~\ref{subsec:comparison-preliminaries}
with $\sigma=-$. In particular,
\[
 K=K_\tau,\quad K_-=K_{\tau-\epsilon}
 \qquad\text{and}\qquad
 \fw_{\tau-\epsilon}=\fw_\tau-\epsilon\delta^i.
\]
In this subsection, we prove the following.
\begin{proposition}\label{prop:left-comparison}
For sufficiently small $\epsilon>0$, every extension of
$\rho_{\tau-\epsilon}$ from $K_-$ to $K$ is conjugate to
$\rho_\tau$ under the pro-$p$ subgroup
\[
 \bigl(G^i(F)_{\fw_\tau,0}\cap\overline U^i(F)\bigr)\widetilde K_-,
\]
which normalizes $K$ and $K_-$ and fixes
$\rho_\tau\restriction_{K_-}$.
Consequently, we have
\[
 \ind_{K_-}^{G(F)}(\rho_{\tau-\epsilon})
 \simeq\left(\ind_K^{G(F)}(\rho_\tau)\right)^{\oplus[K:K_-]}.
\]
\end{proposition}

We first compare the characters $\rho_{\tau}$ and $\rho_{\tau - \epsilon}$.
\begin{lemma}\label{lem:left-character-restriction}
We have $\rho_\tau\restriction_{K_-}=\rho_{\tau-\epsilon}$.
Every extension of $\rho_{\tau-\epsilon}$ to $K$ is therefore
$\widetilde K_-$-conjugate to a character of the form
\eqref{eq:comparison-tail-form}, where
\[
 \nu\restriction_{{}^{\delta^i}_{\le1}\fg^i(F)_{\fw_\tau,\tau:\tau+}}
 =\eta_\tau^i\restriction_{{}^{\delta^i}_{\le1}\fg^i(F)_{\fw_\tau,\tau:\tau+}}.
\]
\end{lemma}
\begin{proof}
By \eqref{eq:definition-nbar-character}, the restrictions of
$\eta_\tau^i$ and $\eta_{\tau-\epsilon}^i$ to $K_-$ are defined by
the same functional $n^{i,*}$ and hence agree.
Moreover, according to Lemma~\ref{lemma:G^iintertwinesphii}, the
restrictions of the factors $\widehat\phi_{h,\fw_\tau}$ and
$\widehat\phi_{h,\fw_{\tau-\epsilon}}$ agree for $i\le h<d$.
Thus, we obtain that $\rho_\tau\restriction_{K_-}=\rho_{\tau-\epsilon}$.
Proposition~\ref{prop:comparison-tail-normal-form} now applies.
Since $\rho_\tau(\theta^{\ge i})^{-1}=\eta_\tau^i\restriction_K$ for $r_{i-1} < \tau \le r_{i}$, we have
\[
 \inf(\nu)\restriction_{K_-}=\eta_\tau^i\restriction_{K_-}.
\]
By Lemma~\ref{lem:comparison-quotients},
$q(K_-)={}^{\delta^i}_{\le1}\fg^i(F)_{\fw_\tau,\tau:\tau+}$,
which proves the assertion about $\nu$.
\end{proof}

We next compare $\nu$ with $\eta_\tau^i$.

\begin{lemma}\label{lem:opposite-principal-orbit}
Let $\nu$ be a character of $\fg^i(F)_{\fw_\tau,\tau:\tau+}$ that agrees with
$\eta_\tau^i$ on ${}^{\delta^i}_{\le1}\fg^i(F)_{\fw_\tau,\tau:\tau+}$.
Then $\nu$ is
$\left(G^i(F)_{\fw_\tau,0}\cap\overline U^i(F)\right)$-conjugate
to $\eta_\tau^i\restriction_{G^i(F)_{\fw_\tau,\tau}}$, which we regard as the character of $\fg^i(F)_{\fw_\tau,\tau:\tau+}$.
\end{lemma}
\begin{proof}
The argument is similar to that in the proof of
Lemma~\ref{lem:comparison-critical-left-reduction}.
We denote by $\bar n_\tau^{i,*}$ the image of $n^{i,*}$ in $(\fg^i)^*(F)_{\fw_\tau,-\tau:(-\tau)+}$.
Via the pairing induced by $\Psi$, the character $\nu$ is identified with an element in
\[
 \bar n_\tau^{i,*}+{}^{\delta^i}_{<-1}(\fg^i)^*(F)_{\fw_\tau,-\tau:(-\tau)+}.
\]
This identification is compatible with conjugation.
Since the action of
$G^i(F)_{\fw_\tau,0}\cap\overline U^i(F)$ lowers
$\delta^i$-weights, it preserves this set.
Thus, it suffices to show that the map
\[
\begin{aligned}
 G^i(F)_{\fw_\tau,0}\cap\overline U^i(F)
 &\longrightarrow
 \bar n_\tau^{i,*}+{}^{\delta^i}_{<-1}(\fg^i)^*(F)_{\fw_\tau,-\tau:(-\tau)+},\\
 u&\longmapsto\Ad^*(u)\bar n_\tau^{i,*}
\end{aligned}
\]
is surjective.

Since
$\langle\alpha,\delta^i\rangle=1$ for every simple relative root, the $\delta^i$-weights on $\fg^i$ are integers.
For each integer $h\ge1$, let $\overline U^i_{\ge h}$ be the
subgroup generated by the root subgroups $U_\alpha$ with
$\langle\alpha,\delta^i\rangle\le-h$, and put
\[
 \overline U^i_{\fw_\tau,\ge h}
 =
 G^i(F)_{\fw_\tau,0}\cap\overline U^i_{\ge h}(F).
\]
In particular,
$\overline U^i_{\fw_\tau,\ge1}
=G^i(F)_{\fw_\tau,0}\cap\overline U^i(F)$.
By \cite[Lemma~3.12]{Sch24}, we have an isomorphism
\begin{equation}\label{eq:negative-height-group-quotient}
 \frac{\overline U^i_{\fw_\tau,\ge h}}
 {\overline U^i_{\fw_\tau,\ge h+1}
  \cdot \bigl(G^i(F)_{\fw_\tau,0+}
        \cap\overline U^i_{\ge h}(F)\bigr)}
 \simeq
 {}^{\delta^i}_{-h}\fg^i(F)_{\fw_\tau,0:0+}.
\end{equation}
Here we apply the lemma at $\fw_\tau-a\delta^i$, replacing each
root depth $b$ by $b-a\langle\alpha,\delta^i\rangle$ for sufficiently
small $a>0$, so that all finite depths are positive.

Let $m\ge2$ and $u\in\overline U^i_{\fw_\tau,\ge m-1}$.
We denote by $ Z\in{}^{\delta^i}_{1-m}\fg^i(F)_{\fw_\tau,0:0+}$ the image of $u$ under
\eqref{eq:negative-height-group-quotient} with $h=m-1$.
Since 
\[
\ad^*(Z)\left({}^{\delta^i}_{<-1}(\fg^i)^*(F)_{\fw_\tau,-\tau:(-\tau)+}\right) \subseteq {}^{\delta^i}_{<-m}(\fg^i)^*(F)_{\fw_\tau,-\tau:(-\tau)+},
\]
for every
$Y^*\in\bar n_\tau^{i,*}+{}^{\delta^i}_{<-1}(\fg^i)^*(F)_{\fw_\tau,-\tau:(-\tau)+}$, we obtain from \cite[Proposition~1.2.5]{MR1653184} that
\[
 \Ad^*(u)Y^*
 \equiv
 Y^*+\ad^*(Z)\bar n_\tau^{i,*}
 \pmod{{}^{\delta^i}_{<-m}(\fg^i)^*(F)_{\fw_\tau,-\tau:(-\tau)+}}.
\]
By \eqref{eq:principal-lattice-shifted}, applied in $G^i$ with
$t=a=\tau$, the map
\[
\begin{aligned}
 {}^{\delta^i}_{1-m}\fg^i(F)_{\fw_\tau,0:0+}
 &\longrightarrow{}^{\delta^i}_{-m}(\fg^i)^*(F)_{\fw_\tau,-\tau:(-\tau)+},\\
 Z&\longmapsto\ad^*(Z)\bar n_\tau^{i,*}
\end{aligned}
\]
is surjective.
Fix
\[
 Y^*\in
 \bar n_\tau^{i,*}
 +{}^{\delta^i}_{<-1}(\fg^i)^*(F)_{\fw_\tau,-\tau:(-\tau)+}.
\]
Choose an integer $M\ge2$ such that
\[
 {}^{\delta^i}_{<-M}(\fg^i)^*(F)_{\fw_\tau,-\tau:(-\tau)+}=0.
\]
By the preceding congruence and surjectivity, we can choose
\[
 u_h\in\overline U^i_{\fw_\tau,\ge h}
 \qquad(1\le h<M)
\]
inductively so that, for each $2\le m\le M$, we have
\[
 \Ad^*(u_{m-1}\cdots u_1)\bar n_\tau^{i,*}
 \equiv Y^*
 \pmod{{}^{\delta^i}_{<-m}
       (\fg^i)^*(F)_{\fw_\tau,-\tau:(-\tau)+}}.
\]
Thus, we obtain the claim.
\end{proof}

\begin{proof}[Proof of Proposition~\ref{prop:left-comparison}]
According to Lemmas~\ref{lem:left-character-restriction} and
\ref{lem:comparison-normalizers}, the product
\[
 \bigl(G^i(F)_{\fw_\tau,0}\cap\overline U^i(F)\bigr)\widetilde K_-
\]
is a pro-$p$ subgroup normalizing $K$ and $K_-$ and fixing
$\rho_\tau\restriction_{K_-}$.
Let $\chi$ be an extension of $\rho_{\tau-\epsilon}$ to $K$.
According to Lemma~\ref{lem:left-character-restriction}, there exists
$u\in\widetilde K_-$ such that
\[
 {}^u\chi=\inf(\nu)\otimes\theta^{\ge i},
\]
where $\nu$ agrees with $\eta_\tau^i$ on
${}^{\delta^i}_{\le1}\fg^i(F)_{\fw_\tau,\tau:\tau+}$.
By Lemma~\ref{lem:opposite-principal-orbit}, there exists
$v\in G^i(F)_{\fw_\tau,0}\cap\overline U^i(F)$ such that
${}^v\nu=\eta_\tau^i\restriction_{G^i(F)_{\fw_\tau,\tau}}$.
The projection $q$ is $G^i(F)_{\fw_\tau,0}$-equivariant, and
$G^i(F)_{\fw_\tau,0}$ fixes $\theta^{\ge i}$ by
Lemma~\ref{lemma:G^iintertwinesphii}. Thus, we have
\[
 {}^{vu}\chi
 =\inf({}^v\nu)\otimes\theta^{\ge i}
 =\rho_\tau.
\]

All extensions of $\rho_{\tau-\epsilon}$ to $K$ therefore form one orbit under the 
pro-$p$ subgroup $\bigl(G^i(F)_{\fw_\tau,0}\cap\overline U^i(F)\bigr)\widetilde K_-$. 
By applying Proposition~\ref{prop:one-orbit-induction}
to $(K,K_-)$ with the identity projection, we obtain the desired isomorphism.
\end{proof}

\subsection{Comparison from \texorpdfstring{$\tau$}{tau}
 to \texorpdfstring{$\tau+\epsilon$}{tau+epsilon}}
\label{subsec:right-comparison}

Fix $0\le i<d$ and $r_{i-1}\le\tau<r_i$ with $\tau>0$.
We also include $i=d$ and $\tau=r_{d-1}$, taking
$\epsilon=\epsilon_0$ in this case.
We use the notation of Section~\ref{subsec:comparison-preliminaries}
with $\sigma=+$. In particular,
\[
 K=K_\tau,\quad K_+=K_{\tau+\epsilon}
 \qquad\text{and}\qquad
 \fw_{\tau+\epsilon}=\fw_\tau+\epsilon\delta^i.
\]
For $i=d$, the group $\widetilde K_+$ is trivial.
In this subsection, we prove the following.

\begin{proposition}\label{prop:right-comparison}
For sufficiently small $\epsilon>0$, there exists
$c\in\mathbb Z_{\ge0}$ such that
\[
 e_{\phi,I}\left(\ind_{K_+}^{G(F)}(\rho_{\tau+\epsilon})\right)
 \simeq
 \left(e_{\phi,I}\left(\ind_K^{G(F)}(\rho_\tau)\right)\right)^{\oplus p^c}.
\]
\end{proposition}

If $\tau=r_{i-1}$ with $1\le i\le d$, we have
\[
 \fw_{r_{i-1}}=\fw^{i-1}+r_{i-1}\delta^{i-1}
              =\fw^i+r_{i-1}\delta^i.
\]
We set
\[
 Y_{i-1}^*=X_{i-1}^*+n^{i-1,*}
 \in(\fg^i)^*(F)_{\fw_{r_{i-1}},-r_{i-1}}.
\]
By Assumption~\ref{cond:Whittaker-compatibility}, we have
\[
 Y_{i-1}^*\in n^{i,*}
 +{}^{\delta^i}_{\ge0}(\fg^i)^*(F)_{
       \fw_{r_{i-1}},-r_{i-1}}.
\]

\begin{lemma}\label{lem:right-character-restriction}
We have $\rho_\tau\restriction_{K_+}=\rho_{\tau+\epsilon}$.
\end{lemma}
\begin{proof}
If $\tau>r_{i-1}$, then $i<d$ and
\eqref{eq:definition-nbar-character} implies that
\[
 \eta_\tau^i\restriction_{K_+}
 =\eta_{\tau+\epsilon}^i\restriction_{K_+}.
\]
Moreover, according to Lemma~\ref{lemma:G^iintertwinesphii}, the
restrictions of $\widehat\phi_{h,\fw_\tau}$ and
$\widehat\phi_{h,\fw_{\tau+\epsilon}}$ agree for $i\le h<d$.
Thus, we obtain the claim.

Suppose that $\tau=r_{i-1}$ with $1\le i\le d$.
By Lemma~\ref{lem:comparison-quotients} and the integrality of the
$\delta^i$-weights on $\fg^i$, we have
\[
 K_+\cap G^i(F)
 =\bigl(G^i(F)_{\fw_\tau,\tau}\cap U^i(F)\bigr)
      G^i(F)_{\fw_\tau,\tau+}.
\]
On $G^i(F)_{\fw_\tau,\tau}$, the character
$\eta_\tau^{i-1}\widehat\phi_{i-1,\fw_\tau}$ is represented by $Y_{i-1}^*$.
Since $Y_{i-1}^*\in n^{i,*}
 +{}^{\delta^i}_{\ge0}(\fg^i)^*(F)_{
       \fw_{r_{i-1}},-r_{i-1}}$, and $\eta_{\tau+\epsilon}^i$ is represented by $n^{i,*}$, we obtain that
\[
 \bigl(\eta_\tau^{i-1}\widehat\phi_{i-1,\fw_\tau}\bigr)
       \restriction_{K_+\cap G^i(F)}
 =\eta_{\tau+\epsilon}^i\restriction_{K_+\cap G^i(F)}.
\]
On the other factors of $K_{+}$, whose depths exceed $\tau$, all three
functionals $n^{i-1,*},X_{i-1}^*,n^{i,*}$ induce the trivial character.
For $i\le h<d$, Lemma~\ref{lemma:G^iintertwinesphii} identifies the
restrictions of $\widehat\phi_{h,\fw_\tau}$ and
$\widehat\phi_{h,\fw_{\tau+\epsilon}}$.
Thus, we conclude that $\rho_\tau\restriction_{K_+}=\rho_{\tau+\epsilon}$.
\end{proof}

\begin{corollary}\label{cor:right-tail-normal-form}
Every character $\chi$ of $K$ extending $\rho_{\tau+\epsilon}$ is
$\widetilde K_+$-conjugate to
\begin{equation}\label{eq:right-tail-form}
 \inf(\nu)\otimes\prod_{h=i}^{d-1}
       \widehat\phi_{h,\fw_\tau}\restriction_K,
\end{equation}
where $\nu$ is a character of $\fg^i(F)_{\fw_\tau,\tau:\tau+}$ satisfying
\[
 \nu\restriction_{{}^{\delta^i}_{\ge1}\fg^i(F)_{\fw_\tau,\tau:\tau+}}
 =\eta_\tau^i\restriction_{{}^{\delta^i}_{\ge1}\fg^i(F)_{\fw_\tau,\tau:\tau+}}.
\]
Equivalently, it agrees with $\psi^i$ on
$G^i(F)_{\fw_\tau,\tau}\cap U^i(F)$ under the Moy--Prasad isomorphism.
\end{corollary}
\begin{proof}
Lemma~\ref{lem:right-character-restriction} verifies the hypothesis of
Proposition~\ref{prop:comparison-tail-normal-form}, which implies
\eqref{eq:right-tail-form} and
\[
 \inf(\nu)\restriction_{K_+}
 =\bigl(\rho_{\tau+\epsilon}(\theta^{\ge i})^{-1}\bigr)
       \restriction_{K_+}
 =\eta_\tau^i\restriction_{K_+}.
\]
Here, the last equality follows from \eqref{eq:definition-nbar-character}
and Lemma~\ref{lemma:G^iintertwinesphii}.
By Lemma~\ref{lem:comparison-quotients}, we have
$q(K_+)={}^{\delta^i}_{\ge1}\fg^i(F)_{\fw_\tau,\tau:\tau+}$.
Since $\delta^i$-weights on $\fg^i$ are integers, we have
\[
{}^{\delta^i}_{\ge1}\fg^i(F)_{\fw_\tau,\tau:\tau+} = {}^{\delta^i}_{> 0}\fg^i(F)_{\fw_\tau,\tau:\tau+}.
\]
Thus, we obtain the last assertions.
\end{proof}

\begin{remark}
At $\tau=r_{i-1}$, this corollary does not require
Whittaker quadruples for $G^0,\ldots,G^{i-1}$.
It suffices to choose a Whittaker quadruple for $G^i$
and put $\fw_\tau=\fw^i+\tau\delta^i$.
The proof of Proposition~\ref{prop:comparison-tail-normal-form} with $\sigma=+$ applies with $\rho_\tau$ replaced by $\eta_\tau^i\restriction_K\otimes\theta^{\ge i}$, which extends $\rho_{\tau+\epsilon}$.
\end{remark}

For the next three lemmas and the descent calculation that follows,
we assume $\tau=r_{i-1}$ with $1\le i\le d$.
The following lemma does not require $G^{i-1}$ to be quasi-split
or equipped with a Whittaker quadruple.

\begin{lemma}\label{lem:boundary-pure-stratum}
Let $\chi$ have the form \eqref{eq:right-tail-form}, with its
character $\nu$ represented by $Y^*$.
If $e_{\phi,I}\left(\ind_K^{G(F)}(\chi)\right)\ne0$, then, for some
$y\in\cB(G^{i-1},F)$ and $g\in G^i(F)$, we have
\begin{equation}\label{eq:boundary-strata-meet}
 \bigl(Y^*+(\fg^i)^*(F)_{\fw_{r_{i-1}},(-r_{i-1})+}\bigr)
 \cap\Ad^*(g)\bigl(X_{i-1}^*+(\fg^i)^*(F)_{y,(-r_{i-1})+}\bigr)
 \ne\emptyset.
\end{equation}
\end{lemma}
\begin{proof}
According to Corollary~\ref{cor:comparison-core-detection}, there exists $\lambda\in\mathcal L$ such that
\[
 \Hom_{G^i(F)}\left(
 \ind_{G^i(F)_{y_{\lambda},0+}}^{G^i(F)}(\sigma_{y_{\lambda}}^i),
 \ind_{G^i(F)_{\fw_{r_{i-1}},r_{i-1}}}^{G^i(F)}(\nu)
 \right)\ne0.
\]
By Frobenius reciprocity and Mackey decomposition, there exists $g\in G^i(F)$ such that 
\[
\Hom_{G^i(F)_{\fw_{r_{i-1}},r_{i-1}}\cap{}^gG^i(F)_{y_{\lambda},0+}}({}^g\sigma_{y_{\lambda}}^i, \nu) \neq \{0\}.
\]
In particular, we have 
\[
\Hom_{G^i(F)_{\fw_{r_{i-1}},r_{i-1}}\cap{}^gG^i(F)_{y_{\lambda},r_{i-1}}}({}^g\sigma_{y_{\lambda}}^i, \nu) \neq \{0\}.
\]
By Lemma~\ref{lem:DF-truncated-generators}, the first
representation in the last Hom space acts through the
character represented by $\Ad^*(g)X_{i-1}^*$.
Since $\nu$ is represented by $Y^*$,
Lemma~\ref{lemma:basechangeofnontrivialcharacter} implies that
these characters agree on the indicated intersection.
Thus, the claim follows from
\cite[Lemma~2.5.5]{2026arXiv260212333D} with $y=y_\lambda$.
\end{proof}

We choose a finite, Galois, tame splitting
extension $E/F$ over which $\fw_{r_{i-1}}$ is hyperspecial and an element
$c\in E^\times$ of valuation $r_{i-1}$. Such an extension exists because
$r_{i-1}$ is a depth of the fixed tame generic element, $\fw^i$ is
absolutely special, and the absolute root values of $\delta^i$
are integral. We use the extension of the valuation of $F$ to $E$
without renormalizing it. A subscript $E$ on a functional denotes its $E$-linear extension. 
Put $x=\fw_{r_{i-1}}$ and $r=r_{i-1}$, for simplicity.
Let $\ff_E$ be the residue field of $E$ with a fixed embedding
$\ff_E\hookrightarrow \overline\ff$.
Let $\mathcal G_{x,E}$ be the split reductive $\cO_E$-model
of $G^i_E$ associated with the hyperspecial point $x$, and put
\[
 \mathsf H_{\ff_E}=\mathcal G_{x,E}\otimes_{\cO_E}\ff_E,
 \qquad
 \mathsf H=\mathsf H_{\ff_E}\otimes_{\ff_E}\overline\ff,
 \qquad
 \fh^*=\Lie^*(\mathsf H).
\]
Thus, reduction at $x$ identifies
\[
 (\fg^i)^*(E)_{x,0:0+}
 \simeq \Lie^*(\mathsf H_{\ff_E})(\ff_E).
\]
For $Y^*\in(\fg^i)^*(F)_{x,-r}$, write $\overline{Y^*}$
for its image in $(\fg^i)^*(F)_{x,-r:(-r)+}$.
Extension of scalars to $E$, followed by multiplication by $c$,
induces an $\ff$-linear injection
\[
\begin{aligned}
 \iota_{E,c}: (\fg^i)^*(F)_{x,-r:(-r)+}
 &\hookrightarrow (\fg^i)^*(E)_{x,0:0+}
 \simeq \Lie^*(\mathsf H_{\ff_E})(\ff_E)
 \hookrightarrow \fh^*(\overline \ff),\\
 \overline{Y^*}
 &\longmapsto
 cY_E^*+(\fg^i)^*(E)_{x,0+}.
\end{aligned}
\]
We identify $(\fg^i)^*(F)_{x,-r:(-r)+}$ with its
image under $\iota_{E,c}$.
Let $\Gamma=\Gal(E/F)$, acting semilinearly on
$\Lie^*(\mathsf H_{\ff_E})(\ff_E)$ through the $F$-structure of
$G^i$ and the $\Gamma$-fixed point $x$.
For $\gamma\in\Gamma$, put
\[
 a_\gamma=\overline{\gamma(c)/c}\in\ff_E^\times.
\]
Then for every
$\overline{Y^*}\in(\fg^i)^*(F)_{x,-r:(-r)+}$, we have
\[
 \gamma\bigl(\iota_{E,c}(\overline{Y^*})\bigr)
 =
 a_\gamma\iota_{E,c}(\overline{Y^*})
 \qquad(\gamma\in\Gamma).
\]

Let
\[
 \pi_{\mathsf H}:\fh^*
 \longrightarrow
 \fh^*/\!/\mathsf H
 =
 \operatorname{Spec}\bigl(\overline\ff[\fh^*]^{\mathsf H}\bigr)
\]
be the coadjoint quotient morphism.
We define
\[
 q_{x,r}:
 (\fg^i)^*(F)_{x,-r:(-r)+}
 \longrightarrow
 (\fh^*/\!/\mathsf H)(\overline\ff)
\]
by $q_{x,r}=\pi_{\mathsf H}\circ\iota_{E,c}$.

\begin{lemma}\label{lem:boundary-invariant-strata}
If $Y^*\in(\fg^i)^*(F)_{x, -r}$ satisfies
\eqref{eq:boundary-strata-meet}, then
$q_{x, r}(\overline{Y^*})=q_{x, r}(\overline{Y_{i-1}^*})$.
\end{lemma}
\begin{proof}
We apply the integral Chevalley restriction theorem and its
compatibility with reduction
\cite[Proposition~4.2.1 and Corollary~4.2.2]{Ric17},
using Lemma~\ref{lem:invariant-pairing} over $\cO_E$
to pass to the coadjoint representation.
The passage to the present reductive group uses the same
central-isogeny argument as in the proof of that lemma.
We thereby obtain homogeneous invariant polynomials in
\[
 \cO_E[\Lie^*(\mathcal G_{x,E})]^{\mathcal G_{x,E}}
\]
whose reductions modulo $\mathfrak p_E$, viewed over
$\overline\ff$ via $\ff_E\hookrightarrow\overline\ff$, generate
$\overline\ff[\fh^*]^{\mathsf H}$.
For each such polynomial $f$, we use the same notation for
its restriction to the generic fibre $\Lie^*(G^i_E)$.
We claim that for every $v\in\cB(G^i,E)$, $Z^*\in(\fg^i)^*(E)_{v,0} \subseteq (\fg^i)^{*}(E)$ and $Z^{\prime,*}\in(\fg^i)^*(E)_{v,0+} \subseteq (\fg^i)^{*}(E)$, we have
\begin{equation}\label{eq:boundary-invariant-estimate}
 f(Z^*)\in\cO_E,\qquad
 \text{and}
 \qquad
 f\left(Z^* + Z^{\prime,*}\right) \in f(Z^*) + \mathfrak p_E.
\end{equation}
To prove this, fix a split maximal torus
$\mathcal T\subset\mathcal G_{x,E}$, let $T$ be its generic
fibre, and write $\mathcal A_0=\cA(G^i,T,E)$.
By conjugating $v$, $Z^*$, and $Z^{\prime,*}$ and using
the invariance of $f$, we may assume that
$v\in\mathcal A_0$.

Choose an $\cO_E$-basis $e_1^*,\ldots,e_N^*$ of
$(\fg^i)^*(E)_{x,0}$ consisting of $T$-weight vectors,
and denote their weights by $\beta_1,\ldots,\beta_N$.
We write 
\[
 Z^*=\sum_{a=1}^N z_a e_a^*
 \in(\fg^i)^*(E)_{v,0}
 \qquad\text{and}\qquad
 Z^{\prime,*}=\sum_{a=1}^N z'_a e_a^*
 \in(\fg^i)^*(E)_{v,0+}.
\]
The conditions $Z^*\in(\fg^i)^*(E)_{v,0}$ and $Z^{\prime, *}\in(\fg^i)^*(E)_{v,0+}$ imply that
\[
 \operatorname{ord}(z_a)+\beta_a(v-x)\ge0
 \qquad\text{and}\qquad
 \operatorname{ord}(z'_a)+\beta_a(v-x)>0
 \qquad(1\le a\le N).
\]The $\cO_E$-basis $e_1^*,\ldots,e_N^*$ identifies
\[
 \cO_E[\Lie^*(\mathcal G_{x,E})]
 \simeq \cO_E[t_1,\ldots,t_N].
\]
Writing $f$ in these coordinates, we have
\[
 f
 =\sum_{\mathbf n\in\mathbb Z_{\ge0}^N}
   a_{\mathbf n}\prod_{a=1}^N t_a^{n_a},
 \qquad a_{\mathbf n}\in\cO_E,
\]
with only finitely many nonzero coefficients.
The $T$-invariance of $f$ implies that
\[
 a_{\mathbf n}\ne0
 \quad\Longrightarrow\quad
 \sum_{a=1}^N n_a\beta_a=0.
\]
Thus, for each $\mathbf n\in\mathbb Z_{\ge0}^N$
with $a_{\mathbf n}\ne0$, we obtain that
\[
 \operatorname{ord}\left(
   a_{\mathbf n}\prod_{a=1}^N z_a^{n_a}
 \right) \ge\sum_{a=1}^N n_a\operatorname{ord}(z_a) \ge-\sum_{a=1}^N n_a\beta_a(v-x)
 =0.
\]
Hence $f(Z^*)\in\cO_E$.
Moreover, every nonzero term in the expansion of
$f(Z^*+Z^{\prime,*})-f(Z^*)$ has the form
\[
 a_{\mathbf n}
 \prod_{a=1}^N
 \binom{n_a}{b_a}z_a^{n_a-b_a}(z'_a)^{b_a},
 \qquad
 0\le b_a\le n_a,\quad \sum_{a=1}^N b_a>0.
\]
We have
\[
\begin{aligned}
\mathrm{ord}\left(
\prod_{a = 1}^{N} z_a^{n_a-b_a}(z'_a)^{b_a}
\right)
 &=  \sum_{a=1}^N(n_a-b_a)\operatorname{ord}(z_a)
   +\sum_{a=1}^N b_a\operatorname{ord}(z'_a)\\
 &>
 -\sum_{a=1}^N(n_a-b_a)\beta_a(v-x)
 -\sum_{a=1}^N b_a\beta_a(v-x)\\
 &=
 -\sum_{a=1}^N n_a\beta_a(v-x)
 =0.
\end{aligned}
\]
The inequality is strict because at least one $b_a$ is positive.
Thus, every such term belongs to $\mathfrak p_E$, and
\[
 f(Z^*+Z^{\prime,*})-f(Z^*)\in\mathfrak p_E.
\]
This proves \eqref{eq:boundary-invariant-estimate}.

Now, suppose that $Y^*\in(\fg^i)^*(F)_{x,-r}$ satisfies
\[
 \bigl(Y^*+(\fg^i)^*(F)_{x,(-r)+}\bigr)
 \cap\Ad^*(g)\bigl(X_{i-1}^*+(\fg^i)^*(F)_{y,(-r)+}\bigr)
 \ne\emptyset
\]
for some $y\in\cB(G^{i-1},F)$ and $g\in G^i(F)$.
Choose an element $W^*$ in this intersection.
Applying \eqref{eq:boundary-invariant-estimate} at $x$ and $gy$
to
\[
 cY_E^*\in(\fg^i)^*(E)_{x,0}
 \qquad\text{and}\qquad
 \Ad^*(g)(cX_{i-1,E}^*)\in(\fg^i)^*(E)_{gy,0},
\]
respectively, we obtain
\[
 \overline{f(cY_E^*)}
 =\overline{f(cW_E^*)}
 =\overline{f(\Ad^*(g)(cX_{i-1,E}^*))}
 =\overline{f(cX_{i-1,E}^*)},
\]
where the last equality follows from the invariance of $f$.
Since $n^{i-1,*}$ is nilpotent in the centralizer $G^{i-1}$ of $X_{i-1}^*$ in $G^i$, a cocharacter
of $G^{i-1}$ contracts it while fixing $X_{i-1}^*$. Hence, we obtain that
$f(c(X_{i-1,E}^*+n_E^{i-1,*}))=f(cX_{i-1,E}^*)$.
Thus, the reductions of $cY_E^*$ and $cY_{i-1,E}^*$ have equal values under every
generating invariant polynomial, which implies the claim.
\end{proof}

We will combine Lemma~\ref{lem:boundary-invariant-strata} with the following consequence of the Kostant theorem.

\begin{lemma}\label{lem:Kostant-fibre-descent}
Let $\mathsf H$ be a split connected reductive group over an
algebraically closed field $\overline\ff$ of characteristic $p$,
with $p\nmid|W_{\mathrm{abs}}(\mathsf H)|$.
Fix an opposite Borel pair $(\mathsf B,\overline{\mathsf B})$,
put $\mathsf T=\mathsf B\cap\overline{\mathsf B}$, and let
$\mathsf U$ be the unipotent radical of $\mathsf B$.
Write $\mathfrak h=\Lie(\mathsf H)$ and
$\mathfrak h^*=\Lie^*(\mathsf H)$.
Let $\Phi=\Phi(\mathsf H,\mathsf T)$, and denote by
$\mathfrak h_\alpha$ the root space corresponding to
$\alpha\in\Phi$.
We take
\[
 \Phi^+=\{\alpha\in\Phi\mid
                 \mathfrak h_\alpha\subseteq\Lie(\mathsf U)\}
\]
as the set of positive roots, and let $\Delta\subseteq\Phi^+$
be the corresponding set of simple roots.
Let $n^*\in\mathfrak h^*(\overline\ff)$ be a regular nilpotent
functional whose restriction to $\mathfrak h_\alpha$ is nonzero
for every $\alpha\in\Delta$, and which vanishes on
$\Lie(\mathsf T)$ and on $\mathfrak h_\alpha$ for every
$\alpha\in\Phi\smallsetminus\Delta$.
If $Y_{1}^*,Y_{2}^*\in n^*+\operatorname{ann}(\Lie\mathsf U)$ have the same image in
$\mathfrak h^*/\!/\mathsf H$, there is a unique
$u\in\mathsf U(\overline\ff)$ such that
\[
 \Ad^*(u)Y_{1}^*=Y_{2}^*.
\]
\end{lemma}
\begin{proof}
The assumption on $p$ implies (C1)--(C3) of \cite[\S2.2]{Ric17}.
By Lemma~\ref{lem:invariant-pairing}, we may identify the
adjoint and coadjoint representations of $\mathsf H$.
By \cite[Proposition~3.2.1 and Theorem~3.2.2]{Ric17}, there is a
Kostant section $\mathcal S \subseteq \fh^*$ such that
\[
 \mathsf U\times\mathcal S\isoarrow n^*+\operatorname{ann}(\Lie\mathsf U),\qquad
 \mathcal S\isoarrow\mathfrak h^*/\!/\mathsf H.
\]
Here, the first isomorphism is given by
\[
 \mathsf U\times\mathcal S\isoarrow n^*+\operatorname{ann}(\Lie\mathsf U),
 \qquad (u,S^*)\longmapsto\Ad^*(u)S^*,
\]
and the second isomorphism is given by the restriction of $\pi_{\mathsf H}$.
Thus, each fibre of the map $\pi_{\mathsf H} \restriction_{n^*+\operatorname{ann}(\Lie\mathsf U)}$ is identified with $\mathsf U\times\{S^*\}$ for a unique
$S^*\in\mathcal S$.
Since the $\mathsf U$-action on $n^*+\operatorname{ann}(\Lie\mathsf U)$ corresponds to left multiplication
on $\mathsf U\times\mathcal S$, it is free and transitive on each fibre.
\end{proof}

We apply Lemma~\ref{lem:Kostant-fibre-descent} to the group
$\mathsf H$ defined above.
Let $\mathsf B_{\ff_E}$ and $\overline{\mathsf B}_{\ff_E}$
be the special fibres of the closures of $B^i_E$ and
$\overline B^i_E$ in $\mathcal G_{x,E}$, and let
$\mathsf U_{\ff_E}$ be the unipotent radical of
$\mathsf B_{\ff_E}$.
Write $\mathsf B$, $\overline{\mathsf B}$, and $\mathsf U$
for their base changes to $\overline\ff$.
The semilinear action of $\Gamma$ preserves
$\mathsf B_{\ff_E}$, $\overline{\mathsf B}_{\ff_E}$, and
$\mathsf U_{\ff_E}$, since $B^i$ and $\overline B^i$
are defined over $F$ and $x$ is $\Gamma$-fixed.
The functional $\overline{n^{i,*}}$ satisfies the hypothesis on
$n^*$ in Lemma~\ref{lem:Kostant-fibre-descent}, and
\[
 \overline{n^{i,*}}+{}^{\delta^i}_{\ge0}(\fg^i)^*(F)_{x,-r:(-r)+} \subseteq
\overline{n^{i,*}}+\operatorname{ann}(\Lie\mathsf U).
\]

Suppose that $\overline{Y^*},\overline{Y_{i-1}^*}\in \overline{n^{i,*}}+{}^{\delta^i}_{\ge0}(\fg^i)^*(F)_{x,-r:(-r)+}$
have the same image under $q_{x,r}$.
According to Lemma~\ref{lem:Kostant-fibre-descent}, there exists a unique
$u\in\mathsf U(\overline\ff)$ such that
\[
 \Ad^*(u)\overline{Y_{i-1}^*}=\overline{Y^*}.
\]
Let $\mathrm{Fr}_E$ be Frobenius of $\mathsf H_{\ff_E}$.
Since both functionals are $\ff_E$-rational and
$\mathrm{Fr}_E$ preserves $\mathsf U$, the element
$\mathrm{Fr}_E(u)$ satisfies the same conjugacy relation as $u$.
Hence, the uniqueness of $u$ implies that $\mathrm{Fr}_E(u)=u$.
Thus, $u\in\mathsf U_{\ff_E}(\ff_E)$.
For every $\gamma\in\Gamma$, we have
\[
 \gamma(\overline{Y^*})=a_\gamma\overline{Y^*},
 \qquad
 \gamma(\overline{Y_{i-1}^*})
 =a_\gamma\overline{Y_{i-1}^*}.
\]
Applying $\gamma$ to the equality $\Ad^*(u)\overline{Y_{i-1}^*}=\overline{Y^*}$, we obtain that
\[
 \Ad^*(\gamma(u))\overline{Y_{i-1}^*}=\overline{Y^*}.
\]
By the uniqueness of $u$, we conclude that $\gamma(u)=u$.
Applying \cite[Proposition~13.4]{Yu01} to the group
$U^i(E)\cap G^i(E)_{x,0+}$, we have
\[
 H^1\bigl(\Gamma,U^i(E)\cap G^i(E)_{x,0+}\bigr)=1.
\]
Hence, we obtain an isomorphism 
\[
 \frac{G^i(F)_{x,0}\cap U^i(F)}
           {G^i(F)_{x,0+}\cap U^i(F)} \simeq\mathsf U_{\ff_E}(\ff_E)^\Gamma.
\]
Consequently, there exists
$v\in G^i(F)_{x,0}\cap U^i(F)$ such that
\[
 \Ad^*(v)\overline{Y^*}
 =\overline{Y_{i-1}^*}.
\]

We now return to general $\tau$ and prove Proposition~\ref{prop:right-comparison}.
\begin{proof}[Proof of Proposition~\ref{prop:right-comparison}]
Let $\chi$ be a character of $K$ extending $\rho_{\tau+\epsilon}$,
and suppose that
\[
 e_{\phi,I}\left(\ind_K^{G(F)}(\chi)\right)\ne0.
\]
By Corollary~\ref{cor:right-tail-normal-form}, there exists
$u\in\widetilde K_+$ such that
\[
 {}^u\chi
 =
 \inf(\nu)\otimes
 \prod_{h=i}^{d-1}\widehat\phi_{h,\fw_\tau}\restriction_K,
\]
where $\nu$ is a character of
$G^i(F)_{\fw_\tau,\tau:\tau+} \simeq \fg^i(F)_{\fw_\tau,\tau:\tau+}$ such that 
\[
 \nu\restriction_{G^i(F)_{\fw_\tau,\tau}\cap U^i(F)}
 =
 \psi^i\restriction_{G^i(F)_{\fw_\tau,\tau}\cap U^i(F)}.
\]
Since conjugation does not change the compactly induced
representation, we also have
\[
 e_{\phi,I}\left(\ind_K^{G(F)}({}^u\chi)\right)\ne0.
\]

Suppose first that $\tau>r_{i-1}$, so $i<d$.
According to Corollary~\ref{cor:comparison-core-detection}, we have
\[
 \left(
 \ind_{G^i(F)_{\fw_\tau,\tau}}^{G^i(F)}(\nu)
 \right)^{\le r_{i-1}}\ne0.
\]
Since $r_{i-1}<\tau$, by Corollary~\ref{lem:Whittaker-lowdepth-vanishing}, there exists 
$v\in G^i(F)_{\fw_\tau,0}\cap U^i(F)$ such that
\[
 {}^v\nu
 =
 \eta_\tau^i\restriction_{G^i(F)_{\fw_\tau,\tau}}.
\]

At $\tau=r_{i-1}$, let $Y^*$ represent $\nu$.
By Corollary~\ref{cor:right-tail-normal-form}, we have
$\overline{Y^*}\in \overline{n^{i,*}}+{}^{\delta^i}_{\ge0}(\fg^i)^*(F)_{x,-r:(-r)+}$.
According to Lemmas~\ref{lem:boundary-pure-stratum} and
\ref{lem:boundary-invariant-strata} and the argument above, there exists $v\in G^i(F)_{\fw_\tau,0}\cap U^i(F)$ such that
\[
 \Ad^*(v)\overline{Y^*}=\overline{Y_{i-1}^*}.
\]
In particular, ${}^v\nu$ is the character represented by
$Y_{i-1}^{*} = X_{i-1}^*+n^{i-1,*}$.

In either case, the element $v$ normalizes $K$.
For $i\le h<d$, the group $G^i(F)_{\fw_\tau,0}$ fixes
$\widehat\phi_{h,\fw_\tau}\restriction_K$ by
Lemma~\ref{lemma:G^iintertwinesphii}.
Moreover, the projection $q$ defined above is
$G^i(F)_{\fw_\tau,0}$-equivariant, by the equivariance of the
Moy--Prasad isomorphism and $\operatorname{pr}_i$.
Hence, conjugation by $v$ commutes with inflation, and we obtain that
\[
 {}^{vu}\chi
 =
 \inf({}^v\nu)\otimes\theta^{\ge i}
 =\rho_\tau.
\]
By Lemmas~\ref{lem:comparison-normalizers} and
\ref{lem:right-character-restriction}, the product $\bigl(G^i(F)_{\fw_\tau,0}\cap U^i(F)\bigr)\widetilde K_+$
is a pro-$p$ subgroup normalizing $K$ and $K_+$ and fixing
$\rho_\tau\restriction_{K_+}$.
Now, we have shown that every extension $\chi$ of
$\rho_\tau\restriction_{K_+}$ with $e_{\phi,I}\left(\ind_K^{G(F)}(\chi)\right)\ne0$
is conjugate to $\rho_\tau$ under this product.
Thus, Proposition~\ref{prop:right-comparison} follows by applying
Proposition~\ref{prop:one-orbit-induction} to
$(K,K_+)$, the above pro-$p$ subgroup, and the projection $e_{\phi,I}$.
\end{proof}

\subsection{The final endpoint and the proof of the comparison}
\label{subsec:endpoint-comparisons}

In this subsection, we finish the proof of Theorem~\ref{thm:chain-p-equivalence}.
Recall that $t_{\mathrm{end}}=r_{d-1}+\epsilon_0$, for which
$\fw_{t_{\mathrm{end}}}=\fw^d+t_{\mathrm{end}}\delta^d$.
Since $\epsilon_0$ is sufficiently small, we have
\[
K_{t_{\mathrm{end}}} = G(F)_{\fw_{t_{\mathrm{end}}}, t_{\mathrm{end}}} = \bigl(G(F)_{\fw_{r_{d-1}},r_{d-1}}\cap U(F)\bigr) \cdot G(F)_{\fw_{r_{d-1}},r_{d-1}+} \subseteq U^{\DY}_{r_{d-1}}.
\]
We also note that 
\[
\rho_{t_{\mathrm{end}}}=\eta_{t_{\mathrm{end}}}^d = \psi^{\DY}_{r_{d-1}} \restriction_{K_{t_{\mathrm{end}}} }.
\]

The following proposition uses only the Whittaker quadruple for $G$.

\begin{proposition}\label{prop:final-positive-enlargement}
We have
\[
 \ind_{K_{t_{\mathrm{end}}}}^{G(F)}(\rho_{t_{\mathrm{end}}})
 \simeq
 \left(\ind_{U_{r_{d-1}}^{\DY}}^{G(F)}(\psi_{r_{d-1}}^{\DY})\right)^{\oplus[U^{\DY}_{r_{d-1}}:K_{t_{\mathrm{end}}}]}.
\]
In particular, we have 
\[
\ind_{K_{t_{\mathrm{end}}}}^{G(F)}(\rho_{t_{\mathrm{end}}}) \psimeq \ind_{U_{r_{d-1}}^{\DY}}^{G(F)}(\psi_{r_{d-1}}^{\DY}).
\]
\end{proposition}
\begin{proof}
For each positive integer $m$, we denote by $U_{\ge m}$ the subgroup of $U$ generated by the root subgroups of $\delta^d$-weight at least $m$.
For each $m$ and a real number $t$ with $0 \le t \le r_{d-1}$, we define an open subgroup $\mathcal{K}_{m, t}$ of $U^{\DY}_{r_{d-1}}$ as
\[
\mathcal{K}_{m, t} = \bigl(U_{\ge m}(F)\cap G(F)_{\fw_{r_{d-1}},t}\bigr) \cdot \bigl(U(F)\cap G(F)_{\fw_{r_{d-1}},t+}\bigr) \cdot G(F)_{\fw_{r_{d-1}}, r_{d-1}+}.
\]
We also set $\psi_{m, t} = \psi_{r_{d-1}}^{\DY} \restriction_{\mathcal{K}_{m, t}}$.
Choose an integer $M\ge1$ such that $U_{\ge M+1}=\{1\}$.
Then
\[
\begin{aligned}
 \mathcal K_{1,0}&=U^{\DY}_{r_{d-1}},\\
 \mathcal K_{1,r_{d-1}}&=K_{t_{\mathrm{end}}},\\
 \mathcal K_{M+1,t}
 &=\bigl(U(F)\cap G(F)_{\fw_{r_{d-1}},t+}\bigr)
       \cdot G(F)_{\fw_{r_{d-1}},r_{d-1}+}.
\end{aligned}
\]
Fix $0\le t<r_{d-1}$ and $1\le m\le M$.
By \cite[Lemma~3.12]{Sch24}, we have
\[
 \mathcal K_{m+1,t}\triangleleft\mathcal K_{m,t},
 \qquad
 \operatorname{mp}_{m, t} \colon \mathcal K_{m,t}/\mathcal K_{m+1,t}
 \isoarrow {}^{\delta^d}_m\fg(F)_{\fw_{r_{d-1}},t:t+}.
\]
We also write $\operatorname{mp}_{m, t}$ for its composition
with the quotient map from $\mathcal K_{m,t}$.
For $t=0$, we apply \cite[Lemma~3.12]{Sch24} at
$\fw_{r_{d-1}}+\epsilon'\delta^d$, shifting the depth
assigned to each root $\alpha$ by
$\epsilon'\langle\alpha,\delta^d\rangle$.
For sufficiently small $\epsilon'>0$, the resulting depth
functions are positive and define the same subgroups.

Put $\epsilon=r_{d-1}-t>0$.
By restricting the Moy--Prasad isomorphism of
\cite[Corollary~2.4]{Yu01} to the opposite Borel subgroup, we obtain a
surjective homomorphism
\[
 \operatorname{mp}_{\epsilon}:
 \overline B(F)\cap G(F)_{\fw_{r_{d-1}},\epsilon}
 \longrightarrow
 {}^{\delta^d}_{\le0}\fg(F)_{\fw_{r_{d-1}},\epsilon:\epsilon+}
\]
with kernel $\overline B(F)\cap G(F)_{\fw_{r_{d-1}},\epsilon+}$.
Define
\[
 N_{m,\epsilon}=\operatorname{mp}_{\epsilon}^{-1}\!\left(
 {}^{\delta^d}_{1-m}\fg(F)_{\fw_{r_{d-1}},\epsilon:\epsilon+}
 \right).
\]
Then $N_{m,\epsilon}$ is a compact pro-$p$ group, and
\[
 \frac{N_{m,\epsilon}}
 {\overline B(F)\cap G(F)_{\fw_{r_{d-1}},\epsilon+}}
 \simeq
 {}^{\delta^d}_{1-m}\fg(F)_{\fw_{r_{d-1}},\epsilon:\epsilon+}.
\]
Applying \cite[Propositions~1.2.3--1.2.4]{MR1653184} over a tame
splitting field, we obtain that
\[
\begin{aligned}
 [N_{m, \epsilon},\mathcal K_{m,t}]
 &\subseteq
 \bigl(U(F)\cap G(F)_{\fw_{r_{d-1}},r_{d-1}}\bigr)
       \cdot G(F)_{\fw_{r_{d-1}},r_{d-1}+}
 \subseteq\mathcal K_{m+1,t},\\
 [N_{m, \epsilon},\mathcal K_{m+1,t}]
 &\subseteq
 \bigl(U_{\ge2}(F)\cap G(F)_{\fw_{r_{d-1}},r_{d-1}}\bigr)
       \cdot G(F)_{\fw_{r_{d-1}},r_{d-1}+}
 \subseteq\ker\psi_{m+1,t}.
\end{aligned}
\]
Hence, $N_{m,\epsilon}$ normalizes
$\mathcal K_{m,t}$, $\mathcal K_{m+1,t}$, and $\psi_{m+1,t}$.

Let $u\in N_{m,\epsilon}$ and $k\in\mathcal K_{m,t}$.
Combining \cite[Propositions~1.2.3--1.2.4]{MR1653184} with the definition of $\psi$
in Section~\ref{subsec:moving-pairs} and the definition of
$\psi^{\DY}_{r_{d-1}}$ in Section~\ref{sec:depth-GG},
we obtain that for every extension $\xi$ of $\psi_{m+1,t}$
to $\mathcal K_{m,t}$, 
\[
 \frac{({}^{u}\xi)(k)}{\xi(k)}
 =\psi_{m+1,t}(u^{-1}kuk^{-1})
 =\Psi\bigl(
 -\langle n^{d,*},
 [\operatorname{mp}_{\epsilon}(u),\operatorname{mp}_{m, t}(k)]
 \rangle\bigr).
\]
By \eqref{eq:principal-lattice-shifted}, applied at
$\fw_{r_{d-1}}$, the map
\[
 {}^{\delta^d}_{1-m}\fg(F)_{\fw_{r_{d-1}},\epsilon:\epsilon+}
 \xrightarrow{\ Z\mapsto\ad^*(Z)n^{d,*}\ }
 {}^{\delta^d}_{-m}\fg^*(F)_{\fw_{r_{d-1}},-t:(-t)+}
\]
is surjective.
Thus, all extensions of $\psi_{m+1,t}$ are $N_{m,\epsilon}$-conjugate to $\psi_{m,t}$.
We now obtain from Proposition~\ref{prop:one-orbit-induction},
applied with the identity projection, that
\[
 \ind_{\mathcal K_{m+1,t}}^{G(F)}(\psi_{m+1,t})
 \simeq
 \left(\ind_{\mathcal K_{m,t}}^{G(F)}(\psi_{m,t})\right)^{\oplus[\mathcal K_{m,t}:\mathcal K_{m+1,t}]}.
\]
Let $r_{d-1}=t_0>t_1>\cdots>t_q=0$ be the jumps of
$t\mapsto U(F)\cap G(F)_{\fw_{r_{d-1}},t}$ in
$(0,r_{d-1})$, together with the two endpoints.
For $1\le j\le q$, we have
\[
 U(F)\cap G(F)_{\fw_{r_{d-1}},t_j+}
 =
 U(F)\cap G(F)_{\fw_{r_{d-1}},t_{j-1}},
\]
and hence
$\mathcal K_{M+1,t_j}=\mathcal K_{1,t_{j-1}}$.
Since all the characters are restrictions of
$\psi^{\DY}_{r_{d-1}}$, by applying the above isomorphisms
with $t=t_j$ and $m=M,M-1,\ldots,1$, we obtain that
\[
 \ind_{\mathcal K_{1,t_{j-1}}}^{G(F)}(\psi_{1,t_{j-1}})
 \simeq
 \left(
 \ind_{\mathcal K_{1,t_j}}^{G(F)}(\psi_{1,t_j})
 \right)^{\oplus[\mathcal K_{1,t_j}:\mathcal K_{1,t_{j-1}}]}.
\]
Composing these isomorphisms for $j=1,\ldots,q$ joins
$\mathcal K_{1,t_0}=K_{t_{\mathrm{end}}}$ to
$\mathcal K_{1,t_q}=U^{\DY}_{r_{d-1}}$.
The indices multiply to
$[U^{\DY}_{r_{d-1}}:K_{t_{\mathrm{end}}}]$,
which is a power of $p$.
This proves both assertions.
\end{proof}

\begin{proof}[Proof of Theorem~\ref{thm:chain-p-equivalence}]
Consider the finite set of comparison parameters defined in
Section~\ref{subsec:moving-pairs}.
We obtain the comparisons
from $\tau-\epsilon$ to $\tau$ for $r_{i-1}<\tau\le r_i$ by Proposition~\ref{prop:left-comparison}.
We also obtain the comparisons from
$\tau$ to $\tau+\epsilon$ for $r_{i-1}\le\tau<r_i$ with $\tau>0$,
as well as the last comparison from $r_{d-1}$ to $t_{\mathrm{end}}$ by Proposition~\ref{prop:right-comparison}.
The pairs are constant between successive comparison parameters and
on $(r_{d-1},t_{\mathrm{end}}]$. 
Hence, the representations $e_{\phi,I}\left(
\ind_{K_{t}}^{G(F)}(\rho_{t})
\right)$ are $p^{\infty}$-equivalent for all $t \in (0,t_{\mathrm{end}}]$.
Thus, we obtain from Lemma~\ref{lem:first-positive-endpoint} and Proposition~\ref{prop:final-positive-enlargement} that
\[
\begin{aligned}
 I_{\mathcal W_\iota}\left((W_{\psi^0})^{\le 0}\right)
 &\psimeq e_{\phi,I}\left(\ind_{K_\epsilon}^{G(F)}(\rho_\epsilon)\right)\\
 &\psimeq e_{\phi,I}\left(
 \ind_{K_{t_{\mathrm{end}}}}^{G(F)}(\rho_{t_{\mathrm{end}}})\right)\\
 &\psimeq e_{\phi,I}\left(
 \ind_{U_{r_{d-1}}^{\DY}}^{G(F)}(\psi_{r_{d-1}}^{\DY})\right).
\end{aligned}
\]
By Lemma~\ref{lem:DF-truncated-generators}, the image of
$e_{\phi,I}$ has depth at most $r_{d-1}$.
Hence, Corollary~\ref{cor:depthfiltrationofGGrep} implies that
\[
 e_{\phi,I}\left(
 \ind_{U_{r_{d-1}}^{\DY}}^{G(F)}(\psi_{r_{d-1}}^{\DY})
 \right)
 \simeq e_{\phi,I}(W_\psi)^{\le r_{d-1}}=e_{\phi,I}(W_\psi).
\]
Thus, we conclude that 
\[
I_{\mathcal W_\iota}\left((W_{\psi^0})^{\le 0}\right) \psimeq e_{\phi,I}(W_\psi).
\qedhere
\]
\end{proof}

\begin{remark}
The endomorphism algebras of the two representations in
Theorem~\ref{thm:chain-p-equivalence} are commutative by
the level decomposition and
\cite[Theorem~5.17]{DHKM24banal}.
By the rank comparison in the proof of
Proposition~\ref{prop:cancel-p-power} in
Appendix~\ref{sec:cancellation},
the two exponents in their $p^\infty$-equivalence are equal.
\end{remark}

\subsection{Existence and uniqueness of compatible Whittaker data}
\label{subsec:compatible-Whittaker-data}

In this subsection, we return to the Dat--Fintzen data of
Section~\ref{subsec:DF-functor}, retaining
Assumption~\ref{hyp:P} and the assumptions on the coefficient
ring $R$.
We do not assume that the groups $G^i$ for $i<d$ are
quasi-split, and we do not impose
Assumption~\ref{cond:Whittaker-compatibility}.
The Whittaker data and adapted points for these groups
will be chosen below.
We assume that $G$ is quasi-split and fix a Whittaker datum
$(U,\psi)$ for $G$.
We put
\[
 X^*=\sum_{i=0}^{d-1}X_i^*.
\]
Let $(n^*,S,\fw,\delta)$ be a Whittaker quadruple representing
$(U,\psi)$.

\begin{proposition}
\label{prop:compatible-Whittaker-data}
Suppose that $e_{\phi,I}(W_\psi)\ne0$.
Then every $G^i$ is quasi-split.
Moreover, after replacing $(U,\psi)$ by a $G(F)$-conjugate,
one can choose Whittaker quadruples
\[
 (n^{i,*},S^i,\fw^i,\delta^i)
 \qquad(0\le i\le d)
\]
such that the quadruple for $G$ represents $(U,\psi)$
and the two displayed conditions in
Assumption~\ref{cond:Whittaker-compatibility} hold.
The $G^0(F)$-conjugacy class of the resulting Whittaker
datum $(U^0,\psi^0)$ for $G^0$ is independent of these choices.
\end{proposition}

\begin{proof}
By the twisting argument in
Section~\ref{subsec:moving-pairs}, we may assume that
$\phi_d=1$.
This does not change the groups $G^i$, the elements $X_i^*$,
or the condition $e_{\phi,I}(W_\psi)\ne0$.
The case $d=0$ is trivial, so we assume $d\ge1$.

Choose a Whittaker quadruple
$(n^{d,*},S^d,\fw^d,\delta^d)$ representing $(U,\psi)$.
We construct the remaining quadruples in the order
$i=d-1,d-2,\ldots,0$.
At each stage, we define $(K_t,\rho_t)$ as in
Section~\ref{subsec:moving-pairs}
on the intervals for which the required Whittaker
quadruples have already been chosen.
By Lemma~\ref{lem:DF-truncated-generators}, the image of
$e_{\phi,I}$ has depth at most $r_{d-1}$.
Thus, we obtain from Corollary~\ref{cor:depthfiltrationofGGrep} that
\[
 e_{\phi,I}\left(
   \ind_{U^{\DY}_{r_{d-1}}}^{G(F)}
     (\psi^{\DY}_{r_{d-1}})
 \right)
 \simeq e_{\phi,I}(W_\psi)\ne0.
\]
According to Proposition~\ref{prop:final-positive-enlargement}, we also have
\[
 e_{\phi,I}\left(
   \ind_{K_{r_{d-1}+\epsilon}}^{G(F)}
     (\rho_{r_{d-1}+\epsilon})
 \right)\ne0
\]
for sufficiently small $\epsilon>0$.

Suppose now that $1\le i\le d$, that the quadruples for
$G^i,\ldots,G^d$ have been chosen with the required
compatibilities, and that
\[
 e_{\phi,I}\left(
   \ind_{K_{r_{i-1}+\epsilon}}^{G(F)}
     (\rho_{r_{i-1}+\epsilon})
 \right)\ne0.
\]
Put
\[
 \tau=r_{i-1},
 \qquad
 x=\fw^i+\tau\delta^i,
\]
and define
\[
 K=
 G^i(F)_{x,\tau}
 \prod_{j=i+1}^{d}G^j(F)_{x,(r_{j-1}+\tau)/2},
 \qquad
 K_+=K_{\tau+\epsilon}.
\]
The character
\[
 \eta_\tau^i\restriction_K\otimes
 \prod_{h=i}^{d-1}\widehat\phi_{h,x}\restriction_K
\]
extends $\rho_{\tau+\epsilon}$ from $K_+$ to $K$.
Since $K/K_+$ is a finite abelian $p$-group, by transitivity
of compact induction and the character decomposition of
$\ind_{K_+}^{K}(\rho_{\tau+\epsilon})$, there exists an extension
$\chi$ of $\rho_{\tau+\epsilon}$ to $K$ such that
\[
 e_{\phi,I}\left(\ind_K^{G(F)}(\chi)\right)\ne0.
\]
By Corollary~\ref{cor:right-tail-normal-form}, after conjugating $\chi$ by an element of
$\widetilde K_+$, we may assume that
\[
 \chi=
 \inf(\nu)\otimes
 \prod_{h=i}^{d-1}\widehat\phi_{h,x}\restriction_K,
\]
where $\nu$ is a character of $\fg^i(F)_{x,\tau:\tau+}$ represented by an element
\[
 Y^*\in
 n^{i,*}
 +{}^{\delta^i}_{\ge0}(\fg^i)^*(F)_{x,-\tau},
\]
and $\inf(\nu)$ denotes the inflation of $\nu$ to $K$ via the projection
$K\to\fg^i(F)_{x,\tau:\tau+}$ as in
Section~\ref{subsec:comparison-preliminaries}.
According to Lemma~\ref{lem:boundary-pure-stratum}, there exist
$y\in\cB(G^{i-1},F)$ and $g\in G^i(F)$ such that
\[
 \bigl(
   Y^*+(\fg^i)^*(F)_{x,(-\tau)+}
 \bigr)
 \cap
 \Ad^*(g)\bigl(
   X_{i-1}^*+(\fg^i)^*(F)_{y,(-\tau)+}
 \bigr)
 \ne\emptyset.
\]
Thus, we obtain from Lemma~\ref{lem:Whittaker-good-stratum-descent} that $G^{i-1}$ is quasi-split and that after
a $G^i(F)$-conjugation of the quadruple for $G^i$, there
is a Whittaker quadruple
$(n^{i-1,*},S^{i-1},\fw^{i-1},\delta^{i-1})$ satisfying
\[
 \fw^{i-1}+\tau\delta^{i-1}
 =\fw^i+\tau\delta^i
\]
and
\[
 X_{i-1}^*+n^{i-1,*}
 \in
 n^{i,*}
 +{}^{\delta^i}_{\ge0}(\fg^i)^*(F)_{
       \fw^i+\tau\delta^i,-\tau}.
\]
We apply the same conjugation to all the quadruples
already chosen for $G^i,\ldots,G^d$ and continue to use
the same notation.
Since $G^i(F)$ fixes $X_h^*$ for $h\ge i$, the
compatibilities already established are preserved.
By the last assertion of Lemma~\ref{lem:Whittaker-good-stratum-descent} and the definition
of $\rho_\tau$, this conjugation also carries $(K,\chi)$
to $(K_\tau,\rho_\tau)$.
Thus, their compact inductions to $G(F)$ are isomorphic, and we have
\[
 e_{\phi,I}\left(
   \ind_{K_\tau}^{G(F)}(\rho_\tau)
 \right)\ne0.
\]
If $i>1$, we now use the quadruple for $G^{i-1}$ to
define $(K_t,\rho_t)$ on
$r_{i-2}<t\le r_{i-1}$.
Applying Proposition~\ref{prop:left-comparison}
and the noncritical case of
Proposition~\ref{prop:right-comparison}
successively on this interval, we obtain that
\[
 e_{\phi,I}\left(
   \ind_{K_{r_{i-2}+\epsilon}}^{G(F)}
     (\rho_{r_{i-2}+\epsilon})
 \right)\ne0
\]
for sufficiently small $\epsilon>0$.
This completes the induction and proves the existence of Whittaker quadruples.

We prove uniqueness.
By Lemma~\ref{lem:generic-chain-compatibility},
the resulting elements $X^*+n^{0,*}$ are $n^*$-generic.
The genericity of the elements $X_i^*$ and the strict inequalities
between their depths imply that $X^*$ is semisimple and
$Z_G(X^*)=G^0$.
By Lemma~\ref{lem:Kostant-rational-orbit}, any two resulting
pairs $(X^*,n^{0,*})$ are $G(F)$-conjugate.
Since their first components coincide, the conjugating
element belongs to $G^0(F)$.
Thus the resulting Whittaker data are $G^0(F)$-conjugate.
\end{proof}

\begin{corollary}
\label{cor:nonzero-GG-comparison}
Suppose that $e_{\phi,I}(W_\psi)\ne0$.
Then $G^0$ is quasi-split, and there is a unique
$G^0(F)$-conjugacy class of Whittaker data
$(U^0,\psi^0)$ for $G^0$ represented by a regular
nilpotent element $n^{0,*}$ such that
\[
 X^*+n^{0,*}\quad\text{is $n^*$-generic}.
\]
Choose compatible Whittaker quadruples representing
these data.
If $\mathcal W_\iota$ satisfies
Assumption~\ref{assumption:HW-initial-normalization}
with respect to these choices, then
\[
 I_{\mathcal W_\iota}\left((W_{\psi^0})^{\le0}\right)
 \psimeq e_{\phi,I}(W_\psi).
\]
\end{corollary}

\begin{proof}
The existence and uniqueness of the Whittaker datum
follow from
Proposition~\ref{prop:compatible-Whittaker-data}
and Lemma~\ref{lem:generic-chain-compatibility}.
The last claim follows from Theorem~\ref{thm:chain-p-equivalence}.
\end{proof}

We now determine for which $I$ the component
$e_{\phi,I}(W_\psi)$ is nonzero.
We keep $\phi$ fixed and allow $I$ to vary over all
$G(F)$-conjugacy classes of $F$-rational embeddings in
the geometric conjugacy class $I_\phi$ attached to $\phi$ in
\cite[Section~2.2.3]{2026arXiv260212333D}.
For each $I$, choose $\iota\in I$ and use $G^0$ and $X^*$
for the corresponding data.
The existence and uniqueness asserted in the following
proposition were expected in
\cite[4.3.1]{2026arXiv260212333D}.

\begin{proposition}
\label{prop:unique-Whittaker-component}
For a rational conjugacy class $I \subseteq I_{\phi}$, we have $e_{\phi,I}(W_\psi)\ne0$ if and only if
there is a regular nilpotent element
$n^{0,*}\in(\fg^0)^*(F)$ such that
$X^*+n^{0,*}$ is $n^*$-generic.
Thus, there is a unique rational conjugacy class $I \subseteq I_{\phi}$ such that $e_{\phi,I}(W_\psi)\ne0$.
\end{proposition}

\begin{proof}
Fix the cocycles in
\cite[Section~2.4.5]{2026arXiv260212333D}
independently of $\iota$.
For an $F$-rational embedding
$\iota'=\Ad(g)\circ\iota\in I_\phi$
with $g\in G(\overline F)$, conjugation by $g$ identifies
the abelianizations of the corresponding twisted Levi
subgroups over $F$.
By the construction of the characters $\phi_i$ in
\cite[Section~2.4.5]{2026arXiv260212333D},
they are pulled back from the same characters of
these abelianizations.
We choose the realizing elements $X_i^*$ for $\iota$
by pulling back functionals realizing the characters
of these abelianizations and use the same functionals
for $\iota'$.
Then the realizing elements for $\iota'$ are $\Ad^*(g)X_i^*$, and their sum is $\Ad^*(g)X^*$.
Consequently, the map
\[
 \Ad(g)\circ\iota\longmapsto\Ad^*(g)X^*
\]
is a $G$-equivariant isomorphism over $F$ from the
geometric conjugacy class of $\iota$ to the coadjoint
orbit of $X^*$.
Indeed, the stabilizers of $\iota$ and $X^*$ are both
$G_\iota$, so both orbits are isomorphic to $G/G_\iota$.
This isomorphism induces a bijection between the
rational conjugacy classes $I\subseteq I_\phi$ and the
$G(F)$-orbits in
\[
 \bigl(\Ad^*(G(\overline F))X^*\bigr)\cap\fg^*(F).
\]
If $e_{\phi,I}(W_\psi)\ne0$, 
there is a regular nilpotent element
$n^{0,*}\in(\fg^0)^*(F)$ such that
$X^*+n^{0,*}$ is $n^*$-generic by Corollary~\ref{cor:nonzero-GG-comparison}.
Conversely, suppose that such an element $n^{0,*}$ exists.
Then $G^0$ is quasi-split, and $n^{0,*}$ represents a
Whittaker datum $(U^0,\psi^0)$ for $G^0$.
By Lemma~\ref{lem:generic-chain-compatibility},
we may choose compatible Whittaker quadruples,
after replacing $(U,\psi)$ by a $G(F)$-conjugate if
necessary.
This does not change the isomorphism class of $W_\psi$.
Choose a Heisenberg--Weil coefficient system
$\mathcal W_\iota$ satisfying
Assumption~\ref{assumption:HW-initial-normalization}
with respect to these choices, which is possible by
\cite[Definition~3.6.8 and Corollary~3.7.11]{2026arXiv260212333D}.
According to Theorem~\ref{thm:chain-p-equivalence}, we have
\[
 I_{\mathcal W_\iota}\bigl((W_{\psi^0})^{\le0}\bigr)
 \psimeq e_{\phi,I}(W_\psi).
\]
By Corollary~\ref{cor:depthfiltrationofGGrep},
$(W_{\psi^0})^{\le0}$ is compactly induced from a
rank-one representation of a compact open subgroup.
In particular, $(W_{\psi^0})^{\le0} \neq 0$.
Since $I_{\mathcal W_\iota}$ is an equivalence, we obtain that $e_{\phi,I}(W_\psi)\ne0$.

By Lemma~\ref{lem:Kostant-rational-orbit}, exactly one
$G(F)$-orbit in the common geometric orbit of the
elements $X^*$ admits such a regular nilpotent element.
Thus, there exists a unique
rational conjugacy class $I$ for which there exists
a regular nilpotent element $n^{0,*}$ such that
$X^*+n^{0,*}$ is $n^*$-generic.
Now, the last claim follows from the first claim.
\end{proof}

\subsection{Preservation of genericity}
\label{subsec:genericity}

We retain Assumption~\ref{hyp:P}, the coefficient ring $R$,
and the Dat--Fintzen data $(\phi,I,\iota)$ from
Sections~\ref{subsec:DF-functor}
and~\ref{subsec:intertwining}.
We assume that $G$ is quasi-split and let
$\mathcal W_\iota$ be any Heisenberg--Weil coefficient system.
As in Section~\ref{subsec:compatible-Whittaker-data}, put $X^*=\sum_{i=0}^{d-1}X_i^*$.

Let $(U,\psi)$ be a Whittaker datum for $G$.
Following the convention of \cite[\S~6.1]{MR1981032},
we call a simple smooth $R[G(F)]$-module $\pi$
of $G(F)$ \emph{$\psi$-generic} if
\[
 \Hom_{R[G(F)]}(W_\psi,\pi)\ne0.
\]
Since $\pi$ is simple, it belongs to
$\Rep_R^{\le r}(G(F))$ for some $r\ge0$.
By Frobenius reciprocity,
Proposition~\ref{prop:depthlessthanrpartofcoinvariant},
and Corollary~\ref{cor:depthfiltrationofGGrep},
the above condition is equivalent to
$\pi_{(U(F),\psi)}\ne0$.
Hence, the definition is compatible with
\cite[Definition~5.1(3)]{DHKM24banal}.
When $R$ is a field, this is also equivalent to the
existence of a nonzero $(U(F),\psi)$-equivariant
$R$-linear form on $\pi$.
We use the same terminology for representations of $G^0(F)$.

\begin{proposition}
\label{prop:preservation-genericity}
Let $(U,\psi)$ and $(U^0,\psi^0)$ be Whittaker data for
$G$ and $G^0$, represented by regular nilpotent elements
$n^*$ and $n^{0,*}$, respectively.
Suppose that $X^*+n^{0,*}$ is $n^*$-generic.
Then, for every simple
$\pi^0\in\Rep_R^1(G^0(F))$, we have
\[
 I_{\mathcal W_\iota}(\pi^0)
 \text{ is }\psi\text{-generic}
 \quad\Longleftrightarrow\quad
 \pi^0\text{ is }\psi^0\text{-generic}.
\]
\end{proposition}

\begin{proof}
By Lemma~\ref{lem:generic-chain-compatibility},
we may choose Whittaker quadruples satisfying
Assumption~\ref{cond:Whittaker-compatibility} after replacing $(U,\psi)$ by a $G(F)$-conjugate.
This replacement does not change $\psi$-genericity.

We first reduce to the case where
Assumption~\ref{assumption:HW-initial-normalization}
holds for these choices.
By the discussion following
Assumption~\ref{assumption:HW-initial-normalization},
there is an invertible $R$-module $P$ such that
\[
 \mathcal W_{\iota,\fw^0_\epsilon}
 \restriction_{K^\dagger_{\iota,\fw^0_\epsilon}}
 \simeq
 \ind_{L_\epsilon}^{K^\dagger_{\iota,\fw^0_\epsilon}}
   (\nu_\epsilon)\otimes_R P,
\]
where $K^\dagger_{\iota,\fw^0_\epsilon}$ acts trivially on $P$.
Taking $L=P^\vee$ with trivial group action, we see that
$\mathcal W_\iota\otimes_R L$ satisfies
Assumption~\ref{assumption:HW-initial-normalization}.
Moreover, for $V^0 \in \Rep_R^1(G^0(F))$, we have
\[
 I_{\mathcal W_\iota\otimes_R L}(V^0)
 \simeq
 L\otimes_R I_{\mathcal W_\iota}(V^0)
\]
by \cite[(3.4.13)]{2026arXiv260212333D}.
For any smooth $R$-representation $V$ of $G(F)$, we have
\[
 (L\otimes_R V)_{(U(F),\psi)}
 \simeq
 L\otimes_R V_{(U(F),\psi)}.
\]
Since tensoring with the invertible module $L$ is an equivalence, we have $V_{(U(F),\psi)}  \neq 0$ if and only if $L\otimes_R V_{(U(F),\psi)} \neq 0$.
Hence, replacing $\mathcal W_\iota$ by
$\mathcal W_\iota\otimes_R L$ does not change the assertion.
Thus, we may assume Assumption~\ref{assumption:HW-initial-normalization}.

Put $\pi=I_{\mathcal W_\iota}(\pi^0)$.
By Theorem~\ref{thm:chain-p-equivalence}, we have
\[
 I_{\mathcal W_\iota}\bigl((W_{\psi^0})^{\le0}\bigr)
 \psimeq e_{\phi,I}(W_\psi).
\]
By applying $\Hom_{R[G(F)]}(-,\pi)$ to the corresponding
isomorphism between finite direct sums, we obtain that
\[
\Hom_{R[G(F)]}\left(
I_{\mathcal W_\iota}\bigl((W_{\psi^0})^{\le0}\bigr), \pi
\right) \neq 0
\quad
\Longleftrightarrow
\quad
\Hom_{R[G(F)]}\left(
e_{\phi,I}(W_\psi), \pi
\right) \neq 0.
\]
Consequently,
\[
\begin{aligned}
 \Hom_{R[G(F)]}(W_\psi,\pi)\ne0 &\Longleftrightarrow
 \Hom_{R[G(F)]}(e_{\phi,I}(W_\psi),\pi)\ne0\\
 &\Longleftrightarrow
 \Hom_{R[G(F)]}\left(
   I_{\mathcal W_\iota}\bigl((W_{\psi^0})^{\le0}\bigr),
   \pi
 \right)\ne0\\
 &\Longleftrightarrow
 \Hom_{R[G^0(F)]}\bigl((W_{\psi^0})^{\le0},\pi^0\bigr)\ne0\\
 &\Longleftrightarrow
 \Hom_{R[G^0(F)]}(W_{\psi^0},\pi^0)\ne0.
\end{aligned}
\]
Here, the first equivalence uses
$\pi\in\Rep_R^{\phi,I}(G(F))$, the third uses the
equivalence $I_{\mathcal W_\iota}$, and the last uses
$\pi^0\in\Rep_R^1(G^0(F))$.
Thus, we obtain the claim.
\end{proof}

For a simple smooth $R[G(F)]$-module $\pi$,
let $\operatorname{Wh}(\pi)$ denote the set of
$G(F)$-conjugacy classes of Whittaker data $(U,\psi)$
for which $\pi$ is $\psi$-generic.
We use the same notation for representations of $G^0(F)$,
taking this set to be empty if $G^0$ is not quasi-split.
We write $[(U,\psi)]$ and $[(U^0,\psi^0)]$ for the
corresponding conjugacy classes.

Let $I_{\mathcal W_\iota}^{-1}$ denote a quasi-inverse of
$I_{\mathcal W_\iota}$.
The following theorem describes all Whittaker data
for which a representation in
$\Rep_R^{\phi,I}(G(F))$ is generic.

\begin{theorem}
\label{thm:generic-Whittaker-data}
Let $\pi\in\Rep_R^{\phi,I}(G(F))$ be simple, and put $\pi^0=I_{\mathcal W_\iota}^{-1}(\pi)$.
Then we have
\[
 \operatorname{Wh}(\pi)
 =
 \bigsqcup_{
   [(U^0,\psi^0)]\in\operatorname{Wh}(\pi^0)
 }
 \left\{
   [(U,\psi)]
   \;\middle|\;
   X^*+n^{0,*}\text{ is }n^*\text{-generic}
 \right\},
\]
where $n^*$ and $n^{0,*}$ represent $(U,\psi)$ and
$(U^0,\psi^0)$, respectively.
The condition on the right-hand side is independent
of the representatives, and the union is disjoint.
\end{theorem}

\begin{proof}
The independence of representatives follows from the
definition of $n^*$-genericity and the equality
$Z_G(X^*)=G^0$.

Suppose that $\pi$ is $\psi$-generic.
Since $\pi$ belongs to $\Rep_R^{\phi,I}(G(F))$, we have
\[
 0\ne\Hom_{R[G(F)]}(W_\psi,\pi)
 \simeq
 \Hom_{R[G(F)]}(e_{\phi,I}(W_\psi),\pi).
\]
In particular, $e_{\phi,I}(W_\psi)\ne0$.
By Corollary~\ref{cor:nonzero-GG-comparison},
there is a unique $G^0(F)$-conjugacy class of
Whittaker data $(U^0,\psi^0)$ represented by $n^{0,*}$
such that $X^*+n^{0,*}$ is $n^*$-generic.
Proposition~\ref{prop:preservation-genericity}
implies that $\pi^0$ is $\psi^0$-generic.
Thus, $[(U,\psi)]$ belongs to the right-hand side.

Conversely, if $[(U,\psi)]$ belongs to the right-hand side,
Proposition~\ref{prop:preservation-genericity}
implies that $\pi$ is $\psi$-generic.
This proves the equality.
The uniqueness of the class $[(U^0,\psi^0)]$ established
above implies that the union is disjoint.
\end{proof}

\section{Preservation of Gelfand--Graev representations}\label{sec:main}

In this section, we combine the comparison of
Section~\ref{sec:Kos} with the cancellation criterion of
Proposition~\ref{prop:cancel-p-power} in
Appendix~\ref{sec:cancellation} to prove preservation of
Gelfand--Graev representations under $I_{\mathcal W_\iota}$
in the banal setting.
We retain the assumptions on $G$ from
Section~\ref{sec:Kos}.

\subsection{Review of \cite{DHKM24banal}}

We briefly recall the description of the Bernstein center
over banal integral coefficients in \cite{DHKM24banal}.
Let $H$ be either $G$ or $G^0$, and let
$(U_H,\psi_H)$ be a Whittaker datum for $H$.
We denote by $N_H$ the product of all primes that divide
the pro-order of at least one compact open subgroup of $H(F)$.
A prime $\ell$ is called banal for $H$ if $\ell\nmid N_H$.
Since every compact subgroup of $G^0(F)$ is contained in a
compact open subgroup of $G(F)$, we have $N_{G^0}\mid N_G$.
Thus, every prime banal for $G$ is also banal for $G^0$.
Throughout this subsection, we work over the coefficient ring
\[
 R=\overline{\mathbb Z}[1/N_H].
\]

Let $M$ be a Levi subgroup of $H$, and let $\sigma$ be an
irreducible supercuspidal $\overline{\mathbb Q}$-representation
of $M(F)$ with finite-order central character.
Write $\mathfrak s=[M,\sigma]_H$ for its inertial equivalence
class.
We write $\Rep_{\overline{\mathbb{Z}}[1/N_{H}]}^{\mathfrak s}(H(F))$ for the full subcategory of $\Rep_R(H(F))$ indexed by $\mathfrak s$ in \cite[Theorem~4.22]{DHKM24banal}.
By \cite[Theorem~4.22(1)]{DHKM24banal}, this direct factor
has a projective generator of finite type $P^{\mathfrak s}$.
Then the functor
$V\mapsto\Hom_{\overline{\mathbb Z}[1/N_H][H(F)]}(P^{\mathfrak s},V)$
is an equivalence with the category of right
$\End_{\overline{\mathbb Z}[1/N_H][H(F)]}(P^{\mathfrak s})$-modules, where the right action
is given by precomposition.
Write $W_{\psi_H}^{\mathfrak s}$ for the projection of
$\ind_{U_H(F)}^{H(F)}(\psi_H)$ to $\Rep_{\overline{\mathbb Z}[1/N_H]}^{\mathfrak{s}}(H(F))$.
Since each Bernstein block lies in a single level subcategory,
this representation is projective of finite type by
\cite[Corollary~5.12]{DHKM24banal}.
The endomorphism algebra $\End_{\overline{\mathbb Z}[1/N_H][H(F)]}(W_{\psi_H}^{\mathfrak s})$ is described as follows. 
We denote by $\mathfrak Z_{H,\overline{\mathbb Z}[1/N_H],\mathfrak s}$ the center of $\Rep_{\overline{\mathbb Z}[1/N_H]}^{\mathfrak s}(H(F))$.
Let $M(F)^\circ$ be the subgroup generated by the compact open
subgroups of $M(F)$.
Let $X_{M,\sigma}$ be the subgroup of $M(F)/M(F)^\circ$ on which every
unramified character $\chi$ satisfying
$\sigma\otimes\chi\simeq\sigma$ is trivial.
This is a free abelian group of finite type and of finite index in
$M(F)/M(F)^\circ$.
Let $W_{M,\sigma}$ be the stabilizer of the inertial class
$[M,\sigma]_M$ in $N_H(M)(F)/M(F)$.
Note that $W_{M,\sigma}$ is a subquotient of the absolute Weyl group of $H$.
\begin{lemma}
\label{lemma:descriptionofbernsteincenterbanalcase}
Suppose that $\mathfrak s$ is $\psi_H$-generic
in the sense of \cite[Definition~5.18]{DHKM24banal}.
Then we have isomorphisms
\[
\End_{\overline{\mathbb Z}[1/N_H][H(F)]}(W_{\psi_H}^{\mathfrak s}) \simeq 
 \mathfrak Z_{H,\overline{\mathbb Z}[1/N_H],\mathfrak s}
 \simeq \overline{\mathbb Z}[1/N_H][X_{M,\sigma}]^{W_{M,\sigma}},
\]
where $W_{M,\sigma}$ acts on the coordinate ring through its
conjugation action on the family of unramified twists of $\sigma$,
as in \cite[Theorem~4.11(4)]{DHKM24banal}.
\end{lemma}
\begin{proof}
The first isomorphism follows from
\cite[Theorem~5.21]{DHKM24banal}.
The second follows from
\cite[Lemma~4.18(4) and Theorem~4.22(2)]{DHKM24banal}.
\end{proof}

\subsection{Preservation of Gelfand--Graev representations over
$\overline{\mathbb Z}[1/N_{G^0}]$-algebras}

We now prove the main result of this paper.
Let $R$ be a nonzero commutative
$\overline{\mathbb Z}[1/N_{G^0}]$-algebra whose induced
$\mathbb Z[\mu_{4p^\infty},1/\sqrt p]$-algebra structure
agrees with the fixed one.
For instance, $R$ may be an algebraically closed field of
characteristic zero or of characteristic $\ell$ banal for $G^0$,
or $\overline{\mathbb Z}_{\ell}$ for such a prime $\ell$.
For the fixed data $(\phi,I,\iota)$, choose a Heisenberg--Weil
coefficient system
$\mathcal W_{\iota,\overline{\mathbb Z}[1/N_{G^0}]}$
over $\overline{\mathbb Z}[1/N_{G^0}]$
on the same subdivision as $\mathcal W_\iota$, using
\cite[Theorem~3.3.7]{2026arXiv260212333D}.

For an invertible $R$-module $L$ and a depth-zero character
$\chi:G^0(F)\to R^\times$, write $L_\chi$ for $L$ with the action
of $G^0(F)$ through $\chi$.
We use the same notation for the associated constant coefficient system.

\begin{theorem}
\label{thm:preservation-banal}
Suppose that $\mathcal W_\iota$ satisfies
Assumption~\ref{assumption:HW-initial-normalization}
and that the Whittaker data satisfy
Assumption~\ref{cond:Whittaker-compatibility}.
Then we have
\[
 I_{\mathcal W_\iota}\bigl((W_{\psi^0})^{\le0}\bigr)
 \simeq e_{\phi,I}(W_\psi).
\]
\end{theorem}
\begin{proof}
We first prove the assertion when $R=\overline{\mathbb Z}[1/N_{G^0}]$.
Since $\overline{\mathbb Z}[1/N_{G^0}]$ is a GCD domain, its Picard group is trivial.
Hence, Assumption~\ref{assumption:HW-initial-normalization}
holds for every Heisenberg--Weil coefficient system.

By the Bernstein decomposition \cite[Theorem~4.22]{DHKM24banal}, the category
$\Rep_{\overline{\mathbb Z}[1/N_{G^0}]}^1(G^0(F))$ decomposes as a product of full subcategories
$\Rep_{\overline{\mathbb Z}[1/N_{G^0}]}^{\mathfrak s}(G^0(F))$, indexed by the inertial equivalence classes $\mathfrak s$
whose Bernstein blocks are contained in
$\Rep_{\overline{\mathbb Z}[1/N_{G^0}]}^1(G^0(F))$.
Since $I_{\mathcal W_\iota}$ is an equivalence, it suffices to show that
for every such Bernstein block, the corresponding components
$W_{\psi^0}^{\mathfrak s}$ and $\widetilde W_{\psi}^{\mathfrak s}$ of
$(W_{\psi^0})^{\le0}$ and
$I_{\mathcal W_\iota}^{-1}(e_{\phi,I}(W_\psi))$, respectively, are isomorphic.
As recalled in the preceding subsection,
$W_{\psi^0}^{\mathfrak s}$ is projective of finite type.
According to Theorem~\ref{thm:chain-p-equivalence},
$I_{\mathcal W_\iota}((W_{\psi^0})^{\le0})$ and
$e_{\phi,I}(W_\psi)$ are $p^\infty$-equivalent.
Applying $I_{\mathcal W_\iota}^{-1}$ and taking Bernstein components,
we obtain that $W_{\psi^0}^{\mathfrak s}$ and
$\widetilde W_{\psi}^{\mathfrak s}$ are also $p^\infty$-equivalent.
In particular, $\widetilde W_{\psi}^{\mathfrak s}$ is projective of finite type, and
\[
 W_{\psi^0}^{\mathfrak s}\neq 0
 \quad\Longleftrightarrow\quad
 \widetilde W_{\psi}^{\mathfrak s}\neq 0.
\]
We may therefore assume that $W_{\psi^0}^{\mathfrak s}\neq0$.
Since $W_{\psi^0}^{\mathfrak s}$ is a direct summand of the
$R$-torsion-free representation $W_{\psi^0}$, we have
\[
 W_{\psi^0}^{\mathfrak s}\otimes_R\overline{\mathbb Q}\neq0.
\]
Thus, $\mathfrak s$ is $\psi^0$-generic
\cite[\S\S~4.2 and~4.5(1)]{MR1981032}.
Choose a representative $(M,\sigma)$ of $\mathfrak s$
such that $\sigma$ has finite-order central character.
Thus, we obtain from Lemma~\ref{lemma:descriptionofbernsteincenterbanalcase} that
\[
\End_{G^0(F)}\bigl(W_{\psi^0}^{\mathfrak s}\bigr) \simeq \mathfrak Z_{G^0,\overline{\mathbb Z}[1/N_{G^0}], \mathfrak{s}}
 \simeq
 \overline{\mathbb Z}[1/N_{G^0}][X_{M, \sigma}]^{W_{M,\sigma}},
\]
where $\mathfrak{s} = [M, \sigma]_{G^0}$.
By the level decomposition and
\cite[Section~3.2 and Theorem~5.17]{DHKM24banal}, the endomorphism algebra
$\End_{G(F)}(W_\psi)$
is commutative.
Hence, the endomorphism algebra of the direct summand
$e_{\phi,I}(W_\psi)$ of $W_\psi$ is also commutative.
Since $I_{\mathcal W_\iota}$ is an equivalence and
$\widetilde W_{\psi}^{\mathfrak s}$ is a direct summand of
$I_{\mathcal W_\iota}^{-1}(e_{\phi,I}(W_\psi))$,
the algebra
$\End_{G^0(F)}(\widetilde W_{\psi}^{\mathfrak s})$
is also commutative.

Since $W_{M,\sigma}$ is isomorphic to a subquotient of the
absolute Weyl group of $G^0$, hence of $G$, Assumption~\ref{hyp:P} implies
that $p\nmid\abs{W_{M,\sigma}}$.
Passing to the corresponding right
$\End_{G^0(F)}(P^{\mathfrak s})$-modules, we apply
Proposition~\ref{prop:cancel-p-power}, with the module
corresponding to $W_{\psi^0}^{\mathfrak s}$ as $P_1$, to obtain
\[
 W_{\psi^0}^{\mathfrak s}\simeq \widetilde W_\psi^{\mathfrak s},
\]
as desired.

We now consider the general case.
The scalar extension $\mathcal W_{\iota,\overline{\mathbb Z}[1/N_{G^0}]}\otimes_{\overline{\mathbb Z}[1/N_{G^0}]}R$
is a Heisenberg--Weil coefficient system over $R$ satisfying Assumption~\ref{assumption:HW-initial-normalization}.
Using Proposition~\ref{prop:DF-initial-GG} and compatibility of
compact induction and the central projections with scalar extension,
we obtain from the preceding isomorphism over
$\overline{\mathbb Z}[1/N_{G^0}]$ an isomorphism
\[
 I_{\mathcal W_{\iota,\overline{\mathbb Z}[1/N_{G^0}]}\otimes_{\overline{\mathbb Z}[1/N_{G^0}]}R}
 \bigl((W_{\psi^0})^{\le0}\bigr)
 \simeq e_{\phi,I}(W_\psi).
\]
Here, the representations and the central projection are taken over $R$.
We now compare $\mathcal W_{\iota,\overline{\mathbb Z}[1/N_{G^0}]}\otimes_{\overline{\mathbb Z}[1/N_{G^0}]}R$ with $\mathcal W_\iota$.
By \cite[Proposition~3.3.8]{2026arXiv260212333D},
there exist an invertible $R$-module $L$ and a
depth-zero character $\chi:G^0(F)\to R^\times$ such that
\[
 \mathcal W_\iota\simeq
 (\mathcal W_{\iota,\overline{\mathbb Z}[1/N_{G^0}]}\otimes_{\overline{\mathbb Z}[1/N_{G^0}]}R)
 \otimes_R L_\chi.
\]
As in \cite[Section~3.7.12]{2026arXiv260212333D}, the underlying
invertible $R$-module is
\[
 L\simeq
 \Hom_{R[K^\dagger_{\iota,\fw^0_\epsilon}]}
 \left(
   (\mathcal W_{\iota,\overline{\mathbb Z}[1/N_{G^0}]})_{\fw^0_\epsilon}
       \otimes_{\overline{\mathbb Z}[1/N_{G^0}]}R,
   \mathcal W_{\iota,\fw^0_\epsilon}
 \right)
 \simeq R.
\]
The last isomorphism follows from Assumption~\ref{assumption:HW-initial-normalization} for both
coefficient systems and \cite[Lemma~3.5.2]{2026arXiv260212333D}.
Since $\chi$ has depth zero, it is trivial on
$U^{0,\DY}_0=G^0(F)_{\fw^0_\epsilon,0+}$.
Thus, Corollary~\ref{cor:depthfiltrationofGGrep} and compatibility of
compact induction with character twists imply that
\[
 \chi\otimes_R(W_{\psi^0})^{\le0}
 \simeq (W_{\psi^0})^{\le0}.
\]
Combining these isomorphisms with
\cite[(3.4.13)]{2026arXiv260212333D}, we obtain that
\[
 I_{\mathcal W_\iota}\bigl((W_{\psi^0})^{\le0}\bigr)
 \simeq
 I_{\mathcal W_{\iota,\overline{\mathbb Z}[1/N_{G^0}]}\otimes_{\overline{\mathbb Z}[1/N_{G^0}]}R}
 \bigl(\chi\otimes_R(W_{\psi^0})^{\le0}\bigr)
\simeq e_{\phi,I}(W_\psi).
 \qedhere
\]
\end{proof}

\begin{remark}
Let $\ell$ be a banal prime for $G^0$ and $R$ be either $\overline{\mathbb Z}_\ell$ or $\overline{\mathbb F}_\ell$.
Then $R$ is a $\overline{\mathbb Z}[1/N_{G^0}]$-algebra with trivial Picard group.
Thus, the conclusion of Theorem~\ref{thm:preservation-banal}
holds for every Heisenberg--Weil coefficient system over
$R$, provided that the Whittaker data
satisfy Assumption~\ref{cond:Whittaker-compatibility}.
\end{remark}

\begin{remark}
In the proof above, the description of Bernstein centers over
$\overline{\mathbb Z}[1/N_{G^0}]$ verifies the condition on
Picard groups required for cancellation.
More generally, let $R$ be a coefficient ring as in
Section~\ref{sec:Kos}, and suppose that the assumptions of
Theorem~\ref{thm:chain-p-equivalence} hold.
Then the conclusion of Theorem~\ref{thm:preservation-banal}
holds whenever
\[
 \Pic\left(
   \End_{G^0(F)}\bigl((W_{\psi^0})^{\le0}\bigr)
 \right)[p^\infty]=0.
\]
Indeed, $(W_{\psi^0})^{\le0}$ is projective of finite type by
Corollary~\ref{cor:depthfiltrationofGGrep}, and so is the
$p^\infty$-equivalent representation
$I_{\mathcal W_\iota}^{-1}(e_{\phi,I}(W_\psi))$.
Their endomorphism algebras are commutative by the level
decomposition and \cite[Theorem~5.17]{DHKM24banal}.
Since $\Rep_R^1(G^0(F))$ has a projective generator of finite
type by \cite[Section~3.2]{DHKM24banal}, we may apply
Proposition~\ref{prop:cancel-p-power} to the corresponding modules.
\end{remark}

\section{Discussion of the equivalences in \cite{AFMO24,AFMO24b}}
\label{sec:AFMOsection}

In this section, we prove the preservation of Gelfand--Graev
representations under a suitably chosen equivalence arising
from the reduction to depth zero in \cite[Section~4.5]{AFMO24b}.
Let $G$ be a connected reductive group over $F$.
Throughout this section, all representations are smooth and
complex as in \cite[Section~4.5]{AFMO24b}.
We omit the coefficient subscript from the notation for
representation categories.

\subsection{Hecke algebras and functors}
\label{subsection:Heckealgebrasandequivarencesofcategories}

In this subsection, we describe the Hecke algebra functors
and their compatibility with restriction and compact induction.
The notation $\Mod$ refers to the category of right unital
modules over the indicated algebra.

Let $K$ be a compact open subgroup of $G(F)$, and let
$(\rho,V_\rho)$ be an irreducible smooth representation of $K$.
We denote by $\cH(G(F),(K,\rho))$ the Hecke algebra attached
to $(K,\rho)$, with the conventions of
\cite[Section~2.2]{AFMO24}.
For $\varphi\in\cH(G(F),(K,\rho))$, we write
$\supp(\varphi)$ for its support.

For an open subgroup $K'$ of $G(F)$ containing $K$ and
$V\in\Rep(K')$, we define the $(K,\rho)$-isotypic subspace
$V^{(K,\rho)}$ to be the sum of the $K$-subrepresentations
of $V$ isomorphic to $\rho$.
We denote by $\Rep^{(K,\rho)}(K')$ the full subcategory
of $\Rep(K')$ consisting of representations generated
by their $(K,\rho)$-isotypic subspaces as
$K'$-representations.

Following \cite[Section~4.6]{AFMO24}, we define a functor
\[
 \mathbf{M}_\rho\colon
 \Rep^{(K,\rho)}(G(F))
 \longrightarrow
 \Mod\cH(G(F),(K,\rho))
\]
as follows.
For $(\pi,V)\in\Rep^{(K,\rho)}(G(F))$, put
\[
 \mathbf{M}_\rho(\pi,V)
 =
 \Hom_{G(F)}\left(
   \ind_K^{G(F)}(V_\rho),V
 \right).
\]
The algebra isomorphism
\begin{equation}
\label{eqheckevsend}
 \cH(G(F),(K,\rho))
 \isoarrow
 \End_{G(F)}\left(
   \ind_K^{G(F)}(V_\rho)
 \right)
\end{equation}
from \cite[(2.2.3)]{AFMO24}, based on
\cite[Section~8.5]{Vig96}, gives
$\mathbf{M}_\rho(\pi,V)$ a right
$\cH(G(F),(K,\rho))$-module structure by precomposition.

Let $K'$ be a compact open subgroup of $G(F)$ containing $K$.
We define the unital subalgebra
$\cH(K',(K,\rho))$ of $\cH(G(F),(K,\rho))$ by
\[
 \cH(K',(K,\rho))
 =
 \left\{
   \varphi\in\cH(G(F),(K,\rho))
   \mid \supp(\varphi)\subseteq K'
 \right\}.
\]
By \cite[(2.2.6) and (2.2.7)]{AFMO24}, we have an algebra
isomorphism
\begin{equation}
\label{heckevsendforK'}
 \cH(K',(K,\rho))
 \isoarrow
 \End_{K'}\left(
   \ind_K^{K'}(V_\rho)
 \right),
\end{equation}
and the following diagram commutes:
\begin{equation}
\label{commutativediagramheckevsend}
\xymatrix@C=3.2em@R=3.2em{
\cH(K',(K,\rho))
    \ar@{^{(}->}[d]
    \ar[r]^-{\eqref{heckevsendforK'}}
    \ar@{}[dr]|\circlearrowleft
&
\End_{K'}\left(
    \ind_K^{K'}(V_\rho)
\right)
    \ar[d]^{\ind_{K'}^{G(F)}}
\\
\cH(G(F),(K,\rho))
    \ar[r]^-{\eqref{eqheckevsend}}
&
\End_{G(F)}\left(
    \ind_K^{G(F)}(V_\rho)
\right)
},
\end{equation}
where the right vertical map is induced by compact induction
using the transitivity isomorphism
\[
 \ind_{K'}^{G(F)}\left(
   \ind_K^{K'}(V_\rho)
 \right)
 \simeq
 \ind_K^{G(F)}(V_\rho).
\]

The same construction for $K'$ gives a functor
\[
 \mathbf{M}_{K',\rho}\colon
 \Rep^{(K,\rho)}(K')
 \longrightarrow
 \Mod\cH(K',(K,\rho)).
\]
For $(\pi,V)\in\Rep^{(K,\rho)}(G(F))$, let $V_{K'}$ denote
the $K'$-subrepresentation of $V$ generated by $V^{(K,\rho)}$,
and let $\pi_{K'}$ denote the induced action of $K'$ on $V_{K'}$.
This defines a functor
\[
 R_{K'}\colon
 \Rep^{(K,\rho)}(G(F))
 \longrightarrow
 \Rep^{(K,\rho)}(K')
\]
by $R_{K'}(\pi,V)=(\pi_{K'},V_{K'})$.
We also write
\[
 \res_{K'}\colon
 \Mod\cH(G(F),(K,\rho))
 \longrightarrow
 \Mod\cH(K',(K,\rho))
\]
for restriction of scalars along the inclusion
$\cH(K',(K,\rho))\subseteq\cH(G(F),(K,\rho))$.

\begin{proposition}
\label{prop:restrictionbyRK'commutative}
The following diagram commutes up to natural isomorphism:
\[
\xymatrix@R+3pc@C+4pc{
\Rep^{(K,\rho)}(G(F))
    \ar[d]_{R_{K'}}
    \ar[r]^-{\mathbf{M}_\rho}
    \ar@{}[dr]|\circlearrowleft
&
\Mod\cH(G(F),(K,\rho))
    \ar[d]^{\res_{K'}}
\\
\Rep^{(K,\rho)}(K')
    \ar[r]^-{\mathbf{M}_{K',\rho}}
&
\Mod\cH(K',(K,\rho))
}.
\]
If $\mathbf{M}_\rho$ and $\mathbf{M}_{K',\rho}$ are
equivalences, then the following diagram also commutes up to
natural isomorphism:
\[
\xymatrix@R+3pc@C+4pc{
\Rep^{(K,\rho)}(K')
    \ar[d]_{\ind_{K'}^{G(F)}}
    \ar[r]^-{\mathbf{M}_{K',\rho}}
    \ar@{}[dr]|\circlearrowleft
&
\Mod\cH(K',(K,\rho))
    \ar[d]^{-\otimes_{\cH(K',(K,\rho))}
                    \cH(G(F),(K,\rho))}
\\
\Rep^{(K,\rho)}(G(F))
    \ar[r]^-{\mathbf{M}_\rho}
&
\Mod\cH(G(F),(K,\rho))
}.
\]
\end{proposition}

\begin{proof}
For $(\pi,V)\in\Rep^{(K,\rho)}(G(F))$, Frobenius reciprocity
and the transitivity of compact induction imply natural
identifications
\begin{align*}
 \mathbf{M}_\rho(\pi,V)
 &=
 \Hom_{G(F)}\left(
   \ind_K^{G(F)}(V_\rho),V
 \right)\\
 &\simeq
 \Hom_{K'}\left(
   \ind_K^{K'}(V_\rho),V
 \right)\\
 &=
 \Hom_{K'}\left(
   \ind_K^{K'}(V_\rho),V_{K'}
 \right)\\
 &=
 \mathbf{M}_{K',\rho}(\pi_{K'},V_{K'}).
\end{align*}
Indeed, $\ind_K^{K'}(V_\rho)$ is generated by its
$(K,\rho)$-isotypic subspace, so every $K'$-equivariant map
from it to $V$ has image in $V_{K'}$.
By \eqref{commutativediagramheckevsend}, these identifications
respect the right $\cH(K',(K,\rho))$-actions given by
precomposition.
This proves the first assertion.

We prove the second claim.
Note that compact induction maps $\Rep^{(K,\rho)}(K')$ into
$\Rep^{(K,\rho)}(G(F))$, and every $K'$-equivariant map from an object of
$\Rep^{(K,\rho)}(K')$ to $V$ factors through $V_{K'}$.
Thus, Frobenius reciprocity shows that
$\ind_{K'}^{G(F)}$ is left adjoint to $R_{K'}$.
On the Hecke algebra side, the functor
\[
 -\otimes_{\cH(K',(K,\rho))}\cH(G(F),(K,\rho))
\]
is left adjoint to $\res_{K'}$.
If $\mathbf{M}_\rho$ and $\mathbf{M}_{K',\rho}$ are
equivalences, the second diagram therefore follows from
the first by the uniqueness of left adjoints.
\end{proof}

\subsection{Compatible Hecke algebra isomorphisms and
reduction to depth zero}
\label{subsection:canonicalheckealgebraisom}
\label{subsec:Reduction to depth-zero and its restriction to compact part}
\label{subsec:induction-compatible}

In this subsection, we assume that $p\ne2$.
We introduce the notion of $\fw$-compatible Hecke algebra isomorphisms
and describe the corresponding functors.
We first recall the setting of \cite[Section~4]{AFMO24b}.
Let
\[
 \Sigma=
 \bigl(
   (\overrightarrow{G},M^0),
   \overrightarrow{r},
   (x_0,\{\iota\}),
   (K_{M^0},\rho_{M^0}),
   \overrightarrow{\phi}
 \bigr)
\]
be a $G$-datum in the sense of
\cite[Definition~4.1.1]{AFMO24b}, with
\[
 \overrightarrow{G}
 =
 (G^0\subsetneq G^1\subsetneq\cdots\subsetneq G^d=G),
 \qquad d\ge1,
\]
such that
$K_{M^0}=M^0(F)_{x_0,0}$ or $M^0(F)_{x_0}$.
We use the building embeddings $\{\iota\}$ to regard
points of $\cB(M^0,F)$ as points of $\cB(G^i,F)$
for $0\le i\le d$.
Let $A_{M^0}$ denote the maximal split torus in the center
of $M^0$.
We write
\[
 \cA_{x_0}
 =
 x_0+\bigl(X_*(A_{M^0})\otimes_{\mathbb Z}\mathbb R\bigr)
 \subseteq\cB(M^0,F),
\]
as in \cite[Section~3.1]{AFMO24}.
Let $(K_{x_0},\rho_{x_0})$ be the pair attached to $\Sigma$
by the twisted Kim--Yu construction of
\cite[Section~4.1]{AFMO24b}, and let
$(K^0_{x_0},\rho^0_{x_0})$ be the associated depth-zero pair
for $G^0$.
By \cite[Section~4.5]{AFMO24b}, these are types for finite
products of Bernstein blocks of $G(F)$ and $G^0(F)$,
respectively.

Let $\fw\in\cA_{x_0}$.
We impose the following condition.

\begin{condition}
\label{conditioninclusionbetweenx0andw}
For every $0\le i\le d$, we have
\[
 G^i(F)_{\fw,\frac{r_{i-1}}2+}
 \subseteq
 G^i(F)_{x_0,\frac{r_{i-1}}2+}
 \subseteq
 G^i(F)_{x_0,\frac{r_{i-1}}2}
 \subseteq
 G^i(F)_{\fw,\frac{r_{i-1}}2}.
\]
Here we use the convention $r_{-1}=0$.
\end{condition}
In the application below, we will take $\fw$ to be an
absolutely special point adapted to a Whittaker datum for $G^0$.

For $x\in\cA_{x_0}$, put
\[
\begin{aligned}
 K^0_x
 &=
 K_{M^0}\cdot G^0(F)_{x,0},\\
 K_x
 &=
 K^0_x\prod_{i=1}^dG^i(F)_{x,\frac{r_{i-1}}2},\\
 K_{x,0+}
 &=
 G^0(F)_{x,0+}
 \prod_{i=1}^dG^i(F)_{x,\frac{r_{i-1}}2}.
\end{aligned}
\]
When the corresponding Dat--Fintzen data of
Section~\ref{subsec:DF-functor} are defined, we have
$K_{x,0+}=K^\dagger_{\iota,x}$ and
$K_x=K^0_x\cdot K^\dagger_{\iota,x}\subseteq K_{\iota,x}$.
The subgroup $K_{x,0+}$ is normal in $K_x$, and
\[
 K_x=K^0_x\cdot K_{x,0+},
 \qquad
 K^0_x\cap K_{x,0+}=G^0(F)_{x,0+}.
\]
We use $\inf$ for inflation along the natural quotient map
\[
 K_x\longrightarrow K_x/K_{x,0+}
 \simeq K^0_x/G^0(F)_{x,0+}.
\]
Condition~\ref{conditioninclusionbetweenx0andw} implies that
\[
 K^0_{x_0}\subseteq K^0_{\fw},
 \qquad
 G^0(F)_{\fw,0+}\subseteq G^0(F)_{x_0,0+}, \qquad \text{and} \qquad K_{x_0}
 \subseteq K^0_{x_0}\cdot K_{\fw,0+}
 \subseteq K_{\fw}.
\]

For $x\in\{x_0,\fw\}$, let
$(\kappa_x,V_{\kappa_x})$ be the representation of $K_x$
obtained from $\HW(\Sigma)_x$ by the twisted
Heisenberg--Weil construction of
\cite[Notations~3.6.3 and~4.3.6]{AFMO24b}.
By construction,
\[
 \rho_{x_0}
 =
 \inf(\rho^0_{x_0})\otimes\kappa_{x_0}.
\]
According to \cite[Corollary~3.6.14]{AFMO24b}, after factoring out
the final character $\phi_d$ if necessary, we have an isomorphism 
\begin{equation}
\label{kappawvskappax0isom}
 \kappa_{\fw}\restriction_{K^0_{x_0}\cdot K_{\fw,0+}}
 \isoarrow
 \ind_{K_{x_0}}^{K^0_{x_0}\cdot K_{\fw,0+}}
   (\kappa_{x_0}).
\end{equation}
Moreover, the restriction of $\kappa_{\fw}$ to
$K_{\fw,0+}$ is irreducible by
\cite[Lemma~3.6.5]{AFMO24b}.
Since the group $G^0(F)_{\fw,0+}$ is normal in $K^0_{\fw}$ and
is contained in $G^0(F)_{x_0,0+}$, on which
$\rho^0_{x_0}$ is trivial, the representation $\ind_{K^0_{x_0}}^{K^0_{\fw}}(\rho^0_{x_0})$
is trivial on $G^0(F)_{\fw,0+}$ and admits inflation to
$K_{\fw}$.
Combining \eqref{kappawvskappax0isom} with transitivity of
compact induction, we have an isomorphism
\[
 I_{x_0}^{\fw}\colon
 \ind_{K_{x_0}}^{K_{\fw}}(\rho_{x_0})
 \isoarrow
 \inf\left(
   \ind_{K^0_{x_0}}^{K^0_{\fw}}(\rho^0_{x_0})
 \right)\otimes\kappa_{\fw}
\]
(see \cite[Section~4.3]{AFMO24}).
Using this isomorphism, we define an algebra homomorphism
\[
 \eta_{\fw}\colon
 \End_{K^0_{\fw}}\left(
   \ind_{K^0_{x_0}}^{K^0_{\fw}}(\rho^0_{x_0})
 \right)
 \longrightarrow
 \End_{K_{\fw}}\left(
   \ind_{K_{x_0}}^{K_{\fw}}(\rho_{x_0})
 \right)
\]
by
\[
 \eta_{\fw}(\Phi^0)
 =
 (I_{x_0}^{\fw})^{-1}
 \circ
 \left(\Phi^0\otimes\Id_{V_{\kappa_{\fw}}}\right)
 \circ I_{x_0}^{\fw}.
\]
To show that $\eta_{\fw}$ is an isomorphism, we record
the following lemma, which will also be used later.

\begin{lemma}
\label{lemma:isompfhomspacewithtensorkappa}
Let $\pi_1$ and $\pi_2$ be representations of $K_{\fw}$
that are trivial on $K_{\fw,0+}$.
Then the map
\[
 \Hom_{K^0_{\fw}}\left(
   \pi_1\restriction_{K^0_{\fw}},
   \pi_2\restriction_{K^0_{\fw}}
 \right)
 \longrightarrow
 \Hom_{K_{\fw}}\left(
   \pi_1\otimes\kappa_{\fw},
   \pi_2\otimes\kappa_{\fw}
 \right)
\]
given by
$\Phi^0\mapsto\Phi^0\otimes\Id_{V_{\kappa_{\fw}}}$
is an isomorphism.
\end{lemma}

\begin{proof}
As observed above, the restriction of $\kappa_{\fw}$ to
$K_{\fw,0+}$ is irreducible.
Since $K_{\fw,0+}$ acts trivially on $\pi_1$ and $\pi_2$,
Schur's lemma implies an isomorphism
\[
 \Hom_{\mathbb C}(\pi_1,\pi_2)
 \isoarrow
 \Hom_{K_{\fw,0+}}\left(
   \pi_1\otimes\kappa_{\fw},
   \pi_2\otimes\kappa_{\fw}
 \right)
\]
by
$\Phi^0\mapsto\Phi^0\otimes\Id_{V_{\kappa_{\fw}}}$.
Since $K_{\fw}=K^0_{\fw}\cdot K_{\fw,0+}$,
this map restricts to the asserted isomorphism.
\end{proof}

By applying Lemma~\ref{lemma:isompfhomspacewithtensorkappa}
with
\[
 \pi_1=\pi_2=
 \inf\left(
   \ind_{K^0_{x_0}}^{K^0_{\fw}}(\rho^0_{x_0})
 \right),
\]
we obtain that $\eta_{\fw}$ is an isomorphism.
Moreover, the isomorphism in
\eqref{kappawvskappax0isom} is unique up to a nonzero scalar since $\kappa_{\fw}\restriction_{K_{\fw,0+}}$ is irreducible.
Changing that isomorphism therefore multiplies
$I_{x_0}^{\fw}$ by a scalar and leaves $\eta_{\fw}$ unchanged.
Via \eqref{heckevsendforK'}, the isomorphism $\eta_{\fw}$
induces an algebra isomorphism
\[
 \mathcal I_{\fw}\colon
 \cH(K^0_{\fw},(K^0_{x_0},\rho^0_{x_0}))
 \isoarrow
 \cH(K_{\fw},(K_{x_0},\rho_{x_0})).
\]

\begin{definition}
A support-preserving $\mathbb C$-algebra isomorphism
\[
 \mathcal I\colon
 \cH(G^0(F),(K^0_{x_0},\rho^0_{x_0}))
 \isoarrow
 \cH(G(F),(K_{x_0},\rho_{x_0}))
\]
is called $\fw$-compatible if its restriction to
$\cH(K^0_{\fw},(K^0_{x_0},\rho^0_{x_0}))$
agrees with $\mathcal I_{\fw}$.
Here support preservation is understood as in
\cite[Theorem~4.4.11]{AFMO24}.
\end{definition}

We now describe the equivalences induced by a
$\fw$-compatible Hecke algebra isomorphism.
Since $(K^0_{x_0},\rho^0_{x_0})$ and
$(K_{x_0},\rho_{x_0})$ are types, the functors
$\mathbf{M}_{\rho^0_{x_0}}$ and
$\mathbf{M}_{\rho_{x_0}}$ are equivalences by
\cite[(4.6.1)]{AFMO24}.
The functors
$\mathbf{M}_{K^0_{\fw},\rho^0_{x_0}}$ and
$\mathbf{M}_{K_{\fw},\rho_{x_0}}$
are also equivalences by semisimplicity of smooth complex
representations of compact groups.
Let $\mathcal I$ be a $\fw$-compatible isomorphism.
Write
\[
 \mathcal I^*\colon
 \Mod\cH(G(F),(K_{x_0},\rho_{x_0}))
 \isoarrow
 \Mod\cH(G^0(F),(K^0_{x_0},\rho^0_{x_0}))
\]
for restriction of scalars along $\mathcal I$.
We define
\[
 \Red_{\rho_{x_0}}
 :=
 (\mathbf{M}_{\rho^0_{x_0}})^{-1}
 \circ\mathcal I^*
 \circ\mathbf{M}_{\rho_{x_0}},
\]
which is an equivalence
\[
 \Red_{\rho_{x_0}}\colon
 \Rep^{(K_{x_0},\rho_{x_0})}(G(F))
 \isoarrow
 \Rep^{(K^0_{x_0},\rho^0_{x_0})}(G^0(F)).
\]
Similarly, $\mathcal I_{\fw}$ defines an equivalence
\[
 \Red_{K_{\fw},\rho_{x_0}}
 :=
 (\mathbf{M}_{K^0_{\fw},\rho^0_{x_0}})^{-1}
 \circ\mathcal I_{\fw}^*
 \circ\mathbf{M}_{K_{\fw},\rho_{x_0}}
\]
from $\Rep^{(K_{x_0},\rho_{x_0})}(K_{\fw})$ to
$\Rep^{(K^0_{x_0},\rho^0_{x_0})}(K^0_{\fw})$,
where $\mathcal I_{\fw}^*$ denotes restriction of scalars
along $\mathcal I_{\fw}$.
The following proposition describes the inverse of
$\Red_{K_{\fw},\rho_{x_0}}$ explicitly.

\begin{proposition}
\label{prop:explicitdescriptionofcompactpartofredtodepthzero}
For
$\pi^0\in\Rep^{(K^0_{x_0},\rho^0_{x_0})}(K^0_{\fw})$,
we have a natural isomorphism
\[
 \left(\Red_{K_{\fw},\rho_{x_0}}\right)^{-1}(\pi^0)
 \simeq
 \inf(\pi^0)\otimes\kappa_{\fw},
\]
where $\inf$ is defined above.
\end{proposition}

\begin{proof}
Since $\pi^0$ is generated by its
$(K^0_{x_0},\rho^0_{x_0})$-isotypic subspace,
Frobenius reciprocity expresses it as a quotient of a
direct sum of copies of
$\ind_{K^0_{x_0}}^{K^0_{\fw}}(\rho^0_{x_0})$.
As observed above, this induced representation is trivial on
$G^0(F)_{\fw,0+}$.
Hence $\pi^0$ is also trivial on this subgroup, so
$\inf(\pi^0)$ is defined.
Applying $\inf(-)\otimes\kappa_{\fw}$ to the quotient
above and using $I_{x_0}^{\fw}$, we obtain that
$\inf(\pi^0)\otimes\kappa_{\fw}$ is a quotient of a
direct sum of copies of
$\ind_{K_{x_0}}^{K_{\fw}}(\rho_{x_0})$.
Thus,
\[
 \inf(\pi^0)\otimes\kappa_{\fw}
 \in
 \Rep^{(K_{x_0},\rho_{x_0})}(K_{\fw}).
\]
By the isomorphism $I_{x_0}^{\fw}$ and
Lemma~\ref{lemma:isompfhomspacewithtensorkappa},
the map
\[
 f\longmapsto
 \bigl(\inf(f)\otimes\Id_{V_{\kappa_{\fw}}}\bigr)
 \circ I_{x_0}^{\fw}
\]
defines a natural isomorphism
\[
 \Hom_{K^0_{\fw}}\left(
   \ind_{K^0_{x_0}}^{K^0_{\fw}}(\rho^0_{x_0}),
   \pi^0
 \right)
 \isoarrow
 \Hom_{K_{\fw}}\left(
   \ind_{K_{x_0}}^{K_{\fw}}(\rho_{x_0}),
   \inf(\pi^0)\otimes\kappa_{\fw}
 \right).
\]
By the definition of $\eta_{\fw}$ and $\mathcal I_{\fw}$,
this isomorphism respects the right action of
$\cH(K^0_{\fw},(K^0_{x_0},\rho^0_{x_0}))$,
where the action on the right-hand side is obtained by
restriction of scalars along $\mathcal I_{\fw}$.
We therefore obtain a natural isomorphism
\[
 \mathcal I_{\fw}^*\left(
   \mathbf{M}_{K_{\fw},\rho_{x_0}}\left(
     \inf(\pi^0)\otimes\kappa_{\fw}
   \right)
 \right)
 \simeq
 \mathbf{M}_{K^0_{\fw},\rho^0_{x_0}}(\pi^0).
\]
The assertion follows from the definition of
$\Red_{K_{\fw},\rho_{x_0}}$.
\end{proof}

Combining the preceding proposition with
Proposition~\ref{prop:restrictionbyRK'commutative},
we obtain the following compatibility with compact induction.

\begin{proposition}
\label{prop:global-compact-induction}
For
$V^0\in\Rep^{(K^0_{x_0},\rho^0_{x_0})}(K^0_{\fw})$,
we have a natural isomorphism
\[
 \Red_{\rho_{x_0}}^{-1}
 \left(\ind_{K^0_{\fw}}^{G^0(F)}(V^0)\right)
 \simeq
 \ind_{K_{\fw}}^{G(F)}
 \left(\inf(V^0)\otimes\kappa_{\fw}\right).
\]
\end{proposition}
\begin{proof}
According to Proposition~\ref{prop:restrictionbyRK'commutative} and the $\fw$-compatibility
of $\mathcal I$, we obtain a natural isomorphism
\[
 \Red_{\rho_{x_0}}^{-1}
 \left(\ind_{K^0_{\fw}}^{G^0(F)}(V^0)\right)
 \simeq
 \ind_{K_{\fw}}^{G(F)}
 \left(
   \left(\Red_{K_{\fw},\rho_{x_0}}\right)^{-1}(V^0)
 \right).
\]
Thus, the assertion follows from
Proposition~\ref{prop:explicitdescriptionofcompactpartofredtodepthzero}.
\end{proof}

\subsection{Preservation of Gelfand--Graev representations}
\label{subsec:AFMO-preservation}

We retain the setting of the preceding subsection and
additionally assume
Assumptions~\ref{hyp:P} and~\ref{cond:Whittaker-compatibility}.
We use the corresponding Dat--Fintzen data as in \cite[Section~4.1]{2026arXiv260212333D}.
Let $\mathfrak S$ and $\mathfrak S^0$ be the finite sets
of inertial equivalence classes determined by the types
$(K_{x_0},\rho_{x_0})$ and
$(K^0_{x_0},\rho^0_{x_0})$, respectively.
Thus, under the Bernstein decomposition, we have
\[
\begin{aligned}
 \Rep^{(K_{x_0},\rho_{x_0})}(G(F))
 &=
 \prod_{\mathfrak s\in\mathfrak S}
 \Rep^{\mathfrak s}(G(F)),\\
 \Rep^{(K^0_{x_0},\rho^0_{x_0})}(G^0(F))
 &=
 \prod_{\mathfrak s^0\in\mathfrak S^0}
 \Rep^{\mathfrak s^0}(G^0(F)).
\end{aligned}
\]
As in
Section~\ref{subsection:Heckealgebrasandequivarencesofcategories},
the categories on the left consist of smooth
representations generated by their
$(K_{x_0},\rho_{x_0})$-isotypic and
$(K^0_{x_0},\rho^0_{x_0})$-isotypic subspaces, respectively.
We write
\[
 W_\psi^{\mathfrak S}
 =
 \bigoplus_{\mathfrak s\in\mathfrak S}
 W_\psi^{\mathfrak s},
 \qquad
 W_{\psi^0}^{\mathfrak S^0}
 =
 \bigoplus_{\mathfrak s^0\in\mathfrak S^0}
 W_{\psi^0}^{\mathfrak s^0}
\]
for the projections of $W_\psi$ and $W_{\psi^0}$
onto these Bernstein direct factors.
By the proof of
\cite[Corollary~4.1.2]{2026arXiv260212333D},
a suitable Dat--Fintzen equivalence sends
$\ind_{K^0_{x_0}}^{G^0(F)}(\rho^0_{x_0})$ to
$\ind_{K_{x_0}}^{G(F)}(\rho_{x_0})$.
Every object of either full subcategory above is a
quotient of a direct sum of copies of the corresponding
compactly induced representation.
Since an equivalence and its inverse preserve direct
sums and quotients, this equivalence restricts to an
equivalence
\[
 \Rep^{(K^0_{x_0},\rho^0_{x_0})}(G^0(F))
 \isoarrow
 \Rep^{(K_{x_0},\rho_{x_0})}(G(F)).
\]
Since $\Pic(\mathbb C)=0$,
Assumption~\ref{assumption:HW-initial-normalization}
is automatic.
Applying Theorem~\ref{thm:preservation-banal} and taking
the components in the corresponding Bernstein direct
factors, we obtain that this equivalence sends
$W_{\psi^0}^{\mathfrak S^0}$ to $W_\psi^{\mathfrak S}$.
In particular,
\[
 W_{\psi^0}^{\mathfrak S^0}=0
 \quad\Longleftrightarrow\quad
 W_\psi^{\mathfrak S}=0.
\]
In the zero case, any equivalence between these two
full subcategories preserves the projections.
We therefore consider the nonzero case.

Let $\fw^0$ be the absolutely special point adapted to
$(U^0,\psi^0)$ used in Section~\ref{subsec:DF-functor}.
After conjugating $\Sigma$ by an element of $G^0(F)$,
we may assume that $M^0$ contains the maximal split torus
used in the choice of $\fw^0$, that $x_0$ lies in the
apartment of that torus, and that there is a parabolic
subgroup $P$ of $G^0$ with Levi subgroup $M^0$ such that
$P\cap U^0=M^0\cap U^0$.
Since $W_{\psi^0}^{\mathfrak S^0}\ne0$, some supercuspidal
representation of $M^0(F)$ containing $\rho_{M^0}$
is generic for the induced Whittaker datum on $M^0$ by \cite[4.2~Corollary]{MR1981032}.
Applying
\cite[Proposition~H.2 and Lemma~H.1(2)]{KalethaSupercuspidal}
to $M^0$, and conjugating $\Sigma$ further by an element
of the centralizer of that split torus, we may also
assume that $\fw^0\in\cA_{x_0}$.
Indeed, these results allow us to arrange that $x_0$
and $\fw^0$ have the same image in the reduced building
of $M^0$.
This further conjugation preserves $M^0$ and $P$.
Moreover, the restriction of $\rho_{M^0}$ to
$M^0(F)_{x_0,0}$ contains the inflation of a cuspidal
representation that is generic for the Whittaker datum
on $\mathsf{M}^{0,\circ}_{x_0}$ induced by $(U^0,\psi^0)$.

Let $\cA_{\mathrm{gen}}\subseteq\cA_{x_0}$ be the set of
generic points defined in \cite[Section~4.2]{AFMO24b}.
For $x\in\cA_{\mathrm{gen}}$, let
$(K_x,\rho_x)$ and $(K^0_x,\rho^0_x)$ be the pairs obtained
by replacing $x_0$ by $x$ in $\Sigma$.
By \cite[Proposition~3.8.12]{AFMO24}, applied to the two
families in \cite[Section~4.3]{AFMO24b}, the representations $\ind_{K_x}^{G(F)}(\rho_x)$ and $\ind_{K^0_x}^{G^0(F)}(\rho^0_x)$
are independent of $x\in\cA_{\mathrm{gen}}$ up to isomorphism.
Consequently, the full subcategories defined by these types
are also independent of $x$.
We may therefore replace $x_0$ by a generic point
sufficiently close to $\fw^0$ in the chamber corresponding
to $P$, so that
Condition~\ref{conditioninclusionbetweenx0andw} holds
with $\fw=\fw^0$ and
\[
 G^0(F)_{x_0,0}
 =
 \bigl(P(F)\cap G^0(F)_{\fw^0,0}\bigr)
 \cdot G^0(F)_{\fw^0,0+}.
\]
Such a choice is possible by the local finiteness of
the affine hyperplanes defining $\cA_{\mathrm{gen}}$.
Since $K_{M^0}\subseteq M^0(F)\subseteq P(F)$, we also have
\[
 K^0_{x_0}
 =
 \bigl(P(F)\cap K^0_{\fw^0}\bigr)
 \cdot G^0(F)_{\fw^0,0+}.
\]

We describe $W_{\psi^0}^{\mathfrak S^0}$ as a
compactly induced representation.
Let $\sigma_{\psi^{0,\DY}}$ denote the projection of $\ind_{U^{0,\DY}_0}^{K^0_{\fw^0}}(\psi^{0,\DY}_0)$
to
$\Rep^{(K^0_{x_0},\rho^0_{x_0})}(K^0_{\fw^0})$.
The subgroup $G^0(F)_{\fw^0,0+}$ acts trivially on
$\sigma_{\psi^{0,\DY}}$.

\begin{lemma}
\label{lemma:compact-source-GG-type-projection}
We have
\[
 W_{\psi^0}^{\mathfrak S^0}
 \simeq
 \ind_{K^0_{\fw^0}}^{G^0(F)}
   \left(\sigma_{\psi^{0,\DY}}\right).
\]
\end{lemma}

\begin{proof}
By Corollary~\ref{cor:depthfiltrationofGGrep} and
transitivity of compact induction, we have
\[
 (W_{\psi^0})^{\le0}
 \simeq
 \ind_{K^0_{\fw^0}}^{G^0(F)}
 \left(
   \ind_{U^{0,\DY}_0}^{K^0_{\fw^0}}
     (\psi^{0,\DY}_0)
 \right).
\]
Since smooth complex representations of compact groups
are semisimple,
$\ind_{K^0_{\fw^0}}^{G^0(F)}
  (\sigma_{\psi^{0,\DY}})$
is a direct summand of $(W_{\psi^0})^{\le0}$.
It also belongs to
$\Rep^{(K^0_{x_0},\rho^0_{x_0})}(G^0(F))$
and is therefore a direct summand of
$W_{\psi^0}^{\mathfrak S^0}$.

Fix $\mathfrak s^0\in\mathfrak S^0$ with
$W_{\psi^0}^{\mathfrak s^0}\ne0$, and write
$\mathfrak s^0=[M^0,\sigma]_{G^0}$, choosing $\sigma \restriction_{K_{M^0}}$
to contain $\rho_{M^0}$.
Since
$M^0(F)_{\fw^0,0+}=M^0(F)_{x_0,0+}$,
there is a $K_{M^0}$-equivariant embedding
\[
 \rho_{M^0}
 \hookrightarrow
 \sigma^{M^0(F)_{\fw^0,0+}}.
\]
Using $K^0_{\fw^0}\cap M^0(F)=K_{M^0}$,
Iwasawa decomposition gives a
$K^0_{\fw^0}$-equivariant embedding
\[
 \ind_{K^0_{x_0}}^{K^0_{\fw^0}}(\rho^0_{x_0})
 \hookrightarrow
 \left(i_P^{G^0}(\sigma)\right)^{
   G^0(F)_{\fw^0,0+}},
\]
where $i_P^{G^0}$ denotes normalized parabolic induction.
By the genericity of the restriction of $\rho_{M^0}$ to $M^0(F)_{x_0, 0}$ and the choice of $P$ and $x_0$, we have 
\[
 \Hom_{U^{0,\DY}_0\cap K^0_{x_0}}
   \left(\psi^{0,\DY}_0,\rho^0_{x_0}\right)
 =
 \Hom_{U^0(F)\cap M^0(F)_{x_0,0}}
   \left(\psi^0,\rho_{M^0}\right)
 \ne0.
\]
Thus, we obtain from Frobenius reciprocity and Mackey decomposition that
\[
 \Hom_{K^0_{\fw^0}}\left(
   \ind_{U^{0,\DY}_0}^{K^0_{\fw^0}}
     (\psi^{0,\DY}_0),
   \ind_{K^0_{x_0}}^{K^0_{\fw^0}}
     (\rho^0_{x_0})
 \right)\ne0.
\]
Since the second representation belongs to
$\Rep^{(K^0_{x_0},\rho^0_{x_0})}(K^0_{\fw^0})$,
every such homomorphism factors through
$\sigma_{\psi^{0,\DY}}$.
Thus, we have
\[
\Hom_{K^0_{\fw^0}}\left(
  \sigma_{\psi^{0,\DY}},
   \ind_{K^0_{x_0}}^{K^0_{\fw^0}}
     (\rho^0_{x_0})
 \right)\ne0.
\]
Combining this with the embedding $\ind_{K^0_{x_0}}^{K^0_{\fw^0}}(\rho^0_{x_0})
 \hookrightarrow
 \left(i_P^{G^0}(\sigma)\right)^{
   G^0(F)_{\fw^0,0+}}$ above and applying
Frobenius reciprocity, we obtain
\[
 \Hom_{G^0(F)}\left(
   \ind_{K^0_{\fw^0}}^{G^0(F)}
     \left(\sigma_{\psi^{0,\DY}}\right),
   i_P^{G^0}(\sigma)
 \right)\ne0.
\]
Since $i_P^{G^0}(\sigma)$ belongs to
$\Rep^{\mathfrak s^0}(G^0(F))$,
the $\mathfrak s^0$-component $\left(
  \ind_{K^0_{\fw^0}}^{G^0(F)}
    (\sigma_{\psi^{0,\DY}})
\right)^{\mathfrak s^0}$ of
$\ind_{K^0_{\fw^0}}^{G^0(F)}
  (\sigma_{\psi^{0,\DY}})$
is nonzero.
Hence, $\left(
  \ind_{K^0_{\fw^0}}^{G^0(F)}
    (\sigma_{\psi^{0,\DY}})
\right)^{\mathfrak s^0}$ is a nonzero direct summand of $W_{\psi^0}^{\mathfrak s^0}$.
Since the endomorphism ring of $W_{\psi^0}^{\mathfrak s^0}$
is the Bernstein center of its block
\cite[Section~4.3]{MR1981032}, which is an integral domain, we conclude that $\left(
  \ind_{K^0_{\fw^0}}^{G^0(F)}
    (\sigma_{\psi^{0,\DY}})
\right)^{\mathfrak s^0} = W_{\psi^0}^{\mathfrak s^0}$.
Applying this argument to every nonzero Bernstein
component, we obtain the claim.
\end{proof}

We now prove the preservation of the Gelfand--Graev representations for the equivalence arising from a $\fw^0$-compatible Hecke algebra
isomorphism.

\begin{theorem}
\label{thm:AFMO-preservation}
Let $\mathcal I$ be a $\fw^0$-compatible Hecke algebra
isomorphism.
Then the associated equivalence $\Red_{\rho_{x_0}}$
satisfies
\[
 \Red_{\rho_{x_0}}
 \left(W_\psi^{\mathfrak S}\right)
 \simeq W_{\psi^0}^{\mathfrak S^0}.
\]
\end{theorem}

\begin{proof}
With the corresponding character data chosen as in
the proof of
\cite[Corollary~4.1.2]{2026arXiv260212333D},
$\kappa_{\fw^0}$ is the restriction to $K_{\fw^0}$
of a twisted Heisenberg--Weil representation of
$K_{\iota,\fw^0}$ (see \cite[Remark~3.6.9]{2026arXiv260212333D}).
By \cite[Corollary~3.7.11]{2026arXiv260212333D},
we may therefore choose a Heisenberg--Weil coefficient
system $\mathcal W_\iota$ such that
\[
 \mathcal W_{\iota,\fw^0}\restriction_{K_{\fw^0}}
 \simeq\kappa_{\fw^0}.
\]
By \cite[Corollary~3.4.14]{2026arXiv260212333D} and transitivity of compact induction together with the isomorphism $I_{x_0}^{\fw^0}$, we have
\[
 I_{\mathcal W_\iota}
 \left(
   \ind_{K^0_{x_0}}^{G^0(F)}(\rho^0_{x_0})
 \right) \simeq \ind_{K_{x_0}}^{G(F)}(\rho_{x_0}).
\]
Thus, $I_{\mathcal W_\iota}$ identifies the two Bernstein
direct factors $\Rep^{(K_{x_0},\rho_{x_0})}(G(F))$ and $\Rep^{(K^0_{x_0},\rho^0_{x_0})}(G^0(F))$.
Applying Theorem~\ref{thm:preservation-banal} and taking
the components in these factors, we obtain that
\[
 I_{\mathcal W_\iota}
 \left(W_{\psi^0}^{\mathfrak S^0}\right)
 \simeq W_\psi^{\mathfrak S}.
\]
On the other hand, we obtain from \cite[Corollary~3.4.14]{2026arXiv260212333D} and transitivity of compact induction that
\[
 I_{\mathcal W_\iota}
 \left(
   \ind_{K^0_{\fw^0}}^{G^0(F)}
   \left(\sigma_{\psi^{0,\DY}}\right)
 \right)
 \simeq
 \ind_{K_{\fw^0}}^{G(F)}
 \left(
   \inf\left(\sigma_{\psi^{0,\DY}}\right)
   \otimes\kappa_{\fw^0}
 \right).
\]
Combining these isomorphisms with
Lemma~\ref{lemma:compact-source-GG-type-projection}
and Proposition~\ref{prop:global-compact-induction},
we obtain
\begin{align*}
 \Red_{\rho_{x_0}}^{-1}
 \left(W_{\psi^0}^{\mathfrak S^0}\right)
 &\simeq
  \Red_{\rho_{x_0}}^{-1}
 \left(
 \ind_{K^0_{\fw^0}}^{G^0(F)}
   \left(\sigma_{\psi^{0,\DY}}\right)
   \right) \\
&\simeq  \ind_{K_{\fw^0}}^{G(F)}
 \left(
   \inf\left(\sigma_{\psi^{0,\DY}}\right)
   \otimes\kappa_{\fw^0}
 \right)\\
 & \simeq  I_{\mathcal W_\iota}
 \left(
   \ind_{K^0_{\fw^0}}^{G^0(F)}
   \left(\sigma_{\psi^{0,\DY}}\right)
 \right) \\
 &\simeq
 I_{\mathcal W_\iota}
 \left(W_{\psi^0}^{\mathfrak S^0}\right) \simeq W_\psi^{\mathfrak S}.
\end{align*}
Applying $\Red_{\rho_{x_0}}$ proves the assertion.
\end{proof}

\appendix

\section{From \texorpdfstring{$p^\infty$}{p-infinity}-equivalence
to isomorphism}\label{sec:cancellation}

In this appendix, we record a criterion for passing from
$p^\infty$-equivalence to an isomorphism of projective modules of finite type (Proposition~\ref{prop:cancel-p-power}).

\subsection{Picard group of an invariant ring}
\label{subsec:Divisor class group of an invariant ring}

In this subsection, let $R$ be a GCD domain, that is, an
integral domain in which any two nonzero elements admit a
greatest common divisor.
This includes fields and discrete valuation rings.
It also includes $\overline{\mathbb Z}[1/N]$ for every positive
integer $N$, since $\overline{\mathbb Z}$ is a B\'ezout domain
\cite[Theorem~102]{Kaplansky1974} and this property is preserved
under localization.
Let $X$ be a free abelian group of finite type, and let $W$
be a finite group acting by $R$-algebra automorphisms on $R[X]$.

For a commutative ring $A$, we denote by $\Pic(A)$ the abelian group of isomorphism
classes of invertible $A$-modules with group law induced
by $\otimes_A$.
We write $\Pic(A)[p^\infty]$ for the subgroup of classes
annihilated by some power of $p$.

\begin{proposition}\label{prop:class-group-invariants}
We have
\[
 \abs{W}\cdot\Pic(R[X]^W)=0.
\]
\end{proposition}

\begin{proof}
Since polynomial extensions and localizations of GCD domains
are again GCD domains \cite[\S~2.1, p.~9]{Bouvier1980},
the Laurent polynomial ring $R[X]$ is a GCD domain.
Hence, we have $\Pic(R[X])=0$ by \cite[\S~2.1, p.~8]{Bouvier1980}.
Thus, every invertible ideal of $R[X]$ is principal.

We write $S = R[X]$ and $n = \abs{W}$.
Let $I$ be an invertible ideal of $S^W$.
Since $IS$ is an invertible ideal of $S$, we may write
$IS=fS$ with $f\in S\setminus\{0\}$.
Put
\[
 b=\prod_{w\in W}w(f)\in S^{W}.
\]
Since $I$ is invertible, $I_{\mathfrak m}$ is principal
for every maximal ideal $\mathfrak m$ of $S^{W}$.
We write 
\[
I_{\mathfrak m} = a_{\mathfrak{m}} (S^{W})_{\mathfrak m}
\]
with $a_{\mathfrak{m}} \in \operatorname{Frac}(S^W)^\times$.
We set $S_{\mathfrak{m}} = S \otimes_{S^{W}} (S^{W})_{\mathfrak m}$.
Since
\[
 fS_{\mathfrak{m}} 
 = I S_{\mathfrak{m}} 
 =a_{\mathfrak m}S_{\mathfrak{m}},
\]
we have $f/a_{\mathfrak{m}}\in S_{\mathfrak{m}} ^{\times}$.
Hence, we obtain that 
\[
 \frac{b}{(a_{\mathfrak{m}})^n}
 =\prod_{w\in W}w(f/a_{\mathfrak{m}})
 \in (S_{\mathfrak{m}}^{\times})^W
 =((S^{W})_{\mathfrak m})^{\times}.
\]
The last equality follows because taking $W$-invariants
commutes with localization at elements of $S^{W}$.
Thus, $I_{\mathfrak m}^{\,n}=b(S^{W})_{\mathfrak m}$ for every
maximal ideal $\mathfrak m$, and hence $I^n=bS^{W}$.
Since every invertible $S^W$-module is represented by an
invertible ideal, this proves the assertion.
\end{proof}

\begin{corollary}\label{cor:sufficientconditionfordivisortobetrivial}
Let $L$ be an invertible $R[X]^W$-module.
If
\[
L^{\otimes m}\simeq R[X]^W
\]
for a positive integer $m$ with $(m,\abs{W})=1$, then
$L\simeq R[X]^W$.
In particular, if $p\nmid\abs{W}$, then
\[
 \Pic(R[X]^W)[p^\infty]=0.
\]
\end{corollary}
\begin{proof}
Choose integers $a,b$ with $am+b\abs{W}=1$ and apply
Proposition~\ref{prop:class-group-invariants}.
\end{proof}

\subsection{A comparison of projective modules of finite type}

In this subsection, we give a criterion for two
$p^\infty$-equivalent projective modules of finite type
to be isomorphic.

Let $A$ be a unital algebra, and let $P_1,P_2$ be nonzero projective
right $A$-modules of finite type. Suppose that $\End_A(P_1)$ and
$\End_A(P_2)$ are commutative and that
\[
 P_1^{\oplus m_1}\simeq P_2^{\oplus m_2}
\]
for positive integers $m_1,m_2$.
We regard $P_1$, $\Hom_A(P_1,P_2)$, and $\Hom_A(P_2,P_1)$ as
$\End_A(P_1)$-modules by evaluation, precomposition, and
postcomposition, respectively. Thus, for $a\in\End_A(P_1)$, we have
\[
 a\cdot v=a(v),\qquad
 a\cdot f=f\circ a,\qquad
 a\cdot g=a\circ g
\]
for $v \in P_1$, $f \in \Hom_A(P_1,P_2)$, and $g \in \Hom_A(P_2,P_1)$.
Since $\End_A(P_1)$ is commutative, we use these actions on either
side of a tensor product. All tensor products without a subscript
and all tensor powers in this subsection are taken over $\End_A(P_1)$.

\begin{lemma}\label{lemma:Moritatheory}
The evaluation and composition maps
\[
\begin{aligned}
 P_1\otimes\Hom_A(P_1,P_2)&\longrightarrow P_2,
 &v\otimes f&\longmapsto f(v),\\
 \Hom_A(P_2,P_1)\otimes\Hom_A(P_1,P_2)&\longrightarrow\End_A(P_1),
 &g\otimes f&\longmapsto g\circ f
\end{aligned}
\]
are isomorphisms.
In particular, the module $\Hom_A(P_1,P_2)$ is invertible over $\End_A(P_1)$.
Moreover, there is a canonical isomorphism
$\End_A(P_1)\simeq\End_A(P_2)$ characterized by the following
property: $a\in\End_A(P_1)$ corresponds to $b\in\End_A(P_2)$
if and only if
\[
 b\circ f=f\circ a
 \qquad\text{for every }f\in\Hom_A(P_1,P_2).
\]
\end{lemma}
\begin{proof}
Since $P_1^{\oplus m_1}\simeq P_2^{\oplus m_2}$, each of 
$P_1$ and $P_2$ is isomorphic to a direct summand of a finite direct
sum of copies of the other.
Consequently, both $\Hom_A(P_1,P_2)$ and $\Hom_A(P_2,P_1)$ are
projective $\End_A(P_1)$-modules of finite type.

We first construct the isomorphism $\End_A(P_1)\simeq\End_A(P_2)$.
Fix an isomorphism
$P_1^{\oplus m_1}\simeq P_2^{\oplus m_2}$
and use it to identify the two direct sums.
Hence, we also have the identification $\End_A(P_1^{\oplus m_1}) = \End_A(P_2^{\oplus m_2})$.
For $a\in\End_A(P_1)$, the diagonal endomorphism
$a^{\oplus m_1}$ is central in 
$\End_A(P_1^{\oplus m_1}) = \End_A(P_2^{\oplus m_2})$ since $\End_A(P_1)$ is commutative.
Since $a^{\oplus m_1}$ is central in $\End_A(P_2^{\oplus m_2})$, it 
commutes with the projections onto the individual summands
and with the maps identifying any two copies of $P_2$.
The former condition makes it diagonal, and the latter makes
all its diagonal entries equal.
Hence, it has the form $b^{\oplus m_2}$ for a unique
$b\in\End_A(P_2)$.
Since $\End_A(P_2)$ is also commutative, the same construction
in the reverse direction gives an inverse.
Thus, the correspondence $a\mapsto b$ is a ring isomorphism
\[
 \End_A(P_1)\simeq\End_A(P_2).
\]
We check its compatibility with the actions on $\Hom_A(P_1,P_2)$.
Under the fixed identification $P_1^{\oplus m_1}\simeq P_2^{\oplus m_2}$, 
the endomorphisms $a^{\oplus m_1}$ and $b^{\oplus m_2}$ represent the same
central endomorphism.
Hence, every $A$-linear map between $P_1^{\oplus m_1}$ and $P_2^{\oplus m_2}$
intertwines these diagonal endomorphisms.
Taking a matrix with a single nonzero entry gives
\[
 b\circ f=f\circ a
 \qquad\text{and}\qquad
 a\circ g=g\circ b
\]
for every $f\in\Hom_A(P_1,P_2)$ and
$g\in\Hom_A(P_2,P_1)$.
Moreover, since $P_2$ is a direct summand of a finite direct
sum of copies of $P_1$, the images of the maps
$f\in\Hom_A(P_1,P_2)$ generate $P_2$.
Thus, the identities $b\circ f=f\circ a$ determine $b$ uniquely.
Consequently, the resulting isomorphism is independent of
the chosen isomorphism of finite direct sums.

We now prove the first claim.
The evaluation map 
\[
P_1\otimes\Hom_A(P_1,M)\longrightarrow M
\]
is an isomorphism for $M=P_1$, hence for
finite direct sums of copies of $P_1$ and their direct summands.
In particular, it is an isomorphism for $M = P_2$.
Similarly, since $P_1$ is a direct summand of a finite direct sum
of copies of $P_2$, composition gives an isomorphism
\[
 \Hom_A(P_2,P_1)\otimes_{\End_A(P_2)}\Hom_A(P_1,P_2)
 \isoarrow\End_A(P_1).
\]
Indeed, this is the usual matrix identification when $P_1$ is a
finite direct sum of copies of $P_2$, and it passes to direct summands.
Under the preceding identification of the endomorphism algebras,
this is exactly the composition map in the statement.
We now obtain that $\Hom_A(P_2,P_1)$ is a tensor inverse of
$\Hom_A(P_1,P_2)$ over $\End_A(P_1)$.
Thus, $\Hom_A(P_1,P_2)$ is an invertible $\End_A(P_1)$-module.
\end{proof}

We now state the main result of this appendix.
It is used in the proof of
Theorem~\ref{thm:preservation-banal}
to obtain an isomorphism of representations from a
$p^\infty$-equivalence.

\begin{proposition}\label{prop:cancel-p-power}
Suppose that $\Pic(\End_A(P_1))[p^\infty]=0$.
If $P_1\psimeq P_2$, then $P_1\simeq P_2$.
In particular, this holds when $\End_A(P_1)\simeq R[X]^W$,
where $R$, $X$, and $W$ satisfy the assumptions of
Section~\ref{subsec:Divisor class group of an invariant ring}
and $p\nmid\abs{W}$.
\end{proposition}
\begin{proof}
Choose $a,b\in\mathbb Z_{\ge0}$ such that
$P_1^{\oplus p^a}\simeq P_2^{\oplus p^b}$.
By Lemma~\ref{lemma:Moritatheory}, $\Hom_A(P_1,P_2)$ is an
invertible $\End_A(P_1)$-module.
By applying $\Hom_A(P_1,-)$ to the chosen isomorphism, we have
\[
 \End_A(P_1)^{\oplus p^a}
 \simeq \Hom_A(P_1,P_2)^{\oplus p^b}.
\]
Localizing at any maximal ideal of $\End_A(P_1)$ and comparing
ranks, we obtain $p^a=p^b$, and hence $a=b$.
By taking determinants of these locally free modules of rank $p^a$, we obtain that
\[
 \Hom_A(P_1,P_2)^{\otimes p^a}\simeq \End_A(P_1).
\]
Since $\Pic(\End_A(P_1))[p^\infty]=0$, we have
$\Hom_A(P_1,P_2)\simeq\End_A(P_1)$.
The evaluation isomorphism of Lemma~\ref{lemma:Moritatheory}
therefore implies that
\[
 P_2
 \simeq P_1\otimes_{\End_A(P_1)}\Hom_A(P_1,P_2)
 \simeq P_1.
\]
The assertion for $R[X]^W$ follows from
Corollary~\ref{cor:sufficientconditionfordivisortobetrivial}.
\end{proof}

\section{Results for Whittaker quadruples}
\label{appendix:inductionforwhittakerquadruples}

In this appendix, we prove Lemmas~\ref{lem:Whittaker-good-stratum-descent} and \ref{lem:generic-chain-compatibility}.
Everything in this appendix is about $p$-adic (dual) Lie algebras; no representations will appear.

In this appendix, we impose Assumption~\ref{hyp:P}.
This in particular has the effect that $p$ is very good for every reductive group that will matter. 
For notational convenience, we formulate the results
in this appendix for $\fg(F)$.
By Lemma~\ref{lem:invariant-pairing}, we may identify
$\fg(F)$ with $\fg^*(F)$, and hence transfer
the results to the dual Lie algebra.
The depth parameter $r$ in this appendix corresponds
to $-r$ in the applications in the main text.

\subsection{Whittaker quadruples}

We recall the definition of Whittaker quadruples.

\begin{definition} A \emph{Whittaker quadruple} for $G$ over $F$ is $(n,S,\fw,\delta)$ where
\begin{enumerate}[label=(\roman*)]
    \item $n\in\fg(F)$ is regular nilpotent.
    \item $S\subset G$ is a maximal split torus.
    \item $\fw\in\cA(G,S,F)$ is an absolutely special point.
    \item $\delta\in X_*(S\cap G^{\mathrm{der}})\otimes_{\Z}\Q$.
\end{enumerate}
such that
\begin{enumerate}[label=(\alph*)]
    \item There exists an $F$-Borel subgroup $B$ containing $Z_G(S)$ such that \[\langle\alpha,\delta\rangle=1,\quad\;\forall\alpha\in\Delta(G,S)_B.\]
    \item $n\in{}^{\delta}_{-1}\fg(F)$.
    \item $n\in\fg(F)_{\fw,0}$, and its image $\ol{n}\in\fg(F)_{\fw,0:0+}$ has nonzero component $\ol{n}_{-\alpha}\not=0$ for every $\alpha\in\Delta(G,S)_B$.
\end{enumerate}
In this case, we say $(n,S,\fw,\delta)$ \emph{represents} the regular nilpotent orbit $\Ad(G(F))n$. 
\end{definition}

\begin{remark}\label{rmk:always-abs-sp} In fact, the definition stays the same if we only required $\fw\in\cA(G,S,F)$ to be any point; that $\fw$ is absolutely special is a consequence of other properties. Indeed, that $\ol{n}\in\fg(F)_{\fw,0:0+}$ has nonzero component for every simple relative root $\alpha\in\Delta(G,S)_B$ implies that $\fw$ gives a Chevalley valuation, and thus $\fw$ is absolutely special; see \cite[Lemma G.2]{KalethaSupercuspidal}.
\end{remark}

\begin{definition}\label{def:generic} We say $X\in\fg(F)$ is $n$-generic if $\Ad(G(F))X$ and $n+{}^{\delta}_{\ge 0}\fg(F)$ intersect non-trivially.
\end{definition}

\begin{remark} Like the situation after Lemma \ref{lem:Whittaker-data-and-nilpotent-orbits}, the $G(F)$-conjugacy class of $n$ determines that of $(n,S,\fw,\delta)$ up to central translation on $\fw$, so Definition \ref{def:generic} is not an abuse of notation.
\end{remark}

\subsection{Moy--Prasad quotients}\label{subsec:RY}

Suppose $r\in\Z_{(p)}$ is a rational number with prime-to-$p$ denominator, and $x\in\cB(G,F)$ is such that it becomes hyperspecial after some tame base change. Then we have \cite[Theorem 4.1]{RY14} (applied with $x=x_0$ in their notation) 
\[
\sfG_x^\circ\xra{\sim}(\ol{G}^{\theta})^{\circ}
\]
\[
\fg(F)_{x,r:r+}\xra{\sim}\ol{\fg}^{d\theta=\zeta}(\ff)
\]
where we have
\begin{enumerate}
    \item $\ol{G}$ is a connected reductive group over $\ff$ and $\ol{\fg}$ its Lie algebra, such that the base change $\ol{G}_{\bar{\ff}}$ is the reductive quotient of $G_E$ at $x$ for a finite tame extension $E/F^{ur}$ over a maximal unramified extension $F^{ur}$.
    \item $m$ is a positive integer coprime to $p$.
    \item $\theta:\ol{G}_{\bar{\ff}}\ra \ol{G}_{\bar{\ff}}$ is an automorphism of group schemes such that $\theta^m=\mathrm{id}$ and $\Fr^{-1}\circ\theta\circ\Fr=\theta^q$, where $q=|\ff|$ and $\Fr$ is the arithmetic Frobenius, meaning the base change of the automorphism of $\ol{\ff}$ (or more precisely $\Spec(\ol{\ff})$) given by $(\alpha\mapsto\alpha^q)$.
    \item $\zeta$ is an $m$-th root of unity, and $\ol{\fg}^{d\theta=\zeta}$ is the subspace of $\ol{\fg}$ on which $d\theta$ acts by the (potential) eigenvalue $\zeta$.
    \item The two isomorphisms above are equivariant with respect to the (induced) adjoint actions.
\end{enumerate}

We warn that the overline $\ol{(\cdot)}$ has been used to indicate algebraic closure, reduction modulo $\varpi$, and also opposite Borel; the third use will not occur in this section, and we hope the first two won't be confused. In the rest of this subsection we fix $x$, $r$, $\ol{G}$, $\theta$ and $\zeta$.

\begin{definition}\label{def:graded-lie-alg} We say $\ol{n}\in\fg(F)_{x,r:r+}$ is nilpotent or regular if it is so in $\ol{\fg}$.
\end{definition}

When $r=0$, regularity in
Definition~\ref{def:graded-lie-alg}
need not agree with regularity in the Lie algebra
of the usual reductive quotient.

Nevertheless, for general $r$ we have

\begin{lemma}\label{lem:regular-sl2} For any regular nilpotent element $\ol{n}\in\ol{\fg}^{d\theta=\zeta}(\ff)$, there exist a maximal $\ff$-split torus $\ol{S}\subset\ol{G}^{\theta}$ and a Borel subgroup $\ol{B}\subset\ol{G}$, both defined over $\ff$, such that
\begin{enumerate}
    \item $\ol{T}:=Z_{\ol{G}}(\ol{S})$ is a maximal torus contained in $\ol{B}$.
    \item $\theta(\ol{B})=\ol{B}$.
    \item $\ol{n}$ is contained in the sum of negative simple root subspaces with respect to $(\ol{B},\ol{T})$.
\end{enumerate}
\end{lemma}

\begin{proof}
By \cite[Lemma~5.3 and Theorem~5.9]{Spr66}, there is a
unique Borel subgroup $\ol{B}^{\mathrm{op}}\subset\ol{G}$
whose Lie algebra contains $\ol n$.
Since $\ol n$ is $\ff$-rational and
$d\theta(\ol n)=\zeta\ol n$,
this Borel subgroup is defined over $\ff$ and stable under $\theta$. Denote by $\ol{U}^{\mathrm{op}}$ the unipotent radical of $\ol{B}^{\mathrm{op}}$. Thanks to \cite[Theorem 5.9]{Spr66}, the space of maximal tori $\ol{T}\subset\ol{B}^{\mathrm{op}}$ such that $\ol{n}$ is in the sum of the corresponding simple root spaces is a torsor $\cT$ of $C:=Z_{\ol{U}^{\mathrm{op}}}(\ol{n})$, and $C$ is a connected unipotent subgroup. We also have $C$ commutative by \cite[Corollary 3.3.8]{Ric17}. By Lang's theorem, the torsor $\cT$ has $\ff$-points. Let $\ol T' \in\cT(\ff)$ be such a maximal torus.

The automorphism $\theta$ in general does not act on $\cT(\ff)$, as $\theta$ does not commute with $\Fr$. Nevertheless, the $\theta$-orbit of $\ol{T}'$ is defined over $\ff$, and thus we may consider the average of $\ol{T}'$ in the sense of
\[
\mathrm{avg}_{\theta}(\ol{T}'):=\frac{1}{m}\sum_{i=0}^{m-1}\left(\theta^i\ol{T}'-\ol{T}'\right)+\ol{T}'\in\cT(\ff)
\]
where $\theta^i\ol{T}'-\ol{T}'$ are realized as elements in $C(\ol{\ff})$ and $\frac{1}{m}$ is realized as an automorphism of the abelian group $C(\ol{\ff})$. The element $\mathrm{avg}_{\theta}(\ol{T}')$ then corresponds to a maximal torus $\ol{T}$ that is defined over $\ff$ and $\theta$-stable.

We may then take $\ol{B}\subset\ol{G}$ to be the Borel subgroup containing $\ol{T}$ opposite to $\ol{B}^{\mathrm{op}}$. It is again defined over $\ff$ and $\theta$-stable. Let $\ol{S}$ be the maximal $\ff$-split subtorus of $\ol{T}^{\theta}$. Since $\ol{B}$ is $\theta$-stable and defined over $\ff$, no root subspace in $\ol{B}$ can commute with $\ol{S}$. Hence $\ol{T}=Z_{\ol{G}}(\ol{S})$. In particular $Z_{\ol{G}^{\theta}}(\ol{S})\subset\ol{T}$ and $\ol{S}$ is a maximal $\ff$-split torus in $\ol{G}^{\theta}$.
\end{proof}

\begin{corollary}\label{cor:regnil-lift} Suppose we have $\ol{n}\in\fg(F)_{x,r:r+}=\ol{\fg}(\ff)^{d\theta=\zeta}$ that is regular nilpotent. Then there exists a Whittaker quadruple $(n,S,\fw,\delta)$ such that
\begin{enumerate}
    \item $x\in\cA(G,S,F)$ and moreover $x=\fw_{-r}:=\fw-r\delta$.
    \item $n\in\ol{n}+\fg(F)_{x,r+}$. Consequently, $\ol{n}\in{}^{\delta}_{-1}\fg(F)_{x,r:r+}\cong{}^{\delta}_{-1}\ol{\fg}(\ff)^{d\theta=\zeta}$.
\end{enumerate}
\end{corollary}

\begin{proof} Since $\ol{n}$ is regular nilpotent, by Lemma \ref{lem:regular-sl2} we have a maximal $\ff$-split torus $\ol{S}\subset\ol{G}^{\theta}$ contained in a $\theta$-stable Borel $\ol{B}\subset\ol{G}$, as well as a unique $\ol{\delta}\in X_*(\ol{S}\cap\ol{G}^{\mathrm{der}})\otimes\Q$ dominant with respect to $\ol{B}$, such that $\ol{n}\in{}^{\ol{\delta}}_{-1}\ol{\fg}$.

Since $(\ol{G}^{\theta})^{\circ}\cong\sG_x^{\circ}$ is isomorphic to the reductive quotient, we may and shall identify $\ol{S}$ as a maximal split torus $\sS\subset\sG_x^{\circ}$. This $\sS$ is the reductive quotient of some maximal $F$-split torus $S\subset G$ such that $x\in\cA(G,S,F)$. We have canonical isomorphisms of character lattices $X^*(\ol{S})\cong X^*(\sS)\cong X^*(S)$ under which the root systems $\Phi(\ol{G},\ol{S})$ and $\Phi(G,S)$ correspond; indeed after the tame base change making $x$ hyperspecial, the weight decomposition with respect to $S$ is preserved under reduction, including the zero weight. In particular $\ol{\delta}$ is identified with $\delta\in X_*(S\cap G^{\mathrm{der}})\otimes\Q$ and $\ol{B}$ corresponds to a Borel subgroup $B\subset G$ with respect to which $\delta$ is dominant. 

We have an identification ${}^{\delta}_{-1}\fg(F)_{x,r:r+}\cong{}^{\ol{\delta}}_{-1}\ol{\fg}(\ff)^{d\theta=\zeta}$. In particular, we may take $n\in{}^{\delta}_{-1}\fg(F)_{x,r}$ to be any lift. Note that $n$ is regular nilpotent since it is non-zero in every simple root space \cite[Lemma 5.8]{Spr66}. Let $\fw:=x+r\delta$, so $x=\fw-r\delta$. Observe that we have natural identifications ${}^{\delta}_{-1}\fg(F)_{x,r}={}^{\delta}_{-1}\fg(F)_{\fw,0}$ and ${}^{\delta}_{-1}\fg(F)_{x,r:r+}={}^{\delta}_{-1}\fg(F)_{\fw,0:0+}$. With Remark \ref{rmk:always-abs-sp}, this gives the Whittaker quadruple $(n,S,\fw,\delta)$ as asserted.
\end{proof}

\subsection{Induction for Whittaker quadruples}\label{subsec:Induction_of_Whittaker_quadruples}

Let $(n,S,\fw,\delta)$ be a Whittaker quadruple. A weaker version of the following proposition appeared earlier in \cite{DT}. Let $r\in\R$ and $x=\fw_{-r}:=\fw-r\delta$.

\begin{proposition}\label{prop:Kos-lattice} For $Y\in\fg(F)_{r}:=\bigcup_{y\in\cB(G,F)}\fg(F)_{y,r}$, the following are equivalent
\begin{enumerate}[label=(\arabic*)]
    \item\label{prop:Kos-lattice-1}$Y$ is $n$-generic.
    \item\label{prop:Kos-lattice-2} A conjugate of $Y$ belongs to $n+{}^{\delta}_{\ge 0}\fg(F)_{x,r}$.
    \item\label{prop:Kos-lattice-3} A conjugate of $Y$ belongs to $n+{}^{\delta}_{\ge 0}\fg(F)_{x,r}+\fg(F)_{x,r+}$.
\end{enumerate}
Moreover, when $Y\in n+{}^{\delta}_{\ge 0}\fg(F)_{x,r}+\fg(F)_{x,r+}$, there exists $g\in G(F)_{x,0+}$ such that $\Ad(g)Y\in n+{}^{\delta}_{\ge 0}\fg(F)_{x,r}$.
\end{proposition}

\begin{proof} Firstly we show \ref{prop:Kos-lattice-1}$\implies$\ref{prop:Kos-lattice-2}. Suppose $Y$ is $n$-generic, after a $G(F)$-conjugation we have $Y\in n+{}^{\delta}_{\ge 0}\fg(F)$. Let $U_B={}^{\delta}_{>0}G$ be the unipotent radical of the Borel subgroup given by the Whittaker quadruple, so that $n+{}^{\delta}_{\ge 0}\fg(F)$ is $\Ad(U_B(F))$-stable. By assumption $Y\in\fg(F)_{y,r}$ for some $y\in\cB(G,F)$. By a result of Moy and Murnaghan \cite[Corollary 2.4.3]{AD02}, any $U_B(F)$-orbit intersects $\cA(G,S,F)$. In particular replacing $Y$ and $y$ by a $U_B(F)$-conjugation we may furthermore assume $y\in\cA(G,S,F)$. Since $Y\in \left(n+{}^{\delta}_{\ge 0}\fg(F)\right)\cap\fg(F)_{y,r}$, we have that $n\in{}^{\delta}_{-1}\fg(F)_{y,r}$. Since $\ol{n}$ has nonzero component in each negative simple root subspace in $\fg_{-\alpha}(F)_{\fw,0:0+}\subset{}^{\delta}_{-1}\fg(F)_{\fw,0:0+}$, we have for any $\alpha\in\Delta(G,S)_B$ that
\[\langle-\alpha,y-\fw\rangle\ge r\Longleftrightarrow \langle\alpha,y-\fw\rangle\le -r\implies\langle\alpha,y-x\rangle=\langle\alpha,y-\fw\rangle+r\langle\alpha,\delta\rangle\le 0,\]
which implies
\[
{}^{\delta}_{\ge 0}\fg(F)_{y,r}\subset {}^{\delta}_{\ge 0}\fg(F)_{x,r}
\]
and therefore $Y\in n+{}^{\delta}_{\ge 0}\fg(F)_{y,r}\subset n+{}^{\delta}_{\ge 0}\fg(F)_{x,r}$.

It's obvious that \ref{prop:Kos-lattice-2}$\implies$\ref{prop:Kos-lattice-1} and \ref{prop:Kos-lattice-2}$\implies$\ref{prop:Kos-lattice-3}. Next we show \ref{prop:Kos-lattice-3}$\implies$\ref{prop:Kos-lattice-2}. We may assume $Y\in n+{}^{\delta}_{\ge 0}\fg(F)_{x,r}+\fg(F)_{x,r+}$. We claim that, for any $s>r$ and $Y'\in n+{}^{\delta}_{\ge 0}\fg(F)_{x,r}+\fg(F)_{x,s}$, there exists $g\in G(F)_{x,s-r}$ such that $\Ad(g)Y'\in n+{}^{\delta}_{\ge 0}\fg(F)_{x,r}+\fg(F)_{x,s+}$. Suppose the claim holds. Let $\{r=r_0,r_1,r_2,...\}$ be the set of jumps of the filtration $\{\fg(F)_{x,s}\}_{s\ge r}$. Then $Y\in n+{}^{\delta}_{\ge 0}\fg(F)_{x,r}+\fg(F)_{x,r_1}$. Applying the claim inductively, there exist $g_i\in G(F)_{x,r_i-r}$ for $i\in\Z_{\ge 1}$ such that $\Ad(g_ig_{i-1}...g_1)Y\in n+{}^{\delta}_{\ge 0}\fg(F)_{x,r}+\fg(F)_{x,r_{i+1}}$ for any $i\in\Z_{\ge 1}$. With $g:=\lim_{i\ra +\infty}g_i\cdot...\cdot g_1$ we have $\Ad(g)Y\in n+{}^{\delta}_{\ge 0}\fg(F)_{x,r}$, as desired.

To prove the claim, write $Y'\in n+{}^{\delta}_{\ge 0}\fg(F)_{x,r}+\fg(F)_{x,s}$ as $Y'=n'+Y_s'$ where 
\begin{enumerate}
    \item $n'\in n+{}^{\delta}_{\ge 0}\fg(F)_{x,r}$.
    \item $Y_s'\in\fg(F)_{x,s}$.
\end{enumerate}

Choose integer $m$ large enough so that $\fg(F)={}^{\delta}_{\ge -m}\fg(F)$.
Write $Y_s^{(-m)}:=Y_s'$. Inductively for $j=-m,-m+1,...,-1$, we will find
\[Z_j\in {}^{\delta}_{j+1}\fg(F)_{x,s-r},\quad Y_s^{(j+1)}\in\bigoplus_{i\in\Z,\,i\ge j+1}{}^{\delta}_i\fg(F)_{x,s}+\fg(F)_{x,s+}\]
such that $n'+Y_s^{(j+1)}\in n'+Y_s^{(j)}+[Z_j,\,n']+\fg(F)_{x,s+}$. To find the elements, given $Y_s^{(j)}$, denote by ${}_jY_s^{(j)}$ its projection in ${}^{\delta}_j\fg(F)_{x,s}$.
We have
\[
 [n,{}^\delta_{j+1}\fg(F)_{x,s-r}]
 ={}^\delta_j\fg(F)_{x,s}.
\]
Indeed, since $x=\fw-r\delta$, this is equivalent to
\[
 [n,{}^\delta_{j+1}\fg(F)_{\fw,s+jr}]
 ={}^\delta_j\fg(F)_{\fw,s+jr}.
\]
Under the identification of $\fg$ with $\fg^*$ fixed above,
Lemma~\ref{lem:principal-lattice-tame} implies surjectivity
on all graded quotients.
The equality on lattices then follows by successive
approximation and completeness.
In particular we may choose $Z_j\in {}^{\delta}_{j+1}\fg(F)_{x,s-r}$ so that $[n,Z_j]={}_jY_s^{(j)}$. Then $Y_s^{(j)}+[Z_j,n']\in Y_s^{(j)}-{}_jY_s^{(j)}+\bigoplus_{i>j}{}^{\delta}_i\fg(F)_{x,s}$ and we may choose $Y_s^{(j+1)}=Y_s^{(j)}+[Z_j,n']$.

We note that $Y_s^{(0)}\in{}^{\delta}_{\ge 0}\fg(F)_{x,s}+\fg(F)_{x,s+}$.
Denote by $\ol{Z_j}\in\fg(F)_{x,s-r:(s-r)+}$ the image in the Moy--Prasad quotient, and $\ol{h_j}\in G(F)_{x,s-r:(s-r)+}$ the corresponding element under the Moy--Prasad isomorphism \cite[Theorem 13.5.1]{KalethaPrasad}. Take any lift $h_j\in G(F)_{x,s-r}$. By \cite[Lemma 2.3]{AR00} we have inductively that $\Ad(h_j)(n'+Y_s^{(j)})\in n'+Y_s^{(j+1)}+\fg(F)_{x,s+}$. Hence for $g:=h_{-1}...h_{-m}\in G(F)_{x,s-r}$ we have $\Ad(g)(n'+Y_s')\in n'+Y_s^{(0)}+\fg(F)_{x,s+}\subset n+{}^{\delta}_{\ge 0}\fg(F)_{x,r}+\fg(F)_{x,s+}$, which proves the claim. The last sentence of the proposition follows from our choice of $g$.
\end{proof}

Assume that $r\in\Z_{(p)}$ is a rational number with prime-to-$p$ denominator. Let $Y=Y_r+Y_{>r}$ be such that $Y_r$ is good of depth $r$ \cite[Definition 5.2]{AR00} and $Y_{>r}\in\fh(F)_{>r}$, where $H:=Z_G(Y_r)$ and 
\[
 \fh(F)_{>r}
 =
 \bigcup_{y\in\cB(H,F)}\fh(F)_{y,r+}.
\]
We fix an embedding $\cB(H, F)\ira\cB(G, F)$.

\begin{corollary}\label{cor:generic-reduction}
 The following are equivalent
\begin{enumerate}[label=(\arabic*)]
    \item\label{cor:generic-reduction-1} $Y$ is $n$-generic.
    \item\label{cor:generic-reduction-2} After a $G(F)$-conjugation on $(n,S,\fw,\delta)$ (and thus on $x=\fw-r\delta$) we have $Y\in{}n+{}^{\delta}_{\ge 0}\fg(F)_{x,r}+\fg(F)_{x,r+}$, and there exists a Whittaker quadruple $(n_H,S_H,\fw_H,\delta_H)$ for $H$ such that 
    \begin{enumerate}
        \item We have $\fw_H-r\delta_H=\fw-r\delta=x\in\cB(H, F)\ira\cB(G, F)$.
        \item $Y_r,\;Y_{>r}\in\fh(F)_{x,r}$.
        \item $Y_{>r}+\fh(F)_{x,r+}=n_H+\fh(F)_{x,r+}$.
        \item $Y_{>r}$ is $n_H$-generic (with respect to $H$).
        \item $Y_r+n_H\in n+{}^{\delta}_{\ge 0}\fg(F)_{x,r}$
    \end{enumerate}
\end{enumerate}
Moreover, if
\[
 Y\in n+{}^\delta_{\ge0}\fg(F)_{x,r}
       +\fg(F)_{x,r+},
\]
then the conjugation in
\textup{\ref{cor:generic-reduction-2}}
can be chosen in $G(F)_{x,0+}$.
In particular, the point $x$ remains unchanged and
\[
 Y_r+n_H\equiv Y\pmod{\fg(F)_{x,r+}}.
\]
\end{corollary}

\begin{proof} Choose $y\in\cB(H,F)$ such that
$Y_{>r}\in\fh(F)_{y,r+}$.
Since $Y_r$ is central in $\fh(F)$ and has depth $r$,
we have $Y_r\in\fh(F)_{y,r}$.
Hence $Y\in\fg(F)_r$.

The implication
\ref{cor:generic-reduction-2}$\implies$
\ref{cor:generic-reduction-1}
follows from Proposition~\ref{prop:Kos-lattice}.
To prove the converse, suppose that $Y$ is $n$-generic.
By Proposition~\ref{prop:Kos-lattice}, after conjugating
$(n,S,\fw,\delta)$ by an element of $G(F)$, we may assume that
\[
 Y\in n+{}^\delta_{\ge0}\fg(F)_{x,r}.
\]
Denote by $\ol{Y}\in\fg(F)_{x,r:r+}$ the image in the Moy--Prasad quotient. Then $\ol{Y}\in \ol{n}+{}^{\delta}_{\ge 0}\fg(F)_{x,r:r+}$, which implies that $\ol{Y}$ is regular in $\fg(F)_{x,r:r+}$ in the sense of Definition \ref{def:graded-lie-alg}.

By \cite[Lemma 2.3.3]{MR2018660} (and the observation in \cite[Proof of Lemma 3.11]{Fin21c} that we don't need the local field to have characteristic $0$) we have $x\in\cB(H, F)$ and in particular $Y_r,\;Y_{>r}\in\fh(F)_{x,r}$. We can talk about $\ol{H}$ and its Lie algebra $\ol{\fh}$ in the sense of the setup before Definition \ref{def:graded-lie-alg}, as the reductive quotient of the hyperspecial at $x$ after some tame base change, so that $\fh(F)_{x,r:r+}\cong\ol{\fh}^{d\theta_H=\zeta}(\ff)$. For a maximal split torus of $H$ whose apartment contains $x$ and $y$, we have that the image $\ol{Y}_{>r}\in\fh(F)_{x,r:r+}$ is contained in the sum of root spaces for roots $\alpha$ satisfying $\langle\alpha,y-x\rangle>0$. Hence $\ol{Y}_{>r}\in\ol{\fh}(\ff)$ is nilpotent in the sense of Definition \ref{def:graded-lie-alg}. 

Since $Y_r$ is good, by the tame base change we have $\ol{\fh}=Z_{\ol{\fg}}(\ol{Y_r})$. That $\ol{Y}\in\fg(F)_{x,r:r+}$ is regular is equivalent to that $\ol{Y_{>r}}\in\fh(F)_{x,r:r+}$ is regular. By Corollary \ref{cor:regnil-lift} we can lift $\ol{Y_{>r}}$ to $n_H$ and it comes with $(n_H,S_H,\fw_H,\delta_H)$ with $\fw_H-r\delta_H=x$. By Proposition \ref{prop:Kos-lattice}\ref{prop:Kos-lattice-3}$\implies$\ref{prop:Kos-lattice-1}, $Y_{>r}$ is $n_H$-generic. We have $Y_r+n_H\in Y_r+Y_{>r}+\fh(F)_{x,r+}\subset n+{}^{\delta}_{\ge 0}\fg(F)_{x,r}+\fg(F)_{x,r+}$. By the last sentence of Proposition \ref{prop:Kos-lattice} we may further conjugate $(n,S,\fw,\delta)$ by an element in $G(F)_{x,0+}$ such that $Y_r+n_H\in n+{}^{\delta}_{\ge 0}\fg(F)_{x,r}$. This proves \ref{cor:generic-reduction-1}$\implies$\ref{cor:generic-reduction-2}.

If $Y$ initially belongs to
$n+{}^\delta_{\ge0}\fg(F)_{x,r}+\fg(F)_{x,r+}$,
both conjugations of the quadruple can be chosen in
$G(F)_{x,0+}$ by Proposition~\ref{prop:Kos-lattice}.
They fix $x$, and the asserted congruence follows
from the construction of $n_H$.
\end{proof}

\begin{proof}[Proof of Lemma~\ref{lem:Whittaker-good-stratum-descent}]
We use the notation of the lemma and omit the stars
under the identification fixed above.
The element $X$ is good of depth $-r$ and has
centralizer $H$, see \cite[proof of Lemma~3.11]{Fin21c}.
Moreover, $r\in\mathbb Z_{(p)}$, since $X$ has depth
$-r$ in the Lie algebra of a torus that splits over a tamely ramified extension.
Put $x=\fw+r\delta$, and choose
\[
 Z \in
 \bigl(Y+\fg(F)_{x,(-r)+}\bigr)
 \cap
 \Ad(g)\bigl(X+\fg(F)_{y,(-r)+}\bigr).
\]
According to \cite[Lemma~6.3]{AR00}, applied to
$\Ad(g^{-1})Z$, there exist $g'\in G(F)_{y,0+}g^{-1}$ and
$Z_{H}\in\fh(F)_{y,(-r)+}$ such that
\[
 \Ad(g')Z=X+Z_{H}.
\]
Since $Z-Y\in\fg(F)_{x,(-r)+}$, we have
\begin{align*}
 X+Z_{H} 
&= \Ad(g')Z  \\
 &= \Ad(g')(Y + Z-Y) \\
 &\in \Ad(g')(Y) + \fg(F)_{g'x,(-r)+} \\
&\subseteq
 \Ad(g')\bigl(n+{}^\delta_{\ge0}\fg(F)_{x,-r}\bigr)
 +\fg(F)_{g'x,(-r)+}.
\end{align*}
We apply the last assertion of
Corollary~\ref{cor:generic-reduction}, at depth $-r$,
to $X+Z_{H}$ and the $g'$-conjugate of
$(n,S,\fw,\delta)$ to obtain a Whittaker quadruple
$(n_H,S_H,\fw_H,\delta_H)$ for $H$ and an element
$k\in G(F)_{g'x,0+}$ such that
\[
 \fw_H+r\delta_H=g'x,
\]
\[
 \Ad(k^{-1})(X+n_H)
 \in
 \Ad(g')\bigl(n+{}^\delta_{\ge0}\fg(F)_{x,-r}\bigr),
\]
and
\[
 X+n_H\equiv\Ad(g')Z
 \pmod{\fg(F)_{g'x,(-r)+}}.
\]
Set $h=kg'$.
Since $k$ fixes $g'x$, the first two relations imply that
\[
 hx=\fw_H+r\delta_H,
 \qquad
 \Ad(h^{-1})(X+n_H)
 \in n+{}^\delta_{\ge0}\fg(F)_{x,-r}.
\]
Since $k$ acts trivially on
$\fg(F)_{g'x,-r:(-r)+}$, the last relation implies that
\[
 \Ad(h^{-1})(X+n_H)
 \equiv Z \equiv Y
 \pmod{\fg(F)_{x,(-r)+}}.
\]
Finally, the existence of the Whittaker quadruple
for $H$ shows that $H$ is quasi-split.
\end{proof}

Let $r_0>r_1>...>r_{d-1}$ be real numbers. Let $X_0,X_1,...,X_{d-1}\in\fg(F)$ be commuting semisimple elements such that by writing $G=G^d$, we have for $i=d-1,d-2,...,1,0$ that
\begin{enumerate}
    \item $G^i=Z_{G^{i+1}}(X_i)$, and
    \item $X_i$ is good in $\fg^{i+1}$ of depth $r_i$.
\end{enumerate}

Let $(n^0)'\in\fg^0(F)$ be a regular nilpotent element,
and put $X=\sum_{i=0}^{d-1}X_i$.
The following corollary proves
Lemma~\ref{lem:generic-chain-compatibility}
under the identification of $\fg$ with $\fg^*$,
with the signs of the depth parameters reversed. Note that good elements correspond to generic elements \cite[proof of Lemma~3.11]{Fin21c}.

\begin{corollary}\label{cor:generic-chain-compatibility-proof} The following are equivalent:
\begin{enumerate}[label=(\arabic*)]
    \item\label{cor:generic-chain-compatibility-proof-1} $X+(n^0)'$ is $n$-generic.
    \item\label{cor:generic-chain-compatibility-proof-2} 
    After a $G(F)$-conjugation of $(n,S,\fw,\delta)$,
there exist Whittaker quadruples $(n^i,S^i,\fw^i,\delta^i)$ for $G^i$ for $i=0,1,...,d$, such that $(n^d,S^d,\fw^d,\delta^d)=(n,S,\fw,\delta)$,
$n^0=(n^0)'$, and for every $0\le i<d$,
\begin{equation}\label{eq:Whittaker-compatibility1}
\fw^i-r_i\delta^i=\fw^{i+1}-r_i\delta^{i+1}
\end{equation}
and
\begin{equation}\label{eq:Whittaker-compatibility2}
X_i+n^i\in n^{i+1}+{}^{\delta^{i+1}}_{\ge 0}\fg^{i+1}(F)_{\fw^{i+1}-r_i\delta^{i+1},r_i}.
\end{equation}
\end{enumerate}
\end{corollary}
\begin{proof}
The case $d=0$ follows from
Lemma~\ref{lem:Kostant-rational-orbit}, applied with
semisimple element $0$, so we assume that $d\ge1$.

The depths $r_i$ belong to $\mathbb Z_{(p)}$ by tameness.
Choose $y\in\cB(G^0,F)$ such that
\[
 (n^0)'\in\fg^0(F)_{y,r_0+}.
\]
Such a point exists since a cocharacter of $G^0$
contracts $(n^0)'$.
Since $X_j$ is central in $\fg^j(F)$ and has depth $r_j$,
we have $X_j\in\fg^j(F)_{y,r_j}$ for every $j$.
Thus, for every $0\le i<d$, we have 
\[
 \sum_{j=0}^{i-1}X_j+(n^0)'
 \in\fg^i(F)_{y,r_i+}
 \qquad
 \text{and}
 \qquad
 \sum_{j=0}^{i}X_j+(n^0)'
 \in\fg^{i+1}(F)_{y,r_i}.
\]

We first prove
\ref{cor:generic-chain-compatibility-proof-1}$\implies$
\ref{cor:generic-chain-compatibility-proof-2}.
Starting with the given quadruple for $G^d=G$, we apply
Corollary~\ref{cor:generic-reduction} successively in
$G^{i+1}$ for $i=d-1,\ldots,0$, with
\[
 r=r_i,\qquad
 Y_r=X_i,\qquad
 Y_{>r}=\sum_{j=0}^{i-1}X_j+(n^0)'.
\]
At the first step, the required genericity is
\ref{cor:generic-chain-compatibility-proof-1}, and
at each subsequent step, it follows from the preceding
application of Corollary~\ref{cor:generic-reduction}.
This gives a Whittaker quadruple for each $G^i$
satisfying
\eqref{eq:Whittaker-compatibility1} and
\eqref{eq:Whittaker-compatibility2}.
Whenever the quadruple for $G^{i+1}$ is conjugated,
we apply the same conjugation to all the quadruples
already chosen for $G^{i+1},\ldots,G^d$.
The previously established compatibilities are preserved
because $G^{i+1}$ fixes $X_j$ for $j\ge i+1$.

At the last step, Corollary~\ref{cor:generic-reduction}
also shows that $(n^0)'$ is $n^0$-generic.
Since both elements are regular nilpotent in $\fg^0(F)$,
Lemma~\ref{lem:Kostant-rational-orbit}, applied to $G^0$
and the semisimple element $0$, implies that they are
$G^0(F)$-conjugate.
A simultaneous $G^0(F)$-conjugation of all the quadruples
then gives $n^0=(n^0)'$ without changing any $X_i$.
This proves
\ref{cor:generic-chain-compatibility-proof-1}$\implies$
\ref{cor:generic-chain-compatibility-proof-2}.

Conversely, suppose that
\ref{cor:generic-chain-compatibility-proof-2} holds.
We prove by induction on $i$ that
$X_i+\cdots+X_0+n^0$ is $n^{i+1}$-generic in $G^{i+1}$.
For $i=0$, this follows directly from
\eqref{eq:Whittaker-compatibility2}.
Suppose that the assertion holds for $i-1$.
By the depth observation above and
Proposition~\ref{prop:Kos-lattice}, after conjugating
$X_{i-1}+\cdots+X_0+n^0$ by an element of $G^i(F)$,
we may assume that
\[
 X_{i-1}+\cdots+X_0+n^0
 \in n^i+{}^{\delta^i}_{\ge0}
 \fg^i(F)_{\fw^i-r_{i-1}\delta^i,r_{i-1}}.
\]
This conjugation fixes $X_i$.
Since $r_{i-1}>r_i$, we have
\[
\begin{aligned}
 {}^{\delta^i}_{\ge0}
 \fg^i(F)_{\fw^i-r_{i-1}\delta^i,r_{i-1}}
 &\subseteq
 {}^{\delta^i}_{\ge0}
 \fg^i(F)_{\fw^i-r_i\delta^i,r_{i-1}}\\
 &\subseteq
 \fg^i(F)_{\fw^i-r_i\delta^i,r_i+}\\
 &=
 \fg^i(F)_{\fw^{i+1}-r_i\delta^{i+1},r_i+},
\end{aligned}
\]
where the last equality follows from
\eqref{eq:Whittaker-compatibility1}.
Combining this with
\eqref{eq:Whittaker-compatibility2}, we obtain that
\[
\begin{aligned}
 X_i+\cdots+X_0+n^0
 &\in X_i+n^i+
 \fg^i(F)_{\fw^{i+1}-r_i\delta^{i+1},r_i+}\\
 &\subseteq
 n^{i+1}
 +{}^{\delta^{i+1}}_{\ge0}
 \fg^{i+1}(F)_{\fw^{i+1}-r_i\delta^{i+1},r_i}
 +\fg^{i+1}(F)_{\fw^{i+1}-r_i\delta^{i+1},r_i+}.
\end{aligned}
\]
Proposition~\ref{prop:Kos-lattice} now shows that
$X_i+\cdots+X_0+n^0$ is $n^{i+1}$-generic.
Taking $i=d-1$ proves
\ref{cor:generic-chain-compatibility-proof-1}.
\end{proof}

\providecommand{\bysame}{\leavevmode\hbox to3em{\hrulefill}\thinspace}
\providecommand{\MR}{\relax\ifhmode\unskip\space\fi MR }
\providecommand{\MRhref}[2]{\href{http://www.ams.org/mathscinet-getitem?mr=#1}{#2}
}
\providecommand{\href}[2]{#2}

\end{document}